\documentclass[10pt,leqno]{article}

\usepackage[english,french]{babel}
\usepackage{amsmath,amssymb,amscd,mathrsfs}
\usepackage{a4wide}
\usepackage[utf8]{inputenc}
\usepackage{fancyhdr}
\usepackage[T1]{fontenc}
\usepackage{entete2}
\usepackage{xcolor}

\usepackage{hyperref}
\hypersetup{linkcolor=black, citecolor=blue}

\newcommand{\FTnom}[2]{\iflanguage{english}{#1}{#2}}

\renewenvironment{theoreme}{ \medskip\refstepcounter{theo}  \noindent\textbf{\FTnom{Theorem}{Th\'eor\`eme} \thetheo}. ---\em}{\em \medskip}
\renewenvironment{proposition}{\medskip\refstepcounter{theo}   \noindent\textbf{Proposition \thetheo}. ---\em}{\em\medskip}
\renewenvironment{corollaire}{\medskip\refstepcounter{theo}  \noindent\textbf{\FTnom{Corollary}{Corollaire} \thetheo}. ---\em}{\em\medskip}
\renewenvironment{lemme}{\medskip\refstepcounter{theo}   \noindent\textbf{\FTnom{Lemma}{Lemme} \thetheo}. ---\em}{\em\medskip}

\renewenvironment{definition}{\medskip\refstepcounter{theo}  \noindent\textbf{\FTnom{Definition}{D\'efinition} \thetheo}. ---}{\medskip}

\renewenvironment{preuve}[1][]{\noindent \textbf{\FTnom{Proof.}{D\'emonstration.}} #1 --- }{\hfill
  \ensuremath{\square} \medskip}
\renewenvironment{remarque}{\medskip\refstepcounter{theo}  \noindent\textbf{\FTnom{Remark}{Remarque} \thetheo}. ---}{\medskip}

\makeatletter
\let\FT@maketitle\maketitle   \let\FT@@maketitle\@maketitle
\let\FT@title\title  \let\FT@author\author  \let\FT@date\date
\let\FT@and\and  \let\FT@thanks\thanks
\let\FT@addcontentsline\addcontentsline

\newcommand{\EnglishVersion}{\selectlanguage{english}}

\newcommand{\FrenchVersion}{%
  \selectlanguage{french}%
  \global\let\maketitle\FT@maketitle   \global\let\@maketitle\FT@@maketitle
  \global\let\title\FT@title  \global\let\author\FT@author  \global\let\date\FT@date
  \global\let\and\FT@and  \global\let\thanks\FT@thanks
  \setcounter{section}{0}\setcounter{subsection}{0}\setcounter{subsubsection}{0}%
  \setcounter{equation}{0}\setcounter{theo}{0}\setcounter{footnote}{0}%
  \renewcommand{\theHsection}{fr.\arabic{section}}%
  \renewcommand{\theHequation}{\theHsubsubsection.\arabic{equation}}%
  \def\theHtheo{\theHsubsubsection.\arabic{theo}}%
  \renewcommand{\tableofcontents}{\section*{\contentsname}\@starttoc{tfr}}%
  \renewcommand{\addcontentsline}[1]{\FT@addcontentsline{tfr}}%
  \hypersetup{bookmarkstype=tfr}%
}
\makeatother
\usepackage[all]{xy} 

\begin{document}
\counterwithin{equation}{subsubsection}


\EnglishVersion
\title{The unipotent contributions in the Arthur trace formula}
\author{Pierre-Henri Chaudouard}
\date{\today}

\maketitle
\textbf{WARNING: this article is written in French. Automatically generated English translation. Please refer to the French version instead p. \pageref{titre:fr}.}
\begin{abstract}
  We make explicit, for each nilpotent orbit, the corresponding contribution in the trace formula for the Lie algebra of $GL(n)$. In particular, we give a combinatorial expression for all the global coefficients of Arthur's trace formula in terms of logarithmic derivatives of partial Dedekind zeta functions (attached to number fields) evaluated at positive integers. This settles a question that had remained open since Arthur's work on the geometric side of the trace formula. Moreover, for a large class of functions, called ``almost invariant'', which contains the ``unit functions'', we relate the nilpotent weighted orbital integrals to more accessible distributions, namely certain zeta functions attached to nilpotent orbits and introduced in a previous article.
\end{abstract}

\tableofcontents

 \section{Introduction}

 \subsection{Motivations}

 \begin{paragr}
   In the body of the article, $F$ is a number field but, for the purposes of this introduction, we shall restrict ourselves to $F=\QQ$, the field of rational numbers. Let $\AAA=\RR\times \prod'_{p }\Qp$ be the ring of adeles of $F$, where the restricted product of the fields $\Qp$ of $p$-adic numbers is taken over all prime numbers $p$ with respect to the compact subgroups $\Zp$ of $p$-adic integers. Let $n\geq 1$ and $G=GL(n)$, viewed as a group scheme over $\ZZ$. Let $K=K_\infty \prod_{p } K_p \subset G(\AAA)$ be the maximal compact subgroup where we take $K_p=GL(n,\ZZ_p)$ for $p$ prime and where $K_\infty$ is the orthogonal group attached to the usual scalar product on $\RR^n$.
   The double quotient $G(F)\back G(\AAA)/ K$ is naturally identified with $ G(\ZZ)\back G(\RR)/ K_\infty$ and hence with the quotient $\rc/K_\infty$ where $\rc$ is the set of lattices in $\RR^n$. Any $\ZZ$-submodule $R$ of $\RR^n$ which is free and of finite type is equipped with a degree, a rank and a slope in the following way:
   \begin{align*}
     &\deg(R)=-\log(\vol( (R\otimes_\ZZ \RR)/R)) \ \ \ &\rang(R)=\dim_\RR(R\otimes_\ZZ \RR)\\
     &\mu(R)=\deg(R)/\rang(R). &
   \end{align*}
   A lattice of $\RR^n$ is a free $\ZZ$-submodule of rank $n$. Note that $R\otimes_\ZZ \RR$ is a subspace of $\RR^n$, hence is equipped with the induced scalar product, which determines the volume (the sublattice generated by an orthonormal basis has volume $1$).
 \end{paragr}

 \begin{paragr}     Let us introduce a parameter $T=(T_1,\ldots,T_n)\in \RR^n$ such that $T_1\geq T_2\geq \ldots\geq T_n$. We shall say that a lattice $R$ of $\RR^n$ is $T$-semistable if, for every non-zero $\ZZ$-submodule $R'\subset R$, we have the inequality of slopes
   \begin{align*}
     \mu(R')+\frac{T_1+\ldots+T_{\rang(R')}}{\rang(R')}\leq \mu(R)+ \frac{T_1+\ldots+T_{n}}{n}.
   \end{align*}
   For $T=0$, we recover the notion of semistability introduced by Stuhler \cite{Stu} and Grayson \cite{Gray}. This notion of $T$-semistability depends only on the isometry or homothety classes of $R$. Let us then consider the function $F(\cdot,T)$ on $G(F)\back G(\AAA)/ K$ defined as follows: for all $g\in G(\AAA)$, we have $F(g,T)=1$ if the isometry class of the lattice $R_g$ corresponding to $g$ is $T$-semistable and $F(g,T)=0$ otherwise. Let $G(\AAA)^1$ be the kernel of the morphism ``absolute value of the determinant'' $|\det|_\AAA$; the quotient $G(F)\back G(\AAA)^1/ K$ corresponds to the classes of lattices of degree $0$. Since the set of classes of lattices of degree $0$ which are $T$-semistable is compact, we deduce that the restriction of $F(\cdot,T)$ to $G(F)\back G(\AAA)^1/ K$ is compactly supported.
 \end{paragr}

 \begin{paragr}    Let $\ggo$ be the Lie algebra of $G$. Let $\of$ be an orbit of $\ggo$ under the adjoint action of $G$, defined over $F$.   Let $f$ be a function in the Schwartz-Bruhat class $\Sc(\ggo(\AAA))$. The following integral is convergent (the integrand is compactly supported)
   \begin{align*}
     J_\of^{\leq T}(f)=\int_{[G]^1}   F(g,T) \sum_{X\in \of(F)} f(\Ad(g^{-1})X)\, dg
   \end{align*}
   where $[G]^1=G(F)\back G(\AAA)^1$ is equipped with an invariant measure. For ``natural'' normalizations, we have $\vol([G]^1,\, dg)=v_n$ with
   \begin{align*}
     v_n=\xi^*(1)\xi(2)\ldots\xi(n),
   \end{align*}
   where $\xi$ is the completed Riemann zeta function, that is, multiplied by the archimedean factor, and $\xi^*(1)$ is the residue of $\xi$ at $s=1$ (which is equal to $1$). According to \cite[Theorem 3.2.1]{cuft}, there exists a unique polynomial in $T$, denoted by $J_\of^{T}(f)$, such that, for all $\eta>0$, there exists $\eps>0$ small enough with
   \begin{align*}
        J_\of^{\leq T}(f)=   J_\of^{T}(f) +O(\exp( -\eps\|T\|))
   \end{align*}
     for $\|T\|\to+\infty $ (here $\|\cdot\|$ is a fixed norm on $\RR^n$) satisfying $\min_{1\leq i\leq n-1} (T_i-T_{i+1})\geq \eta  \|T\|$. We then set $J_\of^{}(f)=   J_\of^{T=0}(f)$. It is in fact possible to express $J_\of(f) $ as an integral, which is recalled in \eqref{en:eq:Jof}.
   \end{paragr}

   \begin{paragr}        Let $S$ be a finite set of places of $F$ which contains the archimedean place. Let $f$ be in the Schwartz-Bruhat class $\Sc(\ggo(F_S))$ of $\ggo(F_S)$. Let $\lc$ be the (finite) set of Levi subgroups of $G$ which contain the diagonal maximal torus $A$. For $M\in \lc$ and a nilpotent orbit $\of$ for the adjoint action of $M$ on its Lie algebra $\mgo$, Arthur introduced nilpotent weighted orbital integrals $J_M(\of,f)$, cf. \cite{ar_unipvar}. In \cite{scuft}, we had proposed an equivalent construction of these integrals which is, in some respects, more convenient, and which will play a central role in this article. The distribution $J_M(\of,f)$ is a signed measure which is absolutely continuous with respect to an invariant measure (well defined up to a constant) on the induced orbit $I_M(\of)$. Here, induction is to be understood in the sense of Lusztig-Spaltenstein \cite{lus-spal}; it admits a very simple description by means of Young diagrams, cf.  § \ref{en:S:LS}. We refer the reader to subsection \ref{en:ssec:IOP nilp} for the precise definition of these integrals and the normalization that we use.  For $M=G$, we get the ordinary orbital integral $J_G(\of,f)$, whose convergence is due to Rao, cf. \cite{rao}. Arthur defines a coefficient $a^M(S,\of)$ by induction. If $M\subsetneq G$, we have $M=\prod_{i=1}^k GL(n_i)$ and $\of=\of_1\times \ldots\times \of_k$ and we set $a^M(S,\of)=\prod_{i=1}^k a^{GL(n_i)}(S,\of_i)$ where the right-hand side is assumed to be known since we have $n_i<n$. For $\of$ a nilpotent orbit in $\ggo$, Arthur then shows the existence of a unique scalar $a^G(S,\of)$ which satisfies, for all $f\in \Sc(\ggo(F_S))$,
     \begin{align*}
     J_\of(f\otimes \un^S)- \sum_{(M,\of') }   |W^M| \, |W^G|^{-1} a^{M}(S,\of') J_M(\of',f)= a^{G}(S,\of) J_G(\of,f)
     \end{align*}
     where the sum is over the pairs consisting of $M\in \lc$, $M\subsetneq G$, and of a nilpotent adjoint orbit $\of'$ such that $I_M(\of')=\of$. More precisely, Arthur works on groups but his methods are easily adapted to our setting. The groups $W^M$ and $W^G$ are the Weyl groups of $(M,A)$ and $(G,A)$. In this article, we shall give a solution to the following two problems:
     \begin{enumerate}
     \item (Semi-)local problem: are there, for simple test functions $f\in \Sc(\ggo(F_S))$, explicit formulas for $J_M(\of,f)$?
     \item Global problem: are there explicit formulas for the coefficients $a^{G}(S,\of)$?
     \end{enumerate}

     For the global problem, Arthur raises the question of the existence of a formula but does not provide any, except for the zero orbit $\of=(0)$. Since such an orbit is never induced from a proper Levi subgroup, the formula above reduces to $J_{(0)}(f\otimes \un^S)=a^{G}(S,\of) f(0)$, from which we deduce $a^{G}(S,\of)=\vol([G]^1)$. For the local problem, the weighted integrals appear as limits of weighted integrals attached to non-nilpotent elements and it does not seem obvious how to extract formulas from this. For $n=2$, the explicit description of the unipotent part of the trace formula was obtained by Jacquet-Langlands \cite{JL} well before all of Arthur's developments. Let us mention the work of Flicker for $n=3$, cf. \cite{Flicker-GL3}. The reader may also consult the work of Hoffmann and Wakatsuki, which concerns the group $Sp(4)$ but also treats $GL(3)$, cf. \cite[Appendix A]{Hoff-Wak}. Let us note moreover that an upper bound for the coefficients $a^{G}(S,\of)$ was obtained by Matz in \cite[Theorem 1.1]{Matz-bounds} and that a general program was developed by Hoffmann in order to understand these coefficients for any reductive group \cite{Hoff-Zeta}.  Let us now summarize the partial results on these questions that we had obtained so far.   For general $n$ and the nilpotent orbits $\of$ that are regular by blocks (these are the ones whose Young diagram is a rectangle), we had solved both problems, cf.  \cite[Theorem 6.2.1]{cuft} for the computation of Arthur's coefficients and \cite[Theorem 9.2.1]{scuft} for the computation of the weighted integral for the unit function.  For the simple nilpotent orbits $\of$ (in the sense that their Young diagram does not have two rows of the same length), we expressed in \cite[Proposition 11.4.1]{cuft} the contribution $J_\of(f)$ in terms of weighted orbital integrals, from which we deduce an integral formula for the coefficient $a^{G}(S,\of)$, cf. \cite[Theorem 12.7.1]{cuft}.
   \end{paragr}

   \begin{paragr}  The role played by Arthur's trace formula in establishing the Langlands functorialities of endoscopic type is well known. The lack of knowledge of the global coefficients has not been an obstacle to the realization of this program: indeed, one considers there not a single trace formula taken in isolation, but several, for different groups, which one seeks to compare for matching test functions. However, another important application of the trace formula is to obtain asymptotics for the automorphic spectrum (such as, for example, the Weyl law with remainder), for which a control of the unipotent part, or even precise bounds for the global coefficients, may be required, cf. for example \cite{LaMuquot,MaMuGAFA, MaMuJussieu,MaMu-L2torsion}. Langlands' ``beyond endoscopy'' program also suggests using functions that are more general than functions which are smooth and compactly supported at almost every place, and a better understanding of the geometric side of the trace formula and, in particular, of its unipotent part seems crucial. Finally, it is clear that the methods of the article carry over, \emph{mutatis mutandis}, to the case of function fields of curves over finite fields (at least if the characteristic is greater than $n$). The trace formula in this setting was first studied by Lafforgue in \cite{Lafforgue-Ast} and then in great generality by Labesse-Lemaire \cite{Lab-Lem}. For the links between the trace formula and the counting of semistable Higgs bundles, we refer the reader to \cite{scfh} and to \cite{Yu} for an application to the counting of $\ell$-adic local systems via the Langlands correspondence established by Drinfeld and L. Lafforgue. Let us finally mention that the trace formula for Lie algebras, cf. \cite{PH1}, reduces the question of evaluating the sum $\sum_{\of} J_\of(f)$ over all orbits to the same question for the Fourier transform of $f$. This plays a role in the work of Matz \cite{Matz-Zeta} on the study of zeta functions attached to the adjoint action of the group $ GL(n)$. Moreover, if the Fourier transform has small enough support, only the nilpotent orbits remain. Over function fields, this approach makes it possible to reduce the problem of counting Higgs bundles to that of counting nilpotent Higgs bundles, cf. \cite{scfh}.

   \end{paragr}

\subsection{Main results}

\begin{paragr}
 We have chosen to present the results according to their nature, global or local, but this should not mislead the reader: the two kinds of results are of course intimately related.
\end{paragr}

\begin{paragr}[Global results.] --- \label{en:S-intro:glob} Let $\zeta$ be the Riemann zeta function and $\zeta^*(s)=(s-1)\zeta(s)$. For simplicity of exposition, we shall take $S=\{\infty\}$ but our results hold for any finite set $S$ of places, provided that $\zeta$ is replaced by the Riemann zeta function completed by its archimedean factor and deprived of the Euler factors indexed by the places in $S$.   We define
    \begin{align}\label{en:eq-intro:Li}
      & L_0(s)= \log(\zeta^{*}(1+s)/ \zeta^{*}(1))\\
\nonumber      & L_b(s)= \log(\zeta(1+b+s)/ \zeta(1+b)) \ \forall b\geq 1.
    \end{align}
    which can be viewed as Taylor series with vanishing constant term. For integers $1\leq k_1\leq k_2$ and $i\geq 0$, we set
  \begin{align}\label{en:eq-intro:wk1k2}
      w(k_1,k_2,i)=\sum_{j=1}^{k_1}L^{(i)}_{k_2-j}(0).
    \end{align}

    \begin{remarque}
      The quantities $w(k_1,k_2,i)$ are given by remarkable expressions. For example, $w(1,1,1)$ is Euler's constant. For $b,i \geq 1$ we have
      \begin{align*}
        L_b^{(i)}(0)=(-1)^i\sum_{n=1}^\infty \Lambda(n)\frac{(\log n)^{i-1}}{n^{b+1}}
      \end{align*}
      where we introduce the von Mangoldt function $\Lambda$, which appears in the expansion $-\frac{\zeta'(s)}{\zeta(s)}=\sum_{n\geq1}\Lambda(n)\,n^{-s}$. For $i\geq 1$, we have, cf. \cite[(4.1), (4.3)]{Bomb-Lag}
      \begin{align*}
        L_0^{(i)}(0)=(-1)^i\lim_{x\to\infty}\Big(\sum_{n\leq x}\frac{\Lambda(n)(\log n)^{i-1}}{n}-\frac{(\log x)^i}{i}\Big).
      \end{align*}
    \end{remarque}
     
    Let $\of$ be a nilpotent orbit and $Y_\of$ the associated Young diagram (in our dictionary, a diagram consisting of a single row corresponds to a zero orbit and a diagram consisting of a single column to a regular orbit). Let $R$ be the set of rows of $Y_{\of}$.    For a non-empty subset $C\subset R$, we set
     \begin{align}\label{en:eq-intro:poids S}
     w_C=  w(m_C^-,m_C^+,|C|-1),
     \end{align}
     where $m_C^{+}\geq m_C^{-}$ are the lengths of the longest and of the shortest row in $C$.

     \begin{theoreme}\label{en:thm-intro:coeff} (cf. Theorem \ref{en:thm:dvp fin} for a more general version)
       Let $M$ be such that $\of=I_M((0))$. Then
       \begin{align}\label{en:eq-intro:aGinfty}
         a^G( \infty,  \of)= \frac{ \vol([M]^1)  }{|\Norm_W(M)/W^M|} \sum_{ \tc} \prod_{C\in \tc} w_C
       \end{align}
       where the sum is over all hypertrees on $R$.
     \end{theoreme}

     \begin{remarque}
       Here $[M]^1$ is the quotient $M(F)\back M(\AAA)^1$ and the exponent $1$ means that we take the subgroup of $M(\AAA)$ on which the determinants of the blocks of $M(\AAA)$ have absolute value $1$. It is also the product $\prod_{k\in R} v_{m_k}$ where $m_k$ is the length of $k$. Similarly, $\Norm_W(M)/W^M$, which is the quotient of the normalizer of $M$ in the Weyl group of $G$ by the Weyl group of $M$, has an order which can be expressed purely in terms of the diagram $Y_\of$, cf. § \ref{en:S:ens Lof}. We call hypertree any set of subsets of $R$ of cardinality at least $2$ whose bipartite incidence graph (whose vertices are the elements of the disjoint union of $R$ and $\tc$) is a tree, cf. § \ref{en:par:hyper}.
     \end{remarque}

     The map $X\mapsto I_n+X$, where $I_n$ is the identity matrix of size $n$, induces a $G$-equivariant isomorphism from the nilpotent cone in $\ggo$ onto the unipotent variety of $G$, whence a bijection between nilpotent orbits and unipotent orbits. It is not difficult to see that, in this correspondence, the nilpotent coefficients defined above are equal to Arthur's unipotent coefficients. Arthur in fact defines coefficients $a^G(\infty,\oc)$ for any conjugacy class $\oc$ in $G$ defined over $F$, cf. \cite[eq. (8.1)]{dist_orb}. Let us recall here that we work with $G=GL(n)$. In particular, there exist elements $\ga, u\in G(F)$, respectively semisimple and unipotent, such that $\oc$ is the orbit of $\ga u =u\ga$. The most important case (to which all situations reduce) is the case where $\gamma$ is elliptic, in the sense that its characteristic polynomial is a power of an irreducible polynomial. Let $E/F$ be the extension defined by the latter and $d=[E:F]$. The centralizer $G_\ga$ of $\ga$ in $G$ is then identified with the restriction of scalars $\Res_{E/F}(GL_{n/d,E})$. For suitable choices of measures, we then have $a^G(\infty, \oc)=a^{G_\ga}(\infty, \oc_u)$ where $\oc_u$ is the $G_\ga$-orbit of $u$.  The general version of Theorem \ref{en:thm-intro:coeff}, cf. Theorem \ref{en:thm:dvp fin}, then gives an expression for the latter coefficient. Our theorem therefore does compute all the coefficients of the trace formula.

Inspired by conjectures of Hausel and Rodriguez-Villegas on the mixed Hodge polynomial of certain character varieties, cf. \cite{HRV}, we had formulated a conjecture, cf. Conjecture 11.4.1 of \cite{suvta}, for the evaluation of $J_\of(\un)$ where $\un\in \Sc(\ggo(\AAA))$ is the ``unit'' function, obtained as the tensor product of the Gaussian function $X\in \ggo(\RR)\mapsto \exp(-\pi\trace(\,^t X X))$ at the archimedean place and of the characteristic functions of the $\ggo(\Zp)$ for the primes $p$.   Conjecture 11.4.1 of \cite{suvta} is, up to a slight rewriting, the equality between the expression \eqref{en:eq:conjsuvta} and $J_\of(\un)$. Let us state our results on $J_\of(\un)$.

     \begin{theoreme}       \label{en:cor-intro:coef}
       \begin{enumerate}
       \item (cf. Corollary \ref{en:cor:unite}) We have $J_\of(\un)=  a^G(\emptyset,\of)$ where $a^G(\emptyset,\of)$ is given by formula \eqref{en:eq-intro:aGinfty} in which the Riemann zeta function is replaced by the completed zeta function $\xi$.
       \item (cf. Theorem \ref{en:thm:conjsuvta}) Conjecture 11.4.1 of \cite{suvta} is true.
       \end{enumerate}
     \end{theoreme}
       \end{paragr}

       \begin{paragr}[Local results.] --- \label{en:S-intro:loc}They concern the computation of the nilpotent weighted orbital integrals $J_M(\of,f)$ for $\of$ a nilpotent $M$-orbit in $\mgo$. Here again, it is easy to translate the results into the setting of Arthur's unipotent weighted orbital integrals.

         To simplify the exposition, we consider only one place $v$ of $F$ (finite or not) but the results hold for a product of completions of $F$ at a finite number of places. They apply to a class of functions $\SI(\ggo(F_v))\subset \Sc(\ggo(F_v))$ which appeared naturally in our previous work \cite{suvta} and which we had called ``almost invariant'' functions. For any parabolic subgroup $P\subset G$ with semistandard Levi factor $M$, one can define a ``constant term'' $f_P$ which belongs to the Schwartz space of $\mgo(F_v)$. When $f_P$ depends only on $M$, and this for all $M$, we say that $f$ is almost invariant. The functions that are bi-invariant under $K_v$, for example the unit function $\un_v$, are almost invariant. Note that this function enjoys an additional property: its constant term can again be interpreted as a unit function on $\mgo(F_v)$.

         Let $f\in \Sc(\ggo(F_v))$. The nilpotent weighted orbital integral $J_M(\of,f)$ is given by a signed measure which is absolutely continuous with respect to the invariant measure on the induced orbit $I_M(\of)$; in fact one multiplies the invariant measure by a weight. Its computation is by no means obvious since it requires \emph{a priori} to know simultaneously the relative positions of $\Zp$-lattices in $\Qp ^n$ with respect to different flags which are stable under a fixed element of $I_M(\of)$ (these are the Richardson flags of \cite{scuft}). Only the cases where such a flag is unique could be computed for the unit function (this is the case of the elements that are ``regular by blocks'', characterized by the fact that the Young diagram is a rectangle), cf. \cite[Section 9]{scuft}. In fact, one can interpret the weight as a certain polynomial on the space of $(G,M)$-orthogonal families (cf. § \ref{en:S:fam ortho} for reminders on this notion introduced by Arthur) which is evaluated on the family given by the relative positions mentioned above. One could have taken a slightly more sophisticated point of view by introducing certain toric varieties, as Kottwitz does in his presentation of the work of Arthur and Waldspurger on the local trace formula, cf.  \cite{K-LTF}. By taking other polynomials, we obtain in subsection \ref{en:ssec:zeta} an integral which is easier to compute: it turns out to be the local component of a zeta function attached to $\of$ and introduced in \cite[Section 8]{suvta}. We denote it by $Z_{\of_{L}}^{L}(\phi,s)$ where $s\in \CC$, $L$ is a Levi subgroup which contains $M$ and $\of_L=I_M^L(\of)$ is the nilpotent orbit in the Lie algebra $\lgo$ of $L$ induced from $(M,\of)$. It depends on a function $\phi\in \Sc(\lgo(F_v))$. In fact, we rather use the function $\tilde Z_{\of_{L}}^{L}(\phi,s)$ obtained by dividing $Z_{\of_{L}}^{L}(\phi,s)$ by $Z_{\of_{L}}^{L}(\un_v,0)$ where $\un_v$ is the ``unit'' function. The link between the weights which give respectively the weighted integral and the zeta function is expressed, modulo a certain power of $s$, in a recursive way by means of similar objects on the parabolic subgroups, cf. Corollary \ref{en:cor:entiere}. When one evaluates on almost invariant functions, a familiar phenomenon occurs: the objects attached to parabolic subgroups depend only on their Levi factor. We then obtain:
         
     \begin{theoreme}\label{en:thm-intro:IOP loc} (cf. Theorem \ref{en:thm:IOP loc}; for a semi-local variant cf. Theorem \ref{en:thm:IOP semiloc})
    Let $f\in\SI(\ggo(F_v))$. We have
    \begin{align*}
   \lim_{s\to 0} \frac1{s^{r_M^G}}\sum_{L}  (-1)^{r_L^G} r_L^G! \,     \tilde Z_{\of_{L}}^{L}(f_{L},s)  =  J_M^G(\of,f),
    \end{align*}
    where the sum is over the Levi subgroups $L$ containing $M$, and the coefficient $r_L^G$ is the difference between the dimensions of the center of $L$ and of that of $G$. Finally, $f_L$ is the constant term of $f$ along any parabolic subgroup with Levi factor $L$.
\end{theoreme}

For the unit function $\un_v$, the zeta integrals $\tilde Z_{\of_{L}}^{L}(f_{L},s)$ can be computed explicitly in terms of the Young diagram, cf. Proposition \ref{en:prop:zeta unv}. One can then deduce a computation of $  J_M^G(\of,\un_v)$ in the spirit of formula \eqref{en:eq-intro:aGinfty}, cf. Theorem \ref{en:thm:IOP unite} and Remark \ref{en:rq:IOP unite}.
\end{paragr}

\subsection{About the proof}

\begin{paragr}
  The starting point of our proof is a formula that we had obtained in \cite[Theorem 10.1.1]{suvta} and which gives the global contribution $J_\of(f)$ as the limit, when $s$ tends to $0$, of an expression denoted by $s \Sigma_\of(f,s)$ and built from two types of functions of the variable $s$: on the one hand, the global zeta integrals, which are the counterparts of the local zeta integrals mentioned above, and, on the other hand, truncated integrals of Eisenstein series. This construction is recalled in \eqref{en:eq:Sigmas}. According to \cite{suvta}, this formula holds under several conditions: the function $f$ has to be (locally everywhere) almost invariant and compactly supported, with small enough support. Moreover, although a method is proposed in \cite{suvta}, the computation of the truncated integrals of Eisenstein series is not carried out there. We do it in section \ref{en:sec:Eis}: in fact, all the computations are simply a specialization of the computation for the simplest Eisenstein series (induced from a Borel subgroup). The result which is used in the end is a simple equivalent at $s=0$ for these truncated integrals, cf. Theorem \ref{en:thm:Thetao}. It is then possible to prove that the limit of $s \Sigma_\of(f,s)$ exists in fact for every almost invariant $f$ without any auxiliary condition on the support. Moreover, one can compute it by means of the local theory sketched in § \ref{en:S-intro:loc} above, in terms of the local weighted orbital integrals and of explicit coefficients, cf. Theorem \ref{en:thm:une limite}. This is the key result. It is then easy, by combining it with \cite[Theorem 10.1.1]{suvta}, to obtain the formulas for the coefficients $a^G(S,\of)$. We also obtain the fact that \cite[Theorem 10.1.1]{suvta} holds in fact for \emph{every} almost invariant function.
\end{paragr}

\begin{paragr}  Some elementary lemmas of a combinatorial nature obtained in subsection \ref{en:ssec:id comb} play a central technical role and bring out certain sums indexed by hypertrees. It seems to us that these results should have something in common with results of Mellit, cf. \cite{Mellit-Duke}, on the integrality of certain expressions introduced by Hausel and Rodriguez-Villegas, and with the results of Mellit \cite{Mellit-Invent, Mellit-Annals} and Schiffmann \cite{Schif} on the counting of Higgs bundles on curves over finite fields. In \cite{scfh}, we had explained how the geometric side of the trace formula (or rather its variant for Lie algebras, cf. \cite{PH1}) evaluated at a very simple test function gave this count. In doing so, we had arrived at certain conjectures which refined those of Hausel and Rodriguez-Villegas in the sense that they gave, for each orbit $\of$, the computation of the counterpart of the distribution $J_\of(f)$. There is an important difference here: Schiffmann and Mellit consider the nilpotent count as a whole and they obtain universal polynomials in the cardinality of the residue field and the Frobenius eigenvalues.  The computation of $J_\of(f)$ over function fields, on the other hand, does not produce such polynomials: for example, for the zero orbit one gets the volume attached to $G$, that is, the count of vector bundles, which is given by Siegel's formula and hence by a rational function rather than a polynomial. In particular, the computation of $J_\of(f)$ for function fields cannot be interpreted as a count of semistable Higgs bundles. It would be interesting to obtain a cohomological interpretation of it. Moreover, the techniques of subsection \ref{en:ssec:id comb} can be applied to the formulas of Hausel and Rodriguez-Villegas and one may hope that our methods shed new light on these formulas.
\end{paragr}

\subsection{Organization of the article and acknowledgements}

\begin{paragr}
  The notation and the various conventions are presented in subsections \ref{en:ssec:notations}, \ref{en:ssec:mesures} and \ref{en:ssec:mes-gp}. The link between induction and Young diagrams is recalled in subsection \ref{en:ssec:Young}. Subsection \ref{en:ssec:id comb} introduces the combinatorics which underlies many results of the article. The most important result is Lemma \ref{en:lem:hypertree}, which gives the asymptotics of certain combinatorially constructed series. Subsection \ref{en:ssec:fam orthog} gives reminders on Arthur's orthogonal families. We establish there a crucial result, namely Corollary \ref{en:cor:entiere}, which relates the weights of the nilpotent weighted orbital integrals to the one which appears in certain zeta functions. Section \ref{en:sec:IOP} is devoted to the local theory of weighted orbital integrals and of the zeta functions attached to nilpotent orbits. Subsection \ref{en:ssec:rappel scuft} fixes the setting and the notation. Subsection \ref{en:ssec:zeta} introduces the zeta functions and subsection \ref{en:ssec:IOP nilp} the weighted orbital integrals. In subsection \ref{en:ssec:une formule}, we exploit Corollary \ref{en:cor:entiere} to obtain an expression of the weighted integrals in terms of zeta functions: the final result is Theorem \ref{en:thm:IOP loc}. In subsection \ref{en:ssec:semiloc}, we extend the previous results to the ring $\prod_{v\in S}F_v$ for $S$ a finite set of places. We also give the computation of the weighted orbital integral of the unit function, cf. Theorem \ref{en:thm:IOP unite}, which uses the combinatorics of subsection \ref{en:ssec:id comb}. Section \ref{en:sec:Eis} is devoted to computations of truncated integrals of Eisenstein series. The truncations and the various Eisenstein series are introduced in subsections \ref{en:ssec:tronc} and \ref{en:ssec:Eis} respectively. The computation is first carried out for the series induced from the Borel subgroup in subsection \ref{en:ssec:ITEis}. The final result, namely Theorem \ref{en:thm:Thetao}, is established in subsection \ref{en:ssec:Thetaof}. The final section \ref{en:sec:theorie glob} gives the proof of the main global results. We begin by recalling the distributions in the trace formula attached to the orbits in subsection \ref{en:ssec:contrib nil}, then we introduce in subsection \ref{en:ssec:zetaglob} the global counterpart of the zeta functions which appeared in section \ref{en:sec:IOP}. The main results are then stated in subsection \ref{en:ssec:resultats}. The proofs of the auxiliary results are postponed to subsection \ref{en:ssec:une limite}.
\end{paragr}

\begin{paragr}[Acknowledgements.] --- I am grateful to J.-L. Waldspurger for having pointed out to me, some time ago, that Theorem 10.1.1 of \cite{suvta} should hold without any condition on the support.   I thank the Institut Universitaire de France (IUF) for providing me with ideal working conditions and the Agence Nationale de la Recherche for partial support (project: ANR-25-CE40-4664). I benefited from the hospitality of the Morningside Center of Mathematics in Beijing, during a stay in which this article was completed. The results of the present work were presented at the conference for the thirtieth anniversary of the Morningside Center and I warmly thank the organizers for their invitation.
\end{paragr}

\section{Preliminaries}

\subsection{Notation}\label{en:ssec:notations}

\begin{paragr}
  For every integer $n\geq 1$, we denote $[n]=\{1,2,\ldots,n\}$.  Let $\RR_{>0}$ be the set of positive real numbers. It is a group under multiplication. We denote by $\Re(z)$ and $\Im(z)$ the real part and the imaginary part of a complex number $z\in\CC$. For every $\sigma\in \RR$, we denote by $\CC_{>\sigma}$, resp.  $\CC_{\geq \sigma}$, the set of $z\in \CC$ such that $\Re(z)>\sigma$, resp. $\geq \sigma$.
 \end{paragr}

 \begin{paragr} For the moment, $F$ denotes a field of characteristic $0$.  Let $G$ be an algebraic group defined over $F$. Let $N_G$ be its unipotent radical and $Z_G$ its center. We denote by the same letter in lower-case Gothic type, here $\ggo$, its Lie algebra.    Let $X^*(G)$ be the group of rational characters of $G$ defined over $F$. The adjoint action of $G$ on $\ggo$ is denoted by $\Ad$. Unless otherwise stated, a subgroup of $G$ means an algebraic subgroup of $G$ defined over $F$.   Assume that $G$ is connected and reductive.  For all subgroups $M\subset H$ of $G$, let $\fc^H(M)$ be the set of parabolic subgroups of $G$ contained in $H$ and containing $M$. A Levi subgroup of $G$ is a Levi factor of a parabolic subgroup of $G$. Let $M$ be a Levi subgroup of $G$ and $\pc^H(M)$ the set of parabolic subgroups of $G$ contained in $H$ of which $M$ is a Levi factor.  Every parabolic subgroup $Q\in \fc^H(M)$ has a unique Levi factor, denoted by $M_Q$, which contains $M$. In particular, $Q=M_Q N_Q$ is a Levi decomposition of $Q$. The image of the map $Q\in\fc^H(M) \mapsto M_Q$ is denoted by $\lc^H(M)$. When $H=G$, we omit the exponent $G$ in the notation.  Let $P\in \pc(M)$.  Let $A_P=A_M$ be the maximal split subtorus of the center of $M$.  For every subgroup $H$ of $G$ which is stable under conjugation by $A_M$, we denote by $\Sigma^H_M$ the set of roots of $A_M$ on $\hgo$.  If $H=N_P$, we write $\Sigma_P=\Sigma^{N_P}_M$. Let $Q\in \fc^G(P)$, $\Sigma_P^Q=\Sigma_P\cap \Sigma^{M_Q}_M$ and $\Sigma_P^{N_Q}=\Sigma_P\cap \Sigma^{N_Q}_{M}$. Let $\Delta_P^Q$ be the set of simple roots in $\Sigma^{Q}_{P}$. When $Q=G$, we omit the exponent $G$ if the context is clear, for example $\Delta_P=\Delta_P^G$.   We have $\Delta_P^Q\subset \Delta_P$.
    \end{paragr}
    
\begin{paragr}
  For every $P\in \pc(M)$, let $\ago_P=\Hom(X^*(P),\RR)$ and its dual $\ago_P^*=X^*(P)\otimes_\ZZ\RR$.   Let $\bg \cdot, \cdot \bd$ be the canonical pairing between $\ago_P^*$ and $\ago_P$. The restriction morphism $X^*(P)\to X^*(M)$ is bijective, which allows us to identify $\ago_P$ with $\ago_M=\Hom(X^*(M),\RR)$, and similarly for the dual spaces.

Let $M\subset L$ be Levi subgroups and $P\in \pc(M)$ and $Q\in \pc(L)$ be such that $P\subset Q$. Using the restriction morphism $X^*(M)\to X^*(A_M)$, we identify $\ago_M^*$ with $X^*(A_M)\otimes \RR$. In this way, we have $\Sigma_M^G\subset \ago_M^*$. Let $\ago_P^{Q,*}$ be the subspace of $\ago_P^*$ generated by $\Delta_P^Q$; it depends only on $M$ and $L$, and we also denote it by $\ago_M^{L,*}$. We denote by $\rho_P^Q$ the half-sum of the elements of $\Sigma^{Q}_{P}$.    To each $\al\in \Delta_P$ is associated a coroot $\al^\vee\in \ago_P$ (cf. \cite{ar1}). We denote by $\Delta_P^{Q,\vee}$ the set of coroots of the elements of $\Delta_P^Q$. Dually to the restriction morphism $X^*(L)\to X^*(M)$, we have a projection $\ago_{M} \to \ago_{L}$ whose kernel is denoted by $\ago_M^{L}$. The set $\Delta_P^{Q,\vee}$ forms a basis of $\ago_M^{L}$. The latter is in perfect duality with $\ago_M^{L,*}$.  The orthogonal in $\ago_M$ of $\ago_M^{L,*}$ is identified with $\ago_L$ via the projection $\ago_M\to \ago_L$. We thus have decompositions
$$\ago_M=\ago_M^L\oplus \ago_L$$
and similarly for the duals. We denote with an index $\CC$ the $\CC$-vector space obtained by base change; thus $\ago_{M,\CC}^G=\ago_M^G\otimes_\RR \CC$. We denote by $\Re$ and $\Im$ the associated real and imaginary parts.

Let $\hat{\Delta}_P^Q$ be the basis of weights of $\ago_M^{L,*}$, that is, the basis dual to $\Delta_P^{Q,\vee}$: we index its elements $(\varpi_\al)_{\al\in \Delta_P^Q}$ with $\bg \varpi_\be,\al^\vee\bd=\delta_{\al,\be}$ (Kronecker symbol). Let $\hat{\Delta}_P^{Q,\vee}$ be the basis of coweights, that is, the basis of $\ago_M^{L}$ dual to $\Delta_P^{Q}$. Similarly, we index its elements $(\varpi_\al^\vee)_{\al\in \Delta_P^Q}$. Finally, for every $\Delta\subset \ago_M$, we denote by $\ZZ(\Delta)$ the subgroup generated by $\Delta$.
\end{paragr}

\begin{paragr} We fix a minimal parabolic subgroup $B\subset G$ as well as a Levi factor $A$ of $B$. The elements of $\fc^G(B)$, resp. $\fc^G(A)$, are called standard, resp. semistandard, in what follows.   Let $P\subset Q$ be standard parabolic subgroups of $G$. Let $\tau_P^Q$ and $\hat{\tau}_P^Q$ be the characteristic functions of the open cones in $\ago_P^Q$ defined respectively by the sets of roots ${\Delta}_P^{Q}$ and of weights $\hat{\Delta}_P^Q$.  We still view them as functions on $\ago_{B}$ via the projection $\ago_{B}\to \ago_P^Q$.
\end{paragr}

\begin{paragr} From now on, $F$ is a number field. Let $V_F$ be the set of its places, $\oc_F$ its ring of integers and $\AAA$ its ring of adeles.  For every $v\in V_F$ let $F_v$ be the completion of $F$ at $v$ and $|\cdot|_v$ the corresponding normalized absolute value on $F_v$. Let $|\cdot|_\AAA$ be the morphism $\AAA^\times\to \RR_{>0}$, trivial on $F^\times$, given by the product over $v\in V_F$ of the normalized absolute values $|\cdot|_v$. Let $V_{F,\infty}$ be the subset of archimedean places and $V_F^{\infty}$ that of finite places. For every finite set $S\subset V_F$, we denote $F_S=\prod_{v\in S}F_v$ and by $\AAA^S$ the ring of adeles outside $S$, so that we have $\AAA=F_S\times\AAA^S$. For $S=V_{F,\infty}$, we get $F_\infty=F\otimes_\QQ\RR=F_{V_{F,\infty}}$ and $\AAA_f=\prod'_{v\in V_F^\infty}F_v$ is the ring of finite adeles; we also have $\AAA=F_\infty\times \AAA_f$. For $v\in V_F^{\infty}$, let $\oc_v\subset F_v$ be the ring of integers. Let $\hat\oc_F=\prod_{v\in V_F^\infty}\oc_v$. Let $\varpi_v$ be a uniformizer and $\kappa_v=\oc_v/(\varpi_v)$ the residue field, whose cardinality is denoted by $q_v$. For convenience, we set
  \begin{align*}
    [G]=G(F)\back G(\AAA)
  \end{align*}
  for every algebraic group defined over $F$.
\end{paragr}

\begin{paragr}\label{en:S:GLn}
  Let $n\geq 1$ be an integer and $G_n=GL(n)$, viewed as a group scheme over $\ZZ$. Let $B_n$ be the subgroup of upper triangular matrices and $A_n$ the subgroup of diagonal matrices.  When the context is clear, we omit the indices and simply write $G,B,A$.  This will allow us to consider the points of these groups with values in rings of integers. The rest of the time, we shall regard these groups as groups over $F$ (after base change).  Let $W=W_n$ be the Weyl group of $(G,A)$. We identify $W$ with the subgroup of $GL(n,\ZZ)$ consisting of permutation matrices.  Let $K=\prod_{v\in V_F} K_v \subset G(\AAA)$ be the maximal compact subgroup defined as follows:

  \begin{align*}
    K_v=\left\lbrace
       \begin{array}{l}
            O(n,\RR) \text{ if } v \in V_{F,\infty} \text{ is real}; \\
            U(n,\RR)  \text{ if } v \in V_{F,\infty} \text{ is complex}; \\
              GL(n,\oc_v)    \text{ if } v \in V_{F}^{\infty}.
       \end{array}\right.
  \end{align*}
  where $O(n,\RR)$, resp.  $U(n, \RR)$, is the orthogonal, resp. unitary, group attached to the quadratic form on $\RR^n$, resp. the Hermitian form on $\CC^n$, for which the canonical basis is an orthonormal basis. Let $P$ be a parabolic subgroup of $G$.  The map $\chi\in X^*(P)\mapsto \log|\chi(x)|_\AAA$, for $x\in P(\AAA)$, provides a canonical homomorphism $H_P:P(\AAA) \to \ago_P$ which is trivial on the subgroups $P(F)$ and $P(\AAA)\cap K$. The Iwasawa decomposition $G(\AAA)=N_P(\AAA) M_P(\AAA)K$ induces a map $P(F)\back G(\AAA)/K \to P(F)\back  P(\AAA)/ P(\AAA)\cap K$ which, by composition with $H_P$, gives a map still denoted by $H_P$
  \begin{align*}
    H_P:G(\AAA) \to \ago_P.
  \end{align*}
  Let $G(\AAA)^1$ be the kernel of $H_G$. We set
  \begin{align*}
    [G]^1=G(F)\back G(\AAA)^1.
  \end{align*}
  We denote $M_P(\AAA)^1=M_P(\AAA)\cap \Ker(H_P)$ and we set
  \begin{align*}
    [M_P]^1=M_P(F)\back M_P(\AAA)^1.
  \end{align*}
  Let $\overline{\ago_B^{+}}\subset\ago_B$ be the closed acute Weyl chamber (defined by the set $\Delta_B$). Let $\ago_{B}^{P,*,+}\subset  \ago_B^{*}$ be the open acute Weyl chamber (defined by the set $\Delta_B^{P,\vee}$).
\end{paragr}

\begin{paragr}[Numerical invariants.] ---\label{en:S:inv num}
Let $M\in \lc^G(A)$ and $L\in  \lc^G(M)$. We set
  \begin{align*}
        r_M=\dim(\ago_M),  \ \   r_M^L=\dim(\ago_M^L), \ \   \mu_M^L= (-1)^{r_M^L} r_M^L! \, .
  \end{align*}
  Let $P\in \fc^G(A)$ and $Q\in \fc^G(P)$.  We also set
  \begin{align*}
    r_P=r_{M_P},  \ \   r_P^Q=r_{M_P}^{M_Q}, \  \ \mu_P^Q=\mu_{M_P}^{M_Q}.
  \end{align*}

  The parabolic subgroup $P$ is the stabilizer of a certain flag $0\subsetneq W_1\subsetneq \ldots\subsetneq W_{r_P}=F^n$. Let $d_i=\dim(W_i)$. We set $\ga_G=1$ and for $P\subsetneq G$
\begin{align*}
  \ga_P= \frac{1}{(r_P-1)!}\prod_{i=2}^{r_P}\frac{d_i-d_{i-1}}{d_i}.
\end{align*}
For every $Q\in \fc^G(P)$, we set
\begin{align*}
  \eps_P^Q =(-1)^{r_P-r_Q}= (-1)^{\dim(\ago_P^Q)}.
\end{align*}
\end{paragr}

\begin{paragr}[Schwartz--Bruhat spaces.] --- \label{en:S:Sc-arch}
Let $V$ be a finite-dimensional $\RR$-vector space, equipped with a norm $\|\cdot\|$ and a basis, whence differentiation operators $\partial^\al$ with $\al\in\NN^{\dim V}$. The Schwartz space $\Sc(V)$ is the space of functions $\phi:V\to\CC$ of class $C^\infty$ such that, for all integers $m,N\geq0$,
\begin{align*}
  \nu_{m,N}(\phi)=\sup_{|\al|\leq m}\ \sup_{x\in V}(1+\|x\|)^N|\partial^\al\phi(x)|<\infty
\end{align*}
with $|\al|=\sum_{i=1}^{\dim(V)}\al_i$. It is a Fréchet space, equipped with the family of seminorms $(\nu_{m,N})_{m,N}$. For $v\in V_{F,\infty}$, we apply this to $V=\ggo(F_v)$ and $V=\ggo(F_\infty)$, viewed as $\RR$-vector spaces.  Note that we have
\begin{align*}
  \Sc(\ggo(F_\infty))=\hat\bigotimes_{v\in V_{F,\infty}}\Sc(\ggo(F_v)),
\end{align*}
where we take the completed tensor product (projective or injective, which amounts to the same).

  Let $v\in V_F^\infty$ and $V$ a finite-dimensional $F_v$-vector space.  The Schwartz--Bruhat space $\Sc(V)$ is the space of locally constant and compactly supported functions $\phi:V\to\CC$. For $\oc_v$-lattices $L\subset L'$ of $V$, let $\Sc_{L,L'}(V)$ be the finite-dimensional subspace of functions which are supported in $L'$ and invariant under translation by $L$. Let us fix a lattice $L_0\subset V$. We write
\begin{align*}
  \Sc(V)=\varinjlim_{k\in \NN}\Sc_{\varpi_v^kL_0,\varpi_v^{-k}L_0}(V)
\end{align*}
which then equips $\Sc(V)$ with a locally convex topology.  This construction applies in particular to $V=\ggo(F_v)$.

The space $\Sc(\ggo(\AAA_f))$ is the space of locally constant and compactly supported functions on $\ggo(\AAA_f)$. It is also the union of the finite-dimensional subspaces $\Sc_{L,L'}(\ggo(\AAA_f))$, where $L\subset L'$ runs over the compact open subgroups of $\ggo(\AAA_f)$. For an integer $k\geq 1$, let $L_k=k!\,\ggo(\hat\oc_F)\subset L'_k=(k!)^{-1}\ggo(\hat\oc_F)$. We then have
\begin{align*}
  \Sc(\ggo(\AAA_f))=\varinjlim_{k\geq 1}\Sc_{L_k,L'_k}(\ggo(\AAA_f) )
\end{align*}
which, as before, equips $\Sc(\ggo(\AAA_f))$ with a locally convex topology. We have the restricted tensor product
\begin{align*}
  \Sc(\ggo(\AAA_f))=\bigotimes{}'_{v\in V_F^\infty}\Sc(\ggo(F_v))
\end{align*}
with respect to the characteristic functions of $\ggo(\oc_v)$.

The Schwartz--Bruhat space of $\ggo(\AAA)$ is the algebraic tensor product
\begin{align*}
  \Sc(\ggo(\AAA))=\Sc(\ggo(F_\infty))\otimes\Sc(\ggo(\AAA_f)),
\end{align*}
viewed as a space of functions on $\ggo(\AAA)=\ggo(F_\infty)\times\ggo(\AAA_f)$. It is again a locally convex space.
\end{paragr}

\subsection{Measures on fields and adeles}\label{en:ssec:mesures}

\begin{paragr}\label{en:S:Hecke}
  Let $\dd$ be the different of $F/\QQ$, that is, the ideal of $\oc_F$ which is the inverse of the codifferent defined by
  \begin{align*}
   \dd^{-1}= \{x\in F\mid\mathrm{trace}_{F/\QQ}(x\oc_F)\subset\ZZ\}.
  \end{align*}
  Its completion $\dd_v$, at a finite place $v$ above a prime $p$, is the local different of $F_v/\QQ_p$. We have $\Nm(\dd)=|\oc_F/\dd|=|\disc(F)|$ where $\disc(F)$ is the absolute discriminant of $F$.  By a theorem of Hecke, the class of $\dd$ in the class group of $F$ is a square: we fix $a\in F^\times$ and a fractional ideal $\dd'$ of $F$ such that $a\dd=(\dd')^2$. For every finite place $v$, we denote by $\dd_v'$ the completion of $\dd'$ at $v$.
\end{paragr}

\begin{paragr} Let $\psi_\QQ$ be the additive character of the group $\AAA_\QQ$ of adeles of $\QQ$ defined by $\psi_\QQ((x_p)_{p})=\prod_{p} \psi_p(x_p)$, where $p$ runs over the set of prime numbers to which the symbol $\infty$ is adjoined and where we have $\psi_\infty(x_\infty)=e^{-2i\pi x_\infty}$ for $x_\infty\in \RR$ and $\psi_p(x_p)=e^{2i\pi\{x_p\}_p}$ for $x_p\in \Qp$, where $\{x_p\}_p$ is the $p$-adic fractional part of $x_p$. This character is trivial on $\QQ$.

  For every $x\in \AAA$, we set
  \begin{align*}
    \psi(x)=\psi_\QQ(\mathrm{trace}_{F/\QQ}(ax)).
  \end{align*}
  Then $\psi$ is an additive character of the quotient group $F\back\AAA$. For every $v\in V_F$, let $\psi_v$ be the component of $\psi$ on $F_v$. Let $dx_v$ be the measure on $F_v$ which is self-dual for the character $\psi_v$. Let us make this measure explicit. At a real place, it is the measure $|a|_v^{1/2}dx$ where $dx$ is the Lebesgue measure on $\RR$. At a complex place, it is the measure $2|a|_v^{1/2} dx\,dy$ where $dx\,dy$ is the Lebesgue measure on $\CC$. At a finite place, it is the Haar measure which gives volume $1$ to the submodule $(\dd'_v)^{-1}$, which is self-dual for $\psi_v$. We then put on $\AAA$ the product measure $dx= \prod_vdx_v$. The quotient $F\back\AAA$ is equipped with the quotient measure of $dx$ by the counting measure on $F$: this quotient then has volume $1$.
 \end{paragr}

 \begin{paragr}
   Let $\Gamma$ be Euler's Gamma function. We set
   \begin{align*}
     &        \Gamma_\RR(s)=\pi^{-s/2}\Gamma(s/2)  \\
     &  \Gamma_\CC(s)=\Gamma_\RR(s)\Gamma_\RR(s+1)=2(2\pi)^{-s}\Gamma(s)  .
   \end{align*}
     For $v\in V_F$, we define meromorphic functions $\xi_v(s)$ of the variable $s$ by
   \begin{align*}
     \xi_v(s)=\left\lbrace
       \begin{array}{l}
            |a|_v^{-s/2}\Gamma_\RR(s)  \text{ if } v \in V_{F,\infty} \text{ is real}; \\
            |a|_v^{-s/2}\Gamma_\CC(s) \text{ if } v \in V_{F,\infty} \text{ is complex}; \\
             \Nm(\dd_v')^s   \frac1{1-q_v^{-s}}   \text{ if } v \in V_{F}^{\infty}.
       \end{array}\right.
   \end{align*}
   
   The Euler product
   \begin{align*}
     \xi_F(s)=\prod_{ v \in V_{F}} \xi_v(s)
   \end{align*}
   converges for $s\in \CC_{>1}$ and extends to a meromorphic function on $\CC$, still denoted by $\xi_F$. For every finite set $S\subset V_F$, we write $\xi_F(s)=\xi_{F,S}(s) \xi_F^S(s)$ where $\xi_{F,S}(s) $ is the finite product over $v\in S$ of the $\xi_v(s)$ and $\xi_F^S$ is the meromorphic continuation of the Euler product
   \begin{align*}
     \xi_F^S(s)=\prod_{ v \in V_{F}\setminus S} \xi_v(s)
   \end{align*}
which converges for $s\in \CC_{>1}$. Since we have
   \begin{align*}
     \prod_{v\ \text{finite}}\Nm(\dd'_v)^s\prod_{v\mid\infty}|a|_v^{-s/2}=\Nm(\dd')^s\,|\Nm(a)|^{-s/2}=|\disc(F)|^{s/2},
   \end{align*}
   we get
  \begin{align*}
      \xi_F(s)=|\disc(F)|^{s/2}\,\Gamma_\RR(s)^{r_1}\Gamma_\CC(s)^{r_2}\, \xi_F^{V_{F,\infty}}(s),
   \end{align*}
   where $r_1$ and $r_2$ are the respective numbers of real and complex places (up to conjugation). The function $\xi_F$ does not depend on the choice of $a$ and $\dd'_v$ satisfying $a\dd=(\dd')^2$.
  
 We recall that we have $\xi_F(1-s)=\xi_F(s)$ and that $\xi_F$ has exactly two poles, at $s=0$ and $s=1$, which are simple.  The residue of $\xi_F$ at $s=1$ is $\xi_F^*(1)$ where we set $\xi^*_F(s)=(s-1)\xi_F(s)$. Similarly, for every finite set $S\subset V_F$, $\xi_F^S$ has a simple pole at $s=1$ with residue $\xi_F^{S,*}(1)$ where we set $\xi^{S,*}_F(s)=(s-1)\xi_F^S(s)$.
\end{paragr}

\begin{paragr}For every $v\in V_F$, we define a Haar measure $d^\times x_v$ on $F_v^\times$ by setting:
  \begin{align*}
     d^\times x_v=\xi_v(1)dx_v/|x_v|_v .
   \end{align*}

   We equip $\AAA^\times$ with the product measure $d^\times x=\prod_vd^\times x_v$.   Let $\AAA^1$ be the subgroup of elements $x$ such that $|x|_\AAA=1$. We equip $\AAA^1$ with the Haar measure such that the quotient measure on $\RR_{>0}\simeq \AAA^1\back \AAA^\times$ is $dt/t$.    The quotient $F^\times \back\AAA^1$ is equipped with the quotient measure by the counting measure on $F^\times$. We then have $\vol( F^\times \back\AAA^1)=\xi^*_F(1)$.
 \end{paragr}

 \subsection{Measures on groups and Lie algebras}\label{en:ssec:mes-gp}

 \begin{paragr}
   We follow the conventions of the previous subsections. We fix $n \geq 1$ and we resume the notation $G=G_n, B,A$ etc. of § \ref{en:S:GLn}.
 \end{paragr}
 
 \begin{paragr}\label{en:S:mes Lie}
   Let $v\in V_F$. The canonical basis $(e_i)_{1\leq i \leq n}$ of $\ZZ^n$ and its dual basis $(e_i^*)_{1\leq i \leq n}$ give a basis of $\ggo$, as a Lie algebra over $\ZZ$ identified with $\End_\ZZ(\ZZ^n)$, consisting of the elementary matrices $e_i^*\otimes e_j$ for $1\leq i,j \leq n$. This allows us to identify $\ggo(F_v)$ with $(F_v)^{n^2}$, which is then equipped with the measure $dX_v$, the product of the additive measures defined above.
   More generally, for every $\ZZ$-submodule $\ugo$ of $\ggo$ generated by a family of elementary matrices, we equip $\ugo(F_v)$ with a Haar measure. This holds in particular for the Lie algebras of $M_P,N_P,P$.
 \end{paragr}

 \begin{paragr}    \label{en:S:f autoduale}   We define a Fourier transform on $\Sc(\ggo(F_v))$ by
   \begin{align*}
     \hat\phi_v(Y_v)=\int_{ \ggo(F_v)  }\phi_v(X_v)\psi_{v}(\trace(X_vY_v))\,dX_v.
   \end{align*}

Let $\un_v=\un_v^{\ggo}\in \Sc(\ggo(F_v))$ be defined for $X\in \ggo(F_v)$ by
\begin{align}\label{en:eq:fct fv}
  \un_v(X)=\begin{cases}\exp\big(-\pi|a|_v\,\trace({}^tXX)\big)&v\ \text{real},\\ \exp\big(-2\pi|a|_v^{1/2}\,\trace({}^t\bar XX)\big)&v\ \text{complex},\\ \un_{(\dd'_v)^{-1}\ggo(\oc_v)}(X)&v\ \text{finite},\end{cases}
 \end{align}
 where $\bar X$ denotes the complex conjugate and $\un_{(\dd'_v)^{-1}\ggo(\oc_v)}$ is the characteristic function of the lattice $(\dd'_v)^{-1}\ggo(\oc_v)$. For $S\subset V_F$ finite, we also define $\un_{S}=\un_{S}^{\ggo}=\otimes_{v\in S} \un_v^{\ggo}$ and $\un^{S}=\un^{S,\ggo}=\otimes_{v\in V_F\setminus S} \un_v^{\ggo}$. For $S=\emptyset$, we get $\un=\un_{\AAA}^{\ggo}=\otimes_{v\in V_F} \un_v^{\ggo}$.  Let us note the following properties, whose verification is left to the reader.

 \begin{proposition}\label{en:prop:fct f_v}
   \begin{enumerate}
   \item The function $\un_v$ is invariant under $X\mapsto k_1Xk_2$ for all $k_1,k_2\in K_v$ and under transposition.
   \item We have $\hat \un_v=\un_v$. In particular,
 \begin{align}
   \label{en:eq:int f}
   \int_{\ggo(F_v)} \un_v(X_v)\,dX_v=\un_v(0)=1.
 \end{align}
\item  Let $\ugo\oplus \vgo=\ggo$ be a direct sum decomposition into subspaces generated by elementary matrices. For all $X\in \vgo(F_v)$ and $Y\in \ugo(F_v)$, we have
  \begin{align*}
    &\un_v(X+Y)= \un_v(X)\un_v(Y)\\
    &\int_{\ugo(F_v)}\un_v(X+Y) \, dY=\un_v(X).
  \end{align*}
   \end{enumerate}

\end{proposition}

 \end{paragr}

 \begin{paragr}\label{en:S:Haar gp}
   Let $v\in V_F$.  We equip $A(F_v)=(F_v^\times)^n$ with the product measure. For every semistandard parabolic subgroup $P$, the canonical basis of $\ZZ^n$ allows us to identify $N_P(F_v)$ with $F_v^{\dim(N_P)}$ and we equip $N_P(F_v)$ with the Haar measure which is the product of the additive measures on $F_v$. The group $K_v$ is equipped with the Haar measure which gives it volume $1$. The group $G(F_v)$ is then equipped with the measure compatible with the Iwasawa decomposition $G(F_v)=N_B(F_v) A(F_v)K_v$, that is, for every integrable function, we have
   \begin{align*}
        \int_{G(F_v)}f(g_v)\,dg_v=\int_{N_B(F_v)}\int_{A(F_v)}\int_{K_v}f(n_v t_v k_v)\,e^{-\bg2\rho_B^G,H_B(t_v)\bd}\,dt_v\,dn_v\,dk_v.
   \end{align*}
   Let $P\in \fc^G(B)$. The group $M_P(F_v)$ is then equipped with the product of the measures on its linear blocks. This is compatible with the decomposition $G(F_v)=N_P(F_v) M_P(F_v)K_v$ in the sense that, for every integrable function, we have
   \begin{align*}
        \int_{G(F_v)}f(g_v)\,dg_v=\int_{N_P(F_v)}\int_{M_P(F_v)}\int_{K_v}f(n_vm_vk_v)\,e^{-\bg2\rho_P^G,H_P(m_v)\bd}\,dm_v\,dn_v\,dk_v.
   \end{align*}
Let us remark that with these choices, we have
   \begin{align*}
     dg_v=\big(\prod_{i=1}^n\xi_v(i)\big)\,dX_v/|\det (X_v)|_v^n,
   \end{align*}
   where the measure $dX_v$ is that of § \ref{en:S:mes Lie}; in particular, although $\vol(K_v,dk_v)=1$, we have
   \begin{align}\label{en:eq:volGo}
     \vol(G(\oc_v),dg_v)=\Nm(\dd'_v)^{-n(n-1)/2}
   \end{align}
which is equal to $1$ only for almost all $v$.

Let us recall the following computation of the Godement-Jacquet integral for the self-dual function $\un_v$ defined in \eqref{en:eq:fct fv}: for every $s\in \CC_{>n-1}$, we have
   \begin{align}\label{en:eq:GJv}
     \int_{G(F_v)}\un_v(g_v)\,|\det (g_v)|_v^s\,dg_v=\xi_v(s)\xi_v(s-1)\cdots   \xi_v(s-n+1).
   \end{align}
   
The groups $A(\AAA), N_B(\AAA), M_P(\AAA), N_P(\AAA), G(\AAA),K$ are then equipped with the product of the local measures. We then have the counterparts of the integral formulas above, for example
\begin{align*}
  \int_{G(\AAA)}f(g)\,dg=\int_{N_P(\AAA)}\int_{M_P(\AAA)}\int_Kf(nmk)\,e^{-\bg2\rho_P^G,H_P(m)\bd}\,dm\,dn\,dk.
\end{align*}

For $\un=\otimes_{v\in V_F} \un_v$, we have the global variant of the Godement-Jacquet integral for $s\in \CC_{>n}$
\begin{align}\label{en:eq:GJ}
  \int_{G(\AAA)}\un (g)\,|\det g|_\AAA^s\,dg=\xi_F(s)\xi_F(s-1)\cdots   \xi_F(s-n+1).
\end{align}
\end{paragr}

\begin{paragr} \label{en:S:mes ago}  Let $P\in \fc^G(A)$. We equip $\ago_P=\ago_{M_P}$ with the Haar measure $dH_P$ which gives covolume $1$ to the lattice $\Hom_\ZZ(X^*(M_P),\ZZ)\subset \ago_P$. Let $Q\in \fc^G(P)$. We then equip $\ago_{M_P}^{M_Q}=\ago_P^Q\simeq \ago_P/\ago_Q$ with the quotient measure. In this case, the lattice in $\ago_P^Q$ generated by $\Delta_P^{Q,\vee}$ has covolume $1$.  We define polynomials in the variable $\la\in \ago_{P,\CC}^{*}$
   \begin{align*}
     \theta_P^Q(\la)= \prod_{\al \in \Delta_P^Q} \bg \la,\al^\vee\bd.
   \end{align*}
   This is Arthur's definition (\cite{trace_inv} p.15) with our conventions on measures.

   We equip $M_P(\AAA)^1$ with the measure which gives back to the quotient $M_P(\AAA)/M_P(\AAA)^1$, identified with $\ago_P$ via $H_P$, the measure on $\ago_P$.  For $P=G$, the group $G(\AAA)^1$ is thus equipped with the measure which gives the measure $dt/t$ to the quotient $G(\AAA)^1\back G(\AAA)\simeq\RR_{>0}$, the isomorphism being induced by $|\det|_\AAA$.  We set
   \begin{align*}
     v_P=\vol([M_P]^1).
   \end{align*}
   We have the explicit computation
   \begin{align*}
     v_P=\prod_{i=1}^rv_{n_i}
   \end{align*}
   where $(n_1,\ldots,n_r)$ is the type of $P$ and where we have set
  \begin{align}\label{en:eq:vm}
\forall m\geq 1 \     v_m=\xi_F^*(1)\xi_F(2)\cdots\xi_F(m).
  \end{align}

 Let $A_{P,\QQ}$ be the maximal $\QQ$-split subtorus of the restriction of scalars $\mathrm{Res}_{F/\QQ}Z_{M_P}$. Let $A_P^\infty$ be the neutral component of $A_{P,\QQ}(\RR)$. The map $H_P$ induces an isomorphism $A_P^\infty\simeq \ago_P$ which, by transport of structure, equips $A_P^\infty$ with a Haar measure. We have $[M_P]\simeq [M_P]^1\times A_P^\infty$. For every integrable function $f$ on $P(F)\back G(\AAA)$, we have
\begin{equation}
  \label{en:eq:integ}
  \int_{P(F)\back G(\AAA)}f(g)\,dg=\int_{[N_P]}\int_{[M_P]^1}\int_{A_P^\infty}\int_Kf(nmak)\,e^{-\bg2\rho_P,H_P(a)\bd}\,da dm\,dn\,dk.
\end{equation}
Note that with our choices $[N_P]$ has volume $1$.
\end{paragr}

\begin{paragr}[Almost invariant functions.] --- \label{en:S:pinv} Let $f\in \Sc(\ggo(F_v))$. Let $P\in \fc^G(A)$. We then have a map $f\mapsto f_P$ from $ \Sc(\ggo(F_v))$ to $\Sc(\mgo(F_v))$, which is called the constant term along $P$ and which is defined by
  \begin{align*}
  \forall  X\in \mgo(F_v), \ \    f_P(X)=\int_{K_v} \int_{\ngo_P(F_v)} f(k^{-1}(X+U)k)\,dUdk.
  \end{align*}
 
   \begin{definition}\label{en:def:inv}
     A function $f\in \Sc(\ggo(F_v))$ is said to be \emph{almost invariant} if for all $P,Q\in \fc^G(A)$ such that $M_Q=M_P$ we have
     \begin{align*}
       \forall X\in \mgo_P(F_v), \ \      f_Q(X)= f_P(X).
     \end{align*}
   \end{definition}

   Let $ \SI(\ggo(F_v))\subset \Sc(\ggo(F_v))$ be the subspace of almost invariant functions. For every $L\in \lc^G(A)$ and all $P,Q\in \pc^G(L)$ we have $f_P=f_Q$ and we denote this function simply by $f_L$.

   Let $\Sc(\ggo(F_v))^{K_v}\subset  \Sc(\ggo(F_v))$ be the subspace of functions which are left and right $K_v$-invariant. We recall that we have $\Sc(\ggo(F_v))^{K_v}\subset  \SI(\ggo(F_v))$, cf. \cite[Remark 6.1.2]{suvta}.
 \end{paragr}

 \begin{paragr} For every $S\subset V_F$, we define in a similar way a ``constant term'' map $f\mapsto f_P$ from $\Sc(\ggo(\AAA^S)) $, resp.  $\Sc(\ggo(F_S)) $ if $S$ is non-empty, to $\Sc(\mgo(\AAA^S)) $,  resp. $\Sc(\mgo(F_S)) $, as well as the subspace $ \SI(\ggo(\AAA^S))$, resp.  $ \SI(\ggo(F_S))$, of almost invariant functions (cf. \cite[§ 6.1]{suvta}). For $P\in \fc^G(A)$, the constant term $f_P$ of an almost invariant function depends only on $M_P$ and can then be denoted by $f_{M_P}$.
 \end{paragr}

 \subsection{Nilpotent orbits and Young diagrams}\label{en:ssec:Young}

 \begin{paragr}
   Let $n\geq 1$ and $G=G_n$. Let $\of$ be a nilpotent orbit in $\ggo$. Such an orbit is uniquely determined by its Jordan decomposition.  Let $r$ be the size of the largest Jordan block which appears in this decomposition. For $1\leq j\leq r$, let $d_j$ be the multiplicity of the Jordan block of size $j$. We have $\sum_{j=1}^rjd_j=n$. The orbit $\of$ is then entirely determined by its Young diagram $Y_\of$, which is the diagram consisting of $d_r$ columns with $r$ boxes, then $d_{r-1}$ columns with $r-1$ boxes, etc. We thus get a bijective correspondence $\of\mapsto Y_\of$ between nilpotent orbits in $\ggo$ and diagrams consisting of $n$ boxes and arranged in left-justified rows, with the property that the length of the rows decreases from top to bottom. In this correspondence, the zero orbit corresponds to a single row (a single Jordan block of size $1$ with multiplicity $n$) and the regular orbit to a single column (a single Jordan block of size $n$ with multiplicity $1$). We set for $1\leq k \leq r$
   \begin{align*}
     m_k=d_k+d_{k+1}+\ldots+d_r.
   \end{align*}
   This is the number of boxes of the $k$-th row. Let $y\in Y_\of$ be the box located in row $k$ and column $i$, with $1\leq k\leq r$ and $1\leq i\leq m_k$; the arm $b_y$ is the number of boxes to the right of $y$ and the leg $j_y$ the number of boxes below it, in other words we have:
   \begin{align*}
     b_y=m_k-i=\sum_{j\geq k}d_j-i,\qquad j_y=|\{ 1\leq k'\leq r\mid m_{k'}\geq i\}|-k.
   \end{align*}
   The hook length is defined by $c_y=b_y+j_y+1$.
 \end{paragr}

 \begin{paragr}[Lusztig-Spaltenstein induction.] ---  \label{en:S:LS} Let $M\in \lc^G(A)$. Then $M$ is identified with $G_{n_1}\times \ldots\times G_{n_k}$ for $n_1+\ldots+n_k=n$. Let $\of_M$ be a nilpotent $M$-orbit in $\mgo$. This amounts to giving, for every $1\leq i\leq k$, a Young diagram $Y_i$ with $n_i$ boxes. The Lusztig-Spaltenstein induced orbit, denoted by $I_M^G(\of_M)$, is the nilpotent orbit in $\ggo$ whose Young diagram is obtained by merging the rows of the $Y_i$ and reordering them so that their length is decreasing from top to bottom.
    \end{paragr}

    \begin{paragr}   \label{en:S:YB}   Let $X= [r]$ be the set of rows of $Y_\of$, numbered in decreasing order of length.  We set
       \begin{align*}
     \ell_{Y_\of}!=\prod_{i\geq 1} \ell_{Y_\of,i}!
   \end{align*}
   where $\ell_ {Y_\of,i}=|\{1\leq k \leq r \mid m_k=i\}|$.   For every non-empty $B\subset X$, we have a Young diagram $Y_B$ consisting of the rows of $Y_\of$ with index $i\in B$. We then set $\ell_{B,i}= \ell_{Y_B,i}$ for $i\geq 1$ and $ \ell_B!=  \ell_{Y_B}!=\prod_{i\geq 1} \ell_{B,i}!$.

 We also denote
  \begin{align*}
     m_B^+=\max_{x\in B}(m_x) \ \text{  and  } \ m_B^-=\min_{x\in B}(m_x).
  \end{align*}
\end{paragr}

\begin{paragr} \label{en:S:diff} Let $R$ be a commutative $\QQ$-algebra. For every integer $b\geq 0$, let $L_b\in sR[[s]]$. For every $B\subset X$, we define
  \begin{align}\label{en:eq:LaB}
  \La_B(s)=\sum_{y\in Y_B}L_{b_y}(j_y s) \in  R[[s]],
  \end{align}
  where $b_y$ and $j_y$ are the arm and the leg of $y$ in the diagram $Y_B$.   Note that we have $\La_\emptyset=0$ by convention and that if $j_y=0$ we have $L_{b_y}(j_y s)=0$.   For $C\subset X$, we set
  \begin{align}\label{en:eq:phiB}
    \varphi_C(s)=\sum_{B\subset C}(-1)^{|C\setminus B|}\La_B(s)\in  sR[[s]].
  \end{align}
  Here again, we have $\varphi_\emptyset=0$. By Möbius inversion, we have $\La_C=\sum_{ B\subset C}\varphi_B$ for $C\subset X$. We set, for integers $1\leq k_1\leq k_2$ and $i\geq 0$
    \begin{align}\label{en:eq:wk1k2}
      w_{(L_b)_{b\geq 0}}(k_1,k_2,i)=\sum_{j=1}^{k_1}L^{(i)}_{k_2-j}(0).
    \end{align}

  We set, for non-empty $C\subset X$,
  \begin{align}\label{en:eq:poids}
     w_C=w_{(L_b)_{b\geq 0}}(m_C^-,m_C^+,|C|-1).
  \end{align}
The notation $L^{(p)}_{b}$ denotes the $p$-th derivative of $L_b$ so that, if $C$ is a singleton, we have $p=0$ and $w_C=0$.

\begin{lemme}\label{en:lem:asym phi}
Let $C\subset X$ be non-empty and $p=|C|-1\geq 0$. The formal series $\varphi_C$ vanishes if $C$ is a singleton and satisfies in general
\begin{align}\label{en:eq:asym phi}
  \varphi_C(s)=w_C s^{|C|-1}+s^{|C|}R[[s]].
\end{align}

\end{lemme}

\begin{preuve}
  In $Y_B$, the box $(i,j)$, where $i\in B$ is the row index and $1\leq j \leq m_i$ the column index, has arm $b=m_i-j$ and leg
  \begin{align*}
    N_{ij}(B)=|\{i'\in B| i'>i, m_{i'}\geq j\}|.
  \end{align*}
  Thus
  \begin{align*}
\La_B(s)=\sum_{i\in B}\sum_{j=1}^{m_i} L_{m_i-j}(    N_{ij}(B)s).
  \end{align*}
We have $\varphi_{\{i\}}=\La_{\{i\}}=0$.
  
Let $C\subset X$ with $p=|C|-1\geq 1$.  The contribution of the box $(i,j)$ to $\varphi_C(s)$ is

\begin{align*}
  \sum_{\{i\}\subset B\subset C}  (-1)^{|C\setminus B|}L_{m_i-j}(  N_{ij}(B)s).
\end{align*}
If $i\notin C$, it vanishes. If there exists $k\in C\setminus\{i\}$ such that $k<i$ or $m_k<j$, the terms attached to $B$ and $B\cup\{k\}$, for $B\subset C$ such that $i\in B$ and $k\notin B$, cancel each other since $N_{ij}(B)= N_{ij}(B\cup\{k\})$. If this is not the case, then $m_i=m_C^+$ and all the rows of $C$ reach column $j$, that is, $j\leq m_C^-$. It follows that we have $N_{ij}(\{i\}\cup B')=|B'|$ for every $B'\subset C\setminus\{i\}$. The contribution is then equal to
\begin{align*}
    \sum_{B'\subset C\setminus\{i\}}(-1)^{p-|B'|}\,L_{m_C^+-j}(|B'|s).
\end{align*}
We then get
\begin{align*}
  \varphi_C=\sum_{j=1}^{m_C^-}  \, \sum_{q=0}^{p}(-1)^{p-q}C_p^q  L_{m_C^+-j}(q s).
\end{align*}
To get the leading term, we write $L_b(qs)=\sum_{m=0}^{\infty }\frac{L_b^{(m)}(0)}{m!}q^m s^m$ and we use
\begin{align*}
  \sum_{q=0}^p (-1)^{p-q} C_p^q    q^m = \left\lbrace
  \begin{array}{l}
    0 \text{ if } m<p ;\\
    p! \text{ if } m=p.
  \end{array}
 \right.
\end{align*}
The result follows.
\end{preuve}

\begin{remarque}\label{en:rq:asym}
  One can introduce the following variant:
   \begin{align*}
  \La_B'(s)=\sum_{y\in Y_B}L_{b_y}((1+b_y+  j_y) s) \in  R[[s]],
   \end{align*}
   in other words, in the definition of $\La_B$ we replace the leg $j_y$ by the hook length. Let $\varphi_C'$ be associated with $\La_B'$ by relation \eqref{en:eq:phiB}. Then, going back over the proof of Lemma \ref{en:lem:asym phi}, one can check that $\varphi_C'$ satisfies relation \eqref{en:eq:asym phi} for the \emph{same} coefficient $w_C$. The only difference is that $\varphi_C'$ does not necessarily vanish for a singleton.
\end{remarque}

\end{paragr}

 \subsection{Combinatorial identities}\label{en:ssec:id comb}

 \begin{paragr}
  Let $X$ be a non-empty finite set. Let $\mathscr{P}(X)$, resp.  $\Pi(X)$, be the set of subsets, resp. partitions, of $X$. The set of partitions is equipped with a partial order: for all $\pi,\pi'\in \Pi(X)$, we have $\pi\leq \pi'$ if for every $B\in \pi$ there exists $C\in \pi'$ such that $B\subset C$.  Let $\hat 1_X\in \Pi(X)$ be the greatest element, namely the partition of $X$ consisting of the single set $X$. Recall that $\Pi(X)$ equipped with this order is a lattice. For all $\pi,\pi'\in \Pi(X)$, we denote by $\pi \vee \pi'$,  resp. $\pi \wedge \pi'$, the least upper bound, resp. the greatest lower bound.
  Let $\pi,\pi'\in \Pi(X)$ be such that $\pi\leq \pi'$. For every $B\in \pi'$, let $\pi|_B\in \Pi(B)$ be the trace of $\pi$ on $B$. We set:
  \begin{align*}
\mu(\pi,\pi') = \prod_{B \in \pi'} (-1)^{|\pi|_B|  -1}\,(|\pi|_B|-1)!
  \end{align*}
We also set
  \begin{align*}
    \mu(\pi)=\mu(\pi,\hat 1_X)= (-1)^{|\pi|-1}(|\pi|-1)!
  \end{align*}
\end{paragr}

\begin{paragr}[Möbius inversion formula.] ---\label{en:S:mobius}   Let $R$ be a commutative $\ZZ$-algebra.  We have the Möbius inversion formula given, for all maps $f,g : \Pi(X) \to R$, by the equivalence between
  \begin{enumerate}
  \item  for every $\pi'\in \Pi(X)$, $ g(\pi') = \sum_{\pi \leq \pi'} f(\pi) $;
  \item    for every $\pi'\in \Pi(X)$, $f(\pi') =\sum_{\pi \leq \pi'}\mu(\pi,\pi')      g(\pi)$.
  \end{enumerate}

\end{paragr}

\begin{paragr}\label{en:S:Ac} For every $N\in \mathscr{P}(X)$, let $\Ac_N$ be a $\CC$-vector space. We assume $\Ac_\emptyset=\CC$. For all disjoint subsets $N$ and $N'$ of $X$, we are given a product $\Ac_N\times\Ac_{N'}\to\Ac_{N\cup N'}$, denoted by $(x,y)\mapsto xy$, that is, a bilinear map $\Ac_N\times\Ac_{N'}\to\Ac_{N\cup N'}$. We assume that these products are commutative and associative, in an obvious sense, and that the element $1\in\Ac_\emptyset=\CC$ is a neutral element.

  Let $\Ac$ be the set of maps $a$ from $\mathscr{P}(X)$ to $\bigcup_{N\in   \mathscr{P}(X)}\Ac_N$ such that for every $N\in \mathscr{P}(X)$ we have $a_N\in \Ac_N$. Then $\Ac$ is naturally a $\CC$-vector space (for the laws inherited from the $\Ac_N$) and it is also a $\CC$-algebra for the product defined as follows:
  \begin{align*}
    \forall a,b\in \Ac \ \ (a\cdot b)_N=\sum_{C\in \mathscr{P}(N)   }a_C\,b_{N\setminus C}
  \end{align*}
  This product is commutative and associative; its neutral element is the family $\un$ which is equal to $1$ on $\emptyset$ and to $0$ elsewhere. Let $\Ac^0$ and $\Ac^1$ be the subsets consisting of the $a\in \Ac$ which satisfy respectively $a_\emptyset=0$ and $a_\emptyset=1$.
For all $a\in \Ac$, $N\in  \mathscr{P}(X)$ and $\pi\in\Pi(N)$, we set $a_\pi=\prod_{B\in\pi}a_B\in\Ac_N$.
\end{paragr}

\begin{paragr} Let us begin with a definition inspired by \cite{Cumulant}.
  
\begin{definition}\label{en:def:cumulant}
\begin{enumerate}
\item The moment of an element $a\in \Ac^0$ is defined by $m(a)_\emptyset=1$ and for every $N\not=\emptyset\in  \mathscr{P}(X)$
  \begin{align*}
    m(a)_N=\sum_{\pi\in\Pi(N)}a_\pi .
  \end{align*}
\item The cumulant of an element $a\in \Ac^1$ is defined by $\kappa(a)_\emptyset=0$ and for every $N\not=\emptyset  \in  \mathscr{P}(X) $
  \begin{align*}
    \kappa(a)_N=\sum_{\pi\in\Pi(N)}\mu(\pi)\,a_\pi.
  \end{align*}
\end{enumerate}
\end{definition}

\begin{lemme} \label{en:lem:vers Mob}Let $a\in \Ac^{0}$ and $b\in  \Ac^1$.
  \begin{enumerate}
  \item We have $b=m(a)$ if and only if $b_\pi=\sum_{\pi'\leq\pi}a_{\pi'}$ for all $N\not=\emptyset\in  \mathscr{P}(X)$ and $\pi\in \Pi(N)$.
  \item We have $a=\kappa(b)$ if and only if $a_\pi=\sum_{\pi'\leq\pi}  \mu(\pi',\pi) b_{\pi'}$ for all $N\not=\emptyset\in  \mathscr{P}(X)$ and $\pi\in \Pi(N)$.
  \end{enumerate}
  \end{lemme}

  \begin{preuve}
    For each assertion, we get the necessary condition by multiplying the relations relative to the blocks of $\pi$ and the sufficient condition by taking $\pi=\hat 1_{N}$.
  \end{preuve}

  \begin{proposition}\label{en:prop:inverse}
The map $m:\Ac^{0}\to \Ac^1$ is a bijection with inverse $\kappa$.
\end{proposition}

\begin{preuve} Let $a\in \Ac^{0}$ and $b\in  \Ac^1$. We have to prove that $b=m(a)$ if and only if $a=\kappa(b)$. Using Lemma \ref{en:lem:vers Mob}, we see that the desired equivalence follows from the Möbius inversion formula of § \ref{en:S:mobius}.
\end{preuve}

\begin{proposition} \label{en:prop:m kappa}
  \begin{enumerate}
  \item  For $a,b\in \Ac^{0}$, we have $m(a)\cdot m(b)=m(a+b)$. In particular, $m(a)\cdot m(-a)=\un$.
  \item For $a,b\in \Ac^{1}$, we have $\kappa(a\cdot b)=\kappa(a)+\kappa(b)$.
  \end{enumerate}
 \end{proposition}

 \begin{preuve} Proposition \ref{en:prop:inverse} shows that the two assertions are equivalent. We shall prove assertion 1.       Let $N\not=\emptyset\in  \mathscr{P}(X)$. We have
      \begin{align*}
        (m(a)\cdot m(b))_N&=\sum_{C\in  \mathscr{P}(N)} \sum_{\pi_1\in\Pi(C)}\sum_{\pi_2\in\Pi(N\setminus C)}a_{\pi_1}b_{\pi_2}\\
        &=  \sum_{\pi \in\Pi(N)} \prod_{C\in \pi} (a_C+b_C).
      \end{align*}
      We recognize $m(a+b)$. Assertion 1 is then clear.
 \end{preuve}
 
\end{paragr}

\begin{paragr}[Hypergraphs.]\label{en:par:hyper} ---  Let $\hc$ be a hypergraph on $X$, that is, $\hc$ is a (possibly empty) set of subsets of $X$ of cardinality $\geq 2$. We put on $X$ the equivalence relation given by $x\sim x'$ if $x=x'$ or if there exist $A_1,A_2,\ldots,A_k\in \hc$ such that $x\in A_1$, $x'\in A_k$ and $A_{i}\cap A_{i+1}\not=\emptyset$ for $1\leq i <k$. Let $\pi_\hc\in \Pi(X)$ be the partition associated with this relation. We say that $(X,\hc)$ is connected if $\pi_\hc=\hat 1_X$. For every $X'\in \pi_{\hc}$, we denote by $\hc_{X'}\subset \hc$ the subset of the $A\in \hc$ such that $A\subset X'$. Then $\hc_{X'}$ is a hypergraph on $X'$ and $(X',\hc_{X'})$ is connected. The $(X',\hc_{X'})$ are the connected components of $(X,\hc)$ and we denote by $c(\hc)$ their number.  Note that $\hc$ is the union of the $\hc_{X'}$ when $X'$ runs over $\pi_\hc$ and that the latter are pairwise disjoint. If $X$ is a singleton, the only hypergraph on $X$ is the empty hypergraph and it is connected. We set $e(\hc)=\sum_{A\in\hc}(|A|-1)$.

  \begin{lemme}\label{en:lem:hyper}
    We have $e(\hc)\geq|X|-c(\hc)$.
  \end{lemme}

  \begin{preuve} We introduce the incidence graph $\Ga(\hc)$, which is the bipartite graph with vertices $X\sqcup\hc$, where $x\in X$ is joined to $A\in \hc$ if and only if $x\in A$. The number of connected components of $\Ga(\hc)$ is equal to $c(\hc)$, its number of edges is $e(\hc)+|\hc|$ and its number of vertices is $|X|+|\hc|$ (cf. \cite{Berge} p.376). In particular, cf. \cite[Theorem 1, p. 15]{Berge}, we have
    \begin{align*}
      e(\hc)+|\hc| -(|X|+|\hc|) +c(\hc)\geq 0.
    \end{align*}
  \end{preuve}
  
  A hypertree on $X$ is a connected hypergraph for which we have $e(\hc)=|X|-c(\hc)$, in other words the incidence graph is a tree. If $X$ is a singleton, the only hypertree on $X$ is the empty hypergraph. For every subset $N\not=\emptyset\in\mathscr{P}(X)$, we take $\Ac_N=\CC[[s]]$ (the ring of formal power series in the indeterminate $s$). The maps $\Ac_N\times\Ac_{N'}\to\Ac_{N\cup N'}$ are given by the product. An element $a\in \Ac$ is thus the data of $a_\emptyset\in \CC$ and, for $N\not=\emptyset\in\mathscr{P}(X)$, of an element $a_N\in\CC[[s]]$.

  \begin{lemme}\label{en:lem:hypertree} Let $a\in \Ac$ and $b\in \Ac^1$ be such that for every $N\not=\emptyset\in\mathscr{P}(X)$ we have
    \begin{align*}
      b_N=\prod_{\emptyset\neq B\subset N}a_B.
    \end{align*}

    \begin{enumerate}
    \item For every $N\not=\emptyset\in\mathscr{P}(X)$, we have
      \begin{align*}
        \kappa(b)_N=\prod_{x\in N}a_{\{x\}}\sum_{\hc}\ \prod_{B\in\hc}(a_B-1).
      \end{align*}
      where the sum is over all connected hypergraphs $\hc$ on $N$.
    \item Assume moreover that we have
      \begin{align*}
&        a_{\{x\}}=1+O(s) \ \ \ \forall x\in X,\\
  &      a_B-1=w_B s^{|B|-1}+O(s^{|B|}) \ \ \  \forall B\in \mathscr{P}(X) \text{ such that } |B|\geq 2.
      \end{align*}
          Then, for every $N\not=\emptyset\in\mathscr{P}(X)$, we have
      \begin{align*}
         \kappa(b)_N=s^{|N|-1}\sum_{\tc} \prod_{B\in\tc}w_B +O(s^{|N|}),
      \end{align*}
      where the sum is over all hypertrees $\tc$ on $N$. If $N$ is a singleton, then the sum reduces to one term, namely the product over the empty hypergraph, which is equal to $1$. We thus have
       \begin{align*}
\forall x\in X, \ \          \kappa(b)_{\{x\}}=  a_{\{x\}} =1+O(s).
      \end{align*}
    \end{enumerate}
\end{lemme}

\begin{preuve} Let $N\not=\emptyset\in\mathscr{P}(X)$. Expanding $\prod_{B\subset N, |B|\geq2}(1+(a_B-1))$, we have
\begin{align*}
  b_N&=\prod_{x\in N}a_{\{x\}} \sum_{\hc}\prod_{B\in\hc}(a_B-1),
\end{align*}
where the sum over $\hc$ is over all hypergraphs on $N$. Grouping the hypergraphs $\hc$ according to the associated partition $\pi_\hc\in \Pi(N)$, we get
\begin{align*}
  b_N&=\sum_{\pi \in \Pi(N)}    \prod_{C\in \pi } d_C =m(d)_N
\end{align*}
where we set $d_\emptyset=0$ and, for every $\emptyset\neq C\subset N$,
\begin{align*}
 d_C= \prod_{x\in C}a_{\{x\}} \sum_{\hc_C}\prod_{B\in\hc_C}(a_B-1);
\end{align*}
the inner sum is over all connected hypergraphs $\hc_C$ on $C$. We thus have $b=m(d)$ and, by Proposition \ref{en:prop:inverse}, $\kappa(b)=d$, which gives assertion 1.

Let us now prove assertion 2. Using the additional assumption on $a$, we see that for every $\emptyset\not= N\subset X$ and every connected hypergraph $\hc$ on $N$, we have
  \begin{align*}
\prod_{x\in N}a_{\{x\}} \prod_{B\in\hc}(a_B-1)= ( \prod_{B\in\hc}w_B) s^{ e(\hc)} + O(s^{e(\hc)+1}),
  \end{align*}
 where, let us recall, $e(\hc)=\sum_{B\in\hc} (|B|-1)$. Since $\hc$ is connected, Lemma \ref{en:lem:hyper} implies that we have $e(\hc)\geq |N|-1$ with equality if and only if $\hc$ is a hypertree (by definition). The result is then clear.
\end{preuve}
\end{paragr}

 \subsection{Orthogonal families}\label{en:ssec:fam orthog}

 \begin{paragr}
   Let $M\in \lc(A)$ and $r=r_M=\dim(\ago_M)$. There exist $i_0=0<i_1<i_2<\ldots<i_{r-1}<i_r=n$ such that, for $1\leq j\leq r$, if we set $V_j=\vect(e_{1+i_{j-1}}, e_{2+i_{j-1}},\ldots, e_{i_{j}})$, the group $M$ is the stabilizer of the spaces $V_j$, for $1\leq j\leq r$. We then have identifications $M=\prod_{j=1}^r GL(V_j)$ and $\ago_M^*=\RR^r$, the latter being determined by the basis $(\det_j)_{1\leq j\leq r}$ of $X^*(M)$ consisting of the determinants of the blocks $ GL(V_j)$. We denote by $(\pi^\vee_j)_{1\leq j\leq r}$ the basis of $\ago_M$ dual to the basis $(\det_j)_{1\leq j\leq r}$.

   Let $P\in \pc(M)$. Then there exists a permutation $\sigma\in \SG_r$ such that $P$ is the stabilizer of the flag
   \begin{align*}
     (0)\subsetneq V_{\sigma(1)}\subsetneq V_{\sigma(1)}\oplus V_{\sigma(2)}\subsetneq \ldots.
   \end{align*}
   Then we have $     \Delta_P^\vee = \{ \pi^\vee_{\sigma(j)} - \pi^\vee_{\sigma(j+1)} \mid 1 \leq j\leq  r-1 \}$. We then define $P^+$ and $P^-$ as the respective stabilizers of $V_{\sigma(1)}$ and $V_{\sigma(r)}$.

   Let $\Fm(M)$ be the set of maximal proper elements of $\Fc(M)$. Let $Q\in \Fm(M)$. Let $P\in \pc^Q(M)$ and $\sigma\in \SG_r$ the associated permutation. The parabolic subgroup $Q$ is the stabilizer of a subspace $V_Q^+=\oplus_{j=1}^{r_Q^+}V_{\sigma(j)}$ for a certain uniquely determined integer $1\leq r_Q^+\leq r-1$.  We also set $V_Q^-= \oplus_{j=r_Q^++1}^{r}V_{\sigma(j)}$. We set $G_Q^\pm=GL(V_Q^{\pm})$. We have a decomposition $M_Q=G_Q^+\times G_Q^-$. We deduce a natural decomposition $M=M^+\times M^-$ where $M^\pm\subset G_Q^\pm$ are the Levi subgroups which stabilize the subspaces $V_j$. By abuse of notation, $Q$ does not appear in the notation $M^\pm$ but these groups depend on the choice of $Q$. When $Q$ is understood, we have a decomposition
   \begin{align*}
     \ago_M^*=  \ago_{M^+}^*\oplus \ago_{M^-}^*
   \end{align*}
and we denote by $\La^\pm$ the projection of $\La\in \ago_M^*$ on the corresponding factor.

For $Q\in \Fm(M)$, we set $\pi_Q^\vee=\pi_{\sigma(1)}^\vee  + \ldots + \pi_{\sigma(r_Q^+)}^\vee$ (this definition does not depend on the choice of $P$). We also set $\pi_G^\vee=\sum_{j=1}^r\pi_j^\vee$.

Let $\Fm_1(M)$ be the subset of the parabolic subgroups $Q\in \Fm(M)$ such that $r_Q^+=1$. Note that for $P\in \pc(M)$, we have $P^+,P^-\in \Fm_1(M)$ and the inclusions $P\subset P^+$ and $\bar P  \subset P^-$ where $\bar P\in \pc(M)$ is the parabolic subgroup opposite to $P$.

 \end{paragr}

 \begin{paragr}[Orthogonal families.] ---\label{en:S:fam ortho}
   A \emph{$(G,M)$-orthogonal family} is a family $\Yc=(Y_P)_{P\in\pc(M)}$ of points of $\ago_M$ such that, for all adjacent $P,P'\in \pc(M)$ whose common wall is the hyperplane defined by the root $\al\in \Delta_P$, we have $Y_P-Y_{P'}\in\RR\al^\vee$; it is said to be \emph{positive} if, moreover, we have $Y_P-Y_{P'}\in\RR_+\al^\vee$. More generally, for every $L\in \lc(M)$, we have the notion of $(L,M)$-orthogonal family: these are families of elements of $\ago_M$ indexed by $ \pc^L(M)$. The $(L,M)$-orthogonal families naturally form a vector subspace, denoted by $\ec_M^L$, of $(\ago_M)^{\pc^L(M)}$.
 \end{paragr}

 \begin{paragr} Let $\Yc=(Y_P)_{P\in\pc(M)}$ be a $(G,M)$-orthogonal family.
   For every $Q\in\Fc(M)$ and every $P\in \pc^Q(M)$, the projection of $Y_P$ on $\ago_Q$ depends only on $Q$: it is denoted by $Y_Q$.

   Let $L\in \lc(M)$ and $\Yc_L=(Y_R)_{R\in \pc(L)}$: the family $\Yc_L$ is $(G,L)$-orthogonal.
   Let $Q\in\Fc(M)$.  The map $\pc^Q(M)\to \pc^{M_Q}(M)$ given by $P\mapsto P\cap M_Q$ is a bijection with inverse $P\mapsto P N_Q$. Let $\Yc^Q= (Y_{PN_Q})_{P\in \pc^{M_Q}(M)}$: it is an $(M_Q,M)$-orthogonal family. Of course, when $Q\in \fc(L)$, one can combine the two procedures to obtain $(M_Q,L)$-orthogonal families $\Yc_L^Q$.

In the case where $Q$ is maximal, giving $\Yc^Q$ amounts to giving families $\Yc^{Q,\pm}$ which are $(G_Q^{\pm}, M^{\pm})$-orthogonal.

 \end{paragr}

 \begin{paragr}   We define, for $\La\in \ago_{M,\CC}^*$, a function (well defined outside the root hyperplanes)
   \begin{align*}
      v_M^G(\Yc,\La)=\sum_{P\in\pc(M)}\exp({\bg\Lambda,Y_P\bd})\,\theta_P^G(\Lambda)^{-1}.
   \end{align*}
   The family $(\exp({\bg\Lambda,Y_P\bd}))_{P\in \pc(M)}$ is in fact a $(G,M)$-family of functions of the variable $\La\in \ago_{M,\CC}^*$, cf. \cite[p. 36]{trace_inv}. It follows that $ v_M^G(\Yc,\La)$ extends to a regular function on $\ago_{M,\CC}^*$, cf. \cite[Lemma 6.2]{trace_inv}. We use in fact this notion in a slightly more general sense than Arthur's: we consider holomorphic (instead of smooth) functions which glue along the root hyperplanes in $\ago_{M,\CC}^*$, but this variant raises no difficulty. We then set
   \begin{align*}
     v_M^G(\Yc)=\lim_{\Lambda\to0}\sum_{P\in\pc(M)}\exp({\bg\Lambda,Y_P\bd})\,\theta_P^G(\Lambda)^{-1}.
   \end{align*}
   It is a homogeneous polynomial of degree $r-1$ in $\Yc$, invariant under the translations $(Y_P)_{P\in \pc(M)}\mapsto (Y_P+H)_{P\in \pc(M)}$ for $H\in \ago_{M}$. Moreover, if $\Yc$ is positive, $v_M^G(\Yc)$ is the volume of the projection on $\ago_M^G$ of the convex hull of the $Y_P$ (\cite{trace_inv}, §6). Note that $v_G^G(\Yc)=1$. We also denote, for $L\in \lc^G(M)$, $Q\in \fc^G(L)$ and $\zc$ an $(M_Q,L)$-orthogonal family,
   \begin{align*}
      v_L^{M_Q}(\zc,\La)=\sum_{P\in\pc^{M_Q}(L)}\exp({\bg\Lambda,Z_P\bd})\,\theta_P^{M_Q}(\Lambda)^{-1}.
   \end{align*}
   For a $(G,M)$-orthogonal family $\yc$, we define $v_L^Q(\Yc,\La)$, sometimes denoted by $v_L^Q(\Yc_L^Q,\La)$, by
       \begin{align*}
    v_L^Q(\Yc,\La)=v_L^{M_Q}(\Yc_L^Q,\La).
       \end{align*}
       When $\La$ is omitted, we mean the evaluation at $0$.
 \end{paragr}

 \begin{paragr}   In what follows, we shall need the following variant. We set, for $M\subsetneq G$,
    \begin{align*}
      \tilde v_M^G(\Yc,\La)=\sum_{P\in\pc(M)}\frac{\exp({\bg\Lambda,Y_P\bd})}{  \bg \La, \pi_{P^+}^\vee \bd\theta_P^G(\Lambda)}.
    \end{align*}
    If $M=G$, the orthogonal family reduces to a point $Y_G$ and we set
    \begin{align*}
      v_G^G(\Yc,\La)=\exp({\bg\Lambda,Y_G\bd}) \text{  and   }  \tilde v_G^G(\Yc,\La)=v_G^G(\Yc,\La)\bg \La, \pi_{G}^\vee \bd^{-1}.
    \end{align*}

    \begin{lemme}\label{en:lem:Gamma} Assume $M\subsetneq G$.
\begin{enumerate}
\item The function $   \tilde v_M^G(\Yc,\Lambda)$ is holomorphic outside the hyperplanes $\bg\Lambda,\pi_Q^\vee\bd=0$ for $Q\in \Fm_1(M)$, along which it has at most a simple pole.
\item Let $Q\in \Fm_1(M)$. The restriction of
  \begin{align*}
    \bg\Lambda,\pi_Q^\vee\bd \tilde v_M^G(\Yc,\Lambda)
  \end{align*}
  to the hyperplane $\bg\Lambda,\pi_Q^\vee\bd=0$ is equal to $- \tilde v_{M^-}^{G_Q^-}(\Yc^{Q,-},\Lambda^-)$.
\end{enumerate}
\end{lemme}

\begin{preuve}
  1. It suffices to check that $\left(\prod_{Q\in \Fm_1(M)} \bg\Lambda,\pi_Q^\vee\bd\right)\tilde v_M^G(\Yc,\Lambda)$ is holomorphic. For this, we shall check that for adjacent $P_1,P_2\in \pc(M)$, the functions $\prod_{Q\in \Fm_1(M), Q\not=P_1^+} \bg\Lambda,\pi_Q^\vee\bd$ and $\prod_{Q\in \Fm_1(M),Q\not=P_2^+} \bg\Lambda,\pi_Q^\vee\bd$ coincide on the hyperplane defined by the unique coroot $\beta^\vee \in \Delta_{P_1}^\vee\cap (-\Delta_{P_2}^\vee)$. This is obvious if $P_1^+=P_2^+$. Otherwise, we have $\beta^\vee =\pi^\vee_{P_1^+}-\pi^\vee_{P_2^{+}}$ and hence $\bg\Lambda,\pi_{P_1^+}^\vee\bd=\bg\Lambda,\pi_{P_2^+}^\vee\bd$ on the wall $\bg \La,\be^\vee\bd=0$. It follows that $(\prod_{Q\in \Fm_1(M), Q\not=P^+} \bg\Lambda,\pi_Q^\vee\bd \exp(\bg \La, Y_{P}\bd))_{P\in \pc(M)}$ is a $(G,M)$-family. The holomorphy follows.

  2. Only the subgroups $P\in \pc^Q(M)$ contribute to the result. Each such $P$ corresponds to a unique subgroup $P_1\in\pc^{G_Q^-}(M^-)$. For $\La\in \ago_{M^-}^*$, identified with the hyperplane $\bg\Lambda,\pi_Q^\vee\bd=0$, we have
  \begin{align*}
    \theta_P^G(\La)=  \bg \La, \pi_{Q}^\vee-\pi_{P_1^+}^\vee\bd     \theta_{P_1}^{G_Q^-}(\La)= \bg \La, -\pi^\vee_{P_1^+}\bd     \theta_{P_1}^{G_Q^-}(\La).
  \end{align*}
  The result is clear.
\end{preuve}
\end{paragr}

\begin{paragr} Let $\xc=(X_P)_{P\in\pc(M)}$ and $\xc^\circ=(  X_P^G  )_{P\in\pc(M)}$ where, for $P\in\pc(M)$, we set $X_P=\pi^\vee_{P^+}$ and $X_P^G$ is the projection of $\pi^\vee_{P^+}$ on $\ago_M^G$ parallel to $\ago_G$. One easily checks that the families $\xc$ and $\xc^\circ$ are positive $(G,M)$-orthogonal families. Consequently, the projection $X_G$ of $X_P$ on $\ago_G$ does not depend on $P$ and we have $X_P^G=X_P-X_G$.

\begin{lemme}\label{en:lem:vtilde-v}
  For $s\neq 0$, we have
  \begin{align*}
    \tilde v_M^G(\Yc,s \det)=\exp(s \bg \det,Y_G \bd)  \sum_{Q\in\fc(M)}\mu_Q^G \ga_Q v_M^Q(  \yc^Q )  \, s^{-r_Q} .
  \end{align*}

\end{lemme}

\begin{preuve} The left-hand side is holomorphic for $s\not=0$, cf. Lemma \ref{en:lem:Gamma}, and so is, obviously, the right-hand side. It suffices to prove the equality for $s\in \CC_{>0}$.  Assume that we have $\Re(\bg \La,\pi^\vee_Q\bd )>0 $ for every $Q\in\Fm_1(M)$. If, moreover, $\La$ is outside the root hyperplanes, one immediately checks the following formula, by integrating term by term,
  \begin{align}\label{en:eq:vtilde=intv}
    \tilde v_M^G(\Yc, \La)= \int_0^{\infty}  v_M(\yc- t\xc,\La)\,dt
  \end{align}
  where the right-hand side is absolutely convergent.  Let $\La_0\in \ago_M^* $ be outside the root hyperplanes and such that $\bg \La_0,\pi^\vee_Q\bd \geq 0 $ for every $Q\in\Fm_1(M)$.  Let $s\in \CC_{>0}$. Let $\eps>0$ be small enough.  The function $z\mapsto v_M(\yc- t\xc, s\det+z\La_0)$ is holomorphic on $|z|\leq \eps$. There exist $C,c>0$ independent of $z$ and $t$ such that for every $z$ such that $|z|=\eps$ we have
  \begin{align*}
    |v_M(\yc- t\xc, s\det+z\La_0)|\leq C \exp(-ct).
  \end{align*}
  By the maximum principle on the disc $|z|\leq \eps$, the bound above still holds on this disc.
 We can apply equality \eqref{en:eq:vtilde=intv} to $s\det+z\La_0$ for every $z$ such that $|  z|\leq \eps$ and $z\not=0$.    By dominated convergence, we see that formula \eqref{en:eq:vtilde=intv} still holds at $z=0$, that is, for $\La=s\det$.

Moreover, we deduce from the definitions and from the equality $\bg\det, X_G\bd=1$ that we have
  \begin{align*}
    v_M(\yc- t\xc,s\det)= \exp(s \bg \det,Y_G\bd) \exp( - ts)   v_M(\yc- t\xc^\circ)
  \end{align*}
  
  By the splitting formula for the product of two $(G,M)$-families, cf.  \cite[Lemma 6.3]{trace_inv}, we have
\begin{equation}\label{en:eq:produit}
v_M(\yc- t\xc^\circ)=\sum_{Q\in\fc(M)} v_M^Q(  \yc^Q ) \,d'_Q( -tX_Q^G).
\end{equation}
The expression $d'_Q( -tX_Q^G)$ is the value at $\La=0$ of the expression \cite[(6.3) p. 33]{trace_inv} attached to the smooth function $\exp(\bg \La,X_Q\bd)$. It is a polynomial in the variable $X_Q^G$, homogeneous of degree $\dim(\ago_Q^G)$. It then follows from Lemma \ref{en:lem:dprime} that we have $d'_Q( -tX_Q^G)=(-t)^{r_Q-1} \ga_Q $. Finally, we use
\begin{align*}
  \int_0^\infty  \exp(-st )   (-t)^{r_Q-1}\,dt= (-1)^{r_Q-1} (r_Q-1)!  \, s^{-r_Q}.
\end{align*}
\end{preuve}

The lemma below uses the notation of the proof of Lemma \ref{en:lem:vtilde-v}.

\begin{lemme}\label{en:lem:dprime}
  For every $Q\in\Fc(M)$, we have
  \begin{align*}
    d'_Q(X_Q^G)=\ga_Q.
  \end{align*}
  \end{lemme}

\begin{preuve}     The parabolic subgroup $Q$ is the stabilizer of a flag $0\subsetneq W_1\subsetneq \ldots\subsetneq W_{r_Q}=F^n$. Let $d_i=\dim(W_i)$. We naturally index the elements of $\hat\Delta_Q$ and $\hat\Delta_Q^\vee$ by the integers $1\leq i \leq r_Q-1$ so that we have for $1\leq i,j\leq r_Q-1$
  \begin{align*}
    \bg \varpi_i,  \varpi_j^\vee\bd= \frac{(n-\max(d_i,d_j))\min(d_i,d_j)  }{n}.
  \end{align*}
  It follows that $X_Q^G=d_1^{-1}\varpi_1^\vee$.

  Using \cite[§2 and Lemma 2.2]{trace_inv} and the fact that $\bg \al,X_Q^G\bd\geq 0$ for every $\al\in\Delta_Q$, we observe that $d'_Q(X_Q^G)$ can be interpreted as the volume of
\begin{align*}
  S=\{H\in\ago_Q^G\mid \bg \al,H\bd \geq0\ \ \forall \al\in\Delta_Q,\quad
\bg\varpi,H\bd\leq\bg \varpi,X_Q^G\bd\ \ \forall \varpi\in\hat\Delta_Q\}.
\end{align*}

By computing its pairing with $\varpi_j^\vee$, we observe that $(n-d_{r_Q-1})^{-1}\varpi_{r_Q-1}- (n-d_i)^{-1}\varpi_i$ is a linear combination with non-negative coefficients of positive roots. Moreover, this element vanishes on $X_Q^G$.  Consequently, we have
\begin{align*}
  S=\{H\in\ago_Q^G\mid \bg \al,H\bd \geq0\ \ \forall \al\in\Delta_Q,\quad
\bg\varpi_{r_Q-1},H\bd\leq\bg \varpi_{r_Q-1},X_Q^G\bd\}.
\end{align*}
We deduce that $S$ is the simplex with vertices $0$ and the $d_i^{-1}\varpi_i^\vee$. With the normalizations of § \ref{en:S:mes ago}, the covolume of the lattice generated by $\hat\Delta_Q^\vee$ is equal to $ n^{-1}d_1\prod_{i=2}^{r_Q} (d_i-d_{i-1})$ and we have $d_{r_Q}=n$. The lemma follows.
\end{preuve}

Let us also note the following lemma.

\begin{lemme}\label{en:lem:sum gaQ}
  We have
  \begin{align*}
  (r_M-1)!\sum_{P\in \pc^G(M)}\ga_P= 1.
\end{align*}
\end{lemme}

\begin{preuve} By \cite[Corollary 6.4]{trace_inv}, we have
  \begin{align*}
    v_M(\xc^\circ)=\sum_{P\in \pc^G(M)} d'_P(X_P^G).
  \end{align*}
By Lemma \ref{en:lem:dprime}, the right-hand side is equal to $\sum_{P\in \pc^G(M)}\ga_P$. The left-hand side is equal to the volume in $\ago_M^G$ of the convex hull of the points $(X_P^G)_{P\in \pc(M)}$. Note that there are exactly $r_M$ distinct points in this family; moreover, the convex hull is, up to a translation, the simplex with vertex $0$ whose edges from this vertex are the elements $\pi_j^\vee-\pi_1^\vee $, which form a basis of the lattice generated by $\Delta_P^\vee$. Thus the volume to be computed is equal to $ (r_M-1)!^{-1}$ according to the normalizations of § \ref{en:S:mes ago}.
\end{preuve}
\end{paragr}

\begin{paragr}
  We define $D_G(\yc)= Y_G $ and $D_M(\yc)=\sum_{i=1}^r  \bg \det_i, Y_{Q_i}\bd \pi^\vee_i,$ where $Q_i\in\Fm_1(M)$ is the stabilizer of $V_i$. We set
  \begin{align}\label{en:eq:deltaY}
  \delta_\yc=  \bg \det   , D_M(\yc)\bd-\bg \det   , D_G(\yc)\bd.
  \end{align}
  and, for $\La\in\ago_{M,\CC}^*$,
  \begin{align*}
    c^G_M(\yc,\La)=\frac{\exp(\bg\La, D_M(\yc)\bd)}{\prod_{i=1}^r \bg \La, \pi_i^\vee\bd}.
  \end{align*}
  For $s\not=0\in \CC$, we have

  \begin{align}
    \label{en:eq:cGMs}
  c^G_M(\yc,s\det)=  s^{-r}\exp(s\delta_\yc) \exp(s \bg \det   , Y_G\bd).
  \end{align}
  
  \begin{proposition}\label{en:prop:entiere}
Let
    \begin{align*}
     F(\La)= c^G_M(\Yc,\Lambda)-\tilde v^G_M(\Yc,\Lambda)-\sum_{Q\in\Fm(M)}c^{G_{Q}^+}_{M^+}\big(\Yc^{Q,+},\Lambda^+\big)   \, \tilde v^{G_Q^-}_{M^-}\big(\Yc^{Q,-},\Lambda^-\big).
    \end{align*}
The function $F(\La)$ is entire on $\ago_{M,\CC}^*$.
   \end{proposition}

   Before giving the proof, let us state a corollary.
   
   \begin{corollaire}\label{en:cor:entiere}
Let us set
          \begin{align*}
     e_M^G(\yc,s)=  \exp(s\delta_\yc) -    \sum_{Q\in\fc^G(M)}\mu_Q^G \ga_Q v_M^Q(  \yc^Q )  \, s^{r-r_Q} -\\
       \sum_{Q\in\Fm(M)} \exp(s\delta_{\yc^{Q,+}}) \sum_{R\in \fc^{G_Q^-}(M^-)}  \mu_R^{G_Q^-} \ga_R v_{M^-}^R(  (\yc^{Q,-})^R )  \, s^{r_{M^-}-r_R}. 
     \end{align*}
     Then $e_M^G(\yc,s)= O(s^r)   $. If $M=G$, we even have $e_M^G(\yc,s)= 0$.
   \end{corollaire}

   \begin{preuve}
     Using Lemma \ref{en:lem:vtilde-v} and \eqref{en:eq:cGMs}, we get
     \begin{align*}
       e_M^G(\yc,s)=s^r\exp(-s \bg \det,Y_G\bd)F(s\det).
     \end{align*}
    Since $s\mapsto F(s\det)$ is an entire function by Proposition \ref{en:prop:entiere}, the right-hand side above is $O(s^r)$. The vanishing of $e_G^G(\yc,s)$ is obvious from the definition.
   \end{preuve}
   
\end{paragr}

\begin{paragr}[Proof of Proposition \ref{en:prop:entiere}.] ---
  The only possible singular hyperplanes are the $\bg \La,\pi_i^\vee\bd=0$ for $1\leq i \leq r$. Let us fix such an $i$. We have to show that $\bg \La,\pi_i^\vee\bd F(\La)$ vanishes at every point in general position of the hyperplane $\bg \La,\pi_i^\vee\bd=0$. Let $Q\in \Fm(M)$ and $W$ the subspace that $Q$ stabilizes. We decompose $\ago_{M}=\ago_{M^+}\oplus\ago_{M^-}$ where $M^+$ is a Levi subgroup of $GL(W)$. We write $\La=\La^+ +\La^-$ according to this decomposition.   Assume that we have $V_i\not\subset W$. We then have a new decomposition $\ago_{M^-}=\ago_{L^+}\oplus\ago_{L^-}$ where $L^+$ is the factor $GL(V_i)$.  We write $\La^-=\La_L^+ +\La_L^-$.

  The factor in $F(\La)$ attached to $Q$, multiplied by $\bg \La,\pi_i^\vee\bd$, can be written
  \begin{align*}
  -  \bg \La,\pi_i^\vee\bd  c^{G_{Q}^+}_{M^+}\big(\Yc^{Q,+},\Lambda^+\big) \;   \tilde v^{G_Q^-}_{M^-} \big(\Yc^{Q,-},\Lambda^-\big)
  \end{align*}
  On the hyperplane $\bg \La,\pi_i^\vee\bd=0$, the factor $c^{G_{Q}^+}_{M^+}\big(\Yc^{Q,+},\Lambda^+\big) $ is regular.  If $M^-\subsetneq G_Q^-$, we apply Lemma \ref{en:lem:Gamma} to the factor $ \tilde v^{G_Q^-}_{M^-} \big(\Yc^{Q,-},\Lambda^-\big)$. We get
  \begin{align}\label{en:eq:contrib1}
     c^{G_{Q}^+}_{M^+}\big(\Yc^{Q,+},\Lambda^+\big)
    \tilde v^{G_S^-}_{L^-} \big((\Yc^{Q,-})^{S,-},\Lambda_L^-\big)
  \end{align}
  where $S\in \Fc_1^{G_Q^-,\max}(M^-)$ is defined as the stabilizer in $G_Q^-$ of $V_i$. If $M^-=G_Q^-$, that is, if $W\oplus V_i=F^n$, the product $\bg \La,\pi_i^\vee\bd \tilde v^{G_Q^-}_{G_Q^-} \big(\Yc^{Q,-},\Lambda^-\big)$ is equal to $1$ on the hyperplane $\bg \La,\pi_i^\vee\bd =0$ and we get the contribution
    \begin{align}\label{en:eq:contrib2}
      -     c^{G_{Q}^+}_{M^+}\big(\Yc^{Q,+},\Lambda^+\big).
          \end{align}
    
Assume $W\oplus V_i\subsetneq F^n$.  Let $R\in \Fm(M)$ be defined as the stabilizer of $W\oplus V_i$.  The contribution of $R$ in $F(\La)$ multiplied by $\bg \La,\pi_i^\vee\bd$ can be written
  \begin{align*}
   - \bg \La,\pi_i^\vee\bd c^{G_{R}^+}_{M^+\times L^+}\big(\Yc^{R,+},\Lambda^++\La^+_L\big)\tilde   v^{G_S^-}_{L^-} \big((\Yc^{Q,-})^{S,-},\Lambda_L^-\big).
  \end{align*}
On the hyperplane $\bg \La,\pi_i^\vee\bd=0$, the product of the first two factors is equal to
  \begin{align*}
       c^{G_{Q}^+}_{M^+}\big(\Yc^{Q,+},\Lambda^+\big),
  \end{align*}
  so that the contributions of the parabolic subgroups $Q$ and $R$ cancel each other. If $W\oplus V_i=F^n$, then the contribution \eqref{en:eq:contrib2} cancels with
  \begin{align*}
    \bg \La,\pi_i^\vee\bd c^G_M(\Yc,\Lambda)=\frac{\exp(\bg\La, D_M(\yc)\bd)}{\prod_{j\not= i} \bg \La, \pi_j^\vee\bd}
  \end{align*}
  which is equal to $c^{G_{Q}^+}_{M^+}\big(\Yc^{Q,+},\Lambda^+\big)$ on the hyperplane $\bg \La,\pi_i^\vee\bd =0$. Finally, one checks that the contribution of the stabilizer of $V_i$ cancels with that of $-\tilde v^G_M(\Yc,\Lambda)$.
\end{paragr}

\section{Integrals attached to a nilpotent orbit: local theory}\label{en:sec:IOP}

\subsection{Reminders from \cite{scuft}}\label{en:ssec:rappel scuft}

\begin{paragr}\label{en:S:point X}
   Let $n\geq 1$ and $G=G_n$. Let $\of$ be a nilpotent orbit in $\ggo$.  Let $d_j$ be the multiplicity of the block of size $j$ in the Jordan decomposition of $\of$ and $r=\max\{j\mid d_j\not=0\}$. It will be convenient to fix the following representative of $\of$:
\begin{align*}
X=  \begin{pmatrix} 0_{d_1+\ldots +d_r} & \underset{0_{}}{I_{d_2+\ldots+d_r  }} & 0 & 0&  0 \\   &0_{d_2+\ldots+d_r}  & \ddots & 0& 0\\ & & \ddots & \underset{0}{I_{d_{r-1}+d_r}} & 0\\ & & & 0_{d_{r-1}+d_r} & \underset{0}{I_{d_{r}}} \\ & & & & 0_{d_r}\end{pmatrix}.
\end{align*}
In what follows, we shall recall some results of \cite[Section 4]{scuft}.
\end{paragr}

\begin{paragr}\label{en:S:MR}First of all, we have a decomposition
\begin{align*}
  F^n=\bigoplus_{1\leq i\leq j\leq r}V_j^i
\end{align*}
where $V_j^i$ is a subspace of dimension $d_j$, generated by vectors of the canonical basis, such that $X(V^{i}_j)=V^{i-1}_j$ for $1<i\leq j\leq r$ and $X(V^1_j)=0$. For every subset $I\subset [r]$, we set $c_I(j)=|I\cap[1; j]|$ and
\begin{align*}
  V_I=\bigoplus_{j=1}^r\ \bigoplus_{i\leq c_I(j)}V^i_j .
\end{align*}
We assume, moreover, that the flag (note that the inclusions are not necessarily strict)
\begin{align*}
  0\subsetneq V_{\{r\}}\subset   V_{\{r-1\}}  \subset \ldots \subset V_{\{1\}}\subset  \ldots \subset V_{\{1,r\}}  \subset    V_{\{1,r-1\}}  \subset \ldots   \subset     V_{\{1,2\}} \subset V_{\{1,2,r\}}\subset \ldots \subset V_{[r-1]}\subset V_{[r]}
\end{align*}
is standard. Let $R\in \fc(B)$ be the standard parabolic subgroup defined as the stabilizer of the flag above. It is thus of type
  \begin{align*}
    (d_r,d_{r-1}, \ldots,d_1, d_r,\ldots,d_2,d_r, \ldots, d_{r-2},d_r,d_{r-1},d_r).
  \end{align*}
The Levi factor $M_R$ is then identified with $\prod_{1\leq i \leq j \leq r} GL(V^i_j)$.
\end{paragr}

\begin{paragr}     Let $G_X$ be the centralizer of $X$: it admits a Levi decomposition $G_X=M_X N_X$ with $M_X\subset M_R$ and $N_X\subset N_R$. These groups are obtained by base change from group schemes over $\ZZ$. Over $\ZZ$, the unipotent radical $N_X $ is identified with the affine space of dimension $\dim(N_X)$, the Levi factor $M_X$ with $\prod_{j=1}^r G_{d_j}$ and the inclusion $M_X\subset M_R$ with the product over $1\leq j\leq r$ of the diagonal embeddings of $G_{d_j}$ into $\prod_{i=1}^jGL(V^i_{j})$. This then equips $N_X(F_v)$ and $M_X(F_v)$ with Haar measures for every $v\in V_F$ according to the conventions of § \ref{en:S:Haar gp}. We deduce a Haar measure on $G_X(F_v)$ (it is well known that $G_X(F_v)$ is unimodular). The map $n\mapsto \Ad(n)X -X$ induces an isomorphism over $\ZZ$ from $N_X\back N_R$ onto a subspace $\ugo_{\of}\subset \ggo$ generated by elementary matrices.
\end{paragr}

\begin{paragr} \label{en:S:Richardson}A parabolic subgroup $P$ is said to be Richardson for $X$ if it is semistandard, if $\of= I_P^G(0)$ and if $X\in \ngo_P$. It follows from \cite[Proposition 3.4.1, Lemma 3.5.1]{scuft} that the Richardson parabolic subgroups for $X$ are the stabilizers of the flags, for $\sigma\in \SG_r$,
    \begin{align}\label{en:eq:drap richard}
  0\subsetneq V_{\{\sigma(1)\}}\subsetneq   V_{\{\sigma(1),\sigma(2)\}}  \subsetneq \ldots \subsetneq V_{\{\sigma(1),\ldots, \sigma(r)    \}}=F^n.
\end{align}

\begin{remarque}
  The flags above are not necessarily distinct. If the orbit $\of$ is regular, we have $r=n$ and the flag above is the standard complete flag whatever $\sigma\in \SG_n$ is.
\end{remarque}
\end{paragr}

\begin{paragr}\label{en:S:M}
  Let $P_0$ be the standard parabolic subgroup of $G$ defined as the stabilizer of the flag \eqref{en:eq:drap richard} for $\sigma=1$. It is thus of type $( d_1+\ldots +d_r, d_2+\ldots+d_r, \ldots,d_r)$. Let $M=M_{P_0}$. Note that we have $r=\dim(\ago_M)$.
\end{paragr}

\begin{paragr}
  In the rest of this section, we fix a place $v\in V_F$.
\end{paragr}

\subsection{Zeta integrals attached to a nilpotent orbit}\label{en:ssec:zeta}

\begin{paragr}[The family $\yc_g$.] ---  \label{en:S:Yg}
  It is clear from the description of the flags \eqref{en:eq:drap richard} (cf. also \cite[Lemma 3.3.1]{scuft}) that, for every $P\in\pc(M)$, there exists an element $w_P\in W$ such that $w_P^{-1} P w_P$ is Richardson for $X$.  For $g\in G(F_v)$, we set
  \begin{align*}
    R_P(g)=H_P(w_P g).
  \end{align*}
  By \cite[§§ 5.3, 5.4]{scuft}, $R_P(g)$ does not depend on the choice of $w_P$ and the family $(R_P(g))_{P\in\pc(M)}$ is $(G,M)$-orthogonal. We get a new $(G,M)$-orthogonal family by setting
  \begin{align}\label{en:eq:Yg}
    \Yc_g=\big(R_{P_0}(g)-R_P(g)\big)_{P\in\pc(M)}.
  \end{align}
  It follows from \cite[Lemma 5.6.1]{scuft} that the map $g\mapsto  \Yc_g$ is left-invariant under the centralizer $G_X(F_v)$. It is clear from the definition that it is also right-invariant under $K_v$.
\end{paragr}

\begin{paragr} 
  We introduce the following zeta function for $s\in \CC$, attached to the nilpotent orbit $\of$ and the function $f\in \Sc(\ggo(F_v))$, and defined by
  \begin{align}\label{en:eq:zetaloc}
    Z_{\of}^G(f,s)=\int_{G_X(F_v)\back G(F_v)  } f(\Ad(g^{-1})X) \exp(s\delta_{\yc_g})\, dg^*,
  \end{align}
  where $dg^*$ is the quotient measure and $\delta_{\yc_g}$ is the real number associated by \eqref{en:eq:deltaY} with the $(G,M)$-orthogonal family $\yc_g$ introduced in \eqref{en:eq:Yg}. We shall see in Proposition \ref{en:prop:cvloc} that the integral \eqref{en:eq:zetaloc} is absolutely convergent in a half-plane. If $\of$ is the zero orbit, the distribution obtained does not depend on $s$ and is equal to the Dirac distribution at $0$.
  \end{paragr}

\begin{paragr}Let $L= \prod_{1\leq i < j \leq r} GL(d_j)$ and $A= (A_{i,j})_{ 1\leq i <j\leq r}\in L$ with $A_{i,j}\in GL(d_j)$. We define, for $A\in L$, an element $A_X\in \ggo$ by

\begin{align*}
  A_X= \begin{pmatrix} 0_{d_1+\ldots +d_r} & \underset{0_{}}{\Delta_1(A)} & 0 & 0&  0 \\   &0_{d_2+\ldots+d_r}  & \ddots & 0& 0\\ & & \ddots & \underset{0}{\Delta_{r-2}(A)} & 0 \\ & & & 0_{d_{r-1}+d_r} & \underset{0}{\Delta_{r-1}(A)} \\ & & & & 0_{d_r}\end{pmatrix}
\end{align*}
where, for $1\leq i \leq r-1$,
\begin{align*}
  \Delta_i(A)= \begin{pmatrix} A_{i,r} &  &  & \\  & A_{i,r-1}  &  & \\ & & \ddots &  \\ & & & A_{i,i+1}
  \end{pmatrix}.
\end{align*}

 We then set, for $A\in L(F_v)$ and $f\in \Sc(\ggo(F_v))$,
  \begin{align*}
    f_{\of}(A)=\int_{\ugo_{\of}(F_v)} \int_{K_v} f(\Ad(k_v^{-1})(A_X+U) )\, dk_vdU
  \end{align*}
  where the measure $dU$ follows the prescriptions of § \ref{en:S:mes Lie}.  We have $f_\of\in \Sc(\lgo(F_v))$. Let us set

\begin{align*}
  \sigma_\of=\min_{\substack{1\leq i<j\leq r\\ d_j\neq0}}\frac{1+d_i+\ldots+d_{j-1}}{j-i}
  =\min_{\substack{y\in Y_\of\\ j_y>0}}\frac{1+b_y}{j_y}.
\end{align*}

\begin{proposition}\label{en:prop:cvloc}
  Let $f\in \Sc(\ggo(F_v))$.
  \begin{enumerate}
  \item   The integral $Z^G_{\of}(f,s)$ converges absolutely for $s\in\CC_{>-\sigma_\of}$ and defines there a holomorphic function.
  \item On this domain of convergence, we have
    \begin{align*}
    Z_{\of}^G(f,s)= \int_{L(F_v)}  f_{\of}(A)   \prod_{1\leq i < j \leq r}  |\det(A_{i,j})|_v^{d_i+\ldots+d_j+(j-i)s  }\, dA,
    \end{align*}
    where the Haar measure $dA$ on $L(F_v)$ follows the prescriptions of § \ref{en:S:Haar gp}.
  \end{enumerate}
\end{proposition}

\begin{remarque}
 If $\of$ is the zero orbit, we have $L=\{1\}$ and equality 2 is obvious (neither side depends on $s$). Assume $r\geq 2$.  We have $\sigma_\of\geq 1/(r-1)$ since $j-i\leq r-1$. In particular, the zeta integrals are holomorphic in a neighborhood of the closed half-plane $\Re(s)\geq 0$.
\end{remarque}

\begin{preuve} We shall follow the computations of \cite[§ 7.3]{scuft} to show the equality of assertion 2.   To justify the manipulations performed, one can begin with the case of a non-negative function $f$ and of real $s$, and reduce to it in general by means of bounds. We leave the details to the reader.

  By the Iwasawa decomposition of measures, relative to the parabolic subgroup $R$, the integral to be computed is equal to
  \begin{align*}
      \int_{M_X(F_v)\back M_R(F_v)} \!\! \!\! \!\! \!\!\exp(-\bg 2\rho_R^G,H_R(m)\bd)\int_{N_X(F_v)\back N_R(F_v)}\int_{K_v} f(\Ad(k^{-1}m^{-1}n^{-1})X )\, dk    \exp(s\delta_{\yc_{mn}})\,  dn^*\, dm^*.
  \end{align*}
  where the measures on the quotients are the quotient measures. We have to compute $\exp(\delta_{\yc_{mn}})$. We write $m=(m_j^i)_{1\leq i \leq j \leq r}$ according to the identification $M_R=\prod_{1\leq i \leq j \leq r} GL(V_j^i)$ of § \ref{en:S:MR}. It follows from the definition of $\delta_{\yc_{mn}}$ and from the description of the Richardson parabolic subgroups for $X$ recalled in § \ref{en:S:Richardson} that $\delta_{\yc_{mn}}$ depends only on the determinant of the action of $m$ on the spaces $F^n, V_{\{1\}},\ldots, V_{\{r\}}$, which are respectively $\prod_{1\leq i \leq j \leq r} \det(m_j^i) , \prod_{j=1}^r \det(m_j^1), \ldots, \det(m_r^1)$.  More precisely, we have
  \begin{align*}
    \exp( \delta_{\yc_{mn}})&=\prod_{1\leq i \leq j \leq r} |\det(m_j^i)|_v  \times   \prod_{k=1}^r    \prod_{j=k}^{r }|\det(m_j^1)|_v ^{-1}\\
                            & =\prod_{1\leq i \leq j \leq r} |\det(m_j^i)|_v  \times   \prod_{j=1}^r    |\det(m_j^1)|_v ^{-j}\\
    &= \prod_{1\leq i <j\leq r} |\det(A_{i,j})|_v^{j-i}
  \end{align*}
  where we set $A_{i,j}=(m_j^{i})^{-1}m_j^{i+1}$.

  Using the isomorphism between $N_X\back N_R$ and $\ugo_\of$ recalled in subsection \ref{en:ssec:rappel scuft}, as well as \cite[Lemmas 7.3.3,  7.3.4]{scuft}, we get

  \begin{align*}
    \exp(-\bg 2\rho_R^G,H_R(m)\bd)\int_{N_X(F_v)\back N_R(F_v)}\int_{K_v} f(\Ad(k^{-1}m^{-1}n^{-1})X )\, dk   dn^*\\
    =  \exp(-\bg 2\rho_R^G,H_R(m)\bd) \int_{\ugo_\of(F_v)} \int_{K_v} f(\Ad(k^{-1}m^{-1})(X+U))\, dk dU\\
 = \prod_{1\leq i <j\leq r} |\det(A_{i,j})|_v^{d_i+\ldots+d_{j}}  f_\of ( A),
  \end{align*}
where $A=(A_{i,j})$.   The map $(m_j^i)\mapsto A$ induces an isomorphism from $M_X \back M_R$ onto $L$ which, at the level of $F_v$-points, preserves the measures. We then conclude that we have, at least formally, the equality of assertion 2.

 It remains to prove that the integral of assertion 2 converges absolutely for $\Re(s)>-\sigma_\of$.   The map $A\mapsto f_{\of}(A)$ is the restriction to $L(F_v)$ of a Schwartz function on $\prod_{i<j}\mathfrak{gl}(d_j,F_v)$. On each factor $GL(d_j,F_v)$, the Haar measure can be written $dX/|\det X|_v^{d_j}$ (up to a constant). The integral is thus that of a Schwartz function against
  \begin{align*}
    \prod_{i<j}|\det A_{i,j}|_v^{d_i+\ldots+d_{j-1}+(j-i)s }\,dA_{i,j}
  \end{align*}
  for the additive measure.  It is well known that $|\det X|_v^s$ is locally integrable on $\mathfrak{gl}(m,F_v)$ if and only if $\Re(s)>-1$ (cf. \cite{GJ} or \cite{scuft} § 7.2). The absolute convergence is thus implied by the condition
  \begin{align*}
    1+d_i+\ldots+d_{j-1}+(j-i)\Re(s)>0\qquad\text{for all } i<j \text{ such that } d_j\neq0,
  \end{align*}
  that is, $\Re(s)>-\sigma_\of$. This completes the proof.
\end{preuve}

\end{paragr}

\begin{paragr}
 The following proposition makes the zeta function explicit for the unit function.

  \begin{proposition}\label{en:prop:zeta unv}
    For every nilpotent orbit $\of$ of $\ggo$ and every $s\in\CC_{>-\sigma_\of}$, we have
     \begin{align*}
       Z^G_{\of}(\un_v,s)  &  =\prod_{1\leq i<j\leq r}\ \prod_{l=1}^{d_j}\xi_v\big(l+d_i+\ldots+d_{j-1}+(j-i)s\big)\\
       &=\prod_{y\in Y_\of,\ j_y>0}\xi_v(1+b_y+j_ys).
  \end{align*}
\end{proposition}

\begin{preuve} We use Proposition \ref{en:prop:cvloc}; it suffices to compute the integral of assertion 2.  Using Proposition \ref{en:prop:fct f_v}, assertions 1 and 3, we see that the function $(\un_{v})_{\of}$ is the unit function on $\lgo(F_v)$. We are then reduced to the computations of Godement-Jacquet recalled in \eqref{en:eq:GJv}. We then get
   \begin{align*}
    Z^G_{\of}(\un_v,s)=\prod_{1\leq i<j\leq r}\ \prod_{l=1}^{d_j}\xi_v\big(l+d_i+\ldots+d_{j-1}+(j-i)s\big).
   \end{align*}
   It is then easy to check the stated formula.
 \end{preuve}

\end{paragr}

\subsection{Nilpotent weighted orbital integrals}\label{en:ssec:IOP nilp}

\begin{paragr}[Normalized measure on $\of(F_v)$.] --- \label{en:S:mes of}We introduce the $G(F_v)$-invariant measure $dU$ on $\of(F_v)$ normalized in the following way: for every measurable function $\varphi$ on $\of(F_v)$, we have
  \begin{align*}
    \int_{\of(F_v)}\varphi(U)\, dU=  Z^G_{\of}(\un_v,0)^{-1}  \int_{G_X(F_v)\back G(F_v) }  \varphi(\Ad(g^{-1})X) \, dg^*.
  \end{align*}

  Using \cite[Lemma 7.3.1]{scuft} and Proposition \ref{en:prop:zeta unv}, we see that the normalization above implies that, for every $f\in \Sc(\ggo(F_v))$ and every $P\in\pc(M)$, we have
  \begin{align}\label{en:eq:orb terme cst}
    \int_{\of(F_v)}f(U)\, dU= f_P(0).
  \end{align}
\end{paragr}

\begin{paragr}[The family $\yc_U$.] ---  \label{en:S:YU} For every $U\in \of(F_v)$, there exists $g\in G(F_v)$ such that $U=   \Ad(g^{-1})X$. We then set $\Yc_U=\Yc_g$ and this definition does not depend on the choice of $g\in G(F_v)$, cf. § \ref{en:S:Yg}.
\end{paragr}

\begin{paragr}[Weighted orbital integrals.] ---   Let $f\in \Sc(\ggo(F_v))$. It follows from the proof of \cite[Proposition 8.4.2]{scuft} that the integral
  \begin{align*}
      \int_{\of(F_v)}f(U)   p(\Yc_U) \, dU 
  \end{align*}
  converges absolutely for every polynomial $p$ on $(\ago_M)^{\pc(M)}$.

  Let $L\in \lc(M)$, $Q\in \fc^G(L)$ and $\of_L=I_M^L(0)$. We then define the ``normalized'' nilpotent weighted orbital integral
  \begin{align*}
    J_L^Q(\of_L,f)=      \int_{\of(F_v)}f(U)   v_L^Q(\Yc_U) \, dU.
  \end{align*}

  These are, up to the normalizations of measures, the integrals defined in \cite[§ 8.4]{scuft}. In that reference, we rather used the family $(R_P(g))_{P\in\pc(M)}$. The latter is a translate of the family $\Yc_g$ and, consequently, gives the same weights. If $\of$ is the zero orbit, then $M=G$ and the only distribution that we get is a Dirac distribution at $0$.
\end{paragr}

\begin{paragr}[Descent formulas.] ---  Let $L\in \lc(M)$. Following the notation of § \ref{en:S:fam ortho}, $\ec_M^L$ is the space of $(L,M)$-orthogonal families. Let $\ec_M^{L,*}$ be the space of polynomial functions on $\ec_M^L$ which are invariant under translation. The nilpotent $L(F_v)$-orbit $\of_L(F_v)$ is equipped with a measure $dZ$ constructed, linear block by linear block, as in § \ref{en:S:mes of} (for more details, cf. § \ref{en:S:def ob} below). We have the $(L,M)$-orthogonal family $\Yc^L_Z$, attached to $Z\in\of_L(F_v)$ and defined as in §§ \ref{en:S:Yg} and \ref{en:S:YU} relative to the group $L$, to the compact subgroup $K^L_v=K_v\cap L(F_v)$ and to a base point $X_L \in \lgo(F_v)$, defined, block by block, as in § \ref{en:S:point X}.

  \begin{proposition} \label{en:prop:descente} For all $f\in \Sc(\ggo(F_v))$, $Q\in\pc^G(L)$ and $p\in \ec_M^{L,*}$, we have
    \begin{align}\label{en:eq:descente} 
      \int_{\of(F_v)}f(U)\, p(\Yc_U^Q)\,dU=\int_{\of_L(F_v)}f_Q(Z)\, p(\Yc^L_Z )\,dZ.
    \end{align}
  \end{proposition}

  The proof of Proposition \ref{en:prop:descente} will be given in § \ref{en:S:preuve desc} below. Before that, we shall state two corollaries. For this we set, for every $f\in \Sc(\lgo(F_v))$,
  \begin{align*}
    J_M^L(0, f)=\int_{\of_L(F_v)}f(Z)\, v_M^L(\Yc^L_Z)\,dZ.
  \end{align*}

  \begin{corollaire} \label{en:cor:desc1}For every $f\in \Sc(\ggo(F_v))$,
    \begin{align*}
      J_M^Q(0,f)=J_M^L(0,f_Q).
    \end{align*}
  \end{corollaire}

  \begin{preuve}
    It suffices to take $p=v_M^L$ in \eqref{en:eq:descente}.
  \end{preuve}

  \begin{corollaire}\label{en:cor:desc2}
    For every $f\in \Sc(\ggo(F_v))$,
    \begin{align}\label{en:eq:desc2}
      J_L^G(\of_L,f)=\sum_{L'}  J_M^{L'}(0,f_{Q_{L'}}).
    \end{align}
    where we fix an auxiliary point $X_0 \in \ago_M^L$ close to $0$ and in general position, the sum is taken over the $L'\in \lc^G(M)$ such that $\ago_{L}^G\oplus\ago_{L'}^G=\ago_M^G$, and $Q_{L'}\in \pc^G(L')$ is then the unique parabolic subgroup whose corresponding chamber in $\ago_{L'}^G$ contains the singleton $(X_0+ \ago_{L}^G)\cap \ago_{L'}^G$.
  \end{corollaire}

  \begin{preuve}
    All this comes from a descent formula of Arthur for $(G,M)$-families, cf. \cite[Corollary 7.2]{inv_loc}, which gives here for every $U\in \of(F_v)$
      \begin{align}\label{en:eq:desc poids}
        v_L^G(\Yc_U)=\sum_{L'}   v_M^{Q_{L'}}(\Yc_U)
      \end{align}
      where the sum is as in \eqref{en:eq:desc2}. Arthur's formulation involves certain Jacobians. Let us check that with our normalizations of measures, these are equal to $1$ when they do not vanish. Let $L'\in \lc^G(M)$ be such that $\ago_{L}^G\oplus\ago_{L'}^G=\ago_M^G$. This last condition is equivalent to $\ago_M^{L}\oplus\ago_M^{L'}=\ago_M^G$. Arthur's Jacobian is then equal to the covolume of the lattice of $\ago_M^G$ generated by $\Delta_P^{Q,\vee}$ and $\Delta_{P'}^{Q',\vee}$ for $P,P'\in \pc^G(M)$ and $Q\in \pc^G(L)$ and $Q'\in \pc^G(L')$. But one can check that this lattice is generated by $\Delta_P^{G,\vee}$ and that it has covolume $1$. Integrating relation \eqref{en:eq:desc poids} over the orbit $\of(F_v)$ against the measure $f(U)\,dU$, we get the relation
     \begin{align*}
      J_L^G(\of_L,f)=\sum_{L'}  J_M^{Q_{L'}}(0,f).
     \end{align*}
     We use Corollary \ref{en:cor:desc1} to conclude.
  \end{preuve}
  
\end{paragr}

\begin{paragr}[Proof of Proposition \ref{en:prop:descente}.] --- \label{en:S:preuve desc} Let us begin with a lemma.
  
  \begin{lemme}\label{en:lem:poids-descente}
Let $Z\in\of_L(F_v)$, $U\in\ngo_Q(F_v)$ and $k\in K_v$ be such that $Z_0=\Ad(k^{-1})(Z+U)\in\of(F_v)$. Then the $(L,M)$-orthogonal families $\yc_{Z_0}^Q$ and $\yc^L_Z$ are translates of each other.
\end{lemme}

\begin{preuve}   We recall that we have a base point $X_L\in \of_L$ to define the family $\yc^L_Z$. We fix $w_0\in W$ such that the element defined by $X_Q=\Ad(w_0)X$ belongs to $ X_L+\ngo_Q(F_v)$.  Since the set $(\of_L+\ngo_Q)\cap\of$ consists of a single orbit under $Q$, there exists $q\in Q(F_v)$ such that
  \begin{align}\label{en:eq:Z et X}
    Z+U=\Ad(q^{-1}) X_Q \text{  and  }   \ Z_0= \Ad((qk)^{-1}w_0) X. 
  \end{align}
  Writing $q=l n$, with $l\in L(F_v)$ and $n\in N_Q(F_v)$, we get $Z=\Ad(l^{-1}) X_L$. Let $P\in\pc^Q(M)$. Let $w_L\in W^L$ be such that $\Ad(w_L)X_L\in \ngo_{P\cap L}$. We set
  \begin{align*}
(R^L_Z)_{P\cap L}= H_{P\cap L}(w_L l).
  \end{align*}
  We also have $\Ad(w_L)X_Q\in \ngo_{P}$ and, consequently, $\Ad(w_Lw_0)X\in \ngo_{P}$.  Therefore, taking into account the second equality in \eqref{en:eq:Z et X}, we have
   \begin{align*}
    (R^Q_{Z_0})_{P}= H_{P}( w_Lw_0(w_0^{-1}  qk))= H_{P}( w_L l n).
   \end{align*}
   We thus have $(R^L_Z)_{P\cap L}=  (R^Q_{Z_0})_{P}$. It follows from the definitions that the families $\yc_{Z_0}^Q$ and $\yc^L_Z$ are then translates of the same family $ ((R^L_Z)_{P\cap L})_{P\in \pc^Q(M)}$.
\end{preuve}

Let $P\in \pc^Q(M)$. We have
\begin{align*}
  \int_{\of(F_v)}f(U)\, p(\Yc_U^Q)\,dU=  \int_{(\lgo\cap \ngo_P)(F_v)} \int_{\ngo_Q(F_v)}  \int_{K_v}f(\Ad(k^{-1})(Z+U)) \phi(Z, U,k)\,dk dU dZ.
\end{align*}
where, in the right-hand side, outside a set of measure zero, we have $Z\in \of_L(F_v)$ and $\Ad(k^{-1})(Z+U)\in \of(F_v)$; we then set $\phi(Z,U,k) =  p(\Yc_{Z_0}^Q)$ for $Z_0=  \Ad(k^{-1})(Z+U)$. By Lemma \ref{en:lem:poids-descente}, we have $\phi(Z,U,k) =  p(\Yc_{Z}^L)$. Thus, we get
\begin{align*}
  \int_{(\lgo\cap \ngo_P)(F_v)} f_Q(Z) p(\Yc_{Z}^L)\, dZ=\int_{(\lgo\cap \ngo_P)(F_v)} \int_{K^L_v}f_Q(\Ad(k^{-1})Z)    p(\Yc_{\Ad(k^{-1})Z}^L)\, dk dZ.
\end{align*}
We then recognize in the right-hand side that of the identity \eqref{en:eq:descente} to be proved. We have used the fact that the integrand on the left is invariant under $K^L_v$-conjugation, as follows immediately from the definitions of $f_Q$ and $p(\Yc_{Z}^L)$.
\end{paragr}

\subsection{A formula for the nilpotent orbital integrals}\label{en:ssec:une formule}

\begin{paragr}\label{en:S:def ob}
  Let $R=[r]$. One may also think of $R$ as the set of rows (indexed by decreasing size) of the Young diagram $Y_\of$. For every $k\in R$, we denote
  \begin{align*}
    V_k= \bigoplus_{j=1}^r\ \bigoplus_{ c_{I'}(j)< i\leq c_I(j)}V^i_j
  \end{align*}
  with $I=[k]$, $I'=[k-1]$ if $k>1$ and $I'=\emptyset$ if $k=1$. Note that with the notation of subsection \ref{en:ssec:Young} we have
  \begin{align*}
    \dim(V_k)=d_k+d_{k+1}+\ldots+d_r=m_k.
  \end{align*}

  Let $B\not=\emptyset\in  \mathscr{P}(R)$. We set $V_B=\oplus_{j\in B}V_j$ and $G_B=GL(V_B)$. We also define $M_B=\prod_{j\in B}GL(V_j)$: it is a Levi subgroup of $G_B$. Note that $M_R=M$ where $M$ is defined in § \ref{en:S:M}.   Let $\ec_B$ be the vector space of $(G_B,M_B)$-orthogonal families and $\ec_B^*$ the algebra of polynomial functions on $\ec_B$ which are invariant under translation. We thus have $\ec^*_B=\CC$ if $B$ is a singleton.  Let $\of_B=I_{M_B}^{G_B}(0)$. The orbit $\of_B(F_v)$ is equipped with a measure as in § \ref{en:S:mes of}. Every $U\in \of_B(F_v)$ defines an element of $\ec_B$, in other words a $(G_B,M_B)$-orthogonal family $\yc_{B,U}$ according to §§ \ref{en:S:Yg} and \ref{en:S:YU}: the definition depends on the base point denoted by $X_B$ (constructed according to § \ref{en:S:point X}) as well as on a maximal compact subgroup denoted by $K_B\subset G_B(F_v)$. Here, we take the ``standard choice''.
\end{paragr}

\begin{paragr}
  Let $N\not=\emptyset\in  \mathscr{P}(R)$ and $\pi\in \Pi(N)$. Let $\ec_\pi=\prod_{B\in\pi}\ec_B$ and $\ec_\pi^*=\otimes_{B\in\pi}\ec_B^*$.  Every $\otimes_{B\in\pi}a_B\in\ec_\pi^*$ is identified with a function on $\ec_\pi$ by $(z_B)_{B\in\pi}\mapsto\prod_{B\in\pi}a_B(z_B)$.

  We set $\Ac_\emptyset=\CC$ and for $N\not=\emptyset\in  \mathscr{P}(R)$
  \begin{align*}
      \Ac_N=\bigoplus_{\pi\in\Pi(N)}\ec^*_\pi.
  \end{align*}
  Let $N,N'\in  \mathscr{P}(R)$ be non-empty and disjoint, and $\pi\in \Pi(N),\pi'\in \Pi(N') $.  For $a \in \ec^*_\pi$ and $a'\in \ec^*_{\pi'}$, the map $(z,z')\in \ec_\pi\times\ec_{\pi'}\mapsto a(z)a'(z')$ defines an element of $\ec^*_{\pi\cup\pi'}$. In this way, we get products $\Ac_N\times\Ac_{N'}\to\Ac_{N\cup N'}$ which are commutative and associative: we are thus in the setting of § \ref{en:S:Ac}. Following § \ref{en:S:Ac}, we then get a $\CC$-algebra $\Ac$: recall that an element $a\in \Ac$ is given by a family $(a_{N})_{N\in  \mathscr{P}(R)}$ with $a_N\in \Ac_N$. We shall in fact work with the algebra, denoted by $\Ac[[s]]$, of formal power series in $s$ with coefficients in $\Ac$. The results and the constructions which follow § \ref{en:S:Ac} apply without change.
\end{paragr}

\begin{paragr}\label{en:S:deux elements}  We begin by defining two elements of $\Ac[[s]]$. The first one, denoted by $\nu$, belongs to $\Ac^0[[s]]$ and associates with every non-empty $C\in  \mathscr{P}(R)$ the element $\nu_C=s^{|C|-1}\,v_{M_C}^{G_C}\in \ec^*_{\hat 1_C}=\ec_C^*\subset \Ac_C$ (the other components of $\nu_C$ vanish by definition).
  For every family $\yc$ in $\ec_C$, we have $\nu_C(\yc)=s^{|C|-1}\,v_{M_C}^{G_C}(\yc)$.

  The second one is the element $\exp(s\delta)$ of $\Ac^1[[s]]$ defined, for every non-empty $C\in  \mathscr{P}(R)$, by $\exp(s\delta_C) \in \ec_C^*[[s]] $ (here again the other components vanish). With every family $\yc$ in $\ec_C$, we associate $\exp(s\delta_C) (\yc)=\exp(s\delta_\yc) $, which is viewed as a formal power series; here $\delta_\yc$ is given by \eqref{en:eq:deltaY} when $(G,M)$ is replaced by $(G_C,M_C)$.

  We can then set, following Definition \ref{en:def:cumulant},
  \begin{align}\label{en:eq:e}
    e'= \exp(s\delta)  \cdot m(-\nu).
  \end{align}

  \begin{lemme}\label{en:lem:identite poids}
    For every non-empty $N\in  \mathscr{P}(R)$, we have the following equality in $\Ac_N[[s]]$
    \begin{align*}
      \sum_{\pi\in\Pi(N)}\mu(\pi)\prod_{B\in\pi}   \exp(s\delta_B) =\nu_N+\sum_{\pi\in\Pi(N)}\mu(\pi)\prod_{B\in\pi}e_B' .
    \end{align*}
  \end{lemme}

  \begin{preuve}
   By Propositions \ref{en:prop:inverse} and \ref{en:prop:m kappa}, the equality $e'= \exp(s\delta)  \cdot m(-\nu)$ implies $\kappa(\exp(s\delta) )  =  \nu+\kappa(e')$. The statement then follows from Definition \ref{en:def:cumulant}.
 \end{preuve}

In the following lemma, we generalize the identity of Lemma \ref{en:lem:identite poids}.

\begin{lemme}\label{en:lem:identite-finale}
Let $\rho\in\Pi(R)$.  We have, in $\Ac_R[[s]]$,
\begin{equation}\label{en:eq:identite-finale}
\sum_{\pi\geq\rho}\mu(\pi)\prod_{B\in\pi}\exp(s\delta_B)
=\sum_{\substack{\sigma\in\Pi(R)\\ \rho\vee\sigma=\hat 1_R}}\ \prod_{C\in\sigma}\nu_C
\ +\sum_{(U,\sigma,\tau)}\mu(\tau)\prod_{C\in\sigma}\nu_C\prod_{B\in\tau}e'_B,
\end{equation}
where the last sum is over the triples $(U,\sigma,\tau)$ consisting of $U\not=\emptyset\in \mathscr{P}(R)$, of $\sigma\in\Pi(R\setminus U)$ and of $\tau\in\Pi(U)$ such that:
\begin{enumerate}
\item every block of $\rho\vee(\sigma\cup\tau)$ meets $U$;
\item two distinct blocks of $\tau$ are contained in two distinct blocks of $\rho\vee( \sigma\cup\tau)$.
\end{enumerate}
\end{lemme}

\begin{preuve}
The definition \eqref{en:eq:e} of $e'$ implies, via Proposition \ref{en:prop:m kappa}, that we have $\exp(s\delta)=e'\cdot m(\nu)$, that is, for every subset $B$ of $R$, we have
\begin{align*}
  \exp(s\delta_B)=\sum_{U_B\subset B}e'_{U_B}\ \sum_{\omega_B\in\Pi(B\setminus U_B)}\ \prod_{C\in\omega_B}\nu_C.
\end{align*}
Let $\pi\in\Pi(R)$. We take the product of these equalities over the blocks $B$ of $\pi$. The data of the $U_B$ and of the $\omega_B$, for $B\in\pi$, is equivalent to that of the subset $U=\cup_{B\in \pi}U_B \subset R$ and of the partition $\sigma$ of $R\setminus U$ such that $\sigma\leq\pi|_{R\setminus U}$, obtained as the union over ${B\in \pi}$ of the $\omega_B$. We get
\begin{align*}
  \prod_{B\in\pi}\exp(s\delta_B)=\sum_{U\subset R}\ \sum_{\substack{\sigma\in\Pi(R\setminus U)\\ \sigma\leq \pi|_{R\setminus U}}}\ \prod_{C\in\sigma}\nu_C\prod_{B\in\pi|_U}e'_B.
\end{align*}
Multiplying this equality by $\mu(\pi)$, summing over the $\pi\geq\rho$ and grouping the terms according to $\pi|_U$, we get that the left-hand side of \eqref{en:eq:identite-finale} is equal to
\begin{align*}
  \sum_{U\subset R}\ \sum_{\sigma\in\Pi(R\setminus U)}\ \sum_{\tau\in\Pi(U)}c_\rho(U,\sigma,\tau)\prod_{C\in\sigma}\nu_C\prod_{B\in\tau}e'_B
\end{align*}
where we set
\begin{align*}
  c_\rho(U,\sigma,\tau)=\sum_{\substack{\pi\geq\rho,\ \sigma\leq \pi|_{R\setminus U}\\ \pi|_U=\tau}}\mu(\pi).
\end{align*}
Let us then compute these coefficients. We shall use the fact that, for $\rho\in\Pi(R)$, the sum $\sum_{\pi\geq\rho}\mu(\pi)$ is equal to $1$ if $\rho=\hat 1_{R}$ and to $0$ otherwise.

Assume first $U=\emptyset$. Then $\sigma\in\Pi(R)$ and the sum is simply over the $\pi\geq\rho\vee\sigma$. The corresponding coefficient is equal to $1$ if $\rho\vee\sigma=\hat 1_{R}$ and to $0$ otherwise. This gives the first sum of the right-hand side of \eqref{en:eq:identite-finale}.

Assume from now on $U\neq\emptyset$ and set $\beta=\rho\vee(\sigma\cup\tau)$. If $\pi|_U=\tau$, every block of $\tau$ is contained in a block of $\pi$. The sum which defines $c_\rho(U,\sigma,\tau)$ is thus over the partitions $\pi\geq\beta$ such that $\pi|_U=\tau$. For such a partition, $\pi|_U$ is coarser than $\beta|_U$, which is itself coarser than $\tau$. We thus have $\beta|_U=\tau$. Hence $c_\rho(U,\sigma,\tau)=0$ if condition 2 is not satisfied.

Assume that condition 2 is satisfied. Let $\beta_U\subset\beta$ be the set of blocks of $\beta$ which meet $U$. This set is in bijection with $\tau$ and it is non-empty. The set of partitions $\pi\geq\beta$ of $R$ is identified with the set $\Pi(\beta)$ of partitions of the finite set $\beta$. In this identification, $\mu(\pi)$ is the value $\mu(\pi,\hat 1_{  \Pi(\beta)})$ of the Möbius function of $\Pi(\beta)$. The condition $\pi|_U=\tau$ means that no block of $\pi$ contains two elements of $\beta_U$. Let $\gamma\in\Pi(\beta)$ be the partition whose blocks are $\beta_U$ and the singletons $\{b\}$ for $b\in\beta\setminus\beta_U$. The condition is thus that $\pi\wedge\gamma$ is the least element of $\Pi(\beta)$, denoted by $\hat 0$. Since $\sum_{\delta\leq\alpha}\mu(\hat 0,\delta)$ is equal to $1$ if $\alpha=\hat 0$ and to $0$ otherwise, we have
\begin{align*}
c_\rho(U,\sigma,\tau)&=\sum_{\pi\in\Pi(\beta)}\mu(\pi,\hat 1_{  \Pi(\beta)})\sum_{\delta\leq\pi\wedge\gamma}\mu(\hat 0,\delta)
=\sum_{\delta\leq\gamma}\mu(\hat 0,\delta)\sum_{\pi\geq\delta}\mu(\pi,\hat 1_{  \Pi(\beta)}).
\end{align*}
This expression vanishes if $\gamma\neq\hat 1_{  \Pi(\beta)}$, that is, if $\beta_U\neq\beta$: this is the case where condition 1 is not satisfied. If $\beta_U=\beta$, it is equal to $\mu(\hat 0,\hat 1_{  \Pi(\beta)})=(-1)^{|\beta|-1}(|\beta|-1)!$, which is equal to $\mu(\tau)$ since $|\beta|=|\tau|$. We get the second sum of the right-hand side of \eqref{en:eq:identite-finale}.
\end{preuve}

\end{paragr}

\begin{paragr}\label{en:S:ofpi} The map $\pi\in \Pi(R)\mapsto L_\pi=\prod_{B\in\pi}G_B$ induces a bijection from $\Pi(R)$ onto $\lc^G(M)$. We set $K_\pi=\prod_{B\in\pi}K_B$; then $K_\pi=L_\pi(F_v)\cap K_v$. We also set $\of_{\pi}=\prod_{B\in\pi}\of_B$, in other words $\of_{\pi}=I_M^{L_\pi}(0)$. The orbit $\of_\pi(F_v)$ is then equipped with the product measure. Every $U\in \of_\pi(F_v)$ defines an element $\yc_{\pi,U}$ of $\ec_\pi$ whose component on $B\in \pi$ is the $(G_B,M_B)$-orthogonal family $\yc_{B,U_B}$ attached to the component $U_B$ of $U$ on $B$. For $f\in \SI(\ggo(F_v))$, we denote by $f_\pi\in \SI(\lgo_\pi(F_v))$ the constant term of $f$ along any element of $\pc^G(L_\pi)$.

  We have a bilinear pairing
  \begin{align*}
     (a,f)\in   \Ac_{R}\times  \SI(\ggo(F_v)) \mapsto \bg a, f\bd
  \end{align*}
  given, for $a\in \ec_\pi^*$, by
  \begin{align*}
    \bg a, f\bd=\int_{\of_\pi(F_v)}  f_\pi(U)   a(\yc_{\pi,U})\, dU.
  \end{align*}
We have already seen that the integral converges. We extend the pairing to $\Ac_{R}[[s]]\times  \SI(\ggo(F_v)) \to \CC[[s]]$ by integrating term by term.

This pairing allows us to recover previous constructions. Thus, we have
\begin{align*}
  &   \bg \nu_R, f\bd =s^{r-1} J_M^G(0,f),\\
  &  \forall \pi\in \Pi(R), \ \ \bg \prod_{B\in \pi}\nu_B, f\bd =s^{r-|\pi|} J_M^{L_\pi}(0,f_\pi).
\end{align*}

For $\varphi\in \Sc(\lgo_\pi(F_v))$, we set
\begin{align*}
   \tilde Z_{\of_\pi}^{L_\pi}(\varphi,s)=\int_{\of_\pi(F_v)}  \varphi(U)   \prod_{B\in \pi}\exp(s\delta_{\yc_{B,U_B}})\, dU.
\end{align*}
It follows from the methods of subsection \ref{en:ssec:zeta} that this integral converges absolutely in an open half-plane which contains $0$ and defines there a holomorphic function of the variable $s$. Moreover, if $\varphi$ is a pure tensor $\otimes_{B\in \pi} \varphi_B$, we have
\begin{align}
\label{en:eq:calcul Ztilde}   \tilde Z_{\of_\pi}^{L_\pi}(\varphi,s)=  \prod_{B\in \pi } Z_{\of_B}^{G_B}(\un_v,0)^{-1} Z_{\of_B}^{G_B}(\varphi_B,s),
\end{align}
where $Z_{\of_B}^{G_B}(\varphi_B,s)$ is the zeta function of subsection \ref{en:ssec:zeta}.

In particular, the formal series given by the Taylor series of $\tilde Z_{\of_\pi}^{L_\pi}(f_\pi,s)$ is $\bg \prod_{B\in \pi}\exp(s\delta_B), f\bd $. In what follows, we may, by abuse of notation, identify a function which is holomorphic in a neighborhood of $0$ with its (formal) Taylor series.
\end{paragr}

\begin{paragr}
  Let $B\not=\emptyset\in  \mathscr{P}(R)$. We set $e_B=e_{M_B}^{G_B}$ where $e_{M_B}^{G_B}$ is the element defined in Corollary \ref{en:cor:entiere}. We have $e_B\in \ec_B^*[[s]]$. We have also defined an element $e'_B\in \Ac_B[[s]]$, cf. § \ref{en:S:deux elements}.

  \begin{lemme}\label{en:lem:e'e}
    Let $f\in \SI(\ggo(F_v))$. For every $N\in\mathscr{P}(R)$ and every $a\in \Ac_{R\setminus N}[[s]]$, we have
    \begin{align*}
       \bg e_N a ,  f\bd =\bg e_N' a,  f\bd
    \end{align*}
  \end{lemme}

  \begin{preuve}
    We content ourselves with proving the equality in the case $N=R$, the general case following essentially from the same computation. We have to show that
\begin{align*}
       \bg     e_M^G,  f\bd =\bg     e_R',  f\bd.
    \end{align*}
    We shall compute the left-hand side by using the definition of Corollary \ref{en:cor:entiere} and the descent formula of Proposition \ref{en:prop:descente}.  One of the contributions to be computed is given by the opposite of
    \begin{align*}
      \int_{\of(F_v)}  f(U) \sum_{Q\in\fc^G(M)}\mu_Q^G \ga_Q v_M^Q(  \yc^Q_U )  \, s^{r-r_Q} dU\\
      = \sum_{Q\in\fc^G(M)}\mu_Q^G \ga_Q   s^{r-r_Q}   \int_{\of(F_v)}   f(U)  v_M^Q(  \yc^Q_U )  \,dU\\
      = \sum_{Q\in\fc^G(M)}\mu_Q^G \ga_Q   s^{r-r_Q}   \int_{\of_{M_Q}(F_v)}   f_Q(U)  v_M^{M_Q}(  \yc^{M_Q}_U )  \,dU
          \end{align*}
          The constant term $f_Q$ depends only on $M_Q$. We denote it by $f_{M_Q}$. We then get
          \begin{align*}
            \sum_{L\in \lc^G(M)}    s^{r-r_L}   \int_{\of_{L}(F_v)}   f_L(U)  v_M^{L}(  \yc^L_U )  \,dU  \times  (\sum_{Q\in \pc^G(L)}  \mu_Q^G \ga_Q  )
          \end{align*}
          The expression in parentheses is equal to $(-1)^{r_L-1}$ by Lemma \ref{en:lem:sum gaQ}. Finally, using the bijection between $\Pi(R)$ and $\lc^G(M)$, the sum above becomes
          \begin{align*}
     - \sum_{\pi\in \Pi(R)}        \bg    \prod_{B\in \pi} ( -\nu_B), f\bd =- \bg m(-\nu)_R, f\bd.
          \end{align*}
          Let us next deal with the contributions which depend on $Q\in \Fm(M)$. Giving such a $Q$ corresponds to the choice of a subset $C\subsetneq R$. Let us set $R'=R\setminus C$. For every $\pi\in \Pi(R')$ let us denote by $\pi_C$ the partition of $R$ obtained by adding $C$. As before, the contribution can be written (it appears in fact with the sign $-$)
          \begin{align*}
            \sum_{\pi\in \Pi(R') }       (-1)^{|\pi|-1}    s^{ |R'|-|\pi|}\int_{  \of_{\pi_C}(F_v)   }    f_{\pi_C}(U)      \exp(s\delta_{C,U_{C}})  \prod_{B\in\pi} v_B(\yc_{B,U_B}) \, dU\\
            =   - \bg    \exp(s\delta_{C,U_{C}}) m(-\nu)_{R'}, f\bd.
          \end{align*}
          In this way, we see that we have
          \begin{align*}
            \bg     e_M^G,  f\bd &=\bg   \sum_{C \subset R}      \exp(s\delta_{C}) m(-\nu)_{R\setminus C},f\bd\\
           & = \bg    (\exp(s\delta) m(-\nu))_{R}, f\bd= \bg e'_R,f\bd.
          \end{align*}
          
  \end{preuve}
\end{paragr}

\begin{paragr}[A formula for the nilpotent orbital integrals.] --- It is the one given by the following theorem.
  
  \begin{theoreme}\label{en:thm:IOP loc}
    Let $f\in\SI(\ggo(F_v))$ and $L\in \lc^G(M)$. We have
    \begin{align*}
    \sum_{L'\in\lc(L)}\mu_{L' }^G     \tilde Z_{\of_{L'}}^{L'}(f_{L'},s)  =  s^{r_L^G}   J_L^G(\of_L,f)+ O(s^{r_L}).
    \end{align*}
  \end{theoreme}

  \begin{preuve}
    We can write $L=L_\rho$ for $\rho\in \Pi(R)$. We then have
       \begin{align*}
    \sum_{L'\in\lc(L)}\mu_{L' }^G     \tilde Z_{\of_{L'}}^{L'}(f_{L'},s)  =   \bg   \sum_{\pi\geq\rho}\mu(\pi)\prod_{B\in\pi}\exp(s\delta_B),f \bd. 
       \end{align*}
       The result is then a consequence of Proposition \ref{en:prop:accoup} below.
  \end{preuve}
  
  \begin{proposition}\label{en:prop:accoup}
  Let $\rho\in \Pi(R)$ and $L=L_\rho\in \lc^G(M)$. We have
  \begin{align*}
     \bg   \sum_{\pi\geq\rho}\mu(\pi)\prod_{B\in\pi}\exp(s\delta_B),f \bd=  s^{r_L^G}   J_L^G(\of_L,f)+ O(s^{r_L}).
  \end{align*}
  \end{proposition}

  \begin{preuve}
    We start from the identity of Lemma \ref{en:lem:identite-finale}:
     \begin{align*}
       \sum_{\pi\geq\rho}\mu(\pi)\prod_{B\in\pi}\exp(s\delta_B)
=\sum_{\substack{\sigma\in\Pi(R)\\ \rho\vee\sigma=\hat 1_R}}\ \prod_{C\in\sigma}\nu_C
\ +\sum_{(U,\sigma,\tau)}\mu(\tau)\prod_{C\in\sigma}\nu_C\prod_{B\in\tau}e'_B;
     \end{align*}
the sets of summation are those indicated in Lemma \ref{en:lem:identite-finale}. Using the bijection between $\lc^G(M)$ and $\Pi(R)$, we get that the pairing with $f$ can be written
     \begin{align*}
       \sum_{L'\in\lc(L)   }\mu_{L'}^G   \tilde Z_{\of_{L'}}^{L'}(f_{L'},s)  =   \sum_{L''\in\lc(M)   }  s^{r_M^{L''}} J_{M}^{L''}(0,f_{L''})+\sum_{(U,\sigma,\tau)}\mu(\tau) \bg \prod_{C\in\sigma}\nu_C\prod_{B\in\tau}e'_B ,f\bd,
   \end{align*}
   where, in the right-hand side, the first sum is taken over the $L''\in\lc(M) $ such that $\ago_{M}^L+\ago_M^{L''}=\ago_M^G$ and the second sum is as above. Let $L''$ appear in the first sum. We thus have
   \begin{align*}
     r_M^{L''}\geq r_M^G- r_M^L=r_L^G
   \end{align*}
   with equality if and only if the sum in $\ago_M^G=\ago_{M}^L+\ago_M^{L''}$ is direct, that is, if and only if $\ago_{L}^G\oplus\ago_{L''}^G=\ago_M^G$. Using the descent formula of Corollary \ref{en:cor:desc2}, we get
   \begin{align*}
     \sum_{L''\in\lc(M)   }  s^{r_M^{L''}} J_{M}^{L''}(0,f_{L''})=  s^{r_L^G}J_L^G(\of_L,f)+O(s^{r_L}).
   \end{align*}

   Let $   (U,\sigma,\tau)$ be a triple which appears in the second sum. By a repeated use of Lemma \ref{en:lem:e'e}, we have
   \begin{align*}
     \bg \prod_{C\in\sigma}\nu_C\prod_{B\in\tau}e'_B ,f\bd=   \bg \prod_{C\in\sigma}\nu_C\prod_{B\in\tau}e_B ,f\bd.
   \end{align*}
   We use the equality $\nu_C=s^{|C|-1}v_{M_C}^{G_C}$ on the one hand and Corollary \ref{en:cor:entiere} on the other hand. If $B\in \tau$ is a singleton then $e_B=0$, otherwise $e_B=O(s^{|B|})$. We may assume that none of the $B$ is a singleton. We then have
   \begin{align*}
      \bg \prod_{C\in\sigma}\nu_C\prod_{B\in\tau}e_B ,f\bd= O( s^{|R|-|\sigma|}).
   \end{align*}
   Let $L_1\in \lc(M)$ correspond to the partition $\sigma\cup \tau$. The cardinality of $\rho\vee (\sigma\cup\tau)$ is
   \begin{align*}
     |\rho\vee(\sigma \cup\tau)|=\dim(\ago_L\cap \ago_{L_1})\geq   \dim(\ago_L)+\dim(\ago_{L_1})-\dim(\ago_M)     = r_L +|\sigma|+|\tau|- |R|.
   \end{align*}
   On the other hand, the conditions of Lemma \ref{en:lem:identite-finale} imply that we have $|\rho\vee(\sigma \cup\tau)|=|\tau|$. The inequality above implies that we have $|R|-|\sigma|\geq r_L$. Hence the contribution under consideration is indeed $O(s^{r_L})$.
   
  \end{preuve}

\end{paragr}

\subsection{Extension to the semi-local case}\label{en:ssec:semiloc}

\begin{paragr}
  We resume the notation of subsection \ref{en:ssec:une formule}. We fix a finite set of places $S\subset V_F$.  The constructions of subsection \ref{en:ssec:une formule} extend naturally to the semi-local case where the local field $F_v$ is replaced by $F_S$ (the case of that subsection being the particular case of a singleton). Let $B\subset R$ be non-empty. An element $U=(U_v)_{v\in S}\in \of_B(F_S)$ defines a $(G_B,M_B)$-orthogonal family $\yc_{B,U}=\sum_{v\in S}\yc_{B,U_v}   $. For $\pi\in \Pi(R)$, we then define an element $\yc_{\pi,U}\in \ec_\pi $ as in § \ref{en:S:ofpi}.  We then have a bilinear pairing
  \begin{align*}
     (a,f)\in   \Ac_{R}\times  \SI(\ggo(F_S)) \mapsto \bg a, f\bd
  \end{align*}
  given, for $a\in \ec_\pi^*$, by
  \begin{align*}
    \bg a, f\bd=\int_{\of_\pi(F_S)}  f_\pi(U)   a(\yc_{\pi,U})\, dU,
  \end{align*}
where $f_\pi\in \SI(\lgo_\pi(F_S))$ denotes the constant term along any element of $\pc^G(L_\pi)$ and $\of_\pi(F_S)=\prod_{v\in S}\of_\pi(F_v)$ is equipped with the product measure.
\end{paragr}

\begin{paragr}
  Let $Q\in \fc^G(L_\pi)$. The semi-local normalized nilpotent weighted orbital integral is defined by
  \begin{align}\label{en:eq:IOP semiloc}
    J_{L_\pi}^Q(\of_\pi,f)=      \int_{\of(F_S)}f(U)   v_{L_\pi}^Q(\Yc_U) \, dU.
  \end{align}
\end{paragr}

\begin{paragr} \label{en:S:zeta norm semiloc}   We define the normalized zeta integral as follows: for every $\varphi\in \Sc(\lgo_\pi(F_S))$,
\begin{align*}
   \tilde Z_{\of_\pi}^{L_\pi}(\varphi,s)=\int_{\of_\pi(F_S)}  \varphi(U)   \prod_{B\in \pi}\exp(s\delta_{\yc_{B,U_B}})\, dU. 
\end{align*}
It follows from subsection \ref{en:ssec:zeta} that the integral converges absolutely in an open half-plane containing $0$ and defines there a holomorphic function of the variable $s$.  We also have the non-normalized zeta function
\begin{align*}
     Z_{\of_\pi}^{L_\pi}(\varphi,s)=   \tilde Z_{\of_\pi}^{L_\pi}(\varphi,s)  \prod_{B\in \pi } Z_{\of_B}^{G_B}(\un_S,0).
\end{align*}
 \end{paragr}

 \begin{paragr} The following theorem admits the same proof (which is therefore omitted) as that of Theorem \ref{en:thm:IOP loc}.

    \begin{theoreme}\label{en:thm:IOP semiloc}
    Let $f\in\SI(\ggo(F_S))$ and $L\in \lc^G(M)$. We have
    \begin{align*}
    \sum_{L'\in\lc(L)}\mu_{L' }^G     \tilde Z_{\of_{L'}}^{L'}(f_{L'},s)  =  s^{r_L^G}   J_L^G(\of_L,f)+ O(s^{r_L}).
    \end{align*}
  \end{theoreme}

  In many cases, this theorem makes it possible to compute explicitly the weighted orbital integral for an almost invariant function. Let us illustrate it with the example of the unit function $\un_S$. For this, let us introduce for every $b\geq 0$
    \begin{align}\label{en:eq:Li S}
      & L_b(s)= \log(\xi^{}_{F,S}(1+b+s)/ \xi^{}_{F,S}(1+b)) 
    \end{align}
    which we view either as a holomorphic function in a neighborhood of $s=0$ vanishing at this point, or as a (formal) Taylor series in $s\CC[[s]]$. For every non-empty $C\subset R$, let
     \begin{align}\label{en:eq:poids Sloc}
       w_C=  w_{(L_b)_{b\geq 0}}(m_C^-,m_C^+,|C|-1).
     \end{align}
       where $w_{(L_b)_{b\geq 0}}$ is defined in \eqref{en:eq:wk1k2}.

  \begin{theoreme}
    \label{en:thm:IOP unite}
    We have
    \begin{align}
      J_M^G((0),\un_S)=\sum_{\tc} \prod_{C\in\tc}w_C,
     \end{align}
     where the sum is over the hypertrees $\tc$ on $R$.
     \end{theoreme}

  \begin{remarque}\label{en:rq:IOP unite}
    If $R$ is a singleton, then the weighted orbital integral is simply $\un_S(0)=1$ and the right-hand side reduces to the empty hypertree, the associated product being equal to $1$ by convention. It is clear that the formula above makes it possible, thanks to the descent formula (or rather its obvious variant over $F_S$), to compute all the nilpotent orbital integrals $J_L^G(\of',\un_S)$ with $L\in \lc(M)$ and $\of'$ a nilpotent orbit in $\lgo$ (we also refer the reader to Lemma \ref{en:lem:new def IOP}).
  \end{remarque}

  \begin{preuve} Theorem \ref{en:thm:IOP semiloc} for $L=M$ translates into
    \begin{align}\label{en:eq:asym pi}
      \sum_{\pi\in \Pi(R)}\mu(\pi)   \prod_{B\in \pi} \exp(\La_B(s)) =s^{|R|-1}     J_M^G((0),\un_S) + O(s^{|R|}).
    \end{align}
    where we set $\La_B(s)=\sum_{y\in Y_B} L_{b_y}(j_ys)$ following \eqref{en:eq:LaB}. Indeed, it follows from Proposition \ref{en:prop:zeta unv} that we have $\tilde Z_{\of_\pi}^{L_\pi}(\un_S,s)= \prod_{B\in \pi} \exp(\La_B(s)) $. The formula of Proposition \ref{en:prop:zeta unv} does not involve the elements with vanishing leg $j_y$: one can add them in the normalized integral since their (multiplicative) contribution is equal to $1$. Using the function $\varphi_B$ defined in \eqref{en:eq:phiB}, we have
    \begin{align*}
      \exp(\La_B(s)) =\prod_{\emptyset\not=C \subset B} \exp(\varphi_C(s)).
    \end{align*}
    We can use Lemma \ref{en:lem:asym phi} to evaluate $\varphi_C$ modulo $s^{|C|}$. It follows that we can apply Lemma \ref{en:lem:hypertree}, assertion 2, which gives
    \begin{align*}
       \sum_{\pi\in \Pi(R)}\mu(\pi)   \prod_{B\in \pi} \exp(\La_B(s)) =s^{|R|-1} \sum_{\tc} \prod_{C\in\tc}w_C + O(s^{|R|}),
    \end{align*}
    where we sum over the hypertrees $\tc$ on $R$.   It suffices to compare with \eqref{en:eq:asym pi} to get the result.
    
  \end{preuve}
 \end{paragr}

\section{Truncated integrals of Eisenstein series}\label{en:sec:Eis}

\subsection{Truncations}\label{en:ssec:tronc}

\begin{paragr}
Let $n\geq 1$.  We recall in this subsection Arthur's truncations for the group $G=G_n$ (in fact for a slightly more general parameter $T$, a version which can be found in \cite{suvta} or in \cite[§§ 2.4, 2.5]{IRTF}) and a variant considered in \cite{suvta}.
\end{paragr}

\begin{paragr} Let $T\in \overline{\ago_B^{+}}$. For every $g\in G(\AAA)$, we define
\begin{align}\label{en:eq:FQ}
  F^G(g,T)=\sum_{P\in \fc^G(B)} \eps_P^G \sum_{\delta \in P(F)\back G(F)} \hat{\tau}_P^G(H_P(\delta g)-T).
\end{align}

The sum has finite support and $F^G(\cdot,T)$ defines a map on $G(F) Z_G(\AAA)\back G(\AAA)/K$ with values in $\{0,1\}$.
\end{paragr}

\begin{paragr}\label{en:S:EG} The space $\ago_B^*$ has dimension $n$ and it is generated by the characters $(e_i^*)_{1\leq i \leq n}$ attached to the diagonal coefficients. The elements of $\Delta_B$ are then the $\al_i=e_i^*-e_{i+1}^*$ for $1\leq i<n$. Let $g\in G(\AAA)$. We define a point $T_g\in \ago_B^{G}$ by the condition
\begin{align}\label{en:eq:Tg}
 \forall 1\leq i<n,\   \bg\al_i,T_g\bd=-\log |\det(g)|_\AAA\,\delta_{i,n-1}
\end{align}
where we introduce in the right-hand side the Kronecker symbol. Let $\chi_G$ be the characteristic function of the $g\in G(\AAA)$ such that $|\det(g)|_\AAA\leq 1$. It is also the characteristic function of the $g\in G(\AAA)$ such that $T_g\in \overline{\ago_B^{+}}$. We then set
\begin{align*}
  E^G(g)=\chi_G(g)\,F^G(g,T_g).
\end{align*}

\begin{lemme}
  The function $E^G$ is the function of the same name introduced in \cite[(3.2.1)]{suvta}.
\end{lemme}

\begin{preuve} Let $g\in G(\AAA)$ be such that $|\det(g)|_\AAA\leq 1$. For every maximal standard parabolic subgroup $P$ of type $(r,n-r)$, we write $\varpi_P=r^{-1}\sum_{i=1}^r e_i^*$ and $\varpi_G=n^{-1}\sum_{i=1}^n e_i^*$. Then $\varpi_P-\varpi_G$ is the unique weight in $\hat\Delta_P$ up to a positive coefficient.
  It follows rather easily from formula \eqref{en:eq:FQ} that $F^G(g,T_g)=1$ if and only if for every maximal standard parabolic subgroup $P$ and every $\delta\in G(F)$ we have
  \begin{align*}
           \bg \varpi_P-\varpi_G , H_P(\delta g)-T_g\bd \leq 0.
  \end{align*}
  One checks that we have $\bg \varpi_G , H_P(\delta g) \bd=  \bg \varpi_G , H_G( g) \bd=  -\bg \varpi_P-\varpi_G ,  T_g\bd$.  Thus $F^G(g,T_g)=1$ if and only if for every maximal standard parabolic subgroup $P$ and every $\delta\in G(F)$ we have $\bg \varpi_P , H_P(\delta g)\bd \leq 0$. We then conclude by \cite[Corollary 3.5.1]{suvta}.
\end{preuve}
\end{paragr}

\subsection{Eisenstein series}\label{en:ssec:Eis}

\begin{paragr}[Eisenstein series and intertwining operators.] --- \label{en:S:Eis}
  Let $m\geq 1$ be an integer.

  For $\la\in\ago_{B_m,\CC}^*$, we set
\begin{align*}
  \ec^m(g,\la)=\sum_{\delta\in B_m(F)\back G_m(F)}\exp\bg2\rho_{B_m}+\la,H_{B_m}(\delta g)\bd,
\end{align*}
where $\rho_{B_m}=\rho_{B_m}^{G_m}$.  This series converges for $\Re(\la)\in\ago_{B_m}^{G_m,*,+}$.  The series $\ec^m(g,\la)$ admits a meromorphic continuation to $\ago_{B_m,\CC}^*$. In a neighborhood of a point $\la_0$ whose real part $\Re(\la_0)$ lies in the closure of the domain of convergence, the only singularities are simple and carried by the hyperplanes $\bg\la,\al^\vee\bd=0$ passing through $\la_0$ for $\al\in \Delta_{B_m}$. More generally, for $Q\in \fc^{G_m}(B_m)$ and $\la\in \ago_Q^*$, we define
\begin{align*}
    \ec_Q^m(\la,g)=\sum_{\delta\in Q(F)\back G_m(F)}\exp\bg2\rho_Q+\la,H_Q(\delta g)\bd .
\end{align*}
\end{paragr}

\begin{paragr} \label{en:S:rappelsEis} 
Let $W=W^{G_m}$. For $w\in W$, we introduce
\begin{align*}
  M(w,\la)=\prod_{\substack{\al\in \Sigma_{B_m}\\ w \al<0}}\frac{\xi_F(\bg\la+\rho_{B_m},\al^\vee \bd)}{\xi_F(\bg\la+\rho_{B_m},\al^\vee \bd+1)},
\end{align*}
where positivity is relative to the Borel subgroup $B_m$. By the Gindikin-Karpelevich formula, it is the scalar by which the intertwining operator attached to $w$ acts on the spherical vectors. We introduce the affine action of $W$ on $\ago_{B_m,\CC}^*$
$$w\cdot\la=w(\la+\rho_{B_m})-\rho_{B_m}.$$
\end{paragr}

\begin{paragr} Let $Q\in \fc^{G_m}(B_m)$. Let $\la_0\in\ago_{Q,\CC}^*$ be such that $\Re(\bg  \la_0,\al^\vee\bd)>0$ for every $\al\in \Delta_{B_m}\setminus  \Delta_{B_m}^Q$. We have
\begin{align}\label{en:eq:lim eis}
  \lim_{\la\to\la_0}\ \theta_{B_m}^Q(\la)\,\ec^m(g,\la)=  \frac{v_1^{m}}{v_Q} \ec_Q^m(\la_0,g)
\end{align}
where the limit is taken over the $\la\in \ago_{B_m,\CC}^*$ in the domain of convergence of $\ec^m(g,\la)$.
\end{paragr}

\subsection{Computation of truncated integrals of Eisenstein series}\label{en:ssec:ITEis}

\begin{paragr}\label{en:S:ITEis}
  We continue with the notation of the previous subsection. Let $(e_1,\ldots,e_m)$ be the basis of $\ago_{B_m}$ dual to the basis $(e_1^*,\ldots,e_m^*)$ given by the coordinates of a diagonal matrix. We introduced in § \ref{en:S:EG} a function $E^{G_m}$.

  \begin{theoreme}\label{en:thm:thetaB}
  Let $\la\in \ago_{B_m,\CC}^*$ be such that $\Re(\la)\in \ago_{B_m}^{G_m,*,+}$ and $\Re(\bg \la,e_m\bd )>0$.  The integral
  \begin{align*}
      \Theta_{B_m}(\la)=\int_{[{G_m}]}E^{G_m}(g)\,\ec^m(g,\la)\,dg
  \end{align*}
  converges absolutely. Moreover, we have
  \begin{align}\label{en:eq:thetaB}
    \Theta_{B_m}(\la)=v_1^m\sum_{w\in W}\frac{M(w,\la)}{\bg w\cdot\la,e_m\bd\ \theta_{B_m}^{G_m}(w\cdot\la)} ,
  \end{align}
  where $v_1$ is defined in \eqref{en:eq:vm}.  In particular, $\Theta_{B_m}$ extends to a meromorphic function on $\ago_{B_m,\CC}^*$.
\end{theoreme}

\begin{preuve}
By definition of $E^{G_m}$, we have
  \begin{align*}
    \int_{[{G_m}]}E^{G_m}(g)\,\ec^m(g,\la)\,dg&= \int_{[{G_m}]}\chi_{G_m}(g) F^{G_m}(g,T_g)\,\ec^m(g,\la)\,dg\\
    &= \int_{A_{G_m}^\infty}  \chi_{G_m}(a)     \exp(\bg \la_{G_m},H_{G_m}(a)\bd )\int_{[{G_m}]^1} F^{G_m}(g,T_a)\,\ec^m(g,\la^{G_m} )\,dg da.
  \end{align*}
  The inner integral is the computation of a truncated integral of an Eisenstein series, which can be interpreted as the scalar product of the Eisenstein series with the truncation function $F^{G_m}(\cdot,T_a)$. This computation is classical. Let us recall its main steps. We introduce for every $T\in  \overline{\ago_{B_m}^{+}}$ Arthur's truncation operator $\La^T$, cf. \cite{ar2}.  Definition \eqref{en:eq:FQ} translates into the equality
 \begin{align*}
\forall g\in {G_m}(\AAA), \forall T\in  \overline{\ago_{B_m}^{+}}\ \     F^{G_m}(g,T)=(\La^{T} 1)(g), 
  \end{align*}
  where $1$ is the constant function equal to $1$. Note that, for every $a\in A_{G_m}^\infty$, we have $\chi_{G_m}(a)=1$ if and only if $T_a\in \overline{\ago_{B_m}^{+}}$. Moreover, $\La^{T}$ is a self-adjoint operator for the scalar product (it suffices to go back over \cite[Lemma 1.3]{ar2} to get the statement for every $T\in  \overline{\ago_{B_m}^{+}}$). Thus, we get, for every $a\in A_{G_m}^\infty$ such that $\chi_{G_m}(a)=1$,

  \begin{align*}
    \int_{[{G_m}]^1} F^{G_m}(g,T_a)\,\ec^m(g,\la^{G_m} )\,dg& =\int_{[{G_m}]^1} (\La^{T_a}1)(g) \,\ec^m(g,\la^{G_m} )\,dg\\
                                               &=\int_{[{G_m}]^1} (\La^{T_a}\ec^m)(g,\la^{G_m} )\,dg\\
    &=v_1^m \sum_{w\in W}\frac{M(w,\la^{G_m})\,e^{\bg w\cdot\la^{G_m},T_a\bd}}{\theta_{B_m}^{G_m}(w\cdot\la^{G_m})}.
  \end{align*}
  This last computation follows immediately from the explicit computation of $(\La^{T_a}\ec^m)(g,\la^{G_m} ) $ as it can be found in \cite[Lemma 15.2]{Ar-intro}.  Let $(\varpi_i^\vee)_{1\leq i\leq m-1}$ be the set of coweights dual to the simple roots $(\al_i)_ {1\leq i\leq m-1}$. We have
  \begin{align*}
    \bg w\cdot\la^{G_m},T_a\bd&= \sum_{i=1}^{m-1}  \bg w\cdot\la^{G_m},\varpi_i^\vee\bd \bg \al_i,T_a\bd\\
    &= -\bg w\cdot\la^{G_m},\varpi_{m-1}^\vee\bd \log|a^m|_\AAA.
  \end{align*}
  It follows that we have
  \begin{align*}
    \bg \la_{G_m},H_{G_m}(a)\bd + \bg w\cdot\la^{G_m},T_a\bd&=   \bg \la_{G_m},H_{G_m}(a)\bd  -\bg w\cdot\la^{G_m},\varpi_{m-1}^\vee\bd \log|a^m|_\AAA\\
    &= \bg w\cdot\la, e_m\bd \log|a^m|_\AAA.
  \end{align*}
  It is then easy to conclude.

\end{preuve}
\end{paragr}

\begin{paragr}
  For every $\la\in \ago_{B_m,\CC}^*$, we set
  \begin{align*}
    \tilde\Theta_{B_m}(\la)= (v_1)^{-m }\bg \la,e_m\bd \theta_{B_m}(\la) \Theta_{B_m}(\la).
  \end{align*}

  \begin{lemme}\label{en:lem:tildetheta}
    \begin{enumerate}
    \item     The function $\tilde\Theta_{B_m}$ is holomorphic in a neighborhood of $\la=0$.
    \item  We identify $\ago_{B_{m-1},\CC}^*$ with the hyperplane of $\ago_{B_{m},\CC}^*$ defined by $\bg \la,e_m\bd=0$. For every $\la\in \ago_{B_{m-1},\CC}^*$, we have
      \begin{align}\label{en:eq:restriction}
          \tilde\Theta_{B_m}(\la)=\tilde\Theta_{B_{m-1}}(\la).
      \end{align}
      In particular, $\tilde\Theta_{B_m}(0)=1$.
    \end{enumerate}
  \end{lemme}

  \begin{preuve}
1.    Let $w\in W$. Using formula \eqref{en:eq:thetaB} for $\Theta_{B_m}(\la)$, we see that it suffices to prove that the function
    \begin{align*}
      \la\mapsto M(w,\la) \frac{\bg \la,e_m\bd \theta_{B_m}(\la) }{\bg w\cdot\la,e_m\bd\ \theta_{B_m}^{G_m}(w\cdot\la)}
    \end{align*}
    is holomorphic in a neighborhood of $\la=0$. Since the product
    \begin{align*}
      \left( \prod_{\al\in \Delta_{B_m}, w\al<0} \bg \la,\al^\vee\bd \right) M(w,\la) 
    \end{align*}
 is holomorphic in a neighborhood of $\la=0$, it remains to check the holomorphy in a neighborhood of $0$ of the product
      \begin{align}\label{en:eq:fract}
      \frac{\bg \la,e_m\bd \prod_{\substack{\al\in \Delta_{B_m}\\ w\al>0}} \bg \la,\al^\vee\bd }{ \bg w\cdot\la,e_m\bd\ \theta_{B_m}^{G_m}(w\cdot\la) }.
      \end{align}
      Let us consider the singularities of the denominator in a neighborhood of $0$. First of all, the factor $\bg w\cdot\la,e_m\bd$ vanishes at $\la=0$ if and only if $ \bg w\rho_{B_m} -\rho_{B_m}  ,e_m\bd=0$, that is, $w(m)=m$ (identifying $w$ with an element of the symmetric group $\SG_m$). But then we have $\bg w\cdot\la,e_m\bd=  \bg \la,e_m\bd$ and this factor also appears in the numerator. Let $\al\in\Delta_{B_m}$. The factor $\bg w\cdot\la,\al^\vee\bd=\bg\la+\rho_{B_m},w^{-1}\al^\vee\bd-1$ vanishes at $\la=0$ if and only if $w^{-1}\al\in  \Delta_{B_m}$. In this case, we have $\bg w\cdot\la,\al^\vee\bd=\bg \la, w^{-1}\al^\vee\bd $ and this factor is present in the numerator.

      2. Let $w\in W$. If $w(m)\not=m$ then the quotient \eqref{en:eq:fract} vanishes on the hyperplane $\bg \la,e_m\bd=0$ and the term attached to $w$ in formula \eqref{en:eq:thetaB} does not contribute to $\tilde\Theta_{B_m}(\la)$ for $\la\in \ago_{B_{m-1},\CC}^*$. Assume from now on that we have $w(m)=m$. Numbering the roots in $\Delta_{B_m}$ as in § \ref{en:S:EG}, we see that, for every $\la\in \ago_{B_{m-1},\CC}^*$,
      \begin{align*}
        \theta_{B_m}(\la)=  \theta_{B_{m-1}}(\la)  \bg \la,\al_{m-1}^\vee\bd=  \theta_{B_{m-1}}(\la)  \bg \la,e_{m-1}\bd.
      \end{align*}
      The restrictions to $A_{m-1}$ of the roots $\al\in \Sigma_{B_m}$ such that $w\al<0$ are the roots $ \be\in \Sigma_{B_{m-1}}$ such that $w\be<0$. Note that for the roots $\al$ in $\Sigma_{B_{m-1}}$, we have $\bg \rho_{B_m},\al^\vee\bd= \bg \rho_{B_{m-1}},\al^\vee\bd$. It follows that, for every $\la\in \ago_{B_{m-1},\CC}^*$, the factor $M(w,\la)$ is the same for $G_m$ and $G_{m-1}$. Similarly, we have, for every $\la\in \ago_{B_{m-1},\CC}^*$,
            \begin{align*}
        \theta_{B_m}(w\cdot \la)=  \theta_{B_{m-1}}(w\cdot \la)  (\bg w\cdot \la,e_{m-1}\bd  - \bg w\cdot \la,e_{m}\bd )= \bg w\cdot \la,e_{m-1}\bd     \theta_{B_{m-1}}(w\cdot \la)  
      \end{align*}
      since $\bg w\cdot \la,e_{m}\bd =\bg \la, e_m\bd+ \bg \rho_{B_m}, w^{-1}e_m-e_m\bd=0$. We have thus obtained \eqref{en:eq:restriction}.

      It is clear that we have $\tilde\Theta_{B_1}(\la)=1$. By induction, we get $\tilde\Theta_{B_m}(0)=1$.
    \end{preuve}
\end{paragr}

\subsection{Computation of the $\Theta_\of$}\label{en:ssec:Thetaof}

\begin{paragr}
  We recall that $n\geq 1$ is an integer and $G=G_n$. Let $\of$ be a nilpotent orbit in $\ggo(F)$. Let $d_i$ be the multiplicity of the block of size $i$ in the Jordan decomposition of $\of$ and $r=\max\{j\mid d_j\not=0\}$. Let $R$ be the set of rows of the Young diagram $Y_\of$. For every $x\in R$, let $m_x$ be the length of the corresponding row. The longest row has length $m=\sum_{i=1}^r d_i$.

Let $P$ be the standard parabolic subgroup of $G_m$ of type $(d_r,d_{r-1},\ldots, d_1)$. We write an element $x\in M_P$ in the form $(x_r,x_{r-1},\ldots,x_1)$ with $x_i\in G_{d_i}$. Let $\la_P\in \ago_P^*$ be such that for every $x\in M_P(\AAA)$ we have
\begin{align*}
  \exp(\bg \la_P,H_P(x)\bd)= \prod_{i=1}^r |\det(x_i)|^{i}_\AAA.
\end{align*}
Let us introduce the basis of $\ago_{B_m}^*$ given by $(\det_{[i]})_{1\leq i \leq m}$ where, for $1\leq i \leq m$, we set $\det_{[i]}=e_1^*+e_2^*+\ldots+e_i^*$. We then see that we have $\la_P=\sum_{x\in R}   \det_{[m_x]}$.

   Following \cite[Section 7]{suvta}, we introduce, for $s\in  \CC_{>0}$,
  \begin{align}\label{en:eq:Thetao}
    \Theta_\of(s)=\Theta_\of^{G_n}(s)=\int_{[G_m]} E(g) \ec_P^m(s\la_P,g) \, dg
  \end{align}
The integral converges absolutely for $s\in  \CC_{>0}$ and defines on this open set a holomorphic function (\cite[Proposition 7.2.1]{suvta}).

\begin{theoreme}\label{en:thm:Thetao}
  For $s\in \CC_{>0}$, we have
 \begin{align*}
       \Theta_\of(s)=v_P    \left(\prod_{i, \ell_{i}\not=0} \ell_{i}\right)^{-1}   s^{-t}  \tilde\Theta_{B_m}(s\la_P),
  \end{align*}
  where $\ell_{i}$ is the number of rows of length $i$ in the diagram $Y_{\of}$ and $t$ is the number of distinct row lengths. Note that $t$ is also the number of integers $j$ such that $d_j\not=0$.

  In particular, the function $s^{t}   \Theta_\of(s)$ extends to a function which is holomorphic in a neighborhood of $0$ and does not vanish at this point.
\end{theoreme}

\begin{preuve} Since these are meromorphic functions, we show the equality in a neighborhood of $0$. Let $s\in \CC_{>0}$ be in a neighborhood of $0$. Using \eqref{en:eq:lim eis} and the decomposition at work in the proof of \cite[Proposition 7.2.1]{suvta}, we show the following equality,
  \begin{align*}
    \Theta_\of(s)= \frac{v_P}{v_1^m}\lim_{\eps\to 0} \theta_{B_m}^P(\eps) \Theta_{B_m}(s\la_P+\eps),
  \end{align*}
  where the limit is taken over the $\eps\in \ago_{B_m,\CC}^{P,*}$ such that $\Re(\eps)\in \ago_{B_m}^{P,*,+}$. We assume that $\tilde\Theta_{B_m}(\la)$ is holomorphic in a neighborhood of $s\la_P$ (which holds as soon as the neighborhood of $0$ in which $s$ is taken is small enough).  It follows that we have
  \begin{align*}
      \Theta_\of(s)= v_P \frac{\tilde\Theta_{B_m}(s\la_P)}{ \bg s\la_P,e_m\bd     \prod_{\al\in \Delta_{B_m}\setminus \Delta_{B_m}^P}  \bg s\la_P,   \al^\vee\bd}.
  \end{align*}
  The theorem follows since $\tilde\Theta_{B_m}(s\la_P)$ is holomorphic in a neighborhood of $0$ with value $1$ at $0$, cf. Lemma \ref{en:lem:tildetheta}.  The announced constants come from the following computations.  We have $\bg \det_{[k]},\alpha_i^\vee\bd=\delta_{ik}$ for $i<m$ and $\bg\det_{[k]},e_m\bd=\delta_{km}$. Hence $\bg\lambda_P,\alpha_i^\vee\bd=\ell_i$ and $\bg\lambda_P,e_m\bd=\ell_m$.

  \end{preuve}
\end{paragr}

\begin{paragr}
  Finally, we set
  \begin{align}\label{en:eq:tildeTheta}
    \tilde \Theta_\of(s)=s^t \Theta_\of(s)/ \lim_{s\to 0}s^t \Theta_\of(s)=\tilde\Theta_{B_m}(s \sum_{x\in R} \det\!_{[m_x]}).
  \end{align}
  The first equality is a definition whereas the second one follows from Theorem \ref{en:thm:Thetao} and from the equality $\tilde\Theta_{B_m}(0)=1$, cf. Lemma \ref{en:lem:tildetheta}.

  \begin{remarque}\label{en:rq:permanence}
      One can replace $\tilde\Theta_{B_m}$ by $\tilde\Theta_{B_k}$ for $k\geq m$, as follows from Lemma \ref{en:lem:tildetheta}, assertion 2.
    \end{remarque}
    
  Since we have $\tilde \Theta_\of(0)=1$, the logarithm $\log(\tilde \Theta_\of(s))$ is well defined in a neighborhood of $0$. For every subset $B\subset R$, let $Y_B$ be the Young diagram consisting of the rows in $B$. Let $\of_B$ be the orbit attached to $Y_B$.

  \begin{proposition}\label{en:prop:somme alt}
    For $s$ in a neighborhood of $0$ in $\CC$, we have
    \begin{align}\label{en:eq:a estimer}
      \sum_{B\subset R, B\not=\emptyset}(-1)^{|R\setminus B|} \log\Big( \tilde \Theta_{\of_B}(s)\Big)=O(s^{|R|}).
    \end{align}
  \end{proposition}

  \begin{preuve} Let $\varphi$ be a function which is holomorphic in a neighborhood of $0$ in $\ago_{B_m,\CC}^*$ and such that $\varphi(0)=0$.  We shall show that $\varphi$ satisfies
      \begin{align}\label{en:eq:estim phi}
      \sum_{B\subset R}(-1)^{|R\setminus B|} \varphi(s \sum_{x\in B} \det\!_{[m_x]})=O(s^{|R|}).
      \end{align}
      Applying this to $\varphi=\log\circ  \, \tilde\Theta_{B_m}$, we shall get the proposition since, taking into account Remark \ref{en:rq:permanence} and the equality $\tilde\Theta_{B_m}(0)=1$, the left-hand side of \eqref{en:eq:a estimer} can be rewritten
       \begin{align*}
      \sum_{B\subset R} (-1)^{|R\setminus B|}  \log\Big( \tilde\Theta_{B_m}(s \sum_{x\in B} \det\!_{[m_x]})\Big).
       \end{align*}
       For $t=(t_x)_{x\in R}\in\CC^R$ close to $0$, we set $F(t)=\varphi\Big(\sum_{x\in R}t_x\det\!_{[m_x]}\Big)$. It is a holomorphic function in a neighborhood of $0$ in $\CC^R$ whose Taylor expansion we denote by $\sum_{\alpha\in\NN^R}c_\alpha\,t^\alpha$, with $ t^\alpha=\prod_{x\in R}t_x^{\alpha_x}$. The left-hand side of \eqref{en:eq:estim phi} can be written
       \begin{align*}
         \sum_{B\subset R}(-1)^{|R\setminus B|}F(s1_B)=\sum_{\alpha\in\NN^R}c_\alpha\,s^{|\alpha|}\sum_{\mathrm{supp}(\alpha)\subset B\subset R}(-1)^{|R\setminus B|}.
       \end{align*}
where $1_B\in \CC^R$ is the indicator function of $B$, $|\alpha|=\sum_{x\in R}\alpha_x$ and $\mathrm{supp}(\alpha)=\{x\in R\mid\alpha_x\not=0 \}$. We have used the fact that the monomial $t^\alpha$ is equal to $s^{|\alpha|}$ at $t=s1_B$ if $\mathrm{supp}(\alpha)\subset B$ and to $0$ otherwise. The inner sum vanishes unless $R=\mathrm{supp}(\alpha)$, in which case we have $|\alpha|\geq|R|$. The result follows.
\end{preuve}
\end{paragr}

\section{Global theory}\label{en:sec:theorie glob}

\subsection{The contribution of a nilpotent class in the trace formula}\label{en:ssec:contrib nil}

\begin{paragr}
  Let $n\geq 1$ and $G=G_n$. We fix a nilpotent orbit $\of$ in $\ggo$.
\end{paragr}

\begin{paragr} Let $f\in \Sc(\ggo(\AAA))$. For every standard parabolic subgroup $P$ of $G$, let
  \begin{align*}
      k_{P,\of}(f,g)=\sum_{X\in \mgo_P(F), I_P^G(X)=\of} \int_{\ngo_P(\AAA)} f(g^{-1}(X+U)g)\, dU,
  \end{align*}
  where we denote by $I_P^G(X)$ the induced orbit of the $M_P$-orbit of $X$ (cf. § \ref{en:S:LS}). The Haar measure on $\ngo_P(\AAA)$ is the one considered in § \ref{en:S:mes Lie}.

 Let
\begin{equation}
  \label{en:eq:kflat}
k^\flat_\of(f,g)=\sum_{P\in \fc^G(B)} \eps_P^G  \sum_{\delta \in P(F)\back G(F)} \hat{\tau}_P(H_P(\delta g)) k_{P,\of}(f,\delta g)
\end{equation}
 We then introduce the absolutely convergent integral (cf. \cite[Theorem 3.2.2]{cuft} and \cite[Theorem 4.4.2]{suvta})
  \begin{align}
  \label{en:eq:Jof}
  J_\of(f)=\int_{[G]^1 } k^\flat_\of(f, g)\, dg.
  \end{align}
\end{paragr}

\begin{paragr}
  The aim of this section is to establish the expansion of $J_\of(f)$ in terms of semi-local nilpotent weighted orbital integrals and of \emph{explicit} coefficients.
\end{paragr}

\subsection{Global zeta integrals}\label{en:ssec:zetaglob}

\begin{paragr} Let $\of$ be a nilpotent orbit in $\ggo$. Let $f\in \Sc(\ggo(\AAA))$. For $s\in \CC$, we define the global zeta integral attached to $\of$ by
  \begin{align}\label{en:eq:zetaglob}
    Z_{\of}^G(f,s)=\int_{G_X(\AAA)\back G(\AAA)  } f(\Ad(g^{-1})X) \exp(s\delta_{\yc_g})\, dg^*,
  \end{align}
  where $dg^*$ is the quotient measure and $\delta_{\yc_g}$ is the real number associated by \eqref{en:eq:deltaY} with the $(G,M)$-orthogonal family
  \begin{align*}
   \yc_g= \sum_{v\in V_F} \yc_{g_v}
  \end{align*}
  where $\yc_{g_v}$ is the family introduced in \eqref{en:eq:Yg}. Note that if $g_v\in K_v$ then the family $\yc_{g_v}$ reduces to the zero family; in particular, the sum above is finite.

\begin{proposition}\label{en:prop:cvglob}
  The integral $Z^G_{\of}(f,s)$ converges absolutely for
\begin{align*}
    \Re(s)>-\min_{\substack{1\leq i<j\leq r\\ d_j\neq0}}\frac{d_i+\ldots+d_{j-1}}{j-i}.
  \end{align*}
and defines on this domain a holomorphic function. Moreover, it coincides with the function of the same name of \cite[§ 8.3]{suvta}.
\end{proposition}

  \begin{remarque}
The minimum above vanishes as soon as there exists $i<r$ for which we have $d_i=0$ (for example for the regular orbit). In all cases, the integral converges on $\CC_{>0}$. If $f$ is a pure tensor of local functions, then $Z^G_{\of}(f,s)$ is an Euler product, convergent on the domain of Proposition \ref{en:prop:cvglob}, of local zeta integrals.
\end{remarque}

\begin{preuve}
   It is similar to the proof of the local case, namely Proposition \ref{en:prop:cvloc}. We reduce to the global variant of assertion 2 of Proposition \ref{en:prop:cvloc}, this variant being the equality of $Z^G_{\of}(f,s)$ with the construction of \cite[§ 8.3]{suvta}. The difference in the domain of convergence compared with the local case is that, in the global case, $|\det X|_\AAA^s$ is locally integrable on $\mathfrak{gl}(m,\AAA)$ if and only if $\Re(s)>0$ (cf. \cite{GJ} or \cite{scuft} § 10.2).
\end{preuve}

\end{paragr}

\begin{paragr} Let $S\subset V_F$ be a finite set. One can generalize the construction by replacing $\AAA$ by $\AAA^S$, $G$ by a semistandard Levi subgroup $L$ and $\of$ by a nilpotent orbit $\of'$ in $\lgo$. We then set for $f\in \Sc(\lgo(\AAA^S))$
     \begin{align}\label{en:eq:zetaglob 2}
    Z_{\of'}^L(f,s)=\int_{L_{X'}(\AAA^S)\back L(\AAA^S)  } f(\Ad(l^{-1})X') \exp(s\delta_{\yc_l})\, dl^*,
   \end{align}
   where we write $L=\prod_{i=1}^k G_{n_i}$ and $\of'=\prod_{i=1}^k\of_i$. For each block $G_{n_i}$, we have a representative $X_i'$ of $\of_i$ defined as in subsection \ref{en:ssec:rappel scuft} as well as a Levi subgroup $M_i\subset G_{n_i}$, cf. § \ref{en:S:M}. We denote $X'=(X'_i)_{1\leq i \leq k}\in \lgo$. We write $l=(l_i)_{1\leq i \leq k}\in L(\AAA^S)=\prod_{i=1}^k G_{n_i}(\AAA^S)$. We set
   \begin{align*}
     \delta_{\yc_l}=\sum_{i=1}^k \delta_{\yc_{l_i}},
   \end{align*}
   where $\yc_{l_i}=\sum_{v\in V_F\setminus S} \yc_{l_{i,v}} $ and $\yc_{l_{i,v}} $ is the $(G_{n_i},M_i)$-orthogonal family introduced in \eqref{en:eq:Yg}.  Here again, this integral converges at least for $s\in \CC_{>0}$ and defines there a holomorphic function of the variable $s$.
\end{paragr}

\begin{paragr} The following proposition follows easily from Proposition \ref{en:prop:zeta unv}.
  
  \begin{proposition}\label{en:prop:zeta unS}
Let $S\subset V_F$ be a finite set of places.     For every nilpotent orbit $\of$ of $\ggo$ and every $s\in\CC_{>0}$, we have
     \begin{align*}
       Z^G_{\of}(\un^S,s) =\prod_{y\in Y_\of,\ j_y>0}\xi_F^S(1+b_y+j_ys).
  \end{align*}
\end{proposition}
  
\end{paragr}

\subsection{Main results}\label{en:ssec:resultats}

\begin{paragr}
 We continue with the situation of subsection \ref{en:ssec:contrib nil}. Recall that $\of$ is a fixed nilpotent orbit. We resume the notation of subsection \ref{en:ssec:une formule}. We thus have a semistandard Levi subgroup $M$ such that $I_M^G(0)=\of$ as well as the set $R=[r]$ which indexes the rows of the Young diagram $Y_\of$.

\end{paragr}

\begin{paragr}[The sets $\lc(\of)$ and $\Pi(R)$.] ---   \label{en:S:ens Lof}Let $\lc(\of) $ be the set of pairs $(L,\of')$ consisting of a semistandard Levi subgroup $L$ and of a nilpotent $L$-orbit $\of'$ in $\lgo$ such that $I_L^G(\of')=\of$.  The group $W$ acts in an obvious way on $\lc(\of)$. For $(L,\of')\in \lc(\of)$, let $\stab_W(L,\of')$ be the stabilizer of $(L,\of')$ in $W$.  Let $W(L,\of')$ be the quotient of $\stab_W(L,\of')$ by the subgroup $W^L$.

  For every $\pi\in \Pi(R)$, the pair $(L_\pi,\of_\pi)$ introduced in § \ref{en:S:ofpi} belongs to $\lc(\of)$.
Let $\SG_R=\prod_{i\geq 1}\SG_{\ell_{R,i}}$ be the group of permutations of the rows of $R$ of the same length. It has order $\ell_R!$ and it acts on $\Pi(R)$. It is naturally identified with the quotient of the normalizer of $M$ in $W$ by the Weyl group $W^M$.

For $\pi\in\Pi(R)$ and every Young diagram $Y$, we denote
\begin{align*}
  \ell_{\pi,Y}=|\{B\in\pi\mid Y_B=Y\}|.
\end{align*}

\begin{lemme}\label{en:lem:lcof}
  The map $\Pi(R) \to \lc(\of)$ which associates $(L_\pi,\of_\pi)$ with $\pi$ induces a bijection
  \begin{align*}
    \Pi(R) / \SG_R \simeq \lc(\of)/W.
  \end{align*}
   Moreover, for every $\pi\in\Pi(R)$, we have
  \begin{align*}
    |\stab_{\SG_R}(\pi)|=\prod_{Y}\ell_{\pi,Y}!\ \prod_{B\in\pi}\ell_B!
    \quad\text{ and }\quad
    |W(L_\pi,\of_\pi)|=\prod_{Y}\ell_{\pi,Y}!\,,
  \end{align*}
  where the products are over the Young diagrams $Y$.

\end{lemme}

\begin{preuve}
  Let $(L,\of') \in \lc(\of)$. Since the induced orbit of $\of'$ is $\of$, the components of the orbit $\of'$ have Young diagrams whose merging gives that of $\of$. We deduce that the map is surjective. Let $\pi,\pi'\in\Pi(R)$ and $w\in W$ which conjugates $(L_\pi,\of_{\pi})$ into $(L_{\pi'},\of_{\pi'})$. Up to translating $w$ on the left by an element of $W^{L_{\pi'}}$, we may assume that $w$ belongs to the normalizer of $M$ in $W$. It follows that $\pi'$ is in the $\SG_R$-orbit of $\pi$. Thus the map is also injective.

  An element of $\SG_R$ which stabilizes $\pi$ permutes the blocks of $\pi$ while preserving their diagram. We thus get a surjective morphism from $\stab_{\SG_R}(\pi)$ to the group of permutations of the blocks which preserve the diagram, which has order $\prod_Y\ell_{\pi,Y}!$. Its kernel, which consists of the permutations which stabilize each block $B$, has order $\prod_{B\in\pi}\ell_B!$. This gives the first order. For the second one, we no longer count the permutations internal to a block $B$.
\end{preuve}
\end{paragr}

\begin{paragr}[Global coefficients.] --- Let $S\subset V_F$ be a finite (possibly empty) set of places.   We define
    \begin{align}\label{en:eq:Li}
      & L_0(s)= \log(\xi^{S,*}_F(1+s)/ \xi^{S,*}_F(1))\\
\nonumber      & L_b(s)= \log(\xi^{S}_F(1+b+s)/ \xi^{S}_F(1+b)) \ \forall b\geq 1.
    \end{align}
    which we view sometimes as holomorphic functions in a neighborhood of $s=0$ vanishing at this point, sometimes as formal power series in $s\CC[[s]]$. We pass from one point of view to the other by taking the Taylor series at $s=0$.  Following § \ref{en:S:diff}, for every non-empty $C\in \mathscr{P}(R)$, we set
     \begin{align}\label{en:eq:poids S}
     w_C=  w_{(L_b)_{b\geq 0}}(m_C^-,m_C^+,|C|-1),
     \end{align}
     where $w_{(L_b)_{b\geq 0}}$ is defined in \eqref{en:eq:wk1k2}.
We then set
     \begin{align}\label{en:eq:acC}
       a_C=\sum_{\tc} \prod_{B\in\tc}w_B
     \end{align}
     where the sum is over all hypertrees $\tc$ on $C$. Note that $a_C=1$ if $C$ is a singleton.
  We then set, for all $\pi \in \Pi(R)$ and $\of_{\pi}=I_M^{L_\pi}(0)$,
  \begin{align}\label{en:eq:coef glob pi}
    a^{L_\pi}(S, \of_{\pi})=    \prod_{C\in \pi}  \frac{v_C  a _{C}}{\ell_C !}= \left( \prod_{k\in R}v_{m_k}\right) \prod_{C\in \pi}  \frac{  a _{C}}{\ell_C !},
      \end{align}
where $\ell_C !$ is defined in § \ref{en:S:YB}, $v_C=\prod_{k\in C}v_{m_k}$ with $v_{m_k}$ defined in \eqref{en:eq:vm}.

\begin{lemme}\label{en:lem:inv a}
    The coefficient $a^{L_\pi}(S, \of_{\pi})$ depends only on the orbit of $\pi$ under the action of $\SG_R$.
  \end{lemme}

  \begin{preuve}
    We have to show that $\prod_{C\in \pi}  \frac{v_C  a _{C}}{\ell_C !}$ depends only on the orbit of $\pi$ under the action of $\SG_R$. It is clear from the definition that $\frac{v_C  a _{C}}{\ell_C !}$ depends only on the integers $\ell_{C,i}$ for $i\geq 1$ (number of rows of length $i$). An element $\sigma \in \SG_R$ sends the partition $\pi $ to a partition $\sigma(\pi)$ of the same cardinality and every $C\in \pi$ is sent to $\sigma(C)\in \sigma(\pi)$ such that $\ell_{C,i}=\ell_{\sigma(C),i}$ for every $i\geq 1$.  The lemma follows.
  \end{preuve}

  For every $(L,\of')\in \lc(\of)$, we then set
  \begin{align}\label{en:eq:coef glob}
    a^{L}(S, \of')=  a^{L_\pi}(S, \of_{\pi}),
  \end{align}
where $\pi$ is any partition of $R$ such that $(L,\of')$ and $(L_\pi,\of_\pi)$ have the same image in $ \lc(\of)/W$. By Lemmas \ref{en:lem:lcof} and \ref{en:lem:inv a}, this definition is legitimate.
\end{paragr}

\begin{paragr}[A limit formula for almost invariant functions.] ---  Inspired by \cite[Theorem 10.1.1]{suvta}, for every $f\in \SI(\ggo(\AAA))$ and $s\in \CC$, we define
  \begin{align}\label{en:eq:Sigmas}
\Sigma_\of(f,s)=\sum_{(L,\of')\in\lc(\of)/W}\frac{ \mu_L^G }{|W(L,\of')|}\,Z^L_{\of'}(f_L,s)\,\Theta^L_{\of'}(s).
  \end{align}
  where we sum over the finite set $\lc(\of)/W$ of $W$-orbits in $\lc(\of)$.  The function $\Theta^L_{\of'}(s)$ is the one introduced in \cite[§ 7.3]{suvta}. If $L=G_{n_1}\times \ldots \times G_{n_k}$ and $\of'=\of'_1\times \ldots \times \of'_k$, we have
  \begin{align*}
    \Theta^L_{\of'}(s)=\prod_{i=1}^k    \Theta^{G_{n_i}}_{\of'_i}(s),
  \end{align*}
where $\Theta^{G_{n_i}}_{\of'_i}(s)$ is the function introduced in \eqref{en:eq:Thetao}. The zeta function $Z^L_{\of'}(f_L,s)$ is the one defined in subsection \ref{en:ssec:zetaglob}.

\begin{theoreme}\label{en:thm:une limite}
    Let $S\subset V_F$ be a non-empty finite set of places and $f_S\in \SI(\ggo(F_S))$. We have
    \begin{align}\label{en:eq:une limite}
      \lim_{s\to 0} s \Sigma_\of(f_S\otimes\un^S,s)=  \sum_{(L,\of')\in \lc(\of)}  |W^L| \,|W^G|^{-1} a^L(S,\of')   J_{L}^G(\of',f_S).
    \end{align}
  \end{theoreme}

The proof of Theorem \ref{en:thm:une limite} is given \emph{in extenso} in subsection \ref{en:ssec:une limite}.
  
  \begin{remarque}
    When $f$ is almost invariant and compactly supported, with ``small enough'' support, \cite[Theorem 10.1.1]{suvta} asserts the existence of a limit for the left-hand side and that this limit is precisely $J_\of(f)$. Theorem \ref{en:thm:une limite} shows, without any assumption of compact support, that the limit always exists and gives another expression for it. Note that \emph{once} Theorems \ref{en:thm:une limite} and \ref{en:thm:dvp fin} are proved, we shall also have proved the equality $\lim_{s\to 0} s \Sigma_\of(f,s)=J_\of(f)$ for \emph{every} function $f=f_S\otimes\un^S$ with $f_S \in \SI(\ggo(F_S))$.
  \end{remarque}
  
\end{paragr}

\begin{paragr}[The semi-local expansion of the contribution $J_\of(f)$.] --- Let $S\subset V_F$ be a non-empty finite set of places. We shall need the weighted orbital integrals $J_L(\of',f_S)$ for every pair $(L,\of')\in \lc(\of)$. We have seen, in Lemma \ref{en:lem:lcof}, that such a pair is $W$-conjugate to a pair $(L_\pi,\of_\pi)$ for $\pi\in \Pi(R)$. We then set
  \begin{align*}
     J_L(\of',f_S)= J_{L_\pi}(\of_\pi,f_S).
  \end{align*}
  This definition is legitimate by the following lemma. The reader who is uncomfortable with this apparently \emph{ad hoc} definition may consult \cite[Theorem 8.5.1, Remark 8.5.2]{scuft} to check that it does coincide with Arthur's.

  \begin{lemme}
    \label{en:lem:new def IOP}
    Let $w\in W$ normalize $M$ and send $(L_\pi,\of_\pi)$ to $(L_{\pi'},\of_{\pi'})$. We have, for every $f_S\in \Sc(\ggo(F_S))$,
    \begin{align*}
       J_{L_\pi}(\of_\pi,f_S)=J_{L_{\pi'}}(\of_{\pi'},f_S).
    \end{align*}
  \end{lemme}

  \begin{preuve}
      Let $w\in W$ normalize $M$ and send $(L_\pi,\of_\pi)$ to $(L_{\pi'},\of_{\pi'})$. The integrals $ J_{L_\pi}(\of_\pi,f_S)$ and $J_{L_{\pi'}}(\of_{\pi'},f_S)$ are both given by the integral \eqref{en:eq:IOP semiloc} (for $Q=G$). It suffices to show that we have $v_{L_\pi}^G(\yc_U)=v_{L_{\pi'}}^G(\yc_U)$ for every $U\in \of(F_S)$. Let us check it. It suffices to treat the case $S=\{v\}$ and to show that we have $v_{L_\pi}^G(\yc_g)=v_{L_{\pi'}}^G(\yc_g)$ for every $g\in G(F_v)$. The first weight is the ``volume'' of the $(G,L_\pi)$-orthogonal family deduced from the family $(R_P(g))_{P\in\pc(M)}$ (it is not the family $\yc_g$ but a translate, which does not change the ``volume''). One can interpret the second one, by means of the isomorphism $\ago_{L_\pi}^G \to \ago_{L_{\pi'}}^G$ induced by $w$, as the ``volume'' of the $(G,L_\pi)$-orthogonal family deduced from the family $(w^{-1}\cdot R_{wPw^{-1}}(g))_{P\in\pc(M)}$ (where $\cdot$ denotes the action of $w$ on $\ago_M^G$). Now, by definition, see § \ref{en:S:Yg}, we have $R_{wPw^{-1}}(g)=H_{wPw^{-1}}(ww_P g)=w\cdot H_P(w_P g)$. The ``volumes'' are thus those of one and the same $(G,L_\pi)$-orthogonal family.
    \end{preuve}
    
    We can then state the main result of this article.   It gives an explicit formula for the coefficients introduced by Arthur in \cite{ar_unipvar}.
  
  \begin{theoreme}\label{en:thm:dvp fin}
    Let $S\subset V_F$ be a non-empty finite set of places.  For every $f_S\in \Sc(\ggo(F_S))$, we have
  \begin{align*}
      J_\of(f_S\otimes \un^S)=  \sum_{(L,\of')\in \lc(\of) }   |W^L| \, |W^G|^{-1} a^{L}(S,\of') J_L(\of',f_S).
  \end{align*}
  In particular, the coefficients $a^{L}(S,\of') $ defined in \eqref{en:eq:coef glob pi} and \eqref{en:eq:coef glob} are equal to the coefficients implicitly defined by Arthur for $G=GL(n)$ in \cite[Theorem 8.1]{ar_unipvar}, via the identification given by $X\mapsto I_n+X$ between the nilpotent cone of $\ggo$ and the unipotent variety of $G$.
  \end{theoreme}

  \begin{preuve}
    Let us denote by $a^{L}_{Ar}(S,\of') $ the coefficients that Arthur defines in \cite[Theorem 8.1]{ar_unipvar} for the group $G=GL(n)$ (modulo the identification between the nilpotent cone and the unipotent variety). We shall in fact take for granted that Arthur's definition holds for every set $S$, cf. Remark \ref{en:rq:ext arthur} below. By \cite[Corollary  8.3]{ar_unipvar}, we thus have, for every $f_S\in \Sc(\ggo(F_S))$,
 \begin{align*}
      J_\of(f_S\otimes \un^S)=  \sum_{(L,\of')\in \lc(\of) }   |W^L| \, |W^G|^{-1} a^{L}_{Ar}(S,\of') J_L(\of',f_S).
 \end{align*}
  Indeed, the distribution denoted by $J_U$ in \cite[Corollary  8.3]{ar_unipvar} is the value at $T=0$ of a polynomial in $T$, denoted by $J_U^T$, which is characterized by the asymptotics (4.3) of \cite[Theorem 4.2]{ar_unipvar}. Moreover, it then follows from \cite[Theorem 1.2.1]{cuft} that $J_\of$ is also the value at $T=0$ of a polynomial in $T$ which satisfies the same asymptotics. In this way, one can identify, \emph{mutatis mutandis}, the distribution $J_U$ with the distribution $J_\of$. More precisely, we consider the distributions $J_U$ and $J_\of$ as linear forms on $\Cc(G(F_S))$ and $\Sc(\ggo(F_S))$ respectively. The link between the two is made via the exponential map for functions supported in a small enough neighborhood of the neutral element.

    Arthur's coefficients are defined by induction, cf. the beginning of the proof of \cite[Theorem 8.1]{ar_unipvar}. In particular, for a proper Levi subgroup $L$, we write $L=G_{n_1}\times \ldots \times G_{n_k}$ and $\of'=\of'_1\times \ldots \times \of'_k$; then we have
    \begin{align*}
      a^{L}_{Ar}(S,\of') =\prod_{i=1}^k    a^{G_{n_i}}_{Ar}(S,\of'_i). 
    \end{align*}
    If $\of_i'$ is the zero orbit $(0)$, then Arthur gives a formula in \cite[Theorem 8.5]{ar_unipvar} for the corresponding coefficient, namely $a^{G_{n_i}}_{Ar}(S,\of'_i)=v_{n_i}$. This is also what formula \eqref{en:eq:coef glob} gives. More generally, by induction, we shall assume that we have the equality $a^{G_{n'}}_{Ar}(S,\of')=a^{G_{n'}}(S,\of')$ for every $n'<n$ and every nilpotent orbit $\of'$ in $G_{n'}$; the case $n'=1$ starts the induction since we then have $\of'=(0)$. It follows that, for every pair $(L,\of')\in \lc(\of)$ with $L\subsetneq G$, we have $a^{L}_{Ar}(S,\of')=a^{L}(S,\of')$.

     Let us set
  \begin{align*}
      D_\of(f_S)=  \sum_{(L,\of')\in \lc(\of) }   |W^L| \, |W^G|^{-1} a^{L}(S,\of') J_L(\of',f_S).
  \end{align*}

  We have to show that $J_\of(f_S\otimes \un^S)- D_\of(f_S)=0$ for every $f_S\in \Sc(\ggo(F_S))$. By the induction hypothesis, we have
  \begin{align*}
    J_\of(f_S\otimes \un^S)- D_\of(f_S) =  (a^{G}_{Ar}(S,\of) -a^{G}_{}(S,\of))   J_G(\of,f_S). 
  \end{align*}
  We shall prove that we have
  \begin{align}
    \label{en:eq:but des a}
    (a^{G}_{Ar}(S,\of) -a^{G}_{}(S,\of))   J_G(\of,\un_S)=0;
  \end{align}
since we have $J_G(\of,\un_S)=1$, this will allow us to conclude that we have $a^{G}_{Ar}(S,\of) =a^{G}_{}(S,\of) $ and thus to complete the induction and the proof of the theorem.   Assume for the moment that we have $V_{F,\infty}\subset S$. For $v\in V_{F,\infty}$ and $X_v\in \ggo(F_v)$ let $ \|X_{v}\|_v^2$ be the sum of the squares of the absolute values of the coefficients of $X_v$ in the basis of elementary matrices, cf. § \ref{en:S:mes Lie}.   For $X=(X_v)_{v\in S}\in \ggo(F_{S})$, we set $\|X\|^2=\sum_{v\in  V_{F,\infty}}    \|X_{v}\|_v^2$. Let $\chi$ be a smooth compactly supported function on $\RR$ which is equal to $1$ on $[-1;1]$. Let $N\geq 1$ and
  \begin{align*}
 f_{S,N}:   X\in \ggo(F_S) \mapsto    \chi( \|X\|^2/N) \un_S(X).
  \end{align*}
Let $v_0\in S$.   For every $t\in F_{v_0}^\times$, let $f_{S,N}^t\in \Sc(\ggo(F_S))$ be defined by $f_{S,N}^t(  (X_v)_{v\in S})=   f_{S,N}(   ((X_v)_{v\in S,v\not=v_0}, tX_{v_0}))$.  The functions $f_{S,N}$ and $f_{S,N}^t$ are functions in $\Sc(\ggo(F_S))$ which are compactly supported and almost invariant, since they are left and right invariant under $K_S=\prod_{v\in S}K_v$. Moreover, for $|t|_{v_0}$ large enough (this notion will depend on $N$), the support of the function $f_{S,N}^t$ is ``sufficiently small'', cf. \cite[Remark 9.1.2]{suvta}, so that \cite[Theorem 10.1.1]{suvta} implies that we have
  \begin{align*}
    J_\of(f_{S,N}^t\otimes \un^S)=\lim_{s\to 0} s \Sigma_\of(f_{S,N}^t\otimes \un^S,s).
  \end{align*}
  Theorem \ref{en:thm:une limite} asserts that $D_\of(f_{S,N}^t)$ is precisely this limit. We deduce that for every $N\geq 1$ and $|t|_{v_0}$ large compared with $N$,
  \begin{align*}
    (a^{G}_{Ar}(S,\of) -a^{G}_{}(S,\of))   J_G(\of,f_{S,N}^t)=0. 
  \end{align*}
  At this stage, we use the homogeneity of the nilpotent orbital integrals, which is obvious from formula \eqref{en:eq:orb terme cst} and the well-known equality $\dim(\of)=\dim(G)-\dim(M)$,
  \begin{align*}
    J_G(\of,f_{S,N}^t)=|t|_{v_0}^{-\dim(\of)/2}  J_G(\of,f_{S,N}).
  \end{align*}
  We thus have for every $N\geq 1$
   \begin{align*}
    (a^{G}_{Ar}(S,\of) -a^{G}_{}(S,\of))   J_G(\of,f_{S,N})=0. 
   \end{align*}
   Now, we have $f_{S,N}\to \un_S$ as $N\to+\infty$. By continuity of the map $f_S\in \Sc(\ggo(F_S))\mapsto J_G(\of,f_S)$, we get \eqref{en:eq:but des a}, which completes the proof for $V_{F,\infty}\subset S$.

   Let us now consider the general case. We set $S'=V_{F,\infty}\cup S$ and $S_\infty=V_{F,\infty}\cap S$.   Let $f_S\in\SI(\ggo(F_S))$ and $f=f_S\otimes \un ^S\in \SI(\ggo(\AAA))$. By what precedes, Theorem \ref{en:thm:dvp fin} holds for $S'$, and comparing with Theorem \ref{en:thm:une limite} applied to $S'$, we get
   \begin{align*}
     J_\of(f_S\otimes \un^S)&=      J_\of( (f_S\otimes \un_{V_{F,\infty}\setminus S_\infty}) \otimes\un^{S'})\\
     &= \lim_{s\to 0} s\Sigma_\of(f).
   \end{align*}
   At this stage, we can use Theorem \ref{en:thm:une limite} applied to $S$. We then get formula \eqref{en:eq:une limite} for every $f_S\in\SI(\ggo(F_S))$. For $f_S=\un_S$ we get \eqref{en:eq:but des a}, which concludes the proof.
      \end{preuve}

   \begin{remarque}\label{en:rq:ext arthur}
     The proof presented uses Arthur's work \cite{ar_unipvar}, which makes it possible to make the link with the coefficients that Arthur constructs. To avoid these contortions, one can appeal directly to the constructions of \cite{cuft}. By induction, one shows that the distribution
    \begin{align*}
   f_S\in \Sc(\ggo(F_S))   \mapsto J_\of(f_S\otimes \un^S) - \sum_{(L,\of')\in \lc(\of), L\subsetneq G }   |W^L| \, |W^G|^{-1} a^{L}(S,\of') J_L(\of',f_S)
    \end{align*}  
    is invariant under the adjoint action of $G(F_S)$. This step is similar to \cite[bottom of p. 1269]{ar_unipvar}: it relies on the similar covariance properties under the adjoint action of $G(F_S)$ of the distribution $f_S\mapsto J_\of(f_S\otimes \un^S) $ and of the weighted orbital integrals. Since the distribution depends in fact only on the values of $f_S$ on the orbit $\of(F_S)$, it is equal, up to a coefficient, to $J_G(\of,f_S)$. One then shows as in the proof of Theorem \ref{en:thm:dvp fin} that this coefficient is precisely $a^G(S,\of)$.
  \end{remarque}
\end{paragr}

\begin{paragr}[The case of the unit function.] --- To conclude, let us give two formulas for $J_\of(\un)$. Here is the first one.
  
  \begin{corollaire}
    \label{en:cor:unite}
    We have $J_\of(\un)=a^G(\emptyset,\of)$.
  \end{corollaire}

  \begin{preuve}
    It is given in § \ref{en:S:cor unit}.
  \end{preuve}

The second one is in the spirit of \cite[Conjecture 11.4.1]{suvta}. For this, for each Young diagram $Y$, we introduce the function of the variable $s\in \CC$
  \begin{align*}
    \zc_{Y}(s)=\prod_{y\in Y} \xi_F(1+b_y+ (1+b_y+j_y)s).
  \end{align*}
  Let $\of$ be a nilpotent orbit and $R$ the set of rows of $Y_\of$. For every non-empty $B\subset R $, let $Y_B$ be the Young diagram whose rows are those in $B$.

  \begin{theoreme}\label{en:thm:conjsuvta}
    The expression
    \begin{align}\label{en:eq:conjsuvta}
     s  (\ell_R!)^{-1} \sum_{\pi\in \Pi(R)}  \mu(\pi) \Big(\prod_{B\in\pi}\ell_B!\,\zc_{Y_B}(s)\Big) 
    \end{align}
    is holomorphic at $s=0 $ and its value at this point is $J_\of(\un)$.
  \end{theoreme}

  \begin{remarque} 
    A computation similar to the one carried out in the proof of Proposition \ref{en:prop:reecriture} shows that the expression under consideration is equal to the one introduced in \cite[Conjecture 11.4.1]{suvta}. In particular, the theorem above proves this conjecture for every number field.
  \end{remarque}

  \begin{preuve}
    It can be found in § \ref{en:S:conjsuvta}.
  \end{preuve}
\end{paragr}

\subsection{Proof of Theorem \ref{en:thm:une limite} and of other results}\label{en:ssec:une limite}

\begin{paragr} We remain in the setting of subsection \ref{en:ssec:resultats}. We shall give the proof of Theorem \ref{en:thm:une limite}.  The proofs of Corollary \ref{en:cor:unite} and of Theorem \ref{en:thm:conjsuvta} can also be found in §§ \ref{en:S:cor unit} and \ref{en:S:conjsuvta}.
\end{paragr}

\begin{paragr}[Rewriting.] --- We begin by rewriting $ \Sigma_\of(f,s)$ in a more combinatorial way.
  
\begin{proposition}\label{en:prop:reecriture}
   For every $f\in \SI(\ggo(\AAA))$, we have
    \begin{align*}
     \ell_R! \Sigma_\of(f,s)=\sum_{\pi\in \Pi(R)}  \mu(\pi) \Big(\prod_{B\in\pi}\ell_B!\,\Theta_{\of_B}(s)\Big)\,Z^{L_\pi}_{\of_{\pi}}(f_{L_\pi},s).
    \end{align*}
  \end{proposition}

  \begin{preuve}
    We use Lemma \ref{en:lem:lcof} and the fact that we have
  \begin{align*}
    & \of_\pi= (\of_B)_{B\in \pi},  \text{   } &\Theta^{L_\pi}_{\of_\pi}(s)=\prod_{B\in \pi}\Theta_{\of_B}(s),\\
      &\mu_{L_\pi}^G= \mu(\pi) .
      \end{align*}
  We then get
  \begin{align*}
    \Sigma_\of(f,s)&=\sum_{\pi\in \Pi(R)  }  \mu(\pi)   \frac{|\stab_{\SG_R}(\pi)|}{|\SG_R  |}  \frac1{|W(L_\pi,\of_\pi)|  }    \Big(\prod_{B\in\pi}\Theta_{\of_B}(s)\Big)\,Z^{L_\pi}_{\of_{\pi}}(f_{L_\pi},s)\\
    &= \frac1{ |\SG_R|}\sum_{\pi\in \Pi(R)  }  \mu(\pi) \Big(\prod_{B\in\pi}\ell_B!\,\Theta_{\of_B}(s)\Big)\,Z^{L_\pi}_{\of_{\pi}}(f_{L_\pi},s)
  \end{align*}
which gives the result.

  \end{preuve}

\end{paragr}

\begin{paragr}Let $\pi\in \Pi(R)$ and $f_S\in \SI(\ggo(F_S))$.  Let $f=f_S\otimes \un^S$. We then have

  \begin{align*}
    Z^{L_\pi}_{\of_{\pi}}(f_{L_\pi},s)= \tilde Z^{L_\pi}_{\of_{\pi}}(f_{S,L_\pi},s)   \prod_{B\in \pi}   \big(Z^{G_B}_{\of_{B}}(\un^S_{B},s)   \prod_{v\in S}   Z^{G_B}_{\of_{B}}(\un_v,0)\big),
  \end{align*}
  where the normalized zeta function $\tilde Z^{L_\pi}_{\of_{\pi}}(f_{S,L_\pi},s) $ is defined in § \ref{en:S:zeta norm semiloc} and $\un_{B}^S$ is the unit function outside $S$ on the Lie algebra of $G_B$. The other zeta functions are those introduced in subsection \ref{en:ssec:zetaglob}. For $B\in \pi$, we set
  \begin{align*}
    g_B(s)&=  s^{|B|} \Big(\prod_{i\in B} v_{m_i}\Big)^{-1}  \ell_B!\,\Theta_{\of_B}(s)  Z^{G_B}_{\of_{B}}(\un^S_{B},s)   \prod_{v\in S}   Z^{G_B}_{\of_{B}}(\un_v,0).
  \end{align*}

  \begin{lemme}
    We have $ g_B(0)=1$.
  \end{lemme}

  \begin{preuve} Let $d'_i$ be the number of columns of size $i$ in $Y_B$ and $k$ the size of the largest column.     Let $t'$ be the number of distinct row lengths in $B$. An elementary computation based on Proposition \ref{en:prop:zeta unS} shows that we have
    \begin{align*}
      s^{|B|-t'}  Z^{G_B}_{\of_{B}}(\un^S_{B},s)   \prod_{v\in S}   Z^{G_B}_{\of_{B}}(\un_v,0) \to_{s\to 0}  \frac{\prod_{i\in B} v_{m_i}}{ \prod_{i=1}^k v_{d_i'}\prod_{i=1, \ell_{B,i}\not=0}^{m_B^+}(\ell_{B,i}-1)!}.
    \end{align*}
    Recall that $\ell_{B,i}$ is defined in § \ref{en:S:YB}.     Moreover, it follows from Theorem \ref{en:thm:Thetao} and from Lemma \ref{en:lem:tildetheta}, assertion 2, that we have
    \begin{align*}
      s^{t'} \Theta_{\of_B}(s) \to_{s\to 0}\big( \prod_{i=1}^k v_{d_i'}\big) \left(\prod_{i=1, \ell_{B,i}\not=0}^{m_B^+} \ell_{B,i}\right)^{-1} .
    \end{align*}
    The lemma follows.
  \end{preuve}

\end{paragr}

\begin{paragr}   We define an element $g\in \Ac^1[[s]]$ by setting $g_\emptyset=1$ and by identifying $g_B(s)$ with an element of $\ec_B^*$ given by a constant polynomial function. Let $\kappa( g)\in \Ac^0[[s]]$ be deduced from $g$ by Definition \ref{en:def:cumulant}.

  \begin{lemme} \label{en:lem:asym gC} For every non-empty $C\in \mathscr{P}(R)$, we have
    \begin{align*}
          \kappa(g)_C(s)=    a_C s^{|C|-1}+O(s^{|C|}),
    \end{align*}
    where $a_C$ is defined in \eqref{en:eq:acC} and depends on the choice of $S$. Here $S$ may be empty.
  \end{lemme}
  
  \begin{preuve}
    We can define $\log(g_B(s))\in s\CC[[s]]$. Note that with the definitions \eqref{en:eq:Li} we have
    \begin{align*}
      \log(g_B(s))=   \sum_{y\in Y_B}L_{b_y}(j_y s)+ \log( \tilde \Theta_{\of_B}(s)),
    \end{align*}
    where $\tilde \Theta_{\of_B}(s)$ is defined in \eqref{en:eq:tildeTheta}.    Imitating the constructions of § \ref{en:S:diff}, we set, for every $C\in \mathscr{P}(R)$,
    \begin{align*}
          \varphi_C(s)=\sum_{B\subset C}(-1)^{|C\setminus B|}\log(g_B(s)) \in  s\CC[[s]].
    \end{align*}
    It then follows from Lemma \ref{en:lem:asym phi} and from Proposition \ref{en:prop:somme alt} that we have $\varphi_C(s)=w_C s^{|C|-1}+ O(s^{|C|})$ where $w_C$ is defined in \eqref{en:eq:poids S}. We observe that we have $w_C=0$ if $C$ is a singleton. We thus have
    \begin{align*}
      \exp(\varphi_C(s))= \left\lbrace\begin{array}{l} 1+O(s) \text{ if } C \text{ is a singleton;}\\
       1+ w_C  s^{|C|-1}+ O(s^{|C|})  \text{ otherwise.}
         \end{array}\right.
    \end{align*}
    Since $g_C(s)=\prod_{B\subset C } \exp( \varphi_B(s))$, it follows from Lemma \ref{en:lem:hypertree} that we have
    \begin{align*}
      \kappa(g)_C(s)= s^{|C|-1}\sum_{\tc} \prod_{B\in\tc}w_B +O(s^{|C|}),
      \end{align*}
      where the sum is over all hypertrees $\tc$ on $C$. It then suffices to compare with definition \eqref{en:eq:acC}.
  \end{preuve}
\end{paragr}

\begin{paragr}  We define an element of $\Ac_R[[s]]$ by
  \begin{align*}
    b(s)&=  \sum_{\pi\in \Pi(R)}  \mu(\pi) \prod_{B\in \pi}  g_B(s) \exp(s\delta_B).
  \end{align*}

We then have
  \begin{equation}\label{en:eq:sigmafo}
    \ell_R! s \Sigma_\of(f,s)= v_M s^{1-r}   \bg b(s), f_S\bd .
 \end{equation}

By Lemma \ref{en:lem:vers Mob}, we have, for every non-empty $B\in \mathscr{P}(R)$, $g_B=\sum_{\rho\in \Pi(B)} \prod_{C\in \rho} \kappa(g)_C$. We deduce that we have $b(s)= \sum_{\rho\in \Pi(R)}   c_\rho(s)$ where we set for every $\rho\in \Pi(R)$

  \begin{align} 
    c_\rho(s)=    \Big( \prod_{C\in \rho}   \kappa(g)_C(s) \Big)  \Big(  \sum_{\pi\in \Pi(R),\pi\geq \rho }  \mu(\pi)  \prod_{B\in \pi}\exp(s\delta_B)\Big)
  \end{align}

\begin{proposition}\label{en:prop:estimee}
    Let $\rho\in \Pi(R)$. We have
    \begin{align*}
    \bg c_\rho(s),f_S\bd      =   s^{r-1} \big(\prod_{C\in \rho}a_C \big)  J_{L_\rho}^G(\of_\rho,f_S)+ O(s^{r}).
    \end{align*}
    
  \end{proposition}

  \begin{preuve}
    We set $L=L_\rho\in \lc^G(M)$. We have explicitly
    \begin{align*}
      \bg c_\rho(s),f_S\bd      =     \Big( \prod_{C\in \rho}   \kappa(g)_C(s) \Big)     \bg \sum_{\pi\in \Pi(R),\pi\geq \rho }  \mu(\pi)  \prod_{B\in \pi}\exp(s\delta_B)     , f_S\bd
    \end{align*}

    On the one hand, by Lemma \ref{en:lem:asym gC}, we have
    \begin{align*}
      \prod_{C\in \rho}   \kappa(g)_C(s) &=    s^{r_M^L}   \prod_{C\in \rho} a_C+ O(s^{1+r_M^L}).
        \end{align*}
    On the other hand, by the obvious extension of Proposition \ref{en:prop:accoup} to the case of a finite set which is not necessarily a singleton, we have
    \begin{align*}
        \bg \sum_{\pi\in \Pi(R),\pi\geq \rho }  \mu(\pi)  \prod_{B\in \pi}\exp(s\delta_B)     , f_S\bd=   s^{r_L^G}   J_{L}^G(\of_\rho,f_S)+ O(s^{r_L}).
    \end{align*}
    The result is then clear since we have $r=r_M$.
  \end{preuve}

\end{paragr}

\begin{paragr}[End of the proof of Theorem \ref{en:thm:une limite}.] ---  We start from the expression \eqref{en:eq:sigmafo}, which gives
  \begin{align*}
    s \Sigma_\of(f,s)= v_M s^{1-r} |\SG_R|^{-1}   \bg b(s), f_S\bd,
  \end{align*}
  we then use $b(s)= \sum_{\rho\in \Pi(R)}   c_\rho(s)$ and Proposition \ref{en:prop:estimee} to estimate the pairing $\bg c_\rho(s),f_S\bd$. We get
  
    \begin{align*}
    s \Sigma_\of(f,s)= v_M |\SG_R|^{-1} \sum_{\pi\in \Pi(R)}  \big(\prod_{C\in \pi}a_C \big)   J_{L_\pi}^G(\of_\pi,f_S)+ O(s).
    \end{align*}
We then use the equality $v_M=\prod_{C\in \pi} v_C$ for every $\pi\in \Pi(R)$ and Lemma \ref{en:lem:lcof} to rewrite the main term in the following form
    \begin{align*}
      v_M |\SG_R|^{-1} \sum_{\pi\in \Pi(R)}  \big(\prod_{C\in \pi}a_C \big)   J_{L_\pi}^G(\of_\pi,f_S)&= \sum_{\pi\in \Pi(R)/\SG_R} |\stab_{\SG_R}(\pi)|^{-1}  \big(\prod_{C\in \pi} v_C a_C \big)   J_{L_\pi}^G(\of_\pi,f_S)\\
                                                                                                      &=\sum_{(L,\of')\in \lc(\of)/W}   |W(L,\of')|^{-1} \big(\prod_{C\in \pi} \frac{v_C a_C}{\ell_C !} \big)   J_{L}^G(\of',f_S)\\
      &= \sum_{(L,\of')\in \lc(\of)}  |W^L| |W|^{-1} a^L(S,\of')   J_{L}^G(\of',f_S).
    \end{align*}
\end{paragr}

\begin{paragr}[Proof of Corollary \ref{en:cor:unite}.] --- \label{en:S:cor unit}For $S=\emptyset$, the function $g_B$ takes the following definition:
   \begin{align*}
    g_B(s)&=  s^{|B|} \Big(\prod_{i\in B} v_{m_i}\Big)^{-1}  \ell_B!\,\Theta_{\of_B}(s)  Z^{G_B}_{\of_{B}}(\un_{B},s).
  \end{align*}
  We still have $g_B(0)=1$. Equality \eqref{en:eq:sigmafo} then takes the form
   \begin{equation}\label{en:eq:sigmafobis}
    \ell_R! s \Sigma_\of(f,s)= v_M s^{1-r}  \kappa(g)_R.
 \end{equation}
 By Lemma \ref{en:lem:asym gC} we have
 \begin{align*}
    s \Sigma_\of(f,s)\to v_M a_R/\ell_R!=a^G(\emptyset,\of).
 \end{align*}
 We conclude by Theorems \ref{en:thm:dvp fin} and \ref{en:thm:une limite} applied to $\un_S\otimes \un^S$ for an arbitrary non-empty finite set $S\subset V_F$.
\end{paragr}

\begin{paragr}[Proof of Theorem \ref{en:thm:conjsuvta}.] --- \label{en:S:conjsuvta}
  We set
  \begin{align*}
    g_B(s)&=  s^{|B|} \Big(\prod_{i\in B} v_{m_i}\Big)^{-1}  \ell_B!  \zc_{Y_{B}}(s). 
  \end{align*}
  This function is holomorphic at $s=0$ and $g_B(0)=1$. The expression \eqref{en:eq:conjsuvta} is thus equal to
  \begin{align*}
    \frac{  \prod_{i\in R} v_{m_i}}{   \ell_R!  s^{|R|-1}   }  \kappa(g)_R.
  \end{align*}
As above, we then conclude by Lemmas \ref{en:lem:hypertree} and \ref{en:lem:asym phi}, usefully supplemented by Remark \ref{en:rq:asym}, that this function has limit $a^G(\emptyset,\of)$. We conclude by Corollary \ref{en:cor:unite}.
\end{paragr}

\clearpage

\fancyhf{}
\fancyfoot[C]{\thepage}
\FrenchVersion
\title{Les contributions unipotentes dans la formule des traces d'Arthur}
 \author{Pierre-Henri Chaudouard}

 \date{\today}

\maketitle

\begin{abstract}
  Nous explicitons, pour chaque orbite nilpotente, la  contribution correspondante dans la formule des traces pour l'algèbre de Lie de $GL(n)$. En particulier, nous donnons une expression combinatoire pour tous les coefficients globaux de la formule des traces d'Arthur en  termes de valeurs aux entiers naturels non nuls de dérivées logarithmiques de fonctions zêta partielles  de Dedekind associées aux corps de nombres. Cela résout une question en suspens depuis les travaux d'Arthur sur la partie géométrique de la formule des traces. En outre, pour une vaste classe de fonctions, dites presque invariantes,  contenant les fonctions unités, nous relions les intégrales orbitales pondérées nilpotentes à des distributions plus accessibles, certaines fonctions zêta  associées aux orbites nilpotentes introduites dans un article précédent. 
\end{abstract}

\tableofcontents

\label{titre:fr}
 \section{Introduction}

 \subsection{Motivations}

 \begin{paragr}
   Dans le corps de  l'article, $F$ est un corps de nombres mais, pour les besoins de cette introduction, nous allons nous limiter à $F=\QQ$ le corps des rationnels. Soit $\AAA=\RR\times \prod'_{p }\Qp$ l'anneau des adèles de $F$, où le produit restreint des corps  $\Qp$ des nombres $p$-adiques est  pris sur tous les nombres premiers $p$ relativement aux sous-groupes compacts  $\Zp$ des entiers $p$-adiques. Soit $n\geq 1$ et $G=GL(n)$ vu comme schéma en groupes sur $\ZZ$. Soit $K=K_\infty \prod_{p } K_p \subset G(\AAA)$ le sous-groupe compact maximal où l'on prend  $K_p=GL(n,\ZZ_p)$ pour $p$ premier et $K_\infty$ est le groupe orthogonal associé au produit scalaire usuel  sur $\RR^n$.
   Le double quotient $G(F)\back G(\AAA)/ K$ s'identifie naturellement à $ G(\ZZ)\back G(\RR)/ K_\infty$ et par conséquent au quotient $\rc/K_\infty$ où $\rc$   est  l'ensemble des réseaux dans $\RR^n$. Tout sous-$\ZZ$-module $R$  de $\RR^n$, libre et de type fini,  est muni d'un degré,  d'un rang et d'une pente de la façon suivante:
   \begin{align*}
     &\deg(R)=-\log(\vol( (R\otimes_\ZZ \RR)/R)) \ \ \ &\rang(R)=\dim_\RR(R\otimes_\ZZ \RR)\\
     &\mu(R)=\deg(R)/\rang(R). &
   \end{align*}
   Un réseau de $\RR^n$ est un sous-$\ZZ$-module libre de rang $n$. Notons que $R\otimes_\ZZ \RR$ est un sous-espace de $\RR^n$ donc muni du produit scalaire induit ce qui détermine le  volume (le sous-réseau engendré par une base orthonormale est de volume $1$).
 \end{paragr}

 \begin{paragr}     Introduisons un paramètre $T=(T_1,\ldots,T_n)\in \RR^n$ tel que $T_1\geq T_2\geq \ldots\geq T_n$. Nous dirons qu'un réseau  $R$ de $\RR^n$ est $T$-semi-stable si, pour tout sous-$\ZZ$-module non nul  $R'\subset R$, on a l'inégalité des pentes
   \begin{align*}
     \mu(R')+\frac{T_1+\ldots+T_{\rang(R')}}{\rang(R')}\leq \mu(R)+ \frac{T_1+\ldots+T_{n}}{n}.
   \end{align*}
   Pour $T=0$,   on retrouve la notion de semi-stabilité introduite par Stuhler \cite{Stu} et Grayson \cite{Gray}. Cette notion de $T$-semi-stabilité ne dépend que des classes d'isométrie ou d'homothétie de $R$. Considérons alors la fonction $F(\cdot,T)$ sur  $G(F)\back G(\AAA)/ K$ définie ainsi: pour tout $g\in G(\AAA)$, on a  $F(g,T)=1$ si la classe d'isométrie du réseau $R_g$ correspondant à $g$ est $T$-semi-stable et  $F(g,T)=0$ sinon. Soit $G(\AAA)^1$ le noyau du morphisme \og{}module du déterminant\fg  $|\det|_\AAA$; le quotient $G(F)\back G(\AAA)^1/ K$  correspond aux classes de réseaux de degré $0$. Comme l'ensemble des classes de réseaux de degré $0$ qui sont $T$-semi-stables est compact, on en déduit que la restriction de $F(\cdot,T)$ à $G(F)\back G(\AAA)^1/ K$  est à support compact.
 \end{paragr}

 \begin{paragr}    Soit $\ggo$ l'algèbre de Lie de $G$. Soit $\of$ une orbite de $\ggo$ sous l'action adjointe de $G$ définie sur $F$.   Soit $f$ une fonction dans la classe de Schwartz-Bruhat $\Sc(\ggo(\AAA))$. L'intégrale suivante est convergente (l'intégrande est à support compact)
   \begin{align*}
     J_\of^{\leq T}(f)=\int_{[G]^1}   F(g,T) \sum_{X\in \of(F)} f(\Ad(g^{-1})X)\, dg
   \end{align*}
   pour une mesure invariante sur $[G]^1=G(F)\back G(\AAA)^1$. Pour des normalisations \og{} naturelles\fg, on a $\vol([G]^1,\, dg)=v_n$ avec
   \begin{align*}
     v_n=\xi^*(1)\xi(2)\ldots\xi(n),
   \end{align*}
   où $\xi$ est la fonction zêta de Riemann complétée, c'est-à-dire multipliée par le facteur archimédien et $\xi^*(1)$ est le résidu de $\xi$ en $s=1$ (qui est égal à $1$). D'après \cite[théorème 3.2.1]{cuft}, il existe un unique polynôme en $T$, noté $J_\of^{T}(f)$, de sorte que, pour tout $\eta>0$, il existe $\eps>0$ assez petit,
   \begin{align*}
        J_\of^{\leq T}(f)=   J_\of^{T}(f) +O(\exp( -\eps\|T\|))
   \end{align*}
     pour  $\|T\|\to+\infty $  (ici $\|\cdot\|$ est une norme fixée sur $\RR^n$) vérifiant $\min_{1\leq i\leq n-1} (T_i-T_{i+1})\geq \eta  \|T\|$. On pose alors    $J_\of^{}(f)=   J_\of^{T=0}(f)$. Il est en fait possible d'exprimer $J_\of(f) $ sous forme d'une intégrale qui est rappelée en \eqref{eq:Jof}.
   \end{paragr}

   \begin{paragr}        Soit $S$ un ensemble fini de places de $F$ qui contient la place archimédienne. Soit $f$ dans la classe de Schwartz-Bruhat $\Sc(\ggo(F_S))$ de $\ggo(F_S)$. Soit $\lc$ l'ensemble (fini) des sous-groupes de Levi de $G$ qui contiennent  le tore maximal diagonal $A$. Pour $M\in \lc$ et une orbite nilpotente $\of$ pour l'action adjointe de $M$ sur son algèbre de Lie $\mgo$, Arthur a introduit des intégrales orbitales nilpotentes pondérées  $J_M(\of,f)$, cf. \cite{ar_unipvar}. Dans \cite{scuft}, nous avions proposé une construction équivalente  de ces intégrales qui est, par certains aspects,  plus commode, et qui va jouer un rôle central dans cet article. La distribution $J_M(\of,f)$ est une mesure signée absolument continue par rapport à une mesure invariante (bien définie à une constante près)  sur l'orbite induite $I_M(\of)$. Ici, l'induction est à prendre au sens de Lusztig-Spaltenstein \cite{lus-spal}; elle admet une description très simple à l'aide des diagrammes de Young, cf.  § \ref{S:LS}. On renvoie le lecteur à la sous-section \ref{ssec:IOP nilp} pour la définition précise de ces intégrales et la normalisation qu'on utilise.  Pour $M=G$, on obtient l'intégrale orbitale ordinaire  $J_G(\of,f)$ dont la convergence est due à Rao, cf. \cite{rao}. Arthur définit un coefficient $a^M(S,\of)$ par récurrence. Si $M\subsetneq G$, on a $M=\prod_{i=1}^k GL(n_i)$  et $\of=\of_1\times \ldots\times \of_k$ et on pose $a^M(S,\of)=\prod_{i=1}^k a^{GL(n_i)}(S,\of_i)$ où le second membre est supposé connu puisqu'on a  $n_i<n$. Pour $\of$ orbite nilpotente dans $\ggo$, Arthur montre alors l'existence d'un  unique scalaire  $a^G(S,\of)$  qui vérifie, pour tout $f\in \Sc(\ggo(F_S))$,
     \begin{align*}
     J_\of(f\otimes \un^S)- \sum_{(M,\of') }   |W^M| \, |W^G|^{-1} a^{M}(S,\of') J_M(\of',f)= a^{G}(S,\of) J_G(\of,f)
     \end{align*}
     où la somme porte sur les couples formés de $M\in \lc$, $M\subsetneq G$,  et d'une orbite adjointe nilpotente $\of'$ telle que $I_M(\of')=\of$. Plus exactement,  Arthur travaille sur les groupes mais on adapte aisément ses méthodes à notre cadre. Les groupes $W^M$ et $W^G$ sont les groupes de Weyl de $(M,A)$ et $(G,A)$. Dans cet article, nous  donnerons une solution aux deux problèmes suivants:
     \begin{enumerate}
     \item Problème (semi-)local: y a-t-il, pour des fonctions test simples $f\in \Sc(\ggo(F_S))$, des formules explicites pour $J_M(\of,f)$ ?
     \item Problème global: y a-t-il des formules explicites pour les coefficients $a^{G}(S,\of)$ ?
     \end{enumerate}

     Pour le problème global, Arthur pose la question de l'existence d'une formule  mais n'en fournit aucune, excepté  pour l'orbite nulle $\of=(0)$. Comme une telle orbite  n'est jamais induite d'un sous-groupe de Levi propre,  la formule ci-dessus se réduit à $J_{(0)}(f\otimes \un^S)=a^{G}(S,\of) f(0)$ d'où l'on déduit $a^{G}(S,\of)=\vol([G]^1)$. Pour le problème local, les intégrales pondérées apparaissent comme des limites d'intégrales pondérées associées à des éléments non nilpotents et il ne semble pas évident d'en extraire des formules. Pour $n=2$, l'explicitation de la partie unipotente de la formule des traces a été obtenue par Jacquet-Langlands \cite{JL} bien avant  tous les développements  d'Arthur. Mentionnons les travaux de Flicker pour $n=3$, cf. \cite{Flicker-GL3}. Le lecteur pourra aussi consulter  le travail de Hoffmann et  Wakatsuki qui concerne le groupe $Sp(4)$ mais traite aussi $GL(3)$, cf. \cite[Appendice A]{Hoff-Wak}. Notons par ailleurs qu'une majoration des coefficients  $a^{G}(S,\of)$ a été obtenue par Matz dans \cite[théorème 1.1]{Matz-bounds} et qu'un programme général a été élaboré par Hoffmann pour comprendre ces coefficients pour tout groupe réductif \cite{Hoff-Zeta}.  Résumons maintenant les résultats partiels sur ces questions que nous avions obtenus jusqu'alors.   Pour $n$ général et les  orbites nilpotentes $\of$ régulières par bloc (ce sont celles dont le diagramme de Young est un rectangle),  nous avions résolu les deux problèmes, cf.  \cite[théorème 6.2.1]{cuft} pour le calcul des coefficients d'Arthur et \cite[théorème 9.2.1]{scuft} pour le calcul de l'intégrale pondérée pour la fonction unité.  Pour les orbites nilpotentes $\of$ simples (au sens où leur diagramme de Young ne possède pas deux lignes de même longueur), nous avons exprimé dans \cite[proposition 11.4.1]{cuft} la contribution $J_\of(f)$ sous forme d'intégrales orbitales pondérées, d'où nous déduisons une formule intégrale pour le coefficient $a^{G}(S,\of)$, cf. \cite[théorème 12.7.1]{cuft}. 
   \end{paragr}

   \begin{paragr}  On sait le rôle que joue la formule des traces  d'Arthur  dans l'obtention des fonctorialités de Langlands de type endoscopique. La méconnaissance des coefficients globaux n'a pas été un obstacle pour la réalisation de ce programme : on y considère en effet, non pas une  formule des traces prise isolément, mais plusieurs, pour des  groupes différents, qu'on cherche à  comparer pour des fonctions test en correspondance. Cependant, une autre application importante de la formule des traces est l'obtention d'asymptotiques pour le spectre automorphe (comme, par exemple la loi de Weyl avec reste) pour lesquelles  un contrôle de la partie unipotente, voire des bornes précises pour les coefficients globaux, peuvent être requis, cf. par exemple \cite{LaMuquot,MaMuGAFA, MaMuJussieu,MaMu-L2torsion}. Le programme \og au-delà de l'endoscopie\fg{} de Langlands suggère aussi d'utiliser des fonctions plus générales que des fonctions lisses à support compact en presque toute place et une meilleure compréhension de la partie géométrique de la formule des traces et, en particulier  de sa partie unipotente,  semble cruciale. Enfin, il est évident que les méthodes de l'article se transposent, \emph{mutatis mutandis},  au cas des corps de fonctions de  courbes sur les corps finis (du moins si la caractéristique est supérieure à $n$). La formule des traces dans ce cadre a été abordée par Lafforgue dans \cite{Lafforgue-Ast} puis dans une grande généralité par Labesse-Lemaire \cite{Lab-Lem}. Pour les  liens entre la formule des traces et le comptage des fibrés de Higgs semi-stables, nous renvoyons le lecteur à  \cite{scfh} et à \cite{Yu} pour une application au comptage des systèmes locaux $\ell$-adiques via la correspondance de Langlands établie par Drinfeld et L. Lafforgue. Mentionnons enfin que la formule des traces pour les algèbres de Lie, cf. \cite{PH1}, ramène la question de l'évaluation de la somme $\sum_{\of} J_\of(f)$ sur toutes les orbites à la même question pour la transformée de Fourier de $f$. Cela joue un rôle dans le travail de Matz \cite{Matz-Zeta} sur l'étude de fonctions zêta associées à l'action adjointe du groupe $ GL(n)$. De plus, si cette dernière est de support assez petit, il ne subsiste plus que les orbites nilpotentes. Cette approche permet sur les corps de fonctions de ramener le  problème de comptage de fibrés de Higgs  à celui des fibrés de Higgs nilpotents, cf. \cite{scfh}.

   \end{paragr}

\subsection{Principaux résultats}

\begin{paragr}
 On a choisi de présenter les résultats selon leur nature, globale ou locale, mais cela ne doit pas tromper le lecteur: les deux résultats sont bien sûr intimement  liés.
\end{paragr}

\begin{paragr}[Résultats globaux.] --- \label{S-intro:glob} Soit $\zeta$ la fonction zêta de Riemann  et $\zeta^*(s)=(s-1)\zeta(s)$. Pour la simplicité de l'exposition, nous allons prendre $S=\{\infty\}$ mais nos résultats valent pour tout ensemble fini $S$ de places, à condition de remplacer $\zeta$ par la fonction zêta de Riemann complétée de son facteur archimédien privée des facteurs eulériens  indexés par les places dans $S$.   On définit
    \begin{align}\label{eq-intro:Li}
      & L_0(s)= \log(\zeta^{*}(1+s)/ \zeta^{*}(1))\\
\nonumber      & L_b(s)= \log(\zeta(1+b+s)/ \zeta(1+b)) \ \forall b\geq 1.
    \end{align}
    qu'on peut voir comme des séries de Taylor de terme constant nul. Pour des entiers $1\leq k_1\leq k_2$ et $i\geq 0$, on pose
  \begin{align}\label{eq-intro:wk1k2}
      w(k_1,k_2,i)=\sum_{j=1}^{k_1}L^{(i)}_{k_2-j}(0).
    \end{align}

    \begin{remarque}
      Les quantités $w(k_1,k_2,i)$ sont données par des expressions remarquables. Par exemple,  $w(1,1,1)$ est la constante d'Euler. Pour $b,i \geq 1$ on a
      \begin{align*}
        L_b^{(i)}(0)=(-1)^i\sum_{n=1}^\infty \Lambda(n)\frac{(\log n)^{i-1}}{n^{b+1}}
      \end{align*}
      où l'on introduit $\Lambda$ la fonction de von Mangoldt  qui apparaît dans  le développement $-\frac{\zeta'(s)}{\zeta(s)}=\sum_{n\geq1}\Lambda(n)\,n^{-s}$. Pour $i\geq 1$, on a, cf. \cite[(4.1), (4.3)]{Bomb-Lag}
      \begin{align*}
        L_0^{(i)}(0)=(-1)^i\lim_{x\to\infty}\Big(\sum_{n\leq x}\frac{\Lambda(n)(\log n)^{i-1}}{n}-\frac{(\log x)^i}{i}\Big).
      \end{align*}
    \end{remarque}
     
    Soit $\of$ une orbite nilpotente et $Y_\of$ le diagramme de Young associé (dans notre dictionnaire, un diagramme formé d'une seule ligne correspond à une orbite nulle et celui d'une seule colonne à une orbite régulière). Soit $R$ l'ensemble des lignes de $Y_{\of}$.    Pour une partie non vide $C\subset R$, on pose
     \begin{align}\label{eq-intro:poids S}
     w_C=  w(m_C^-,m_C^+,|C|-1),
     \end{align}
     où $m_C^{+}\geq m_C^{-}$ sont  les longueurs de la plus grande et de la plus petite ligne dans $C$.

     \begin{theoreme}\label{thm-intro:coeff} (cf. théorème \ref{thm:dvp fin} pour une version plus générale)
       Soit $M$ tel que $\of=I_M((0))$. Alors
       \begin{align}\label{eq-intro:aGinfty}
         a^G( \infty,  \of)= \frac{ \vol([M]^1)  }{|\Norm_W(M)/W^M|} \sum_{ \tc} \prod_{C\in \tc} w_C
       \end{align}
       où la somme porte sur  tous les hyperarbres sur $R$.
     \end{theoreme}

     \begin{remarque}
       Ici $[M]^1$ est le quotient $M(F)\back M(\AAA)^1$ et l'exposant $1$ signifie qu'on prend le sous-groupe de $M(\AAA)$ dont les déterminants des blocs de $M(\AAA)$ sont de module $1$. C'est encore le produit $\prod_{k\in R} v_{m_k}$ où $m_k$ est la longueur de $k$. De même, $\Norm_W(M)/W^M$, qui  est le quotient du normalisateur de $M$ dans le groupe de Weyl dans $G$ divisé par le groupe de Weyl dans $M$, a un ordre qui s'exprime purement en termes du diagramme $Y_\of$, cf. § \ref{S:ens Lof}. On appelle hyperarbre tout ensemble de parties de $R$ de cardinal au moins $2$ dont le graphe biparti d'incidence (de sommets les éléments de la réunion disjointe de $R$ et $\tc$) est un arbre, cf. § \ref{par:hyper}.
     \end{remarque}

     L'application $X\mapsto I_n+X$, pour $I_n$ la matrice identité de taille $n$ induit un isomorphisme $G$-équivariant du cône nilpotent dans $\ggo$ sur la variété unipotente de $G$, d'où une bijection entre orbites  nilpotentes et orbites unipotentes. Il n'est pas difficile de voir que,  dans cette correspondance, les coefficients nilpotents définis ci-dessus sont égaux  aux coefficients unipotents d'Arthur. Arthur définit  en fait des coefficients  $a^G(\infty,\oc)$ pour toute classe de conjugaison $\oc$ dans $G$ définie sur $F$, cf. \cite[eq. (8.1)]{dist_orb}. Rappelons ici qu'on travaille avec $G=GL(n)$. En particulier, il existe des éléments $\ga, u\in G(F)$ respectivement semi-simples et unipotents tels que $\oc$ est l'orbite de $\ga u =u\ga$. Le cas le plus important (auquel se ramènent toutes les situations) est le cas où $\gamma$ est elliptique au sens où son polynôme caractéristique est une puissance d'un polynôme irréductible. Soit $E/F$ l'extension que définit ce dernier et  $d=[E:F]$. Le centralisateur $G_\ga$ de $\ga$ dans $G$ s'identifie alors  à la restriction des scalaires $\Res_{E/F}(GL_{n/d,E})$. Pour des choix des mesures, on a alors $a^G(\infty, \oc)=a^{G_\ga}(\infty, \oc_u)$ où $\oc_u$ est la $G_\ga$-orbite de $u$.  La version générale du théorème \ref{thm-intro:coeff}, cf. théorème \ref{thm:dvp fin}, donne alors une expression pour ce dernier coefficient. Notre théorème calcule donc bien tous les coefficients de la formule des traces.

Inspiré par des conjectures de Hausel et Rodriguez-Villegas sur le polynôme de Hodge mixte de certaines variétés caractères, cf. \cite{HRV}, nous avions formulé une conjecture, cf.  conjecture 11.4.1 de \cite{suvta}, pour l'évaluation de $J_\of(\un)$ où  $\un\in \Sc(\ggo(\AAA))$ est la fonction \og unité\fg{},  obtenue comme produit tensoriel de la fonction gaussienne $X\in \ggo(\RR)\mapsto \exp(-\pi\trace(\,^t X X))$ à la place archimédienne et des fonctions caractéristiques des $\ggo(\Zp)$ pour les premiers $p$.   La conjecture 11.4.1 de \cite{suvta} est, à une légère réécriture près,  l'égalité entre l'expression \eqref{eq:conjsuvta} et $J_\of(\un)$. Donnons nos résultats sur  $J_\of(\un)$.

     \begin{theoreme}       \label{cor-intro:coef}
       \begin{enumerate}
       \item (cf. corollaire \ref{cor:unite}) On a $J_\of(\un)=  a^G(\emptyset,\of)$ où  $a^G(\emptyset,\of)$ est donné par la formule \eqref{eq-intro:aGinfty} où l'on remplace la fonction zêta de Riemann par la fonction zêta complétée $\xi$. 
       \item (cf. théorème \ref{thm:conjsuvta}) La conjecture 11.4.1 de \cite{suvta} est vraie. 
       \end{enumerate}
     \end{theoreme}
       \end{paragr}

       \begin{paragr}[Résultats locaux.] --- \label{S-intro:loc}Ils concernent le calcul  des intégrales orbitales pondérées nilpotentes $J_M(\of,f)$ pour $\of$ une $M$-orbite  nilpotente dans $\mgo$. Là encore, il est aisé de traduire les résultats dans le cadre des  intégrales orbitales pondérées unipotentes d'Arthur.

         Pour simplifier l'exposition, on ne considère qu'une place $v$ de $F$ (finie ou non) mais les résultats valent pour un produit de complétés de $F$ sur un nombre fini de places. Ils s'appliquent à une classe de fonctions $\SI(\ggo(F_v))\subset \Sc(\ggo(F_v))$ qui apparaissaient naturellement dans nos précédents travaux \cite{suvta} et que nous avions appelées fonctions \og presque invariantes\fg{}. Pour tout sous-groupe  parabolique $P\subset G$ de facteur de Levi $M$ semi-standard, on peut définir un \og terme constant \fg{} $f_P$ qui appartient à l'espace de Schwartz de $\mgo(F_v)$. Lorsque $f_P$ ne dépend que de $M$, et ce pour tout $M$, on dit que $f$ est presque invariante. Les fonctions bi-invariantes par $K_v$, par exemple  la fonction unité $\un_v$, sont presque invariantes. Notons que cette fonction jouit d'une propriété supplémentaire: son terme constant s'interprète encore comme une fonction unité sur $\mgo(F_v)$.

         Soit $f\in \Sc(\ggo(F_v))$. L'intégrale orbitale pondérée nilpotente $J_M(\of,f)$ est donnée par une mesure signée absolument continue par rapport à la mesure invariante sur l'orbite induite $I_M(\of)$; en fait on multiplie la mesure invariante par un poids. Son  calcul n'est nullement évident puisqu'il requiert  \emph{a priori} de connaître simultanément les positions relatives de $\Zp$-réseaux dans $\Qp ^n$ par rapport à différents drapeaux stables par un élément fixé dans $I_M(\of)$ (ce sont les drapeaux de Richardson de \cite{scuft}). Seuls les cas où un tel drapeau est unique ont pu être calculés pour la fonction unité (c'est le cas des éléments \og réguliers par bloc\fg{} caractérisés par  le fait que le diagramme de Young est un rectangle), cf. \cite[section 9]{scuft}. En fait, on peut interpréter le poids comme  un certain polynôme sur l'espace des familles $(G,M)$-orthogonales (cf. § \ref{S:fam ortho} pour des rappels sur cette notion introduite par Arthur) qu'on évalue sur la famille donnée par les positions relatives qu'on a mentionnées. On aurait pu prendre un point de vue légèrement plus sophistiqué en introduisant certaines variétés toriques comme le fait Kottwitz dans sa présentation des travaux d'Arthur et  Waldspurger sur la formule des traces locale, cf.  \cite{K-LTF}. En prenant d'autres polynômes, on obtient dans la sous-section \ref{ssec:zeta} une intégrale plus facile à calculer: il se trouve que c'est la composante  locale d'une fonction zêta attachée à $\of$ introduite dans \cite[section 8]{suvta}. On la note $Z_{\of_{L}}^{L}(\phi,s)$ où $s\in \CC$,   $L$ est un sous-groupe de Levi qui contient $M$  et $\of_L=I_M^L(\of)$ est l'orbite nilpotente dans l'algèbre de Lie $\lgo$ de $L$ induite à partir de $(M,\of)$. Elle   dépend d'une fonction $\phi\in \Sc(\lgo(F_v))$. En fait, on utilise plutôt la fonction $\tilde Z_{\of_{L}}^{L}(\phi,s)$ obtenue en divisant  $Z_{\of_{L}}^{L}(\phi,s)$  par $Z_{\of_{L}}^{L}(\un_v,0)$ où $\un_v$ est la fonction \og unité\fg{}. Le lien entre les  poids  qui donnent respectivement  l'intégrale pondérée et la fonction zêta s'exprime, modulo une certaine puissance de $s$,  de manière récursive à l'aide d'objets similaires sur les sous-groupes paraboliques,  cf. corollaire \ref{cor:entiere}. Lorsqu'on  évalue sur des fonctions presque invariantes, un phénomène habituel se passe : les objets associés à des sous-groupes paraboliques, ne dépendent plus que de leur facteur de Levi. On obtient alors:
         
     \begin{theoreme}\label{thm-intro:IOP loc} (cf. théorème \ref{thm:IOP loc}, pour une variante semi-locale cf. théorème \ref{thm:IOP semiloc})
    Soit $f\in\SI(\ggo(F_v))$. On a
    \begin{align*}
   \lim_{s\to 0} \frac1{s^{r_M^G}}\sum_{L}  (-1)^{r_L^G} r_L^G! \,     \tilde Z_{\of_{L}}^{L}(f_{L},s)  =  J_M^G(\of,f),
    \end{align*}
    où la somme porte  sur les sous-groupes de Levi $L$ contenant $M$,  le coefficient   $r_L^G$ est la différence entre les dimensions du centre de $L$ et de celui de $G$. Enfin $f_L$ est le terme constant de $f$ le long d'un sous-groupe parabolique quelconque de Levi $L$.
\end{theoreme}

Pour la fonction unité $\un_v$, les intégrales zêta $\tilde Z_{\of_{L}}^{L}(f_{L},s)$ se calculent explicitement en termes du diagramme de Young, cf. proposition \ref{prop:zeta unv}. On peut alors en déduire un calcul de $  J_M^G(\of,\un_v)$ dans l'esprit de la formule \eqref{eq-intro:aGinfty}, cf. théorème \ref{thm:IOP unite} et remarque \ref{rq:IOP unite}.
\end{paragr}

\subsection{À propos de la démonstration}

\begin{paragr}
  Le point de départ de notre démonstration est une formule qu'on avait   obtenue dans \cite[théorème 10.1.1]{suvta} et qui donne la contribution globale $J_\of(f)$ comme limite quand $s$ tend vers $0$ d'une expression notée $s \Sigma_\of(f,s)$ construite à l'aide de deux types de fonctions de la variable $s$: d'une part, les intégrales zêta globales, pendant des intégrales zêta locales mentionnées plus haut,  et,  d'autre part, des intégrales tronquées de séries d'Eisenstein. Cette construction est rappelée en \eqref{eq:Sigmas}. Selon \cite{suvta}, cette formule vaut sous plusieurs conditions: il faut que la fonction $f$ soit (localement partout) presque invariante et à support compact, de support assez petit. Par ailleurs, bien qu'une méthode soit proposée  dans \cite{suvta}, le calcul des intégrales  tronquées de séries d'Eisenstein n'y est pas effectué. On le fait dans la section \ref{sec:Eis}: en fait, tous les calculs sont simplement une spécialisation du calcul pour la série  d'Eisenstein la plus simple (induite d'un sous-groupe de Borel). Le résultat qui  sert au final est un équivalent simple en $s=0$ pour ces intégrales tronquées, cf. théorème \ref{thm:Thetao}. Il est alors possible de prouver que la  limite de  $s \Sigma_\of(f,s)$ existe en fait pour tout $f$ presque invariante sans condition auxiliaire de support. De plus, on peut la  calculer à l'aide de la théorie locale esquissée au § \ref{S-intro:loc} ci-dessus à l'aide des intégrales orbitales pondérées locales et de coefficients explicites, cf. théorème \ref{thm:une limite}. C'est le résultat clef. Il est alors facile en combinant  avec \cite[théorème 10.1.1]{suvta} d'obtenir les formules pour les coefficients $a^G(S,\of)$. On obtient également le fait que \cite[théorème 10.1.1]{suvta} vaut en fait pour \emph{toute} fonction presque invariante.
\end{paragr}

\begin{paragr}  Certains lemmes élémentaires de nature combinatoire obtenus dans la sous-section \ref{ssec:id comb} jouent un rôle technique central et font apparaître certaines sommes indexées par  les hyperarbres. Il nous semble que ces résultats devraient avoir quelques points communs avec des résultats de Mellit, cf. \cite{Mellit-Duke}, sur l'intégralité de certaines expressions introduites par Hausel et Rodriguez-Villegas et les résultats de Mellit \cite{Mellit-Invent, Mellit-Annals} et Schiffmann \cite{Schif}  sur  le comptage des fibrés de Higgs sur les courbes sur les corps finis. Dans \cite{scfh}, nous avions expliqué comment le côté géométrique de la formule des  traces (ou plutôt sa variante sur les algèbres de Lie, cf. \cite{PH1}) évalué en une fonction test très simple donnait ce comptage. Ce faisant, nous étions arrivé à certaines conjectures qui raffinaient celles de Hausel et Rodriguez-Villegas en ce sens qu'elles donnaient, pour chaque  orbite $\of$, le calcul du pendant de la distribution $J_\of(f)$. C'est là  une différence importante :  Schiffmann et Mellit considèrent le comptage nilpotent comme un tout et ils obtiennent  des polynômes universels en le cardinal du corps résiduel et  les valeurs propres de Frobenius.  Le calcul de $J_\of(f)$ sur les corps de fonctions en revanche ne  fait pas apparaître de tels polynômes: par exemple, pour l'orbite nulle on obtient  le volume associé à $G$, c'est-à-dire le comptage des fibrés vectoriels,  qui est donné par la formule de Siegel donc par une fraction rationnelle  plutôt qu'un polynôme. En particulier, le calcul de $J_\of(f)$ pour  les corps de fonctions ne s'interprète pas comme un comptage de fibrés de Higgs semi-stables. Il serait intéressant d'en obtenir une interprétation cohomologique. Par ailleurs, les techniques de  la sous-section \ref{ssec:id comb} peuvent être appliquées aux formules de Hausel et Rodriguez-Villegas et on peut espérer que nos méthodes apportent un éclairage nouveau à ces formules.
\end{paragr}

\subsection{Organisation de l'article et remerciements}

\begin{paragr}
  Les notations et les différentes conventions sont présentées aux sous-sections \ref{ssec:notations}, \ref{ssec:mesures} et \ref{ssec:mes-gp}. Le lien entre induction et diagrammes de Young est rappelé dans la sous-section \ref{ssec:Young}. La sous-section \ref{ssec:id comb} introduit la combinatoire qui sous-tend de nombreux résultats de l'article. Le résultat le plus important est le lemme \ref{lem:hypertree} qui donne l'asymptotique de certaines séries construites combinatoirement. La sous-section \ref{ssec:fam orthog} donne des rappels sur les familles orthogonales d'Arthur. On y établit un résultat crucial, à savoir le corollaire \ref{cor:entiere}, qui relie les poids des intégrales orbitales pondérées nilpotentes à celui qui apparaît dans certaines fonctions zêta. La section \ref{sec:IOP} est consacrée à la théorie locale des intégrales orbitales pondérées et des fonctions zêta associées aux orbites nilpotentes. La sous-section \ref{ssec:rappel scuft} fixe le cadre et les notations. La sous-section \ref{ssec:zeta} introduit les fonctions zêta et la sous-section \ref{ssec:IOP nilp} les intégrales orbitales pondérées. Dans la sous-section \ref{ssec:une formule}, on exploite le corollaire \ref{cor:entiere} pour obtenir une expression des intégrales pondérées en termes de fonctions zêta: le résultat final est le théorème \ref{thm:IOP loc}. Dans la sous-section \ref{ssec:semiloc}, on étend les résultats précédents à l'anneau $\prod_{v\in S}F_v$ pour $S$ un ensemble fini de places. On donne aussi le calcul de l'intégrale orbitale pondérée de la fonction unité, cf. théorème \ref{thm:IOP unite} ce qui utilise la combinatoire de la sous-section \ref{ssec:id comb}. La section \ref{sec:Eis} est vouée à des calculs d'intégrales tronquées de séries d'Eisenstein. Les troncatures et les différentes séries d'Eisenstein sont respectivement  introduites aux sous-sections \ref{ssec:tronc} et \ref{ssec:Eis}. Le calcul est d'abord entrepris pour la série induite du sous-groupe de Borel dans la sous-section \ref{ssec:ITEis}. Le résultat final, à savoir le théorème \ref{thm:Thetao}, est établi dans la sous-section \ref{ssec:Thetaof}. La section \ref{sec:theorie glob} finale  donne la démonstration des principaux résultats globaux. On commence par rappeler les distributions dans la formule des traces attachées aux orbites dans la sous-section \ref{ssec:contrib nil} puis on introduit dans la sous-section \ref{ssec:zetaglob} le pendant global des fonctions zêta apparues dans la section \ref{sec:IOP}. Les résultats principaux sont alors énoncés dans la sous-section \ref{ssec:resultats}. Les démonstrations des résultats auxiliaires sont déportées à  la sous-section \ref{ssec:une limite}.
\end{paragr}

\begin{paragr}[Remerciements.] --- Je sais gré à  J.-L. Waldspurger de m'avoir signalé, il y a quelque temps déjà,  que le théorème 10.1.1 de \cite{suvta} devait valoir sans condition de support.   Je remercie l'Institut Universitaire de France (IUF) de me fournir des conditions idéales de travail et  l'Agence Nationale de la Recherche pour un soutien partiel  (projet: ANR-25-CE40-4664). J'ai bénéficié de l'hospitalité du  Morningside Center of Mathematics de Pékin, séjour  durant lequel cet article a été finalisé. Les résultats du présent travail ont été présentés lors  de la conférence pour le trentième anniversaire du  Morningside Center  et je remercie vivement les organisateurs pour leur invitation.  
\end{paragr}

\section{Préliminaires}

\subsection{Notations}\label{ssec:notations}

\begin{paragr}
  Pour tout entier $n\geq 1$, on note $[n]=\{1,2,\ldots,n\}$.  Soit  $\RR_{>0}$ l'ensemble des réels strictement positifs. C'est un groupe pour le produit. On note $\Re(z)$ et $\Im(z)$ la partie réelle et la partie imaginaire d'un nombre complexe $z\in\CC$. Pour tout $\sigma\in \RR$, on note $\CC_{>\sigma}$, resp.  $\CC_{\geq \sigma}$ l'ensemble des $z\in \CC$ tels que $\Re(z)>\sigma$, resp. $\geq \sigma$.
 \end{paragr}

 \begin{paragr} Pour le moment, $F$ désigne un corps de caractéristique $0$.  Soit $G$ un groupe algébrique défini sur $F$. Soit $N_G$ son radical unipotent et $Z_G$ son centre. On note par la même lettre en minuscule gothique, ici $\ggo$, son algèbre de Lie.    Soit $X^*(G)$ le groupe des caractères rationnels de $G$ défini sur $F$. L'action adjointe de $G$ sur $\ggo$ est notée $\Ad$. Sauf mention contraire, un sous-groupe de $G$ signifie un sous-groupe algébrique de $G$ défini sur $F$.   Supposons $G$ connexe et réductif.  Pour tous sous-groupes  $M\subset H$ de $G$, soit $\fc^H(M)$ l'ensemble des sous-groupes paraboliques de $G$ inclus dans $H$ et contenant $M$. Un sous-groupe de Levi de $G$ est un facteur de Levi d'un sous-groupe parabolique de $G$. Soit  $M$ un sous-groupe de Levi de $G$ et  $\pc^H(M)$ l'ensemble des sous-groupes paraboliques de $G$ inclus dans $H$, dont $M$ est un facteur de Levi.  Tout sous-groupe parabolique $Q\in \fc^H(M)$, possède un unique facteur de Levi noté $M_Q$ qui contient $M$. En particulier, $Q=M_Q N_Q$ est une décomposition de Levi de $Q$. L'image de l'application $Q\in\fc^H(M) \mapsto M_Q$ est notée $\lc^H(M)$. Lorsqu'on a  $H=G$, on omet l'exposant $G$ dans la notation.  Soit  $P\in \pc(M)$.  Soit $A_P=A_M$ le sous-tore déployé maximal du centre de $M$.  Pour tout sous-groupe $H$ de $G$ stable par conjugaison par $A_M$, on note $\Sigma^H_M$ l'ensemble des racines de $A_M$ sur $\hgo$.  Si $H=N_P$, on note $\Sigma_P=\Sigma^{N_P}_M$. Soit   $Q\in \fc^G(P)$, $\Sigma_P^Q=\Sigma_P\cap \Sigma^{M_Q}_M$ et $\Sigma_P^{N_Q}=\Sigma_P\cap \Sigma^{N_Q}_{M}$. Soit    $\Delta_P^Q$ l'ensemble des racines simples dans $\Sigma^{Q}_{P}$. Lorsque $Q=G$, on omet l'exposant $G$ si le contexte est clair, par exemple  $\Delta_P=\Delta_P^G$.   On a $\Delta_P^Q\subset \Delta_P$.
    \end{paragr}
    
\begin{paragr}
  Pour tout $P\in \pc(M)$, soit $\ago_P=\Hom(X^*(P),\RR)$ et son dual $\ago_P^*=X^*(P)\otimes_\ZZ\RR$.   Soit $\bg \cdot, \cdot \bd$ l'accouplement canonique entre $\ago_P^*$ et $\ago_P$. Le morphisme de  restriction $X^*(P)\to X^*(M)$ est bijectif ce qui permet d'identifier $\ago_P$ à $\ago_M=\Hom(X^*(M),\RR)$, de même pour les espaces duaux. 

Soit $M\subset L$ des sous-groupes de Levi et $P\in \pc(M)$ et $Q\in \pc(L)$ tels que $P\subset Q$. En utilisant le morphisme de  restriction $X^*(M)\to X^*(A_M)$, on identifie $\ago_M^*$ à $X^*(A_M)\otimes \RR$. De la sorte, on a $\Sigma_M^G\subset \ago_M^*$. Soit $\ago_P^{Q,*}$ le sous-espace de $\ago_P^*$ engendré par $\Delta_P^Q$ ; il ne dépend que de $M$ et $L$, on le note encore $\ago_M^{L,*}$. On note $\rho_P^Q$ la demi-somme des éléments de  $\Sigma^{Q}_{P}$.    À chaque $\al\in \Delta_P$ est associée une coracine $\al^\vee\in \ago_P$ (cf. \cite{ar1}). On note $\Delta_P^{Q,\vee}$ l'ensemble des coracines des éléments de $\Delta_P^Q$. Dualement au morphisme de  restriction $X^*(L)\to X^*(M)$, on a une projection  $\ago_{M} \to \ago_{L}$ dont on note $\ago_M^{L}$ le noyau. L'ensemble $\Delta_P^{Q,\vee}$ forme une base de $\ago_M^{L}$. Ce dernier est en dualité parfaite avec $\ago_M^{L,*}$.  L'orthogonal dans $\ago_M$ de $\ago_M^{L,*}$ s'identifie via la projection $\ago_M\to \ago_L$  à $\ago_L$. On a donc des décompositions
$$\ago_M=\ago_M^L\oplus \ago_L$$
et de même pour les duaux. On note avec un indice $\CC$ le $\CC$-espace vectoriel obtenu par changement de base ; ainsi  $\ago_{M,\CC}^G=\ago_M^G\otimes_\RR \CC$. On note $\Re$ et $\Im$ les parties réelles et imaginaires associées.

Soit $\hat{\Delta}_P^Q$ la base des poids de  $\ago_M^{L,*}$, c'est-à-dire la base duale de $\Delta_P^{Q,\vee}$ : on indexe ses éléments  $(\varpi_\al)_{\al\in \Delta_P^Q}$ avec $\bg \varpi_\be,\al^\vee\bd=\delta_{\al,\be}$ (symbole de Kronecker). Soit  $\hat{\Delta}_P^{Q,\vee}$ la base des copoids, c'est-à-dire la base de  $\ago_M^{L}$ duale de  $\Delta_P^{Q}$. De même, on indexe ses éléments $(\varpi_\al^\vee)_{\al\in \Delta_P^Q}$. Finalement, pour tout $\Delta\subset \ago_M$, on note $\ZZ(\Delta)$ le sous-groupe engendré par $\Delta$. 
\end{paragr}

\begin{paragr} On fixe $B\subset G$ un sous-groupe parabolique minimal ainsi que $A$ un facteur de Levi de $B$. Les éléments de $\fc^G(B)$, resp. $\fc^G(A)$, sont dits standard, resp. semi-standard, dans la suite.   Soit $P\subset Q$ des sous-groupes paraboliques standard de $G$. Soit  $\tau_P^Q$ et $\hat{\tau}_P^Q$ les fonctions caractéristiques des cônes ouverts dans $\ago_P^Q$ définis respectivement par les ensembles de racines ${\Delta}_P^{Q}$ et de poids   $\hat{\Delta}_P^Q$.  On les voit encore comme des fonctions sur $\ago_{B}$ via la projection  $\ago_{B}\to \ago_P^Q$. 
\end{paragr}

\begin{paragr} Désormais,  $F$ est un corps de nombres. Soit  $V_F$ l'ensemble de ses places,  $\oc_F$ son anneau d'entiers et  $\AAA$  son anneau des adèles.  Pour tout $v\in V_F$ soit $F_v$ le complété de $F$ en $v$ et $|\cdot|_v$ la valeur absolue normalisée correspondante sur $F_v$. Soit $|\cdot|_\AAA$  le morphisme $\AAA^\times\to \RR_{>0}$, trivial sur $F^\times$,  donné par le produit sur $v\in V_F$ des valeurs absolues normalisées $|\cdot|_v$. Soit $V_{F,\infty}$ le sous-ensemble des places archimédiennes et $V_F^{\infty}$ celui des places finies. Pour tout ensemble fini $S\subset V_F$, on note $F_S=\prod_{v\in S}F_v$ et  $\AAA^S$ l'anneau des adèles hors $S$ de sorte qu'on a $\AAA=F_S\times\AAA^S$. Pour $S=V_{F,\infty}$, on obtient  $F_\infty=F\otimes_\QQ\RR=F_{V_{F,\infty}}$ et $\AAA_f=\prod'_{v\in V_F^\infty}F_v$ est l'anneau des adèles finis; on a aussi $\AAA=F_\infty\times \AAA_f$. Pour $v\in V_F^{\infty}$, soit $\oc_v\subset F_v$ l'anneau des entiers. Soit $\hat\oc_F=\prod_{v\in V_F^\infty}\oc_v$. Soit $\varpi_v$ une uniformisante et $\kappa_v=\oc_v/(\varpi_v)$ le corps résiduel dont on note $q_v$ le cardinal. Par commodité, on pose
  \begin{align*}
    [G]=G(F)\back G(\AAA)
  \end{align*}
  pour tout groupe algébrique défini sur $F$.
\end{paragr}

\begin{paragr}\label{S:GLn}
  Soit $n\geq 1$ un entier et $G_n=GL(n)$ vu comme schéma en groupe sur $\ZZ$. Soit $B_n$ le sous-groupe des matrices triangulaires supérieures et $A_n$ le sous-groupe des matrices diagonales.  Lorsque le contexte est clair, on omet les indices et on note simplement $G,B,A$.  Cela nous permettra de  considérer les points de ces groupes à valeurs dans des anneaux d'entiers. Le reste du temps, on regardera ces groupes comme des groupes sur $F$ (après changement de base).  Soit $W=W_n$  le groupe de Weyl de $(G,A)$. On identifie $W$ au sous-groupe de $GL(n,\ZZ)$ formé des matrices de permutation.  Soit  $K=\prod_{v\in V_F} K_v \subset G(\AAA)$ le sous-groupe compact maximal défini ainsi:

  \begin{align*}
    K_v=\left\lbrace
       \begin{array}{l}
            O(n,\RR) \text{ si } v \in V_{F,\infty} \text{ est réelle}; \\
            U(n,\RR)  \text{ si } v \in V_{F,\infty} \text{ est complexe}; \\
              GL(n,\oc_v)    \text{ si } v \in V_{F}^{\infty}.
       \end{array}\right.
  \end{align*}
  où $O(n,\RR)$, resp.  $U(n, \RR)$, est le groupe orthogonal, resp. unitaire,  associé à la  forme quadratique sur $\RR^n$, resp. hermitienne sur $\CC^n$, dont la base canonique est une base orthonormale. Soit $P$ un sous-groupe parabolique de $G$.  L'application $\chi\in X^*(P)\mapsto \log|\chi(x)|_\AAA$, pour $x\in P(\AAA)$,  fournit un homomorphisme canonique $H_P:P(\AAA) \to \ago_P$ qui est trivial sur les sous-groupes $P(F)$ et $P(\AAA)\cap K$. La décomposition d'Iwasawa $G(\AAA)=N_P(\AAA) M_P(\AAA)K$ induit une application $P(F)\back G(\AAA)/K \to P(F)\back  P(\AAA)/ P(\AAA)\cap K$ qui, par composition avec $H_P$, donne une application encore notée $H_P$
  \begin{align*}
    H_P:G(\AAA) \to \ago_P.
  \end{align*}
  Soit  $G(\AAA)^1$ le noyau de $H_G$. On pose
  \begin{align*}
    [G]^1=G(F)\back G(\AAA)^1.
  \end{align*}
  On note $M_P(\AAA)^1=M_P(\AAA)\cap \Ker(H_P)$  et on pose
  \begin{align*}
    [M_P]^1=M_P(F)\back M_P(\AAA)^1.
  \end{align*}
  Soit $\overline{\ago_B^{+}}\subset\ago_B$ la chambre de Weyl aiguë fermée (définie par l'ensemble $\Delta_B$). Soit $\ago_{B}^{P,*,+}\subset  \ago_B^{*}$ la chambre de Weyl aiguë ouverte (définie par l'ensemble $\Delta_B^{P,\vee}$). 
\end{paragr}

\begin{paragr}[Invariants numériques.] ---\label{S:inv num}
Soit $M\in \lc^G(A)$ et $L\in  \lc^G(M)$. On pose
  \begin{align*}
        r_M=\dim(\ago_M),  \ \   r_M^L=\dim(\ago_M^L), \ \   \mu_M^L= (-1)^{r_M^L} r_M^L! \, .
  \end{align*}
  Soit $P\in \fc^G(A)$ et $Q\in \fc^G(P)$.  On pose aussi
  \begin{align*}
    r_P=r_{M_P},  \ \   r_P^Q=r_{M_P}^{M_Q}, \  \ \mu_P^Q=\mu_{M_P}^{M_Q}.
  \end{align*}

  Le sous-groupe parabolique $P$ est le stabilisateur d'un certain drapeau $0\subsetneq W_1\subsetneq \ldots\subsetneq W_{r_P}=F^n$. Soit $d_i=\dim(W_i)$. On pose $\ga_G=1$ et pour $P\subsetneq G$
\begin{align*}
  \ga_P= \frac{1}{(r_P-1)!}\prod_{i=2}^{r_P}\frac{d_i-d_{i-1}}{d_i}.
\end{align*}
Pour tout $Q\in \fc^G(P)$, on pose
\begin{align*}
  \eps_P^Q =(-1)^{r_P-r_Q}= (-1)^{\dim(\ago_P^Q)}.
\end{align*}
\end{paragr}

\begin{paragr}[Espaces de Schwartz--Bruhat.] --- \label{S:Sc-arch}
Soit $V$ un $\RR$-espace vectoriel de dimension finie, muni d'une norme $\|\cdot\|$ et d'une base, d'où des opérateurs de dérivation $\partial^\al$  avec $\al\in\NN^{\dim V}$. L'espace de Schwartz $\Sc(V)$ est l'espace des fonctions $\phi:V\to\CC$ de classe $C^\infty$ telles que, pour tous entiers $m,N\geq0$,
\begin{align*}
  \nu_{m,N}(\phi)=\sup_{|\al|\leq m}\ \sup_{x\in V}(1+\|x\|)^N|\partial^\al\phi(x)|<\infty
\end{align*}
avec $|\al|=\sum_{i=1}^{\dim(V)}\al_i$. C'est un espace de Fréchet, muni de la famille des semi-normes $(\nu_{m,N})_{m,N}$. Pour $v\in V_{F,\infty}$, on applique cela à $V=\ggo(F_v)$ et $V=\ggo(F_\infty)$, vus comme $\RR$-espace vectoriel.  Notons qu'on a
\begin{align*}
  \Sc(\ggo(F_\infty))=\hat\bigotimes_{v\in V_{F,\infty}}\Sc(\ggo(F_v)),
\end{align*}
où l'on prend le produit tensoriel complété (projectif ou injectif, cela  revient au même). 

  Soit $v\in V_F^\infty$ et $V$ un $F_v$-espace vectoriel de dimension finie.  L'espace de Schwartz--Bruhat $\Sc(V)$ est l'espace des fonctions $\phi:V\to\CC$ localement constantes à support compact. Pour des $\oc_v$-réseaux $L\subset L'$ de $V$, soit $\Sc_{L,L'}(V)$ le sous-espace  de dimension finie des fonctions à support dans $L'$ et invariantes par translation par $L$. Fixons un réseau $L_0\subset V$. On écrit
\begin{align*}
  \Sc(V)=\varinjlim_{k\in \NN}\Sc_{\varpi_v^kL_0,\varpi_v^{-k}L_0}(V)
\end{align*}
ce qui munit alors $\Sc(V)$ d'une   topologie localement convexe.  Cette construction s'applique en particulier à $V=\ggo(F_v)$. 

L'espace $\Sc(\ggo(\AAA_f))$ est l'espace des fonctions localement constantes à support compact sur $\ggo(\AAA_f)$. C'est encore la réunion des sous-espaces de dimension finie $\Sc_{L,L'}(\ggo(\AAA_f))$, où $L\subset L'$ parcourt les sous-groupes ouverts compacts de $\ggo(\AAA_f)$. Pour $k\geq 1$ entier, soit  $L_k=k!\,\ggo(\hat\oc_F)\subset L'_k=(k!)^{-1}\ggo(\hat\oc_F)$. On a alors
\begin{align*}
  \Sc(\ggo(\AAA_f))=\varinjlim_{k\geq 1}\Sc_{L_k,L'_k}(\ggo(\AAA_f) )
\end{align*}
ce qui,   comme précédemment, munit $\Sc(\ggo(\AAA_f))$   d'une topologie localement convexe. On a le produit tensoriel restreint
\begin{align*}
  \Sc(\ggo(\AAA_f))=\bigotimes{}'_{v\in V_F^\infty}\Sc(\ggo(F_v))
\end{align*}
relativement aux fonctions caractéristiques de  $\ggo(\oc_v)$.

L'espace de Schwartz--Bruhat de $\ggo(\AAA)$  est le produit tensoriel algébrique
\begin{align*}
  \Sc(\ggo(\AAA))=\Sc(\ggo(F_\infty))\otimes\Sc(\ggo(\AAA_f)),
\end{align*}
vu comme espace de fonctions sur $\ggo(\AAA)=\ggo(F_\infty)\times\ggo(\AAA_f)$. C'est encore un espace  localement convexe. 
\end{paragr}

\subsection{Mesures sur les corps et les adèles}\label{ssec:mesures}

\begin{paragr}\label{S:Hecke}
  Soit $\dd$ la différente de $F/\QQ$, c'est-à-dire l'idéal de $\oc_F$ inverse de la codifférente définie par
  \begin{align*}
   \dd^{-1}= \{x\in F\mid\mathrm{trace}_{F/\QQ}(x\oc_F)\subset\ZZ\}.
  \end{align*}
  Son complété $\dd_v$, en une place finie $v$ au-dessus d'un premier $p$, est la différente locale  de $F_v/\QQ_p$. On a  $\Nm(\dd)=|\oc_F/\dd|=|\disc(F)|$ où $\disc(F)$ est le discriminant absolu de $F$.  D'après un théorème de Hecke,  la classe de $\dd$ dans le groupe des classes de $F$ est un carré: on fixe $a\in F^\times$  et $\dd'$ un idéal fractionnaire de $F$ tel que $a\dd=(\dd')^2$. Pour toute  place finie $v$, on note  $\dd_v'$ le complété de $\dd'$ en $v$.
\end{paragr}

\begin{paragr} Soit $\psi_\QQ$ le caractère  additif du groupe $\AAA_\QQ$ des adèles de $\QQ$    défini par $\psi_\QQ((x_p)_{p})=\prod_{p} \psi_p(x_p)$, où $p$ parcourt l'ensemble des nombres premiers auquel on adjoint le symbole $\infty$ et où l'on a   $\psi_\infty(x_\infty)=e^{-2i\pi x_\infty}$ pour $x_\infty\in \RR$ et  $\psi_p(x_p)=e^{2i\pi\{x_p\}_p}$ pour $x_p\in \Qp$ où $\{x_p\}_p$ est la partie fractionnaire $p$-adique de $x_p$. Ce caractère est trivial sur $\QQ$.

  Pour tout $x\in \AAA$, on pose
  \begin{align*}
    \psi(x)=\psi_\QQ(\mathrm{trace}_{F/\QQ}(ax)).
  \end{align*}
  Alors $\psi$  est un caractère additif du groupe quotient $F\back\AAA$. Pour tout $v\in V_F$, soit $\psi_v$ la composante de $\psi$ sur $F_v$. Soit  $dx_v$ la mesure sur $F_v$ autoduale pour le caractère $\psi_v$. Précisons cette mesure. En une place réelle, c'est la mesure $|a|_v^{1/2}dx$ où $dx$ est la  mesure de Lebesgue sur $\RR$. En une place complexe, c'est la mesure $2|a|_v^{1/2} dx\,dy$ où $dx\,dy$ est la  mesure de Lebesgue sur $\CC$. En une place finie, c'est la mesure de Haar qui donne le volume $1$ au sous-module  $(\dd'_v)^{-1}$ qui est autodual pour $\psi_v$. On met alors  sur $\AAA$ la mesure  produit $dx= \prod_vdx_v$. Le quotient  $F\back\AAA$ est muni de la mesure quotient de $dx$ par la mesure de comptage sur $F$: ce quotient est alors de volume $1$.
 \end{paragr}

 \begin{paragr}
   Soit $\Gamma$ la fonction d'Euler. On pose
   \begin{align*}
     &        \Gamma_\RR(s)=\pi^{-s/2}\Gamma(s/2)  \\
     &  \Gamma_\CC(s)=\Gamma_\RR(s)\Gamma_\RR(s+1)=2(2\pi)^{-s}\Gamma(s)  .
   \end{align*}
     Pour $v\in V_F$, on définit    des fonctions méromorphes  $\xi_v(s)$ de la variable $s$ par 
   \begin{align*}
     \xi_v(s)=\left\lbrace
       \begin{array}{l}
            |a|_v^{-s/2}\Gamma_\RR(s)  \text{ si } v \in V_{F,\infty} \text{ est réelle}; \\
            |a|_v^{-s/2}\Gamma_\CC(s) \text{ si } v \in V_{F,\infty} \text{ est complexe}; \\
             \Nm(\dd_v')^s   \frac1{1-q_v^{-s}}   \text{ si } v \in V_{F}^{\infty}.
       \end{array}\right.
   \end{align*}
   
   Le produit eulérien
   \begin{align*}
     \xi_F(s)=\prod_{ v \in V_{F}} \xi_v(s)
   \end{align*}
   converge pour $s\in \CC_{>1}$ et se prolonge en une fonction méromorphe sur $\CC$, encore notée $\xi_F$. Pour tout ensemble fini $S\subset V_F$, on écrit    $\xi_F(s)=\xi_{F,S}(s) \xi_F^S(s)$ où $\xi_{F,S}(s) $ est le produit fini sur $v\in S$ des $\xi_v(s)$ et  $\xi_F^S$  est le prolongement méromorphe du produit eulérien
   \begin{align*}
     \xi_F^S(s)=\prod_{ v \in V_{F}\setminus S} \xi_v(s)
   \end{align*}
qui    converge pour $s\in \CC_{>1}$. Comme on a
   \begin{align*}
     \prod_{v\ \text{finie}}\Nm(\dd'_v)^s\prod_{v\mid\infty}|a|_v^{-s/2}=\Nm(\dd')^s\,|\Nm(a)|^{-s/2}=|\disc(F)|^{s/2},
   \end{align*}
   on obtient
  \begin{align*}
      \xi_F(s)=|\disc(F)|^{s/2}\,\Gamma_\RR(s)^{r_1}\Gamma_\CC(s)^{r_2}\, \xi_F^{V_{F,\infty}}(s),
   \end{align*}
   où  $r_1$ et $r_2$ sont les nombres respectifs de places réelles et complexes (à conjugaison près). La fonction  $\xi_F$  ne dépend pas du choix de $a$ et $\dd'_v$ qui vérifient $a\dd=(\dd')^2$.
  
 On rappelle qu'on a $\xi_F(1-s)=\xi_F(s)$ et que $\xi_F$ a exactement deux pôles en $s=0$ et $s=1$ qui sont simples.  Le résidu de $\xi_F$  en $s=1$ est  $\xi_F^*(1)$ où l'on pose $\xi^*_F(s)=(s-1)\xi_F(s)$. De même, pour tout ensemble fini $S\subset V_F$, $\xi_F^S$ a un pôle simple en $s=1$ de résidu   $\xi_F^{S,*}(1)$ où l'on pose $\xi^{S,*}_F(s)=(s-1)\xi_F^S(s)$. 
\end{paragr}

\begin{paragr}Pour tout $v\in V_F$,  on définit une mesure de Haar $d^\times x_v$  sur $F_v^\times$ en posant:
  \begin{align*}
     d^\times x_v=\xi_v(1)dx_v/|x_v|_v .
   \end{align*}

   On munit  $\AAA^\times$ de la mesure produit  $d^\times x=\prod_vd^\times x_v$.   Soit $\AAA^1$ le sous-groupe des éléments $x$ tels que $|x|_\AAA=1$. On  munit $\AAA^1$ de la mesure de Haar de sorte que la mesure quotient sur $\RR_{>0}\simeq \AAA^1\back \AAA^\times$ soit $dt/t$.    Le quotient  $F^\times \back\AAA^1$ est muni de la mesure quotient par la mesure de comptage sur $F^\times$. On a alors $\vol( F^\times \back\AAA^1)=\xi^*_F(1)$.
 \end{paragr}

 \subsection{Mesures sur les groupes et les algèbres de Lie}\label{ssec:mes-gp}

 \begin{paragr}
   On suit les conventions des sous-sections précédentes. On fixe $n \geq 1$ et on reprend les notations $G=G_n, B,A$ etc. du § \ref{S:GLn}.  
 \end{paragr}
 
 \begin{paragr}\label{S:mes Lie}
   Soit $v\in V_F$. La base canonique $(e_i)_{1\leq i \leq n}$ de $\ZZ^n$ et sa base duale $(e_i^*)_{1\leq i \leq n}$ donnent une base de $\ggo$, en tant qu'algèbre de Lie sur $\ZZ$ identifiée à $\End_\ZZ(\ZZ^n)$, formée des  matrices élémentaires $e_i^*\otimes e_j$ pour $1\leq i,j \leq n$. Cela permet d'identifier $\ggo(F_v)$ à $(F_v)^{n^2}$ qui est alors muni de la mesure $dX_v$,  produit des mesures additives définies ci-dessus.
   Plus généralement, pour tout sous-$\ZZ$-module $\ugo$ de $\ggo$ engendré par une famille de matrices élémentaires, on munit $\ugo(F_v)$ d'une mesure de Haar. Cela vaut en particulier pour les algèbres de Lie de $M_P,N_P,P$. 
 \end{paragr}

 \begin{paragr}    \label{S:f autoduale}   On définit une transformation de Fourier sur $\Sc(\ggo(F_v))$ par
   \begin{align*}
     \hat\phi_v(Y_v)=\int_{ \ggo(F_v)  }\phi_v(X_v)\psi_{v}(\trace(X_vY_v))\,dX_v.
   \end{align*}

Soit   $\un_v=\un_v^{\ggo}\in \Sc(\ggo(F_v))$   définie pour $X\in \ggo(F_v)$ par
\begin{align}\label{eq:fct fv}
  \un_v(X)=\begin{cases}\exp\big(-\pi|a|_v\,\trace({}^tXX)\big)&v\ \text{réelle},\\ \exp\big(-2\pi|a|_v^{1/2}\,\trace({}^t\bar XX)\big)&v\ \text{complexe},\\ \un_{(\dd'_v)^{-1}\ggo(\oc_v)}(X)&v\ \text{finie},\end{cases}
 \end{align}
 où $\bar X$ désigne le complexe conjugué et $\un_{(\dd'_v)^{-1}\ggo(\oc_v)}$ est la fonction caractéristique du réseau  $(\dd'_v)^{-1}\ggo(\oc_v)$. Pour $S\subset V_F$ fini, on définit aussi $\un_{S}=\un_{S}^{\ggo}=\otimes_{v\in S} \un_v^{\ggo}$ et   $\un^{S}=\un^{S,\ggo}=\otimes_{v\in V_F\setminus S} \un_v^{\ggo}$. Pour $S=\emptyset$, on obtient  $\un=\un_{\AAA}^{\ggo}=\otimes_{v\in V_F} \un_v^{\ggo}$.  Notons les propriétés suivantes dont la vérification est laissée au lecteur.

 \begin{proposition}\label{prop:fct f_v}
   \begin{enumerate}
   \item La fonction $\un_v$ est invariante par $X\mapsto k_1Xk_2$ pour tous $k_1,k_2\in K_v$ et par transposition. 
   \item On a $\hat \un_v=\un_v$. En particulier,
 \begin{align}
   \label{eq:int f}
   \int_{\ggo(F_v)} \un_v(X_v)\,dX_v=\un_v(0)=1.
 \end{align}
\item  Soit $\ugo\oplus \vgo=\ggo$ une décomposition en somme directe de sous-espaces engendrés par les matrices élémentaires. Pour tout $X\in \vgo(F_v)$ et $Y\in \ugo(F_v)$, on a
  \begin{align*}
    &\un_v(X+Y)= \un_v(X)\un_v(Y)\\
    &\int_{\ugo(F_v)}\un_v(X+Y) \, dY=\un_v(X).
  \end{align*}
   \end{enumerate}

\end{proposition}

 \end{paragr}

 \begin{paragr}\label{S:Haar gp}
   Soit $v\in V_F$.  On munit $A(F_v)=(F_v^\times)^n$ de la mesure produit. Pour tout sous-groupe parabolique semi-standard $P$, la base canonique de $\ZZ^n$ permet d'identifier    $N_P(F_v)$ à $F_v^{\dim(N_P)}$ et  on munit $N_P(F_v)$ de la mesure de Haar qui est le produit des mesures additives sur $F_v$. Le groupe $K_v$ est muni de la mesure de Haar qui lui donne le volume $1$. Le  groupe  $G(F_v)$ est alors muni de la mesure compatible à la décomposition d'Iwasawa $G(F_v)=N_B(F_v) A(F_v)K_v$, c'est-à-dire,  pour toute fonction intégrable, on a 
   \begin{align*}
        \int_{G(F_v)}f(g_v)\,dg_v=\int_{N_B(F_v)}\int_{A(F_v)}\int_{K_v}f(n_v t_v k_v)\,e^{-\bg2\rho_B^G,H_B(t_v)\bd}\,dt_v\,dn_v\,dk_v.
   \end{align*}
   Soit  $P\in \fc^G(B)$. Le groupe $M_P(F_v)$ est alors  muni de la mesure produit des mesures sur ses blocs linéaires. C'est compatible à la décomposition $G(F_v)=N_P(F_v) M_P(F_v)K_v$ au sens où, pour toute fonction intégrable, on a 
   \begin{align*}
        \int_{G(F_v)}f(g_v)\,dg_v=\int_{N_P(F_v)}\int_{M_P(F_v)}\int_{K_v}f(n_vm_vk_v)\,e^{-\bg2\rho_P^G,H_P(m_v)\bd}\,dm_v\,dn_v\,dk_v.
   \end{align*}
Remarquons qu'avec ces choix, on a
   \begin{align*}
     dg_v=\big(\prod_{i=1}^n\xi_v(i)\big)\,dX_v/|\det (X_v)|_v^n,
   \end{align*}
   où la mesure $dX_v$ est celle du § \ref{S:mes Lie}; en particulier,  bien que $\vol(K_v,dk_v)=1$, on a
   \begin{align}\label{eq:volGo}
     \vol(G(\oc_v),dg_v)=\Nm(\dd'_v)^{-n(n-1)/2}
   \end{align}
qui vaut $1$ seulement pour presque tout $v$. 

Rappelons  le calcul suivant de l'intégrale de Godement-Jacquet  pour  la  fonction $\un_v$ autoduale définie en \eqref{eq:fct fv}: pour tout $s\in \CC_{>n-1}$, on a 
   \begin{align}\label{eq:GJv}
     \int_{G(F_v)}\un_v(g_v)\,|\det (g_v)|_v^s\,dg_v=\xi_v(s)\xi_v(s-1)\cdots   \xi_v(s-n+1).
   \end{align}
   
Les groupes $A(\AAA), N_B(\AAA), M_P(\AAA), N_P(\AAA), G(\AAA),K$ sont alors munis de la mesure  produit des mesures locales. On a alors les pendants des formules intégrales ci-dessus, par exemple
\begin{align*}
  \int_{G(\AAA)}f(g)\,dg=\int_{N_P(\AAA)}\int_{M_P(\AAA)}\int_Kf(nmk)\,e^{-\bg2\rho_P^G,H_P(m)\bd}\,dm\,dn\,dk.
\end{align*}

Pour $\un=\otimes_{v\in V_F} \un_v$, on a la variante globale de  l'intégrale de Godement-Jacquet pour $s\in \CC_{>n}$
\begin{align}\label{eq:GJ}
  \int_{G(\AAA)}\un (g)\,|\det g|_\AAA^s\,dg=\xi_F(s)\xi_F(s-1)\cdots   \xi_F(s-n+1).
\end{align}
\end{paragr}

\begin{paragr} \label{S:mes ago}  Soit $P\in \fc^G(A)$. On munit $\ago_P=\ago_{M_P}$ de la mesure de Haar $dH_P$ qui donne le covolume $1$ au réseau   $\Hom_\ZZ(X^*(M_P),\ZZ)\subset \ago_P$. Soit  $Q\in \fc^G(P)$. On munit alors  $\ago_{M_P}^{M_Q}=\ago_P^Q\simeq \ago_P/\ago_Q$  de la mesure quotient. Dans ce cas, le réseau dans $\ago_P^Q$ engendré par $\Delta_P^{Q,\vee}$ est de covolume $1$.  On définit des polynômes de la variable $\la\in \ago_{P,\CC}^{*}$ 
   \begin{align*}
     \theta_P^Q(\la)= \prod_{\al \in \Delta_P^Q} \bg \la,\al^\vee\bd.
   \end{align*}
   C'est la définition d'Arthur (\cite{trace_inv} p.15) avec nos conventions de mesure.

   On munit $M_P(\AAA)^1$ de la mesure qui redonne au quotient $M_P(\AAA)/M_P(\AAA)^1$, identifié à $\ago_P$ via $H_P$, la mesure sur $\ago_P$.  Pour $P=G$, le groupe $G(\AAA)^1$ est ainsi muni de la mesure  qui donne la mesure de Lebesgue $dt/t$ au quotient $G(\AAA)^1\back G(\AAA)\simeq\RR_{>0}$, l'isomorphisme étant induit par $|\det|_\AAA$.  On pose
   \begin{align*}
     v_P=\vol([M_P]^1).
   \end{align*}
   On a le calcul explicite
   \begin{align*}
     v_P=\prod_{i=1}^rv_{n_i}
   \end{align*}
   où  $(n_1,\ldots,n_r)$ est  le type de $P$ et où l'on a posé
  \begin{align}\label{eq:vm}
\forall m\geq 1 \     v_m=\xi_F^*(1)\xi_F(2)\cdots\xi_F(m).
  \end{align}

 Soit $A_{P,\QQ}$ le sous-tore $\QQ$-déployé maximal de la restriction des scalaires $\mathrm{Res}_{F/\QQ}Z_{M_P}$. Soit  $A_P^\infty$ la composante neutre de $A_{P,\QQ}(\RR)$. L'application $H_P$ induit un isomorphisme $A_P^\infty\simeq \ago_P$ ce qui par transport de structure munit $A_P^\infty$ d'une mesure de Haar. On a $[M_P]\simeq [M_P]^1\times A_P^\infty$. Pour toute fonction intégrable $f$ sur $P(F)\back G(\AAA)$, on  a
\begin{equation}
  \label{eq:integ}
  \int_{P(F)\back G(\AAA)}f(g)\,dg=\int_{[N_P]}\int_{[M_P]^1}\int_{A_P^\infty}\int_Kf(nmak)\,e^{-\bg2\rho_P,H_P(a)\bd}\,da dm\,dn\,dk.
\end{equation}
Notons qu'avec nos choix $[N_P]$ est de volume $1$.
\end{paragr}

\begin{paragr}[Fonction presque invariante.] --- \label{S:pinv} Soit $f\in \Sc(\ggo(F_v))$. Soit $P\in \fc^G(A)$. On a alors une application $f\mapsto f_P$ de  $ \Sc(\ggo(F_v))$ dans $\Sc(\mgo(F_v))$, qui est appelée terme constant le long de $P$ et qui est définie par
  \begin{align*}
  \forall  X\in \mgo(F_v), \ \    f_P(X)=\int_{K_v} \int_{\ngo_P(F_v)} f(k^{-1}(X+U)k)\,dUdk.
  \end{align*}
 
   \begin{definition}\label{def:inv}
     Une fonction $f\in \Sc(\ggo(F_v))$ est dite \emph{presque invariante} si pour tous $P,Q\in \fc^G(A)$ tels que   $M_Q=M_P$ on a
     \begin{align*}
       \forall X\in \mgo_P(F_v), \ \      f_Q(X)= f_P(X).
     \end{align*}
   \end{definition}

   Soit $ \SI(\ggo(F_v))\subset \Sc(\ggo(F_v))$ le sous-espace des fonctions presque invariantes. Pour tout $L\in \lc^G(A)$ et tous $P,Q\in \pc^G(L)$ on a $f_P=f_Q$ et on note cette fonction simplement $f_L$.

   Soit $\Sc(\ggo(F_v))^{K_v}\subset  \Sc(\ggo(F_v))$ le sous-espace des fonctions $K_v$-invariantes à gauche et à droite. On rappelle qu'on a  $\Sc(\ggo(F_v))^{K_v}\subset  \SI(\ggo(F_v))$, cf. \cite[remarque 6.1.2]{suvta}.
 \end{paragr}

 \begin{paragr} Pour tout $S\subset V_F$, on définit de manière analogue une application \og terme constant\fg{}  $f\mapsto f_P$ de $\Sc(\ggo(\AAA^S)) $, resp.  $\Sc(\ggo(F_S)) $ si $S$ est non vide, dans  $\Sc(\mgo(\AAA^S)) $,  resp. $\Sc(\mgo(F_S)) $, ainsi que  le sous-espace $ \SI(\ggo(\AAA^S))$, resp.  $ \SI(\ggo(F_S))$, des fonctions respectivement   presque invariantes (cf. \cite[§ 6.1]{suvta}). Pour $P\in \fc^G(A)$, le terme constant $f_P$ d'une fonction presque invariante ne dépend que de $M_P$ et peut alors être noté $f_{M_P}$.
 \end{paragr}

 \subsection{Orbite nilpotente et diagramme de Young}\label{ssec:Young}

 \begin{paragr}
   Soit $n\geq 1$ et $G=G_n$. Soit $\of$ une orbite nilpotente dans $\ggo$. Une telle orbite est uniquement déterminée par sa décomposition de Jordan.  Soit $r$ la taille du plus grand bloc de Jordan qui apparaît dans cette décomposition. Pour $1\leq j\leq r$, soit $d_j$ la multiplicité du bloc de Jordan de taille $j$. On a $\sum_{j=1}^rjd_j=n$. L'orbite $\of$ est alors entièrement déterminée par la donnée de son diagramme de Young $Y_\of$ qui est le diagramme formé de $d_r$ colonnes à $r$ cases, puis $d_{r-1}$  colonnes à $r-1$ cases etc. On obtient alors une correspondance bijective $\of\mapsto Y_\of$ entre orbites nilpotentes dans  $\ggo$ et diagrammes formés de $n$ cases et  organisés en lignes alignées à gauche, avec la propriété que la longueur des lignes décroît du haut vers le bas. Dans cette correspondance, l'orbite nulle correspond à une seule ligne (un seul bloc de Jordan de taille $1$ avec multiplicité $n$) et l'orbite régulière à une seule colonne (un seul bloc de Jordan de taille $n$ avec multiplicité $1$). On pose pour $1\leq k \leq r$
   \begin{align*}
     m_k=d_k+d_{k+1}+\ldots+d_r.
   \end{align*}
   C'est le nombre de cases de la $k$-ième ligne. Soit $y\in Y_\of$  la case située dans la ligne $k$ et la colonne $i$, avec $1\leq k\leq r$ et $1\leq i\leq m_k$, le bras $b_y$ est le nombre de cases à  droite de $y$ et la jambe $j_y$ le nombre de cases en-dessous, autrement dit on a:
   \begin{align*}
     b_y=m_k-i=\sum_{j\geq k}d_j-i,\qquad j_y=|\{ 1\leq k'\leq r\mid m_{k'}\geq i\}|-k.
   \end{align*}
   L'équerre  est définie par $c_y=b_y+j_y+1$.
 \end{paragr}

 \begin{paragr}[Induite de Lusztig-Spaltenstein.] ---  \label{S:LS} Soit $M\in \lc^G(A)$. Alors $M$ s'identifie à $G_{n_1}\times \ldots\times G_{n_k}$ pour $n_1+\ldots+n_k=n$. Soit $\of_M$ une $M$-orbite nilpotente dans $\mgo$. Cela revient à se donner, pour tout $1\leq i\leq k$, un diagramme de Young $Y_i$ à $n_i$ cases. L'induite de Lusztig-Spaltenstein, notée $I_M^G(\of_M)$ est l'orbite nilpotente dans $\ggo$ dont on obtient le diagramme de Young en fusionnant les lignes des $Y_i$ et en les réordonnant pour que leur longueur soit décroissante de haut en bas.
    \end{paragr}

    \begin{paragr}   \label{S:YB}   Soit $X= [r]$  l'ensemble des lignes de $Y_\of$  numérotées dans l'ordre décroissant de longueur.  On pose
       \begin{align*}
     \ell_{Y_\of}!=\prod_{i\geq 1} \ell_{Y_\of,i}!
   \end{align*}
   où $\ell_ {Y_\of,i}=|\{1\leq k \leq r \mid m_k=i\}|$.   Pour tout $B\subset X$ non vide, on dispose d'un diagramme de Young $Y_B$ formé des lignes de $Y_\of$ d'indice $i\in B$. On pose alors $\ell_{B,i}= \ell_{Y_B,i}$ pour $i\geq 1$ et $ \ell_B!=  \ell_{Y_B}!=\prod_{i\geq 1} \ell_{B,i}!$.

 On note aussi
  \begin{align*}
     m_B^+=\max_{x\in B}(m_x) \ \text{  et  } \ m_B^-=\min_{x\in B}(m_x).
  \end{align*}
\end{paragr}

\begin{paragr} \label{S:diff} Soit $R$ une  $\QQ$-algèbre  commutative. Pour tout entier $b\geq 0$, soit $L_b\in sR[[s]]$. Pour tout $B\subset X$, on définit
  \begin{align}\label{eq:LaB}
  \La_B(s)=\sum_{y\in Y_B}L_{b_y}(j_y s) \in  R[[s]],
  \end{align}
  où $b_y$ et $j_y$ sont les bras et jambe de $y$ dans le diagramme $Y_B$.   Notons qu'on a $\La_\emptyset=0$ par convention et que si $j_y=0$ on a $L_{b_y}(j_y s)=0$.   Pour $C\subset X$, on pose
  \begin{align}\label{eq:phiB}
    \varphi_C(s)=\sum_{B\subset C}(-1)^{|C\setminus B|}\La_B(s)\in  sR[[s]].
  \end{align}
  Là encore, on a $\varphi_\emptyset=0$. Par inversion de Möbius,   on  a $\La_C=\sum_{ B\subset C}\varphi_B$ pour $C\subset X$. On pose, pour des entiers $1\leq k_1\leq k_2$ et $i\geq 0$
    \begin{align}\label{eq:wk1k2}
      w_{(L_b)_{b\geq 0}}(k_1,k_2,i)=\sum_{j=1}^{k_1}L^{(i)}_{k_2-j}(0).
    \end{align}

  On pose, pour $C\subset X$ non vide,
  \begin{align}\label{eq:poids}
     w_C=w_{(L_b)_{b\geq 0}}(m_C^-,m_C^+,|C|-1).
  \end{align}
La notation $L^{(p)}_{b}$ désigne la dérivée $p$-ième de $L_b$ de sorte que, si $C$ est un singleton, on a $p=0$ et $w_C=0$.

\begin{lemme}\label{lem:asym phi}
Soit $C\subset X$ non vide et $p=|C|-1\geq 0$. La série formelle  $\varphi_C$ s'annule si $C$ est un singleton et vérifie en général 
\begin{align}\label{eq:asym phi}
  \varphi_C(s)=w_C s^{|C|-1}+s^{|C|}R[[s]].
\end{align}

\end{lemme}

\begin{preuve}
  Dans $Y_B$, la case $(i,j)$, où $i\in B$ est l'indice de ligne et $1\leq j \leq m_i$ l'indice de colonne, a pour bras $b=m_i-j$ et pour jambe
  \begin{align*}
    N_{ij}(B)=|\{i'\in B| i'>i, m_{i'}\geq j\}|.
  \end{align*}
  Ainsi
  \begin{align*}
\La_B(s)=\sum_{i\in B}\sum_{j=1}^{m_i} L_{m_i-j}(    N_{ij}(B)s).
  \end{align*}
On a $\varphi_{\{i\}}=\La_{\{i\}}=0$.
  
Soit $C\subset X$ avec  $p=|C|-1\geq 1$.  La contribution de la case $(i,j)$ à $\varphi_C(s)$ est

\begin{align*}
  \sum_{\{i\}\subset B\subset C}  (-1)^{|C\setminus B|}L_{m_i-j}(  N_{ij}(B)s).
\end{align*}
Si $i\notin C$, elle est nulle. S'il existe $k\in C\setminus\{i\}$ tel que $k<i$ ou  $m_k<j$, les termes associés à $B$ et $B\cup\{k\}$, pour $B\subset C$ tel que $i\in B$ et $k\notin B$, se compensent vu que  $N_{ij}(B)= N_{ij}(B\cup\{k\})$. Si ce n'est pas le cas, alors   $m_i=m_C^+$ et toutes les lignes de $C$ atteignent la colonne $j$ c'est-à-dire  $j\leq m_C^-$. Il s'ensuit qu'on a $N_{ij}(\{i\}\cup B')=|B'|$ pour tout $B'\subset C\setminus\{i\}$. La contribution vaut alors
\begin{align*}
    \sum_{B'\subset C\setminus\{i\}}(-1)^{p-|B'|}\,L_{m_C^+-j}(|B'|s).
\end{align*}
On obtient alors 
\begin{align*}
  \varphi_C=\sum_{j=1}^{m_C^-}  \, \sum_{q=0}^{p}(-1)^{p-q}C_p^q  L_{m_C^+-j}(q s).
\end{align*}
Pour obtenir le terme dominant, on écrit $L_b(qs)=\sum_{m=0}^{\infty }\frac{L_b^{(m)}(0)}{m!}q^m s^m$ et on utilise
\begin{align*}
  \sum_{q=0}^p (-1)^{p-q} C_p^q    q^m = \left\lbrace
  \begin{array}{l}
    0 \text{ si } m<p ;\\
    p! \text{ si } m=p.
  \end{array}
 \right.
\end{align*}
Le résultat s'ensuit.
\end{preuve}

\begin{remarque}\label{rq:asym}
  On peut introduire la variante suivante:
   \begin{align*}
  \La_B'(s)=\sum_{y\in Y_B}L_{b_y}((1+b_y+  j_y) s) \in  R[[s]],
   \end{align*}
   autrement dit on remplace dans la définition de $\La_B$ la jambe $j_y$ par l'équerre. Soit $\varphi_C'$ associé à $\La_B'$ par la relation \eqref{eq:phiB}. Alors, en reprenant la preuve du lemme \ref{lem:asym phi}, on peut vérifier que $\varphi_C'$ satisfait  la relation \eqref{eq:asym phi} pour le \emph{même} coefficient $w_C$. La seule différence est que $\varphi_C'$ n'est pas nécessairement nul pour un singleton.
\end{remarque}

\end{paragr}

 \subsection{Identités combinatoires}\label{ssec:id comb}

 \begin{paragr}
  Soit $X$ un ensemble fini non vide. Soit $\mathscr{P}(X)$, resp.  $\Pi(X)$, l'ensemble des parties, resp. partitions,  de $X$. L'ensemble des partitions est muni d'un ordre partiel: pour tous $\pi,\pi'\in \Pi(X)$, on a $\pi\leq \pi'$ si pour tout $B\in \pi$ il existe $C\in \pi'$ tel que $B\subset C$.  Soit $\hat 1_X\in \Pi(X)$ l'élément le plus grand, à savoir  la partition de $X$ formée du seul ensemble $X$. Rappelons que $\Pi(X)$ muni de cet ordre est un ensemble réticulé. Pour tous  $\pi,\pi'\in \Pi(X)$, on note  $\pi \vee \pi'$,  resp. $\pi \wedge \pi'$,   le plus petit majorant commun, resp. le plus grand minorant commun.
  Soit  $\pi,\pi'\in \Pi(X)$ tels que $\pi\leq \pi'$. Pour tout $B\in \pi'$, soit $\pi|_B\in \Pi(B)$ la trace de $\pi$ sur $B$. On pose:
  \begin{align*}
\mu(\pi,\pi') = \prod_{B \in \pi'} (-1)^{|\pi|_B|  -1}\,(|\pi|_B|-1)!
  \end{align*}
On pose aussi
  \begin{align*}
    \mu(\pi)=\mu(\pi,\hat 1_X)= (-1)^{|\pi|-1}(|\pi|-1)!
  \end{align*}
\end{paragr}

\begin{paragr}[Formule d'inversion de Möbius.] ---\label{S:mobius}   Soit  $R$ une $\ZZ$-algèbre commutative.  On dispose de   la formule d'inversion de Möbius  donnée,     pour toutes applications $f,g : \Pi(X) \to R$, par l'équivalence entre
  \begin{enumerate}
  \item  pour tout $\pi'\in \Pi(X)$, $ g(\pi') = \sum_{\pi \leq \pi'} f(\pi) $;
  \item    pour tout $\pi'\in \Pi(X)$, $f(\pi') =\sum_{\pi \leq \pi'}\mu(\pi,\pi')      g(\pi)$.
  \end{enumerate}

\end{paragr}

\begin{paragr}\label{S:Ac} Pour tout $N\in \mathscr{P}(X)$, soit $\Ac_N$ un $\CC$-espace vectoriel. On suppose $\Ac_\emptyset=\CC$. Pour toutes parties disjointes $N$ et $N'$ de $X$, on se donne un produit $\Ac_N\times\Ac_{N'}\to\Ac_{N\cup N'}$, noté $(x,y)\mapsto xy$, c'est-à-dire  une application bilinéaire $\Ac_N\times\Ac_{N'}\to\Ac_{N\cup N'}$. On suppose que ces produits sont commutatifs et associatifs, en un sens évident, et que l'élément $1\in\Ac_\emptyset=\CC$ est un élément neutre. 

  Soit $\Ac$ l'ensemble des  applications $a$ de  $\mathscr{P}(X)$ dans $\bigcup_{N\in   \mathscr{P}(X)}\Ac_N$ telles que pour tout $N\in \mathscr{P}(X)$ on ait $a_N\in \Ac_N$. Alors $\Ac$ est naturellement un $\CC$-espace vectoriel (pour les lois héritées des $\Ac_N$) et c'est aussi une $\CC$-algèbre pour le  produit défini ainsi:
  \begin{align*}
    \forall a,b\in \Ac \ \ (a\cdot b)_N=\sum_{C\in \mathscr{P}(N)   }a_C\,b_{N\setminus C}
  \end{align*}
  Ce produit est commutatif et associatif ; son élément neutre est la famille $\un$ qui vaut $1$ sur  $\emptyset$ et $0$ ailleurs. Soit $\Ac^0$ et $\Ac^1$ les sous-ensembles formés des  $a\in \Ac$  qui vérifient respectivement  $a_\emptyset=0$ et  $a_\emptyset=1$.
Pour  tous $a\in \Ac$, $N\in  \mathscr{P}(X)$ et $\pi\in\Pi(N)$, on pose $a_\pi=\prod_{B\in\pi}a_B\in\Ac_N$.
\end{paragr}

\begin{paragr} Commençons par une définition inspirée par   \cite{Cumulant}.
  
\begin{definition}\label{def:cumulant}
\begin{enumerate}
\item Le moment  d'un élément  $a\in \Ac^0$  est défini par $m(a)_\emptyset=1$ et pour tout $N\not=\emptyset\in  \mathscr{P}(X)$
  \begin{align*}
    m(a)_N=\sum_{\pi\in\Pi(N)}a_\pi .
  \end{align*}
\item Le cumulant d'un élément  $a\in \Ac^1$  est défini par $\kappa(a)_\emptyset=0$ et pour tout $N\not=\emptyset  \in  \mathscr{P}(X) $
  \begin{align*}
    \kappa(a)_N=\sum_{\pi\in\Pi(N)}\mu(\pi)\,a_\pi.
  \end{align*}
\end{enumerate}
\end{definition}

\begin{lemme} \label{lem:vers Mob}Soit $a\in \Ac^{0}$ et $b\in  \Ac^1$.
  \begin{enumerate}
  \item On a $b=m(a)$ si et seulement si  $b_\pi=\sum_{\pi'\leq\pi}a_{\pi'}$ pour tous $N\not=\emptyset\in  \mathscr{P}(X)$ et $\pi\in \Pi(N)$.
  \item On a $a=\kappa(b)$ si et seulement si  $a_\pi=\sum_{\pi'\leq\pi}  \mu(\pi',\pi) b_{\pi'}$ pour tous $N\not=\emptyset\in  \mathscr{P}(X)$ et $\pi\in \Pi(N)$.
  \end{enumerate}
  \end{lemme}

  \begin{preuve}
    Pour chaque assertion, on obtient la condition nécessaire en multipliant les relations relatives aux blocs de $\pi$  et la condition suffisante  en prenant $\pi=\hat 1_{N}$. 
  \end{preuve}

  \begin{proposition}\label{prop:inverse}
L'application $m:\Ac^{0}\to \Ac^1$ est une bijection d'inverse $\kappa$.
\end{proposition}

\begin{preuve} Soit $a\in \Ac^{0}$ et $b\in  \Ac^1$. Il s'agit de prouver qu'on a $b=m(a)$ si et seulement si $a=\kappa(b)$. En utilisant le lemme \ref{lem:vers Mob}, on voit que l'équivalence cherchée résulte de la formule d'inversion de Möbius du § \ref{S:mobius}.
\end{preuve}

\begin{proposition} \label{prop:m kappa}
  \begin{enumerate}
  \item  Pour  $a,b\in \Ac^{0}$, on a $m(a)\cdot m(b)=m(a+b)$. En particulier,  $m(a)\cdot m(-a)=\un$.
  \item Pour  $a,b\in \Ac^{1}$, on a $\kappa(a\cdot b)=\kappa(a)+\kappa(b)$.
  \end{enumerate}
 \end{proposition}

 \begin{preuve} La proposition \ref{prop:inverse} montre que les deux assertions sont équivalentes. On va prouver l'assertion 1.       Soit $N\not=\emptyset\in  \mathscr{P}(X)$. On  a
      \begin{align*}
        (m(a)\cdot m(b))_N&=\sum_{C\in  \mathscr{P}(N)} \sum_{\pi_1\in\Pi(C)}\sum_{\pi_2\in\Pi(N\setminus C)}a_{\pi_1}b_{\pi_2}\\
        &=  \sum_{\pi \in\Pi(N)} \prod_{C\in \pi} (a_C+b_C).
      \end{align*}
      On reconnaît $m(a+b)$. L'assertion 1 est alors claire.
 \end{preuve}
 
\end{paragr}

\begin{paragr}[Hypergraphes.]\label{par:hyper} ---  Soit $\hc$ un hypergraphe  sur $X$ c'est-à-dire $\hc$  est un ensemble  (éventuellement vide) de parties de cardinal $\geq 2$ de $X$. On met sur $X$ la relation d'équivalence donnée par $x\sim x'$  si $x=x'$ ou s'il existe $A_1,A_2,\ldots,A_k\in \hc$ tels que $x\in A_1$, $x'\in A_k$ et $A_{i}\cap A_{i+1}\not=\emptyset$ pour $1\leq i <k$. Soit $\pi_\hc\in \Pi(X)$ la partition associée à cette relation. On dit que $(X,\hc)$ est connexe si $\pi_\hc=\hat 1_X$. Pour tout $X'\in \pi_{\hc}$, on note $\hc_{X'}\subset \hc$ le sous-ensemble des $A\in \hc$ tels que $A\subset X'$. Alors $\hc_{X'}$ est un hypergraphe   sur $X'$ et  $(X',\hc_{X'})$ est connexe. Les  $(X',\hc_{X'})$ sont  les composantes connexes de $(X,\hc)$ et on  note  $c(\hc)$ leur nombre.  Notons que  $\hc$ est la réunion de $\hc_{X'}$ quand $X'$ parcourt $\pi_\hc$ et que ces derniers sont deux-à-deux disjoints. Si $X$ est un singleton, le seul hypergraphe sur $X$ est l'hypergraphe vide et il est connexe. On pose $e(\hc)=\sum_{A\in\hc}(|A|-1)$.

  \begin{lemme}\label{lem:hyper}
    On a $e(\hc)\geq|X|-c(\hc)$.
  \end{lemme}

  \begin{preuve} On introduit le graphe d'incidence $\Ga(\hc)$ qui est le graphe biparti de sommets $X\sqcup\hc$, où $x\in X$ est relié à $A\in \hc$ si et seulement si $x\in A$. Le nombre de composantes connexes de  $\Ga(\hc)$ est égal à $c(\hc)$, son nombre d'arêtes est  $e(\hc)+|\hc|$ et son nombre de sommets est $|X|+|\hc|$ (cf. \cite{Berge} p.376). En particulier, cf. \cite[Théorème 1, p. 15]{Berge}, on a
    \begin{align*}
      e(\hc)+|\hc| -(|X|+|\hc|) +c(\hc)\geq 0.
    \end{align*}
  \end{preuve}
  
  Un hyperarbre sur $X$ est un hypergraphe connexe pour lequel on a  $e(\hc)=|X|-c(\hc)$ autrement dit le graphe d'incidence est un arbre. Si $X$ est un singleton,  le seul hyperarbre sur $X$ est  l'hypergraphe vide. Pour toute partie $N\not=\emptyset\in\mathscr{P}(X)$, on prend $\Ac_N=\CC[[s]]$ (anneau  de séries formelles en l'indéterminée $s$). Les applications $\Ac_N\times\Ac_{N'}\to\Ac_{N\cup N'}$ sont données par le produit. Un élément $a\in \Ac$ est donc la donnée de $a_\emptyset\in \CC$ et pour  $N\not=\emptyset\in\mathscr{P}(X)$ d'un élément $a_N\in\CC[[s]]$.

  \begin{lemme}\label{lem:hypertree} Soit $a\in \Ac$ et $b\in \Ac^1$ tels que pour tout $N\not=\emptyset\in\mathscr{P}(X)$ on a
    \begin{align*}
      b_N=\prod_{\emptyset\neq B\subset N}a_B.
    \end{align*}

    \begin{enumerate}
    \item Pour tout $N\not=\emptyset\in\mathscr{P}(X)$, on a
      \begin{align*}
        \kappa(b)_N=\prod_{x\in N}a_{\{x\}}\sum_{\hc}\ \prod_{B\in\hc}(a_B-1).
      \end{align*}
      où la  somme  porte sur tous les hypergraphes  connexes $\hc$  sur $N$.
    \item Supposons, de plus, qu'on ait
      \begin{align*}
&        a_{\{x\}}=1+O(s) \ \ \ \forall x\in X,\\
  &      a_B-1=w_B s^{|B|-1}+O(s^{|B|}) \ \ \  \forall B\in \mathscr{P}(X) \text{ tel que } |B|\geq 2.
      \end{align*}
          Alors, pour tout $N\not=\emptyset\in\mathscr{P}(X)$, on a
      \begin{align*}
         \kappa(b)_N=s^{|N|-1}\sum_{\tc} \prod_{B\in\tc}w_B +O(s^{|N|}),
      \end{align*}
      où la  somme  porte sur tous les hyperarbres  $\tc$  sur $N$. Si $N$ est un singleton, alors la somme se réduit à un terme, à savoir  le produit sur  l'hypergraphe vide, qui vaut $1$. On a donc 
       \begin{align*}
\forall x\in X, \ \          \kappa(b)_{\{x\}}=  a_{\{x\}} =1+O(s).
      \end{align*}
    \end{enumerate}
\end{lemme}

\begin{preuve} Soit $N\not=\emptyset\in\mathscr{P}(X)$. En développant $\prod_{B\subset N, |B|\geq2}(1+(a_B-1))$, on a
\begin{align*}
  b_N&=\prod_{x\in N}a_{\{x\}} \sum_{\hc}\prod_{B\in\hc}(a_B-1),
\end{align*}
où la somme sur $\hc$ porte sur  tous les hypergraphes  sur $N$. En regroupant  les hypergraphes  $\hc$ selon la partition associée $\pi_\hc\in \Pi(N)$, on obtient
\begin{align*}
  b_N&=\sum_{\pi \in \Pi(N)}    \prod_{C\in \pi } d_C =m(d)_N
\end{align*}
où l'on pose $d_\emptyset=0$ et,  pour tout $\emptyset\neq C\subset N$,  
\begin{align*}
 d_C= \prod_{x\in C}a_{\{x\}} \sum_{\hc_C}\prod_{B\in\hc_C}(a_B-1);
\end{align*}
la somme intérieure  porte sur tous les hypergraphes  connexes $\hc_C$  sur $C$. On a donc $b=m(d)$ et, par la proposition \ref{prop:inverse}, $\kappa(b)=d$ ce qui donne l'assertion 1.

Prouvons maintenant l'assertion 2. En utilisant l'hypothèse supplémentaire sur $a$, on voit que pour tout $\emptyset\not= N\subset X$ et tout hypergraphe  connexe $\hc$  sur $N$, on a 
  \begin{align*}
\prod_{x\in N}a_{\{x\}} \prod_{B\in\hc}(a_B-1)= ( \prod_{B\in\hc}w_B) s^{ e(\hc)} + O(s^{e(\hc)+1}),
  \end{align*}
 où, rappelons-le,  $e(\hc)=\sum_{B\in\hc} (|B|-1)$. Comme $\hc$ est connexe, le lemme \ref{lem:hyper} implique qu'on a $e(\hc)\geq |N|-1$ avec égalité si et seulement si $\hc$ est un hyperarbre (par définition). Le résultat est alors clair.
\end{preuve}
\end{paragr}

 \subsection{Familles  orthogonales}\label{ssec:fam orthog}

 \begin{paragr}
   Soit $M\in \lc(A)$ et $r=r_M=\dim(\ago_M)$. Il existe $i_0=0<i_1<i_2<\ldots<i_{r-1}<i_r=n$ tels que, pour $1\leq j\leq r$ si l'on pose $V_j=\vect(e_{1+i_{j-1}}, e_{2+i_{j-1}},\ldots, e_{i_{j}})$,  le groupe $M$ est le stabilisateur des espaces $V_j$, pour $1\leq j\leq r$. On a alors des identifications $M=\prod_{j=1}^r GL(V_j)$ et $\ago_M^*=\RR^r$, cette dernière étant déterminée par la base $(\det_j)_{1\leq j\leq r}$ de $X^*(M)$ formée des déterminants des blocs $ GL(V_j)$. On note $(\pi^\vee_j)_{1\leq j\leq r}$ la base de $\ago_M$ duale de la base  $(\det_j)_{1\leq j\leq r}$.  

   Soit $P\in \pc(M)$. Alors, il existe une permutation $\sigma\in \SG_r$ telle que $P$ soit le stabilisateur du drapeau
   \begin{align*}
     (0)\subsetneq V_{\sigma(1)}\subsetneq V_{\sigma(1)}\oplus V_{\sigma(2)}\subsetneq \ldots.
   \end{align*}
   Alors, on a  $     \Delta_P^\vee = \{ \pi^\vee_{\sigma(j)} - \pi^\vee_{\sigma(j+1)} \mid 1 \leq j\leq  r-1 \}$. On définit alors $P^+$ et $P^-$ comme les stabilisateurs respectifs  de  $V_{\sigma(1)}$ et $V_{\sigma(r)}$. 

   Soit $\Fm(M)$ l'ensemble des éléments propres maximaux de $\Fc(M)$. Soit  $Q\in \Fm(M)$. Soit $P\in \pc^Q(M)$ et   $\sigma\in \SG_r$ la permutation associée. Le sous-groupe parabolique $Q$ est  le stabilisateur d'un  sous-espace  $V_Q^+=\oplus_{j=1}^{r_Q^+}V_{\sigma(j)}$ pour un certain entier $1\leq r_Q^+\leq r-1$ uniquement déterminé.  On pose aussi $V_Q^-= \oplus_{j=r_Q^++1}^{r}V_{\sigma(j)}$. On pose $G_Q^\pm=GL(V_Q^{\pm})$. On a une décomposition $M_Q=G_Q^+\times G_Q^-$. On en déduit une décomposition naturelle $M=M^+\times M^-$ où $M^\pm\subset G_Q^\pm$ sont les sous-groupes de Levi qui stabilisent les sous-espaces $V_j$. Par abus, on ne fait pas figurer $Q$ dans la notation $M^\pm$ mais ces groupes dépendent du choix de $Q$. Lorsque $Q$ est sous-entendu, on a une décomposition
   \begin{align*}
     \ago_M^*=  \ago_{M^+}^*\oplus \ago_{M^-}^*
   \end{align*}
et l'on écrit $\La^\pm$ la projection de $\La\in \ago_M^*$ sur le facteur correspondant.

Pour  $Q\in \Fm(M)$, on pose $\pi_Q^\vee=\pi_{\sigma(1)}^\vee  + \ldots + \pi_{\sigma(r_Q^+)}^\vee$ (cette définition  ne dépend pas du choix de $P$). On pose aussi $\pi_G^\vee=\sum_{j=1}^r\pi_j^\vee$.

Soit  $\Fm_1(M)$ le sous-ensemble des sous-groupes paraboliques $Q\in \Fm(M)$ tels que $r_Q^+=1$. Notons que pour $P\in \pc(M)$, on a $P^+,P^-\in \Fm_1(M)$ et les inclusions $P\subset P^+$ et $\bar P  \subset P^-$ où $\bar P\in \pc(M)$ est le sous-groupe parabolique opposé à $P$.

 \end{paragr}

 \begin{paragr}[Familles orthogonales.] ---\label{S:fam ortho}
   Une \emph{famille  $(G,M)$-orthogonale} est une famille $\Yc=(Y_P)_{P\in\pc(M)}$ de points de $\ago_M$ telle que, pour tous $P,P'\in \pc(M)$ adjacents de mur commun l'hyperplan défini par la racine  $\al\in \Delta_P$,   on a $Y_P-Y_{P'}\in\RR\al^\vee$ ; elle est dite \emph{positive} si, de plus,  on a $Y_P-Y_{P'}\in\RR_+\al^\vee$. Plus généralement, pour tout $L\in \lc(M)$, on dispose de la notion de  famille  $(L,M)$-orthogonale:  ce sont des familles d'éléments de $\ago_M$ indexées par $ \pc^L(M)$. Les familles  $(L,M)$-orthogonales forment naturellement un sous-espace vectoriel noté $\ec_M^L$ de $(\ago_M)^{\pc^L(M)}$. 
 \end{paragr}

 \begin{paragr} Soit $\Yc=(Y_P)_{P\in\pc(M)}$ une famille  $(G,M)$-orthogonale.
   Pour tout  $Q\in\Fc(M)$ et tout $P\in \pc^Q(M)$, la projection de $Y_P$ sur $\ago_Q$ ne dépend que de $Q$: elle est notée $Y_Q$.

   Soit  $L\in \lc(M)$ et $\Yc_L=(Y_R)_{R\in \pc(L)}$: la famille $\Yc_L$ est $(G,L)$-orthogonale.
   Soit $Q\in\Fc(M)$.  L'application $\pc^Q(M)\to \pc^{M_Q}(M)$ donnée par $P\mapsto P\cap M_Q$, est  une bijection d'inverse $P\mapsto P N_Q$. Soit  $\Yc^Q= (Y_{PN_Q})_{P\in \pc^{M_Q}(M)}$: c'est  une famille $(M_Q,M)$-orthogonale. Bien sûr, lorsqu'on a  $Q\in \fc(L)$,  on peut combiner les deux procédés pour obtenir des familles  $(M_Q,L)$-orthogonales $\Yc_L^Q$.

Dans le cas où $Q$ est maximal, la donnée de $\Yc^Q$ revient à la donnée de familles $\Yc^{Q,\pm}$ qui sont $(G_Q^{\pm}, M^{\pm})$-orthogonales.

 \end{paragr}

 \begin{paragr}   On définit, pour $\La\in \ago_{M,\CC}^*$, une fonction (bien définie en dehors des hyperplans radiciels)
   \begin{align*}
      v_M^G(\Yc,\La)=\sum_{P\in\pc(M)}\exp({\bg\Lambda,Y_P\bd})\,\theta_P^G(\Lambda)^{-1}.
   \end{align*}
   La famille $(\exp({\bg\Lambda,Y_P\bd}))_{P\in \pc(M)}$ est en fait une $(G,M)$-famille de fonctions de la variable $\La\in \ago_{M,\CC}^*$, cf. \cite[p. 36]{trace_inv}. Il s'ensuit que  $ v_M^G(\Yc,\La)$ se prolonge en une fonction régulière sur  $\ago_{M,\CC}^*$, cf. \cite[lemme 6.2]{trace_inv}. On utilise en fait cette notion dans un sens un peu plus général que celui d'Arthur : on considère des fonctions holomorphes (au lieu de lisses) qui se recollent le long des hyperplans radiciels dans $\ago_{M,\CC}^*$ mais cette variante ne pose aucune difficulté. On  pose alors
   \begin{align*}
     v_M^G(\Yc)=\lim_{\Lambda\to0}\sum_{P\in\pc(M)}\exp({\bg\Lambda,Y_P\bd})\,\theta_P^G(\Lambda)^{-1}.
   \end{align*}
   C'est un polynôme homogène de degré $r-1$ en $\Yc$, invariant par les translations $(Y_P)_{P\in \pc(M)}\mapsto (Y_P+H)_{P\in \pc(M)}$ pour $H\in \ago_{M}$. De plus, si $\Yc$ est positif,  $v_M^G(\Yc)$ est le volume de la projection sur $\ago_M^G$ de l'enveloppe convexe des $Y_P$ (\cite{trace_inv}, §6). Notons que $v_G^G(\Yc)=1$. On note aussi pour $L\in \lc^G(M)$, $Q\in \fc^G(L)$ et $\zc$ une famille $(M_Q,L)$-orthogonale
   \begin{align*}
      v_L^{M_Q}(\zc,\La)=\sum_{P\in\pc^{M_Q}(L)}\exp({\bg\Lambda,Z_P\bd})\,\theta_P^{M_Q}(\Lambda)^{-1}.
   \end{align*}
   Pour une famille $(G,M)$-orthogonale $\yc$, on définit $v_L^Q(\Yc,\La)$, parfois noté $v_L^Q(\Yc_L^Q,\La)$ par 
       \begin{align*}
    v_L^Q(\Yc,\La)=v_L^{M_Q}(\Yc_L^Q,\La).
       \end{align*}
       Lorsqu'on omet $\La$, on signifie l'évaluation en $0$.
 \end{paragr}

 \begin{paragr}   Dans la suite, on aura besoin de la variante suivante. On pose, pour $M\subsetneq G$,
    \begin{align*}
      \tilde v_M^G(\Yc,\La)=\sum_{P\in\pc(M)}\frac{\exp({\bg\Lambda,Y_P\bd})}{  \bg \La, \pi_{P^+}^\vee \bd\theta_P^G(\Lambda)}.
    \end{align*}
    Si $M=G$, la famille orthogonale se réduit à un point $Y_G$ et on pose
    \begin{align*}
      v_G^G(\Yc,\La)=\exp({\bg\Lambda,Y_G\bd}) \text{  et   }  \tilde v_G^G(\Yc,\La)=v_G^G(\Yc,\La)\bg \La, \pi_{G}^\vee \bd^{-1}.
    \end{align*}

    \begin{lemme}\label{lem:Gamma} Supposons $M\subsetneq G$.
\begin{enumerate}
\item La fonction $   \tilde v_M^G(\Yc,\Lambda)$ est holomorphe hors des hyperplans $\bg\Lambda,\pi_Q^\vee\bd=0$ pour  $Q\in \Fm_1(M)$, le long desquels elle a au plus un pôle simple.
\item Soit  $Q\in \Fm_1(M)$. La restriction de 
  \begin{align*}
    \bg\Lambda,\pi_Q^\vee\bd \tilde v_M^G(\Yc,\Lambda)
  \end{align*}
  à  l'hyperplan $\bg\Lambda,\pi_Q^\vee\bd=0$, est égale  à $- \tilde v_{M^-}^{G_Q^-}(\Yc^{Q,-},\Lambda^-)$.
\end{enumerate}
\end{lemme}

\begin{preuve}
  1. Il suffit de vérifier que $\left(\prod_{Q\in \Fm_1(M)} \bg\Lambda,\pi_Q^\vee\bd\right)\tilde v_M^G(\Yc,\Lambda)$ est holomorphe. Pour cela, on va vérifier que pour $P_1,P_2\in \pc(M)$ adjacents, les fonctions $\prod_{Q\in \Fm_1(M), Q\not=P_1^+} \bg\Lambda,\pi_Q^\vee\bd$ et $\prod_{Q\in \Fm_1(M),Q\not=P_2^+} \bg\Lambda,\pi_Q^\vee\bd$ coïncident sur l'hyperplan défini par l'unique coracine $\beta^\vee \in \Delta_{P_1}^\vee\cap (-\Delta_{P_2}^\vee)$. C'est évident si $P_1^+=P_2^+$. Sinon, on a $\beta^\vee =\pi^\vee_{P_1^+}-\pi^\vee_{P_2^{+}}$ et donc $\bg\Lambda,\pi_{P_1^+}^\vee\bd=\bg\Lambda,\pi_{P_2^+}^\vee\bd$ sur le mur $\bg \La,\be^\vee\bd=0$. Il en résulte que $(\prod_{Q\in \Fm_1(M), Q\not=P^+} \bg\Lambda,\pi_Q^\vee\bd \exp(\bg \La, Y_{P}\bd))_{P\in \pc(M)}$ est une $(G,M)$-famille. L'holomorphie en résulte.

  2. Seuls contribuent au résultat  les sous-groupes $P\in \pc^Q(M)$. Chaque tel $P$ correspond à un  unique  sous-groupe $P_1\in\pc^{G_Q^-}(M^-)$. Pour $\La\in \ago_{M^-}^*$, identifié à l'hyperplan $\bg\Lambda,\pi_Q^\vee\bd=0$, on a
  \begin{align*}
    \theta_P^G(\La)=  \bg \La, \pi_{Q}^\vee-\pi_{P_1^+}^\vee\bd     \theta_{P_1}^{G_Q^-}(\La)= \bg \La, -\pi^\vee_{P_1^+}\bd     \theta_{P_1}^{G_Q^-}(\La).
  \end{align*}
  Le résultat est clair.
\end{preuve}
\end{paragr}

\begin{paragr} Soit   $\xc=(X_P)_{P\in\pc(M)}$ et $\xc^\circ=(  X_P^G  )_{P\in\pc(M)}$ où, pour  $P\in\pc(M)$, on pose $X_P=\pi^\vee_{P^+}$ et $X_P^G$ est  la projection de  $\pi^\vee_{P^+}$ sur $\ago_M^G$ parallèlement à $\ago_G$. On vérifie aisément que les  familles $\xc$ et $\xc^\circ$ sont des  familles $(G,M)$-orthogonales positives. Par conséquent,  la projection $X_G$ de $X_P$ sur $\ago_G$ ne dépend pas de $P$ et on a  $X_P^G=X_P-X_G$.

\begin{lemme}\label{lem:vtilde-v}
  Pour $s\neq 0$, on a
  \begin{align*}
    \tilde v_M^G(\Yc,s \det)=\exp(s \bg \det,Y_G \bd)  \sum_{Q\in\fc(M)}\mu_Q^G \ga_Q v_M^Q(  \yc^Q )  \, s^{-r_Q} .
  \end{align*}

\end{lemme}

\begin{preuve} Le membre de gauche est holomorphe pour $s\not=0$, cf.  lemme \ref{lem:Gamma}, le membre de droite aussi de manière évidente. Il suffit  de prouver l'égalité  pour $s\in \CC_{>0}$.  Supposons qu'on ait $\Re(\bg \La,\pi^\vee_Q\bd )>0 $ pour tout $Q\in\Fm_1(M)$. Si, de plus $\La$ est hors des hyperplans radiciels, on vérifie immédiatement la formule suivante,  en intégrant terme à terme,
  \begin{align}\label{eq:vtilde=intv}
    \tilde v_M^G(\Yc, \La)= \int_0^{\infty}  v_M(\yc- t\xc,\La)\,dt
  \end{align}
  où le second membre est absolument convergent.  Soit $\La_0\in \ago_M^* $   hors des hyperplans radiciels tel que   $\bg \La_0,\pi^\vee_Q\bd \geq 0 $ pour tout $Q\in\Fm_1(M)$.  Soit $s\in \CC_{>0}$. Soit $\eps>0$ assez petit.  La fonction  $z\mapsto v_M(\yc- t\xc, s\det+z\La_0)$ est holomorphe sur $|z|\leq \eps$. Il existe $C,c>0$ indépendants de $z$ et $t$ tels que pour tout $z$ tel que   $|z|=\eps$ on a
  \begin{align*}
    |v_M(\yc- t\xc, s\det+z\La_0)|\leq C \exp(-ct).
  \end{align*}
  Par le principe du maximum sur le disque  $|z|\leq \eps$, la majoration ci-dessus vaut encore sur ce disque.
 On peut appliquer l'égalité  \eqref{eq:vtilde=intv} à  $s\det+z\La_0$   pour tout $z$  tel que $|  z|\leq \eps$ et $z\not=0$.    Par convergence dominée, on voit que la formule \eqref{eq:vtilde=intv} vaut encore en $z=0$ c'est-à-dire pour $\La=s\det$.

Par ailleurs, on tire des définitions et de l'égalité  $\bg\det, X_G\bd=1$ qu'on a
  \begin{align*}
    v_M(\yc- t\xc,s\det)= \exp(s \bg \det,Y_G\bd) \exp( - ts)   v_M(\yc- t\xc^\circ)
  \end{align*}
  
  D'après la formule de scindage du produit des  deux $(G,M)$-familles, cf.  \cite[lemme 6.3]{trace_inv}, on a 
\begin{equation}\label{eq:produit}
v_M(\yc- t\xc^\circ)=\sum_{Q\in\fc(M)} v_M^Q(  \yc^Q ) \,d'_Q( -tX_Q^G).
\end{equation}
L'expression  $d'_Q( -tX_Q^G)$ est la valeur en $\La=0$ de l'expression \cite[(6.3) p. 33]{trace_inv} associée à la fonction lisse $\exp(\bg \La,X_Q\bd)$. C'est un polynôme de la variable  $X_Q^G$ homogène de degré $\dim(\ago_Q^G)$. Il résulte alors du lemme \ref{lem:dprime} qu'on a $d'_Q( -tX_Q^G)=(-t)^{r_Q-1} \ga_Q $. Finalement, on utilise
\begin{align*}
  \int_0^\infty  \exp(-st )   (-t)^{r_Q-1}\,dt= (-1)^{r_Q-1} (r_Q-1)!  \, s^{-r_Q}.
\end{align*}
\end{preuve}

Le lemme ci-dessous reprend les notations de la preuve du lemme \ref{lem:vtilde-v}.

\begin{lemme}\label{lem:dprime}
  Pour tout  $Q\in\Fc(M)$, on a 
  \begin{align*}
    d'_Q(X_Q^G)=\ga_Q.
  \end{align*}
  \end{lemme}

\begin{preuve}     Le sous-groupe parabolique $Q$ est le stabilisateur d'un drapeau $0\subsetneq W_1\subsetneq \ldots\subsetneq W_{r_Q}=F^n$. Soit $d_i=\dim(W_i)$. On indexe naturellement les éléments de $\hat\Delta_Q$ et $\hat\Delta_Q^\vee$ par les entiers $1\leq i \leq r_Q-1$ de sorte qu'on a pour $1\leq i,j\leq r_Q-1$ 
  \begin{align*}
    \bg \varpi_i,  \varpi_j^\vee\bd= \frac{(n-\max(d_i,d_j))\min(d_i,d_j)  }{n}.
  \end{align*}
  Il s'ensuit que $X_Q^G=d_1^{-1}\varpi_1^\vee$.

  En utilisant \cite[§2 et lemme 2.2]{trace_inv}  et le fait que  $\bg \al,X_Q^G\bd\geq 0$ pour tout $\al\in\Delta_Q$, on observe  que $d'_Q(X_Q^G)$ s'interprète comme le volume de 
\begin{align*}
  S=\{H\in\ago_Q^G\mid \bg \al,H\bd \geq0\ \ \forall \al\in\Delta_Q,\quad
\bg\varpi,H\bd\leq\bg \varpi,X_Q^G\bd\ \ \forall \varpi\in\hat\Delta_Q\}.
\end{align*}

En calculant son accouplement avec $\varpi_j^\vee$, on observe que $(n-d_{r_Q-1})^{-1}\varpi_{r_Q-1}- (n-d_i)^{-1}\varpi_i$ est une combinaison linéaire à coefficients positifs de racines positives. De plus,  cet élément s'annule sur $X_Q^G$.  Par conséquent, on a
\begin{align*}
  S=\{H\in\ago_Q^G\mid \bg \al,H\bd \geq0\ \ \forall \al\in\Delta_Q,\quad
\bg\varpi_{r_Q-1},H\bd\leq\bg \varpi_{r_Q-1},X_Q^G\bd\}.
\end{align*}
On en déduit que $S$ est le simplexe de sommets $0$ et les $d_i^{-1}\varpi_i^\vee$. Avec les normalisations du § \ref{S:mes ago}, le covolume du réseau engendré par $\hat\Delta_Q^\vee$ est égal à $ n^{-1}d_1\prod_{i=2}^{r_Q} (d_i-d_{i-1})$ et on a $d_{r_Q}=n$. Le lemme s'en déduit.
\end{preuve}

Notons aussi le lemme suivant.

\begin{lemme}\label{lem:sum gaQ}
  On a
  \begin{align*}
  (r_M-1)!\sum_{P\in \pc^G(M)}\ga_P= 1.
\end{align*}
\end{lemme}

\begin{preuve} D'après \cite[corollaire 6.4]{trace_inv}, on a
  \begin{align*}
    v_M(\xc^\circ)=\sum_{P\in \pc^G(M)} d'_P(X_P^G).
  \end{align*}
D'après le lemme \ref{lem:dprime}, le membre de droite vaut  $\sum_{P\in \pc^G(M)}\ga_P$. Le membre de gauche est égal au volume dans $\ago_M^G$ de l'enveloppe convexe des points $(X_P^G)_{P\in \pc(M)}$. Notons qu'il y a exactement $r_M$ points distincts dans cette famille; de plus, l'enveloppe convexe est, à une translation près, le simplexe de sommet $0$ et d'arêtes issues du sommet les éléments de $\pi_j^\vee-\pi_1^\vee $ qui forment une base du réseau engendré par   $\Delta_P^\vee$. Ainsi le volume à calculer vaut $ (r_M-1)!^{-1}$ suivant les normalisations du § \ref{S:mes ago}.
\end{preuve}
\end{paragr}

\begin{paragr}
  On définit $D_G(\yc)= Y_G $ et $D_M(\yc)=\sum_{i=1}^r  \bg \det_i, Y_{Q_i}\bd \pi^\vee_i,$ où $Q_i\in\Fm_1(M)$ est le stabilisateur de $V_i$. On pose
  \begin{align}\label{eq:deltaY}
  \delta_\yc=  \bg \det   , D_M(\yc)\bd-\bg \det   , D_G(\yc)\bd.
  \end{align}
  et, pour $\La\in\ago_{M,\CC}^*$,
  \begin{align*}
    c^G_M(\yc,\La)=\frac{\exp(\bg\La, D_M(\yc)\bd)}{\prod_{i=1}^r \bg \La, \pi_i^\vee\bd}.
  \end{align*}
  Pour $s\not=0\in \CC$, on a

  \begin{align}
    \label{eq:cGMs}
  c^G_M(\yc,s\det)=  s^{-r}\exp(s\delta_\yc) \exp(s \bg \det   , Y_G\bd).
  \end{align}
  
  \begin{proposition}\label{prop:entiere}
Soit 
    \begin{align*}
     F(\La)= c^G_M(\Yc,\Lambda)-\tilde v^G_M(\Yc,\Lambda)-\sum_{Q\in\Fm(M)}c^{G_{Q}^+}_{M^+}\big(\Yc^{Q,+},\Lambda^+\big)   \, \tilde v^{G_Q^-}_{M^-}\big(\Yc^{Q,-},\Lambda^-\big).
    \end{align*}
La fonction $F(\La)$     est entière sur $\ago_{M,\CC}^*$.
   \end{proposition}

   Avant de donner la preuve, formulons un corollaire.
   
   \begin{corollaire}\label{cor:entiere}
Posons 
          \begin{align*}
     e_M^G(\yc,s)=  \exp(s\delta_\yc) -    \sum_{Q\in\fc^G(M)}\mu_Q^G \ga_Q v_M^Q(  \yc^Q )  \, s^{r-r_Q} -\\
       \sum_{Q\in\Fm(M)} \exp(s\delta_{\yc^{Q,+}}) \sum_{R\in \fc^{G_Q^-}(M^-)}  \mu_R^{G_Q^-} \ga_R v_{M^-}^R(  (\yc^{Q,-})^R )  \, s^{r_{M^-}-r_R}. 
     \end{align*}
     Alors $e_M^G(\yc,s)= O(s^r)   $. Si $M=G$, on a même $e_M^G(\yc,s)= 0$.
   \end{corollaire}

   \begin{preuve}
     À l'aide du lemme \ref{lem:vtilde-v} et de \eqref{eq:cGMs}, on obtient
     \begin{align*}
       e_M^G(\yc,s)=s^r\exp(-s \bg \det,Y_G\bd)F(s\det).
     \end{align*}
    Comme  $s\mapsto F(s\det)$ est une fonction entière par la proposition \ref{prop:entiere}, le membre de droite ci-dessus est $O(s^r)$. L'annulation de $e_G^G(\yc,s)$ est évidente sur la définition.
   \end{preuve}
   
\end{paragr}

\begin{paragr}[Preuve de la proposition \ref{prop:entiere}.] ---
  Les seuls hyperplans singuliers possibles sont les $\bg \La,\pi_i^\vee\bd=0$ pour $1\leq i \leq r$. Fixons un tel $i$. Il s'agit de voir que   $\bg \La,\pi_i^\vee\bd F(\La)$ s'annule sur tout point en position générale de l'hyperplan   $\bg \La,\pi_i^\vee\bd=0$. Soit $Q\in \Fm(M)$ et $W$ le sous-espace que $Q$ stabilise. On décompose $\ago_{M}=\ago_{M^+}\oplus\ago_{M^-}$ où $M^+$ est un sous-groupe de Levi de $GL(W)$. On écrit   $\La=\La^+ +\La^-$ selon cette décomposition.   Supposons qu'on a  $V_i\not\subset W$. On a alors une nouvelle décomposition $\ago_{M^-}=\ago_{L^+}\oplus\ago_{L^-}$ où $L^+$ est le facteur $GL(V_i)$.  On écrit $\La^-=\La_L^+ +\La_L^-$.

  Le facteur dans $F(\La)$ associé à $Q$, multiplié par  $\bg \La,\pi_i^\vee\bd$, s'écrit
  \begin{align*}
  -  \bg \La,\pi_i^\vee\bd  c^{G_{Q}^+}_{M^+}\big(\Yc^{Q,+},\Lambda^+\big) \;   \tilde v^{G_Q^-}_{M^-} \big(\Yc^{Q,-},\Lambda^-\big)
  \end{align*}
  Sur l'hyperplan  $\bg \La,\pi_i^\vee\bd=0$, le facteur $c^{G_{Q}^+}_{M^+}\big(\Yc^{Q,+},\Lambda^+\big) $ est régulier.  Si $M^-\subsetneq G_Q^-$,   on applique le lemme \ref{lem:Gamma} au facteur $ \tilde v^{G_Q^-}_{M^-} \big(\Yc^{Q,-},\Lambda^-\big)$. On obtient
  \begin{align}\label{eq:contrib1}
     c^{G_{Q}^+}_{M^+}\big(\Yc^{Q,+},\Lambda^+\big)
    \tilde v^{G_S^-}_{L^-} \big((\Yc^{Q,-})^{S,-},\Lambda_L^-\big)
  \end{align}
  où $S\in \Fc_1^{G_Q^-,\max}(M^-)$ est défini comme le stabilisateur dans $G_Q^-$ de $V_i$. Si $M^-=G_Q^-$, c'est-à-dire si  $W\oplus V_i=F^n$,  le produit  $\bg \La,\pi_i^\vee\bd \tilde v^{G_Q^-}_{G_Q^-} \big(\Yc^{Q,-},\Lambda^-\big)$ vaut $1$  sur l'hyperplan  $\bg \La,\pi_i^\vee\bd =0$ et on obtient la contribution
    \begin{align}\label{eq:contrib2}
      -     c^{G_{Q}^+}_{M^+}\big(\Yc^{Q,+},\Lambda^+\big).
          \end{align}
    
Supposons $W\oplus V_i\subsetneq F^n$.  Soit $R\in \Fm(M)$ défini comme le stabilisateur de $W\oplus V_i$.  La contribution de $R$ dans $F(\La)$ multipliée par   $\bg \La,\pi_i^\vee\bd$ s'écrit
  \begin{align*}
   - \bg \La,\pi_i^\vee\bd c^{G_{R}^+}_{M^+\times L^+}\big(\Yc^{R,+},\Lambda^++\La^+_L\big)\tilde   v^{G_S^-}_{L^-} \big((\Yc^{Q,-})^{S,-},\Lambda_L^-\big).
  \end{align*}
Sur l'hyperplan  $\bg \La,\pi_i^\vee\bd=0$, le produit des deux premiers facteurs est égal à
  \begin{align*}
       c^{G_{Q}^+}_{M^+}\big(\Yc^{Q,+},\Lambda^+\big),
  \end{align*}
  de sorte que les contributions des sous-groupes paraboliques $Q$ et $R$ se compensent. Si $W\oplus V_i=F^n$, alors la contribution \eqref{eq:contrib2} va se compenser avec
  \begin{align*}
    \bg \La,\pi_i^\vee\bd c^G_M(\Yc,\Lambda)=\frac{\exp(\bg\La, D_M(\yc)\bd)}{\prod_{j\not= i} \bg \La, \pi_j^\vee\bd}
  \end{align*}
  qui vaut $c^{G_{Q}^+}_{M^+}\big(\Yc^{Q,+},\Lambda^+\big)$ sur l'hyperplan $\bg \La,\pi_i^\vee\bd =0$. Finalement, on vérifie que la contribution du stabilisateur de $V_i$  se compense avec celle de $-\tilde v^G_M(\Yc,\Lambda)$.
\end{paragr}

\section{Intégrales associées à une orbite nilpotente : théorie locale}\label{sec:IOP}

\subsection{Rappels de \cite{scuft}}\label{ssec:rappel scuft}

\begin{paragr}\label{S:point X}
   Soit   $n\geq 1$ et $G=G_n$. Soit $\of$ une orbite nilpotente dans $\ggo$.  Soit $d_j$ la multiplicité du bloc de taille $j$ dans la décomposition de Jordan de $\of$ et $r=\max\{j\mid d_j\not=0\}$. Il sera commode de fixer le représentant suivant de $\of$:
\begin{align*}
X=  \begin{pmatrix} 0_{d_1+\ldots +d_r} & \underset{0_{}}{I_{d_2+\ldots+d_r  }} & 0 & 0&  0 \\   &0_{d_2+\ldots+d_r}  & \ddots & 0& 0\\ & & \ddots & \underset{0}{I_{d_{r-1}+d_r}} & 0\\ & & & 0_{d_{r-1}+d_r} & \underset{0}{I_{d_{r}}} \\ & & & & 0_{d_r}\end{pmatrix}.
\end{align*}
Dans ce qui suit, on va rappeler  quelques résultats de \cite[section 4]{scuft}. 
\end{paragr}

\begin{paragr}\label{S:MR}Tout d'abord, on a une décomposition
\begin{align*}
  F^n=\bigoplus_{1\leq i\leq j\leq r}V_j^i
\end{align*}
où $V_j^i$ est un sous-espace de dimension $d_j$, engendré par des vecteurs de la base canonique, de sorte que   $X(V^{i}_j)=V^{i-1}_j$ pour $1<i\leq j\leq r$ et $X(V^1_j)=0$. Pour toute partie $I\subset [r]$, on pose $c_I(j)=|I\cap[1; j]|$ et
\begin{align*}
  V_I=\bigoplus_{j=1}^r\ \bigoplus_{i\leq c_I(j)}V^i_j .
\end{align*}
On suppose, de plus, que le drapeau (on prendra garde à ce que les inclusions ne sont pas nécessairement strictes)
\begin{align*}
  0\subsetneq V_{\{r\}}\subset   V_{\{r-1\}}  \subset \ldots \subset V_{\{1\}}\subset  \ldots \subset V_{\{1,r\}}  \subset    V_{\{1,r-1\}}  \subset \ldots   \subset     V_{\{1,2\}} \subset V_{\{1,2,r\}}\subset \ldots \subset V_{[r-1]}\subset V_{[r]}
\end{align*}
est standard. Soit $R\in \fc(B)$ le sous-groupe parabolique standard défini comme le stabilisateur du drapeau ci-dessus. Il est donc de type 
  \begin{align*}
    (d_r,d_{r-1}, \ldots,d_1, d_r,\ldots,d_2,d_r, \ldots, d_{r-2},d_r,d_{r-1},d_r).
  \end{align*}
Le facteur de Levi $M_R$ s'identifie alors à $\prod_{1\leq i \leq j \leq r} GL(V^i_j)$.
\end{paragr}

\begin{paragr}     Soit  $G_X$ le centralisateur de $X$: il admet une décomposition de Levi $G_X=M_X N_X$ avec $M_X\subset M_R$ et $N_X\subset N_R$. Ces groupes s'obtiennent par changement de base de schémas en groupes sur $\ZZ$. Sur $\ZZ$,  le radical unipotent $N_X $ s'identifie à l'espace affine de dimension $\dim(N_X)$, le facteur de Levi   $M_X$  à $\prod_{j=1}^r G_{d_j}$ et l'inclusion $M_X\subset M_R$ au produit sur $1\leq j\leq r$ des plongements diagonaux de $G_{d_j}$ dans $\prod_{i=1}^jGL(V^i_{j})$. Cela munit alors $N_X(F_v)$ et $M_X(F_v)$ de mesures de Haar pour tout $v\in V_F$ selon les conventions de § \ref{S:Haar gp}. On en déduit une mesure de Haar sur $G_X(F_v)$ (il est bien connu que $G_X(F_v)$ est unimodulaire). L'application $n\mapsto \Ad(n)X -X$ induit un isomorphisme sur $\ZZ$ de $N_X\back N_R$ sur un sous-espace  $\ugo_{\of}\subset \ggo$ engendré par des matrices élémentaires.
\end{paragr}

\begin{paragr} \label{S:Richardson}Un sous-groupe parabolique $P$  est dit de Richardson pour $X$ s'il est semi-standard, si $\of= I_P^G(0)$ et si $X\in \ngo_P$. Il résulte de \cite[proposition 3.4.1, lemme 3.5.1]{scuft} que les  sous-groupes paraboliques de Richardson pour $X$ sont les stabilisateurs des drapeaux, pour $\sigma\in \SG_r$
    \begin{align}\label{eq:drap richard}
  0\subsetneq V_{\{\sigma(1)\}}\subsetneq   V_{\{\sigma(1),\sigma(2)\}}  \subsetneq \ldots \subsetneq V_{\{\sigma(1),\ldots, \sigma(r)    \}}=F^n.
\end{align}

\begin{remarque}
  Les drapeaux ci-dessus ne sont pas nécessairement distincts. Si l'orbite $\of$ est régulière, on a $r=n$ et le drapeau ci-dessus est le drapeau complet standard quel que soit $\sigma\in \SG_n$.
\end{remarque}
\end{paragr}

\begin{paragr}\label{S:M}
  Soit $P_0$ le sous-groupe parabolique standard de $G$ défini comme le stabilisateur du drapeau \eqref{eq:drap richard} pour $\sigma=1$. Il est donc de type $( d_1+\ldots +d_r, d_2+\ldots+d_r, \ldots,d_r)$. Soit $M=M_{P_0}$. Notons qu'on a $r=\dim(\ago_M)$.
\end{paragr}

\begin{paragr}
  Dans tout le reste de cette section, on fixe une place  $v\in V_F$. 
\end{paragr}

\subsection{Intégrales zêta associées à une orbite nilpotente}\label{ssec:zeta}

\begin{paragr}[Famille $\yc_g$.] ---  \label{S:Yg}
  Il est clair sur la description des drapeaux \eqref{eq:drap richard} (cf. aussi  \cite[lemme 3.3.1]{scuft}) que, pour tout $P\in\pc(M)$, il existe un élément $w_P\in W$ tel que $w_P^{-1} P w_P$ soit de Richardson pour $X$.  Pour $g\in G(F_v)$, on pose
  \begin{align*}
    R_P(g)=H_P(w_P g).
  \end{align*}
  D'après  \cite[§§ 5.3, 5.4]{scuft}, $R_P(g)$ ne dépend pas du choix de $w_P$ et la famille $(R_P(g))_{P\in\pc(M)}$ est $(G,M)$-orthogonale. On obtient une nouvelle famille $(G,M)$-orthogonale en posant
  \begin{align}\label{eq:Yg}
    \Yc_g=\big(R_{P_0}(g)-R_P(g)\big)_{P\in\pc(M)}.
  \end{align}
  Il résulte de  \cite[lemme 5.6.1]{scuft} que l'application $g\mapsto  \Yc_g$ est invariante à gauche par  le centralisateur $G_X(F_v)$. Il est clair sur la définition qu'elle est aussi invariante à droite par $K_v$.
\end{paragr}

\begin{paragr} 
  On introduit la fonction zêta suivante pour $s\in \CC$, associée à l'orbite nilpotente $\of$ et la fonction $f\in \Sc(\ggo(F_v))$, et définie par
  \begin{align}\label{eq:zetaloc}
    Z_{\of}^G(f,s)=\int_{G_X(F_v)\back G(F_v)  } f(\Ad(g^{-1})X) \exp(s\delta_{\yc_g})\, dg^*,
  \end{align}
  où  $dg^*$ est la mesure quotient et $\delta_{\yc_g}$ est le réel associé par \eqref{eq:deltaY} à la famille $(G,M)$-orthogonale $\yc_g$ introduite en  \eqref{eq:Yg}. Nous verrons dans la proposition \ref{prop:cvloc} que l'intégrale \eqref{eq:zetaloc} est absolument convergente dans un demi-plan. Si $\of$ est l'orbite nulle, la distribution obtenue ne dépend pas de $s$ et est égale à la distribution de Dirac en $0$.
  \end{paragr}

\begin{paragr}Soit $L= \prod_{1\leq i < j \leq r} GL(d_j)$ et  $A= (A_{i,j})_{ 1\leq i <j\leq r}\in L$ avec $A_{i,j}\in GL(d_j)$. On définit,  pour $A\in L$,  un élément $A_X\in \ggo$ par

\begin{align*}
  A_X= \begin{pmatrix} 0_{d_1+\ldots +d_r} & \underset{0_{}}{\Delta_1(A)} & 0 & 0&  0 \\   &0_{d_2+\ldots+d_r}  & \ddots & 0& 0\\ & & \ddots & \underset{0}{\Delta_{r-2}(A)} & 0 \\ & & & 0_{d_{r-1}+d_r} & \underset{0}{\Delta_{r-1}(A)} \\ & & & & 0_{d_r}\end{pmatrix}
\end{align*}
où, pour $1\leq i \leq r-1$,
\begin{align*}
  \Delta_i(A)= \begin{pmatrix} A_{i,r} &  &  & \\  & A_{i,r-1}  &  & \\ & & \ddots &  \\ & & & A_{i,i+1}
  \end{pmatrix}.
\end{align*}

 On pose alors, pour $A\in L(F_v)$ et $f\in \Sc(\ggo(F_v))$,
  \begin{align*}
    f_{\of}(A)=\int_{\ugo_{\of}(F_v)} \int_{K_v} f(\Ad(k_v^{-1})(A_X+U) )\, dk_vdU
  \end{align*}
  où la mesure $dU$ respecte les préconisations du § \ref{S:mes Lie}.  On a $f_\of\in \Sc(\lgo(F_v))$. Posons

\begin{align*}
  \sigma_\of=\min_{\substack{1\leq i<j\leq r\\ d_j\neq0}}\frac{1+d_i+\ldots+d_{j-1}}{j-i}
  =\min_{\substack{y\in Y_\of\\ j_y>0}}\frac{1+b_y}{j_y}.
\end{align*}

\begin{proposition}\label{prop:cvloc}
  Soit $f\in \Sc(\ggo(F_v))$.
  \begin{enumerate}
  \item   L'intégrale $Z^G_{\of}(f,s)$ converge absolument pour $s\in\CC_{>-\sigma_\of}$ et y définit une fonction holomorphe. 
  \item Sur ce domaine de convergence, on a
    \begin{align*}
    Z_{\of}^G(f,s)= \int_{L(F_v)}  f_{\of}(A)   \prod_{1\leq i < j \leq r}  |\det(A_{i,j})|_v^{d_i+\ldots+d_j+(j-i)s  }\, dA,
    \end{align*}
    où  la mesure de Haar $dA$ sur $L(F_v)$ suit les prescriptions du § \ref{S:Haar gp}.
  \end{enumerate}
\end{proposition}

\begin{remarque}
 Si $\of$ est l'orbite nulle, on a $L=\{1\}$   et l'égalité 2 est évidente (aucun membre  ne dépend de $s$). Supposons $r\geq 2$.  On a  $\sigma_\of\geq 1/(r-1)$  puisque $j-i\leq r-1$. En particulier, les intégrales zêta  sont  holomorphes au voisinage du demi-plan fermé $\Re(s)\geq 0$.
\end{remarque}

\begin{preuve} On va suivre les calculs de \cite[§ 7.3]{scuft} pour montrer l'égalité de l'assertion 2.   Pour  justifier les manipulations effectuées, on peut commencer par  le cas d'une fonction $f$ positive et de  $s$ réel et s'y ramener en général par des majorations. Nous laissons les détails au lecteur.

  Par décomposition d'Iwasawa des mesures, relativement au sous-groupe parabolique $R$,  l'intégrale à calculer vaut 
  \begin{align*}
      \int_{M_X(F_v)\back M_R(F_v)} \!\! \!\! \!\! \!\!\exp(-\bg 2\rho_R^G,H_R(m)\bd)\int_{N_X(F_v)\back N_R(F_v)}\int_{K_v} f(\Ad(k^{-1}m^{-1}n^{-1})X )\, dk    \exp(s\delta_{\yc_{mn}})\,  dn^*\, dm^*.
  \end{align*}
  où les mesures sur les quotients sont les mesures quotients. Il nous faut calculer $\exp(\delta_{\yc_{mn}})$. On écrit $m=(m_j^i)_{1\leq i \leq j \leq r}$ selon  l'identification $M_R=\prod_{1\leq i \leq j \leq r} GL(V_j^i)$ du § \ref{S:MR}. Il résulte de la définition de $\delta_{\yc_{mn}}$ et de la description des   sous-groupes paraboliques de Richardson pour $X$ rappelée au § \ref{S:Richardson} que $\delta_{\yc_{mn}}$ ne dépend que du déterminant de l'action de $m$ sur les espaces $F^n, V_{\{1\}},\ldots, V_{\{r\}}$, qui sont respectivement $\prod_{1\leq i \leq j \leq r} \det(m_j^i) , \prod_{j=1}^r \det(m_j^1), \ldots, \det(m_r^1)$.  Plus précisément, on a
  \begin{align*}
    \exp( \delta_{\yc_{mn}})&=\prod_{1\leq i \leq j \leq r} |\det(m_j^i)|_v  \times   \prod_{k=1}^r    \prod_{j=k}^{r }|\det(m_j^1)|_v ^{-1}\\
                            & =\prod_{1\leq i \leq j \leq r} |\det(m_j^i)|_v  \times   \prod_{j=1}^r    |\det(m_j^1)|_v ^{-j}\\
    &= \prod_{1\leq i <j\leq r} |\det(A_{i,j})|_v^{j-i}
  \end{align*}
  où l'on pose $A_{i,j}=(m_j^{i})^{-1}m_j^{i+1}$.

  En utilisant l'isomorphisme entre $N_X\back N_R$ et $\ugo_\of$ rappelé dans la sous-section \ref{ssec:rappel scuft}, ainsi que \cite[lemmes 7.3.3,  7.3.4]{scuft}, il vient

  \begin{align*}
    \exp(-\bg 2\rho_R^G,H_R(m)\bd)\int_{N_X(F_v)\back N_R(F_v)}\int_{K_v} f(\Ad(k^{-1}m^{-1}n^{-1})X )\, dk   dn^*\\
    =  \exp(-\bg 2\rho_R^G,H_R(m)\bd) \int_{\ugo_\of(F_v)} \int_{K_v} f(\Ad(k^{-1}m^{-1})(X+U))\, dk dU\\
 = \prod_{1\leq i <j\leq r} |\det(A_{i,j})|_v^{d_i+\ldots+d_{j}}  f_\of ( A),
  \end{align*}
où  $A=(A_{i,j})$.   L'application  $(m_j^i)\mapsto A$ induit un isomorphisme de $M_X \back M_R$ sur $L$ qui, au niveau des $F_v$-points préserve les mesures. On conclut alors qu'on a, formellement du moins, l'égalité de l'assertion 2.

 Il reste à prouver que l'intégrale de l'assertion 2 converge absolument pour $\Re(s)>-\sigma_\of$.   L'application  $A\mapsto f_{\of}(A)$ est la restriction à $L(F_v)$ d'une fonction de Schwartz sur $\prod_{i<j}\mathfrak{gl}(d_j,F_v)$. Sur chaque facteur $GL(d_j,F_v)$, la mesure de Haar s'écrit $dX/|\det X|_v^{d_j}$ (à une constante près). L'intégrale est donc celle d'une fonction de Schwartz contre
  \begin{align*}
    \prod_{i<j}|\det A_{i,j}|_v^{d_i+\ldots+d_{j-1}+(j-i)s }\,dA_{i,j}
  \end{align*}
  pour la mesure additive.  Il est bien connu que $|\det X|_v^s$ est localement intégrable sur $\mathfrak{gl}(m,F_v)$ si et seulement si $\Re(s)>-1$ (cf. \cite{GJ} ou \cite{scuft} § 7.2). La convergence absolue est  donc impliquée par la condition
  \begin{align*}
    1+d_i+\ldots+d_{j-1}+(j-i)\Re(s)>0\qquad\text{pour tous } i<j \text{ tels que } d_j\neq0,
  \end{align*}
  c'est-à-dire $\Re(s)>-\sigma_\of$. Cela termine la démonstration.
\end{preuve}

\end{paragr}

\begin{paragr}
 La proposition suivante explicite la fonction zêta pour la fonction unité.

  \begin{proposition}\label{prop:zeta unv}
    Pour toute orbite nilpotente $\of$  de $\ggo$ et tout $s\in\CC_{>-\sigma_\of}$, on a
     \begin{align*}
       Z^G_{\of}(\un_v,s)  &  =\prod_{1\leq i<j\leq r}\ \prod_{l=1}^{d_j}\xi_v\big(l+d_i+\ldots+d_{j-1}+(j-i)s\big)\\
       &=\prod_{y\in Y_\of,\ j_y>0}\xi_v(1+b_y+j_ys).
  \end{align*}
\end{proposition}

\begin{preuve} On utilise la proposition \ref{prop:cvloc}, il suffit de calculer l'intégrale de l'assertion 2.  En utilisant la proposition \ref{prop:fct f_v} assertions 1 et 3, on voit que la fonction  $(\un_{v})_{\of}$ est la fonction unité sur $\lgo(F_v)$. On est alors ramené aux calculs de Godement-Jacquet rappelés en \eqref{eq:GJv}. On obtient alors
   \begin{align*}
    Z^G_{\of}(\un_v,s)=\prod_{1\leq i<j\leq r}\ \prod_{l=1}^{d_j}\xi_v\big(l+d_i+\ldots+d_{j-1}+(j-i)s\big).
   \end{align*}
   Il est alors facile de vérifier la formule énoncée.
 \end{preuve}

\end{paragr}

\subsection{Intégrales orbitales pondérées nilpotentes}\label{ssec:IOP nilp}

\begin{paragr}[Mesure normalisée sur $\of(F_v)$.] --- \label{S:mes of}On introduit la mesure $G(F_v)$-invariante $dU$ sur $\of(F_v)$ normalisée  de la façon suivante : pour toute fonction $\varphi$ sur $\of(F_v)$ mesurable, on a 
  \begin{align*}
    \int_{\of(F_v)}\varphi(U)\, dU=  Z^G_{\of}(\un_v,0)^{-1}  \int_{G_X(F_v)\back G(F_v) }  \varphi(\Ad(g^{-1})X) \, dg^*.
  \end{align*}

  En utilisant \cite[lemme 7.3.1]{scuft} et la proposition \ref{prop:zeta unv}, on voit que la normalisation ci-dessus entraîne que, pour tout $f\in \Sc(\ggo(F_v))$ et tout $P\in\pc(M)$, on a  
  \begin{align}\label{eq:orb terme cst}
    \int_{\of(F_v)}f(U)\, dU= f_P(0).
  \end{align}
\end{paragr}

\begin{paragr}[Famille $\yc_U$.] ---  \label{S:YU} Pour tout $U\in \of(F_v)$, il existe $g\in G(F_v)$ tel que $U=   \Ad(g^{-1})X$. On pose alors $\Yc_U=\Yc_g$ et cette définition ne dépend pas du choix de $g\in G(F_v)$, cf. § \ref{S:Yg}.
\end{paragr}

\begin{paragr}[Intégrales orbitales pondérées.] ---   Soit $f\in \Sc(\ggo(F_v))$. Il résulte de la preuve de \cite[proposition 8.4.2]{scuft} que l'intégrale
  \begin{align*}
      \int_{\of(F_v)}f(U)   p(\Yc_U) \, dU 
  \end{align*}
  converge absolument pour tout polynôme $p$ sur $(\ago_M)^{\pc(M)}$.

  Soit $L\in \lc(M)$, $Q\in \fc^G(L)$  et $\of_L=I_M^L(0)$. On définit alors  l'intégrale orbitale  pondérée  nilpotente \og normalisée \fg
  \begin{align*}
    J_L^Q(\of_L,f)=      \int_{\of(F_v)}f(U)   v_L^Q(\Yc_U) \, dU.
  \end{align*}

  Ce sont, aux normalisations de mesure près, les intégrales définies dans  \cite[§ 8.4]{scuft}. Dans cette référence, on utilisait plutôt la famille $(R_P(g))_{P\in\pc(M)}$. Celle-ci est une  translatée de la famille $\Yc_g$ et, par conséquent,  donne les mêmes poids. Si $\of$ est l'orbite nulle, alors $M=G$ et la seule distribution  qu'on obtient est une distribution de  Dirac en $0$.
\end{paragr}

\begin{paragr}[Formules de descente.] ---  Soit $L\in \lc(M)$. Suivant les notations de § \ref{S:fam ortho},  $\ec_M^L$ est l'espace des  familles  $(L,M)$-orthogonales. Soit $\ec_M^{L,*}$ l'espace des fonctions polynomiales sur $\ec_M^L$ qui sont invariantes par translation. La $L(F_v)$-orbite nilpotente $\of_L(F_v)$ est munie d'une mesure $dZ$ construite,   bloc linéaire par bloc linéaire, comme au § \ref{S:mes of} (pour plus de précisions, cf. § \ref{S:def ob}  ci-dessous). On dispose  de la  famille $(L,M)$-orthogonale  $\Yc^L_Z$, associée à $Z\in\of_L(F_v)$ et définie comme aux §§ \ref{S:Yg} et  \ref{S:YU} relativement au groupe $L$, au sous-groupe compact $K^L_v=K_v\cap L(F_v)$ et à un point base $X_L \in \lgo(F_v)$, défini,  bloc par bloc, comme au § \ref{S:point X}.

  \begin{proposition} \label{prop:descente} Pour tous $f\in \Sc(\ggo(F_v))$, $Q\in\pc^G(L)$ et $p\in \ec_M^{L,*}$,  on a
    \begin{align}\label{eq:descente} 
      \int_{\of(F_v)}f(U)\, p(\Yc_U^Q)\,dU=\int_{\of_L(F_v)}f_Q(Z)\, p(\Yc^L_Z )\,dZ.
    \end{align}
  \end{proposition}

  La preuve de la  proposition \ref{prop:descente} sera donnée au § \ref{S:preuve desc} ci-dessous. Avant cela, nous allons énoncer deux corollaires. Pour cela on pose, pour tout  $f\in \Sc(\lgo(F_v))$,
  \begin{align*}
    J_M^L(0, f)=\int_{\of_L(F_v)}f(Z)\, v_M^L(\Yc^L_Z)\,dZ.
  \end{align*}

  \begin{corollaire} \label{cor:desc1}Pour tout $f\in \Sc(\ggo(F_v))$,
    \begin{align*}
      J_M^Q(0,f)=J_M^L(0,f_Q).
    \end{align*}
  \end{corollaire}

  \begin{preuve}
    Il suffit de prendre  $p=v_M^L$ dans \eqref{eq:descente}.
  \end{preuve}

  \begin{corollaire}\label{cor:desc2}
    Pour tout $f\in \Sc(\ggo(F_v))$,
    \begin{align}\label{eq:desc2}
      J_L^G(\of_L,f)=\sum_{L'}  J_M^{L'}(0,f_{Q_{L'}}).
    \end{align}
    où l'on fixe un point auxiliaire $X_0 \in \ago_M^L$ proche de $0$ et en position générale,  la somme est prise sur les $L'\in \lc^G(M)$ tels que $\ago_{L}^G\oplus\ago_{L'}^G=\ago_M^G$  et   $Q_{L'}\in \pc^G(L')$ est alors l'unique sous-groupe parabolique dont la chambre correspondante dans $\ago_{L'}^G$ contient le singleton   $(X_0+ \ago_{L}^G)\cap \ago_{L'}^G$. 
  \end{corollaire}

  \begin{preuve}
    Tout ceci provient d'une formule de descente d'Arthur pour les $(G,M)$-familles, cf. \cite[corollaire 7.2]{inv_loc}, qui donne ici pour tout $U\in \of(F_v)$
      \begin{align}\label{eq:desc poids}
        v_L^G(\Yc_U)=\sum_{L'}   v_M^{Q_{L'}}(\Yc_U)
      \end{align}
      où la somme est comme dans \eqref{eq:desc2}. La formulation chez Arthur fait apparaître certains jacobiens. Vérifions qu'avec nos normalisations de mesure, ceux-ci, lorsqu'ils ne sont pas nuls, sont  égaux à $1$. Soit  $L'\in \lc^G(M)$ tel que $\ago_{L}^G\oplus\ago_{L'}^G=\ago_M^G$. Cette dernière condition est équivalente à  $\ago_M^{L}\oplus\ago_M^{L'}=\ago_M^G$. Le jacobien d'Arthur est alors égal au covolume du réseau de $\ago_M^G$  engendré par $\Delta_P^{Q,\vee}$ et $\Delta_{P'}^{Q',\vee}$ pour $P,P'\in \pc^G(M)$ et $Q\in \pc^G(L)$ et $Q'\in \pc^G(L')$. Mais on peut vérifier que ce réseau est engendré par $\Delta_P^{G,\vee}$ et qu'il est de covolume $1$. En intégrant la relation \eqref{eq:desc poids} sur l'orbite $\of(F_v)$ contre la mesure $f(U)\,dU$, on obtient la relation 
     \begin{align*}
      J_L^G(\of_L,f)=\sum_{L'}  J_M^{Q_{L'}}(0,f).
     \end{align*}
     On utilise le corollaire \ref{cor:desc1} pour conclure.
  \end{preuve}
  
\end{paragr}

\begin{paragr}[Démonstration de la proposition \ref{prop:descente}.] --- \label{S:preuve desc} Commençons par un lemme.
  
  \begin{lemme}\label{lem:poids-descente}
Soit $Z\in\of_L(F_v)$, $U\in\ngo_Q(F_v)$ et $k\in K_v$ tels que $Z_0=\Ad(k^{-1})(Z+U)\in\of(F_v)$. Alors les familles $(L,M)$-orthogonales $\yc_{Z_0}^Q$ et $\yc^L_Z$ sont translatées l'une de l'autre.
\end{lemme}

\begin{preuve}   On rappelle qu'on dispose d'un point-base $X_L\in \of_L$ pour définir la famille $\yc^L_Z$. On fixe $w_0\in W$ tel que l'élément défini par $X_Q=\Ad(w_0)X$ appartienne à $ X_L+\ngo_Q(F_v)$.  Comme l'ensemble $(\of_L+\ngo_Q)\cap\of$ est formé d'une seule orbite sous $Q$,  il existe  $q\in Q(F_v)$ tel que 
  \begin{align}\label{eq:Z et X}
    Z+U=\Ad(q^{-1}) X_Q \text{  et  }   \ Z_0= \Ad((qk)^{-1}w_0) X. 
  \end{align}
  En écrivant  $q=l n$, avec $l\in L(F_v)$ et $n\in N_Q(F_v)$, on obtient $Z=\Ad(l^{-1}) X_L$. Soit $P\in\pc^Q(M)$. Soit $w_L\in W^L$ tel que $\Ad(w_L)X_L\in \ngo_{P\cap L}$. On pose
  \begin{align*}
(R^L_Z)_{P\cap L}= H_{P\cap L}(w_L l).
  \end{align*}
  On a également $\Ad(w_L)X_Q\in \ngo_{P}$ et, par suite, $\Ad(w_Lw_0)X\in \ngo_{P}$.  Par conséquent, en tenant compte de la seconde égalité dans \eqref{eq:Z et X}, on  a
   \begin{align*}
    (R^Q_{Z_0})_{P}= H_{P}( w_Lw_0(w_0^{-1}  qk))= H_{P}( w_L l n).
   \end{align*}
   On a donc $(R^L_Z)_{P\cap L}=  (R^Q_{Z_0})_{P}$. Il résulte des définitions que  les  familles  $\yc_{Z_0}^Q$ et $\yc^L_Z$ sont alors des translatées  de la même famille  $ ((R^L_Z)_{P\cap L})_{P\in \pc^Q(M)}$.
\end{preuve}

Soit $P\in \pc^Q(M)$. On a
\begin{align*}
  \int_{\of(F_v)}f(U)\, p(\Yc_U^Q)\,dU=  \int_{(\lgo\cap \ngo_P)(F_v)} \int_{\ngo_Q(F_v)}  \int_{K_v}f(\Ad(k^{-1})(Z+U)) \phi(Z, U,k)\,dk dU dZ.
\end{align*}
où, dans le membre de droite, en dehors d'un ensemble de mesure nulle, on a $Z\in \of_L(F_v)$ et $\Ad(k^{-1})(Z+U)\in \of(F_v)$ ; on pose alors  $\phi(Z,U,k) =  p(\Yc_{Z_0}^Q)$ pour $Z_0=  \Ad(k^{-1})(Z+U)$. D'après le lemme \ref{lem:poids-descente}, on a $\phi(Z,U,k) =  p(\Yc_{Z}^L)$. Ainsi, on obtient
\begin{align*}
  \int_{(\lgo\cap \ngo_P)(F_v)} f_Q(Z) p(\Yc_{Z}^L)\, dZ=\int_{(\lgo\cap \ngo_P)(F_v)} \int_{K^L_v}f_Q(\Ad(k^{-1})Z)    p(\Yc_{\Ad(k^{-1})Z}^L)\, dk dZ.
\end{align*}
On reconnaît alors dans le membre de droite celui de l'identité \eqref{eq:descente} à prouver. On a utilisé le fait que l'intégrande à gauche est invariante par $K^L_v$-conjugaison comme cela résulte immédiatement des définitions de $f_Q$ et $p(\Yc_{Z}^L)$. 
\end{paragr}

\subsection{Une formule pour les intégrales orbitales nilpotentes}\label{ssec:une formule}

\begin{paragr}\label{S:def ob}
  Soit $R=[r]$. On pourra aussi penser à $R$ comme à l'ensemble des lignes (indexées par taille décroissante) du diagramme de Young $Y_\of$. Pour tout $k\in R$, on note
  \begin{align*}
    V_k= \bigoplus_{j=1}^r\ \bigoplus_{ c_{I'}(j)< i\leq c_I(j)}V^i_j
  \end{align*}
  avec $I=[k]$, $I'=[k-1]$ si $k>1$ et $I'=\emptyset$ si $k=1$. Notons qu'avec les notations de la sous-section \ref{ssec:Young} on a
  \begin{align*}
    \dim(V_k)=d_k+d_{k+1}+\ldots+d_r=m_k.
  \end{align*}

  Soit $B\not=\emptyset\in  \mathscr{P}(R)$. On pose $V_B=\oplus_{j\in B}V_j$ et $G_B=GL(V_B)$. On définit  aussi  $M_B=\prod_{j\in B}GL(V_j)$: c'est un  sous-groupe de Levi de $G_B$. Notons que $M_R=M$ où $M$ est défini au  § \ref{S:M}.   Soit $\ec_B$ l'espace vectoriel des familles  $(G_B,M_B)$-orthogonales et $\ec_B^*$ l'algèbre des fonctions polynomiales sur $\ec_B$ qui sont invariantes par translation. On a donc $\ec^*_B=\CC$ si $B$ est un singleton.  Soit $\of_B=I_{M_B}^{G_B}(0)$. L'orbite $\of_B(F_v)$ est munie d'une mesure comme au § \ref{S:mes of}. Tout $U\in \of_B(F_v)$ définit un élément de $\ec_B$ autrement dit une famille $(G_B,M_B)$-orthogonale $\yc_{B,U}$ selon les §§ \ref{S:Yg} et \ref{S:YU}: la définition dépend du point base noté $X_B$ (construit selon § \ref{S:point X}) ainsi que d'un sous-groupe compact maximal noté $K_B\subset G_B(F_v)$. Ici, on prend le \og choix standard\fg{}.
\end{paragr}

\begin{paragr}
  Soit $N\not=\emptyset\in  \mathscr{P}(R)$ et  $\pi\in \Pi(N)$. Soit  $\ec_\pi=\prod_{B\in\pi}\ec_B$ et   $\ec_\pi^*=\otimes_{B\in\pi}\ec_B^*$.  Tout $\otimes_{B\in\pi}a_B\in\ec_\pi^*$ s'identifie à une fonction sur  $\ec_\pi$ par  $(z_B)_{B\in\pi}\mapsto\prod_{B\in\pi}a_B(z_B)$.

  On pose $\Ac_\emptyset=\CC$ et pour   $N\not=\emptyset\in  \mathscr{P}(R)$
  \begin{align*}
      \Ac_N=\bigoplus_{\pi\in\Pi(N)}\ec^*_\pi.
  \end{align*}
  Soit $N,N'\in  \mathscr{P}(R)$, non vides et disjoints et $\pi\in \Pi(N),\pi'\in \Pi(N') $.  Pour $a \in \ec^*_\pi$ et  $a'\in \ec^*_{\pi'}$, l'application $(z,z')\in \ec_\pi\times\ec_{\pi'}\mapsto a(z)a'(z')$ définit un élément de $\ec^*_{\pi\cup\pi'}$. De la sorte, on obtient des produits $\Ac_N\times\Ac_{N'}\to\Ac_{N\cup N'}$ qui sont commutatifs et associatifs: on est donc dans le cadre du § \ref{S:Ac}. Suivant § \ref{S:Ac}, on obtient alors une $\CC$-algèbre $\Ac$: rappelons qu'un élément $a\in \Ac$ est donné par une famille $(a_{N})_{N\in  \mathscr{P}(R)}$ avec $a_N\in \Ac_N$. On va en fait travailler avec l'algèbre, notée  $\Ac[[s]]$ des séries formelles en $s$ à coefficients dans $\Ac$. Les résultats  et les constructions qui suivent le § \ref{S:Ac} s'appliquent sans changement.
\end{paragr}

\begin{paragr}\label{S:deux elements}  On commence par définir deux éléments de $\Ac[[s]]$. Le premier, noté $\nu$, appartient à $\Ac^0[[s]]$ et  associe à tout  $C\in  \mathscr{P}(R)$  non vide, $\nu_C=s^{|C|-1}\,v_{M_C}^{G_C}\in \ec^*_{\hat 1_C}=\ec_C^*\subset \Ac_C$ (les autres composantes de $\nu_C$ sont nulles par définition).
  Pour toute famille $\yc$ dans $\ec_C$, on a  $\nu_C(\yc)=s^{|C|-1}\,v_{M_C}^{G_C}(\yc)$.

  Le second est l'élément $\exp(s\delta)$ de  $\Ac^1[[s]]$ défini, pour  tout  $C\in  \mathscr{P}(R)$  non vide, par $\exp(s\delta_C) \in \ec_C^*[[s]] $ (là encore les autres composantes sont nulles). Pour toute famille $\yc$ dans $\ec_C$, on associe  $\exp(s\delta_C) (\yc)=\exp(s\delta_\yc) $ qui est  vue comme une série formelle; ici $\delta_\yc$ est donné par \eqref{eq:deltaY} lorsqu'on remplace $(G,M)$ par $(G_C,M_C)$.

  On peut alors poser, en suivant la définition \ref{def:cumulant},
  \begin{align}\label{eq:e}
    e'= \exp(s\delta)  \cdot m(-\nu).
  \end{align}

  \begin{lemme}\label{lem:identite poids}
    Pour  tout  $N\in  \mathscr{P}(R)$  non vide, on a l'égalité suivante dans $\Ac_N[[s]]$
    \begin{align*}
      \sum_{\pi\in\Pi(N)}\mu(\pi)\prod_{B\in\pi}   \exp(s\delta_B) =\nu_N+\sum_{\pi\in\Pi(N)}\mu(\pi)\prod_{B\in\pi}e_B' .
    \end{align*}
  \end{lemme}

  \begin{preuve}
   D'après les propositions \ref{prop:inverse} et \ref{prop:m kappa}, l'égalité $e'= \exp(s\delta)  \cdot m(-\nu)$ implique  $\kappa(\exp(s\delta) )  =  \nu+\kappa(e')$. L'énoncé résulte alors de la définition \ref{def:cumulant}.
 \end{preuve}

Dans le lemme suivant, on généralise l'identité du lemme \ref{lem:identite poids}.

\begin{lemme}\label{lem:identite-finale}
Soit $\rho\in\Pi(R)$.  On a, dans $\Ac_R[[s]]$,
\begin{equation}\label{eq:identite-finale}
\sum_{\pi\geq\rho}\mu(\pi)\prod_{B\in\pi}\exp(s\delta_B)
=\sum_{\substack{\sigma\in\Pi(R)\\ \rho\vee\sigma=\hat 1_R}}\ \prod_{C\in\sigma}\nu_C
\ +\sum_{(U,\sigma,\tau)}\mu(\tau)\prod_{C\in\sigma}\nu_C\prod_{B\in\tau}e'_B,
\end{equation}
où la dernière somme porte sur les triplets $(U,\sigma,\tau)$ formés   de $U\not=\emptyset\in \mathscr{P}(R)$, de $\sigma\in\Pi(R\setminus U)$ et de $\tau\in\Pi(U)$  tels que:
\begin{enumerate}
\item tout bloc de $\rho\vee(\sigma\cup\tau)$ rencontre $U$ ;
\item deux blocs distincts de $\tau$ sont contenus dans deux blocs distincts de $\rho\vee( \sigma\cup\tau)$.
\end{enumerate}
\end{lemme}

\begin{preuve}
La définition \eqref{eq:e} de $e'$ implique, via  la proposition \ref{prop:m kappa}, qu'on a $\exp(s\delta)=e'\cdot m(\nu)$, c'est-à-dire que  pour toute partie $B$ de $R$, on a 
\begin{align*}
  \exp(s\delta_B)=\sum_{U_B\subset B}e'_{U_B}\ \sum_{\omega_B\in\Pi(B\setminus U_B)}\ \prod_{C\in\omega_B}\nu_C.
\end{align*}
Soit $\pi\in\Pi(R)$. On fait le produit de ces égalités sur les blocs $B$ de $\pi$. La donnée des $U_B$ et des $\omega_B$, pour $B\in\pi$, équivaut à celle de la partie $U=\cup_{B\in \pi}U_B \subset R$ et de la partition $\sigma$ de $R\setminus U$ telle que $\sigma\leq\pi|_{R\setminus U}$, obtenue comme réunion sur ${B\in \pi}$ des $\omega_B$. On obtient
\begin{align*}
  \prod_{B\in\pi}\exp(s\delta_B)=\sum_{U\subset R}\ \sum_{\substack{\sigma\in\Pi(R\setminus U)\\ \sigma\leq \pi|_{R\setminus U}}}\ \prod_{C\in\sigma}\nu_C\prod_{B\in\pi|_U}e'_B.
\end{align*}
En multipliant par $\mu(\pi)$ cette égalité et en sommant sur les $\pi\geq\rho$ et en regroupant  les termes selon $\pi|_U$, on obtient que le  membre de gauche de  \eqref{eq:identite-finale} est  égal à
\begin{align*}
  \sum_{U\subset R}\ \sum_{\sigma\in\Pi(R\setminus U)}\ \sum_{\tau\in\Pi(U)}c_\rho(U,\sigma,\tau)\prod_{C\in\sigma}\nu_C\prod_{B\in\tau}e'_B
\end{align*}
où l'on pose
\begin{align*}
  c_\rho(U,\sigma,\tau)=\sum_{\substack{\pi\geq\rho,\ \sigma\leq \pi|_{R\setminus U}\\ \pi|_U=\tau}}\mu(\pi).
\end{align*}
Calculons alors ces coefficients. On va utiliser le fait que, pour $\rho\in\Pi(R)$, la somme $\sum_{\pi\geq\rho}\mu(\pi)$ vaut $1$ si $\rho=\hat 1_{R}$ et $0$ sinon.

Supposons d'abord $U=\emptyset$. Alors $\sigma\in\Pi(R)$ et la somme porte simplement sur les $\pi\geq\rho\vee\sigma$. Le coefficient correspondant  vaut $1$ si $\rho\vee\sigma=\hat 1_{R}$ et $0$ sinon. Cela donne la première somme du membre de droite de \eqref{eq:identite-finale}.

Supposons désormais $U\neq\emptyset$ et posons $\beta=\rho\vee(\sigma\cup\tau)$. Si $\pi|_U=\tau$, tout bloc de $\tau$ est contenu dans un bloc de $\pi$. La somme qui définit $c_\rho(U,\sigma,\tau)$ porte donc sur les partitions $\pi\geq\beta$ telles que $\pi|_U=\tau$. Pour une telle partition, $\pi|_U$ est moins fine que $\beta|_U$, qui est elle-même moins fine que $\tau$. On a donc $\beta|_U=\tau$. Ainsi $c_\rho(U,\sigma,\tau)=0$ si la condition 2 n'est pas vérifiée.

Supposons la condition 2 vérifiée. Soit $\beta_U\subset\beta$ l'ensemble des blocs de $\beta$ qui rencontrent $U$. Cet ensemble  est en bijection avec $\tau$ et il est non vide. L'ensemble des partitions $\pi\geq\beta$ de $R$ s'identifie à l'ensemble $\Pi(\beta)$ des partitions de l'ensemble fini $\beta$. Dans cette identification, $\mu(\pi)$ est la valeur $\mu(\pi,\hat 1_{  \Pi(\beta)})$ de la fonction de Möbius de $\Pi(\beta)$. La condition $\pi|_U=\tau$ signifie qu'aucun bloc de $\pi$ ne contient deux éléments de $\beta_U$. Soit $\gamma\in\Pi(\beta)$ la partition dont les blocs sont $\beta_U$ et les singletons $\{b\}$ pour $b\in\beta\setminus\beta_U$. La condition est donc que $\pi\wedge\gamma$ est le plus petit élément de $\Pi(\beta)$ noté $\hat 0$. Comme $\sum_{\delta\leq\alpha}\mu(\hat 0,\delta)$ vaut $1$ si $\alpha=\hat 0$ et $0$ sinon, on a
\begin{align*}
c_\rho(U,\sigma,\tau)&=\sum_{\pi\in\Pi(\beta)}\mu(\pi,\hat 1_{  \Pi(\beta)})\sum_{\delta\leq\pi\wedge\gamma}\mu(\hat 0,\delta)
=\sum_{\delta\leq\gamma}\mu(\hat 0,\delta)\sum_{\pi\geq\delta}\mu(\pi,\hat 1_{  \Pi(\beta)}).
\end{align*}
Cette expression est nulle si $\gamma\neq\hat 1_{  \Pi(\beta)}$, c'est-à-dire si $\beta_U\neq\beta$ : c'est le cas où la condition 1 n'est pas vérifiée. Si $\beta_U=\beta$, elle vaut $\mu(\hat 0,\hat 1_{  \Pi(\beta)})=(-1)^{|\beta|-1}(|\beta|-1)!$, qui est égal à $\mu(\tau)$ puisque $|\beta|=|\tau|$. On obtient la seconde somme du membre de droite de \eqref{eq:identite-finale}.
\end{preuve}

\end{paragr}

\begin{paragr}\label{S:ofpi} L'application $\pi\in \Pi(R)\mapsto L_\pi=\prod_{B\in\pi}G_B$ induit une bijection de  $\Pi(R)$ sur $\lc^G(M)$. On pose $K_\pi=\prod_{B\in\pi}K_B$ alors $K_\pi=L_\pi(F_v)\cap K_v$. On pose aussi $\of_{\pi}=\prod_{B\in\pi}\of_B$ autrement  dit $\of_{\pi}=I_M^{L_\pi}(0)$. L'orbite $\of_\pi(F_v)$ est alors munie de la mesure produit. Tout  $U\in \of_\pi(F_v)$ définit un élément $\yc_{\pi,U}$ de $\ec_\pi$ dont la composante sur $B\in \pi$ est la  famille $(G_B,M_B)$-orthogonale $\yc_{B,U_B}$ associée à la composante $U_B$ de $U$ sur $B$. Pour $f\in \SI(\ggo(F_v))$, on note $f_\pi\in \SI(\lgo_\pi(F_v))$  le terme constant de  $f$ le long d'un élément quelconque de $\pc^G(L_\pi)$.

  On a  un accouplement bilinéaire
  \begin{align*}
     (a,f)\in   \Ac_{R}\times  \SI(\ggo(F_v)) \mapsto \bg a, f\bd
  \end{align*}
  donné,  pour $a\in \ec_\pi^*$, par
  \begin{align*}
    \bg a, f\bd=\int_{\of_\pi(F_v)}  f_\pi(U)   a(\yc_{\pi,U})\, dU.
  \end{align*}
On a déjà vu que l'intégrale converge. On étend l'accouplement à   $\Ac_{R}[[s]]\times  \SI(\ggo(F_v)) \to \CC[[s]]$ en intégrant terme à terme.

Cet accouplement permet de retrouver des constructions précédentes. Ainsi, on a
\begin{align*}
  &   \bg \nu_R, f\bd =s^{r-1} J_M^G(0,f),\\
  &  \forall \pi\in \Pi(R), \ \ \bg \prod_{B\in \pi}\nu_B, f\bd =s^{r-|\pi|} J_M^{L_\pi}(0,f_\pi).
\end{align*}

Pour $\varphi\in \Sc(\lgo_\pi(F_v))$, on pose
\begin{align*}
   \tilde Z_{\of_\pi}^{L_\pi}(\varphi,s)=\int_{\of_\pi(F_v)}  \varphi(U)   \prod_{B\in \pi}\exp(s\delta_{\yc_{B,U_B}})\, dU.
\end{align*}
Il résulte  des méthodes de la sous-section \ref{ssec:zeta} que cette intégrale  converge absolument dans un demi-plan ouvert qui contient $0$ et y définit une fonction  holomorphe de la variable  $s$. De plus, si  $\varphi$ est un  tenseur pur $\otimes_{B\in \pi} \varphi_B$, on a 
\begin{align}
\label{eq:calcul Ztilde}   \tilde Z_{\of_\pi}^{L_\pi}(\varphi,s)=  \prod_{B\in \pi } Z_{\of_B}^{G_B}(\un_v,0)^{-1} Z_{\of_B}^{G_B}(\varphi_B,s),
\end{align}
où $Z_{\of_B}^{G_B}(\varphi_B,s)$ est la fonction zêta de la  sous-section \ref{ssec:zeta}.

En particulier, la série formelle donnée par la série de Taylor de  $\tilde Z_{\of_\pi}^{L_\pi}(f_\pi,s)$ est donnée par $\bg \prod_{B\in \pi}\exp(s\delta_B), f\bd $. Dans la suite, on pourra, par abus,  identifier une fonction holomorphe au voisinage de $0$ et sa série (formelle) de Taylor.
\end{paragr}

\begin{paragr}
  Soit $B\not=\emptyset\in  \mathscr{P}(R)$. On pose $e_B=e_{M_B}^{G_B}$ où $e_{M_B}^{G_B}$ est l'élément défini dans le corollaire \ref{cor:entiere}. On a $e_B\in \ec_B^*[[s]]$. On a également défini un élément $e'_B\in \Ac_B[[s]]$, cf. § \ref{S:deux elements}.

  \begin{lemme}\label{lem:e'e}
    Soit $f\in \SI(\ggo(F_v))$. Pour tout $N\in\mathscr{P}(R)$ et tout $a\in \Ac_{R\setminus N}[[s]]$, on a
    \begin{align*}
       \bg e_N a ,  f\bd =\bg e_N' a,  f\bd
    \end{align*}
  \end{lemme}

  \begin{preuve}
    On se contente de prouver l'égalité dans le cas $N=R$,  le cas général résultant essentiellement du même calcul. Il s'agit de voir qu'on a
\begin{align*}
       \bg     e_M^G,  f\bd =\bg     e_R',  f\bd.
    \end{align*}
    On va calculer le membre de gauche en utilisant la définition du corollaire \ref{cor:entiere} et la formule de descente de la proposition \ref{prop:descente}.  Une des contributions à calculer  est donnée par l'opposé de 
    \begin{align*}
      \int_{\of(F_v)}  f(U) \sum_{Q\in\fc^G(M)}\mu_Q^G \ga_Q v_M^Q(  \yc^Q_U )  \, s^{r-r_Q} dU\\
      = \sum_{Q\in\fc^G(M)}\mu_Q^G \ga_Q   s^{r-r_Q}   \int_{\of(F_v)}   f(U)  v_M^Q(  \yc^Q_U )  \,dU\\
      = \sum_{Q\in\fc^G(M)}\mu_Q^G \ga_Q   s^{r-r_Q}   \int_{\of_{M_Q}(F_v)}   f_Q(U)  v_M^{M_Q}(  \yc^{M_Q}_U )  \,dU
          \end{align*}
          Le terme constant  $f_Q$ ne dépend que de $M_Q$. On le note $f_{M_Q}$. On obtient alors
          \begin{align*}
            \sum_{L\in \lc^G(M)}    s^{r-r_L}   \int_{\of_{L}(F_v)}   f_L(U)  v_M^{L}(  \yc^L_U )  \,dU  \times  (\sum_{Q\in \pc^G(L)}  \mu_Q^G \ga_Q  )
          \end{align*}
          L'expression entre parenthèses vaut $(-1)^{r_L-1}$ d'après le lemme \ref{lem:sum gaQ}. Finalement, en utilisant la bijection entre $\Pi(R)$ et $\lc^G(M)$, la somme ci-dessus devient
          \begin{align*}
     - \sum_{\pi\in \Pi(R)}        \bg    \prod_{B\in \pi} ( -\nu_B), f\bd =- \bg m(-\nu)_R, f\bd.
          \end{align*}
          Traitons ensuite les contributions qui dépendent de $Q\in \Fm(M)$. La donnée d'un tel $Q$ correspond au choix d'une partie $C\subsetneq R$. Posons $R'=R\setminus C$. Pour tout $\pi\in \Pi(R')$ notons $\pi_C$ la partition de $R$ obtenue lorsqu'on  rajoute $C$. Comme précédemment la contribution s'écrit (elle apparaît en fait avec le signe $-$)
          \begin{align*}
            \sum_{\pi\in \Pi(R') }       (-1)^{|\pi|-1}    s^{ |R'|-|\pi|}\int_{  \of_{\pi_C}(F_v)   }    f_{\pi_C}(U)      \exp(s\delta_{C,U_{C}})  \prod_{B\in\pi} v_B(\yc_{B,U_B}) \, dU\\
            =   - \bg    \exp(s\delta_{C,U_{C}}) m(-\nu)_{R'}, f\bd.
          \end{align*}
          De la sorte, on voit qu'on a
          \begin{align*}
            \bg     e_M^G,  f\bd &=\bg   \sum_{C \subset R}      \exp(s\delta_{C}) m(-\nu)_{R\setminus C},f\bd\\
           & = \bg    (\exp(s\delta) m(-\nu))_{R}, f\bd= \bg e'_R,f\bd.
          \end{align*}
          
  \end{preuve}
\end{paragr}

\begin{paragr}[Une formule pour les intégrales orbitales nilpotentes.] --- C'est celle qui est donnée par le théorème suivant.
  
  \begin{theoreme}\label{thm:IOP loc}
    Soit $f\in\SI(\ggo(F_v))$ et $L\in \lc^G(M)$. On a
    \begin{align*}
    \sum_{L'\in\lc(L)}\mu_{L' }^G     \tilde Z_{\of_{L'}}^{L'}(f_{L'},s)  =  s^{r_L^G}   J_L^G(\of_L,f)+ O(s^{r_L}).
    \end{align*}
  \end{theoreme}

  \begin{preuve}
    On peut écrire $L=L_\rho$ pour $\rho\in \Pi(R)$. On a alors
       \begin{align*}
    \sum_{L'\in\lc(L)}\mu_{L' }^G     \tilde Z_{\of_{L'}}^{L'}(f_{L'},s)  =   \bg   \sum_{\pi\geq\rho}\mu(\pi)\prod_{B\in\pi}\exp(s\delta_B),f \bd. 
       \end{align*}
       Le résultat est alors une conséquence de la proposition \ref{prop:accoup} ci-dessous.
  \end{preuve}
  
  \begin{proposition}\label{prop:accoup}
  Soit   $\rho\in \Pi(R)$ et $L=L_\rho\in \lc^G(M)$. On  a
  \begin{align*}
     \bg   \sum_{\pi\geq\rho}\mu(\pi)\prod_{B\in\pi}\exp(s\delta_B),f \bd=  s^{r_L^G}   J_L^G(\of_L,f)+ O(s^{r_L}).
  \end{align*}
  \end{proposition}

  \begin{preuve}
    On part de l'identité  du lemme \ref{lem:identite-finale}:
     \begin{align*}
       \sum_{\pi\geq\rho}\mu(\pi)\prod_{B\in\pi}\exp(s\delta_B)
=\sum_{\substack{\sigma\in\Pi(R)\\ \rho\vee\sigma=\hat 1_R}}\ \prod_{C\in\sigma}\nu_C
\ +\sum_{(U,\sigma,\tau)}\mu(\tau)\prod_{C\in\sigma}\nu_C\prod_{B\in\tau}e'_B;
     \end{align*}
les ensembles de sommation sont ceux indiqués   dans le lemme \ref{lem:identite-finale}. En utilisant  la bijection  entre $\lc^G(M)$ et $\Pi(R)$, on obtient que l'accouplement avec $f$ s'écrit
     \begin{align*}
       \sum_{L'\in\lc(L)   }\mu_{L'}^G   \tilde Z_{\of_{L'}}^{L'}(f_{L'},s)  =   \sum_{L''\in\lc(M)   }  s^{r_M^{L''}} J_{M}^{L''}(0,f_{L''})+\sum_{(U,\sigma,\tau)}\mu(\tau) \bg \prod_{C\in\sigma}\nu_C\prod_{B\in\tau}e'_B ,f\bd,
   \end{align*}
   où, dans le membre de droite, la première somme est prise sur les $L''\in\lc(M) $ tels que $\ago_{M}^L+\ago_M^{L''}=\ago_M^G$ et la seconde somme est comme ci-dessus. Soit $L''$ qui apparaît dans la première somme. On a donc
   \begin{align*}
     r_M^{L''}\geq r_M^G- r_M^L=r_L^G
   \end{align*}
   avec égalité si et seulement si  dans $\ago_M^G=\ago_{M}^L+\ago_M^{L''}$ la somme est directe, c'est-à-dire si et seulement si    $\ago_{L}^G\oplus\ago_{L''}^G=\ago_M^G$. En utilisant la formule de descente du corollaire  \ref{cor:desc2}, on obtient
   \begin{align*}
     \sum_{L''\in\lc(M)   }  s^{r_M^{L''}} J_{M}^{L''}(0,f_{L''})=  s^{r_L^G}J_L^G(\of_L,f)+O(s^{r_L}).
   \end{align*}

   Soit $   (U,\sigma,\tau)$ un triplet qui apparaît dans la seconde somme. Par une utilisation répétée du lemme \ref{lem:e'e}, on a
   \begin{align*}
     \bg \prod_{C\in\sigma}\nu_C\prod_{B\in\tau}e'_B ,f\bd=   \bg \prod_{C\in\sigma}\nu_C\prod_{B\in\tau}e_B ,f\bd.
   \end{align*}
   On utilise l'égalité  $\nu_C=s^{|C|-1}v_{M_C}^{G_C}$ d'une part et le corollaire \ref{cor:entiere} d'autre part. Si $B\in \tau$ est un singleton alors $e_B=0$ sinon    $e_B=O(s^{|B|})$. On peut supposer qu'aucun des $B$ n'est un singleton. On a alors 
   \begin{align*}
      \bg \prod_{C\in\sigma}\nu_C\prod_{B\in\tau}e_B ,f\bd= O( s^{|R|-|\sigma|}).
   \end{align*}
   Soit $L_1\in \lc(M)$ correspondant à la partition $\sigma\cup \tau$. Le cardinal de $\rho\vee (\sigma\cup\tau)$ est
   \begin{align*}
     |\rho\vee(\sigma \cup\tau)|=\dim(\ago_L\cap \ago_{L_1})\geq   \dim(\ago_L)+\dim(\ago_{L_1})-\dim(\ago_M)     = r_L +|\sigma|+|\tau|- |R|.
   \end{align*}
   D'autre part, les conditions du lemme \ref{lem:identite-finale} impliquent qu'on a   $|\rho\vee(\sigma \cup\tau)|=|\tau|$. L'inégalité ci-dessus entraîne qu'on a $|R|-|\sigma|\geq r_L$. Donc la contribution qu'on considère est bien $O(s^{r_L})$.
   
  \end{preuve}

\end{paragr}

\subsection{Extension au cas semi-local}\label{ssec:semiloc}

\begin{paragr}
  On reprend les notations de la sous-section \ref{ssec:une formule}. On fixe $S\subset V_F$ un ensemble fini de places.  Les constructions de la sous-section \ref{ssec:une formule} s'étendent naturellement au cas semi-local où l'on remplace le corps local $F_v$ par $F_S$ (le cas de la sous-section étant le cas particulier d'un singleton). Soit $B\subset R$ non vide. Un élément $U=(U_v)_{v\in S}\in \of_B(F_S)$ définit  une  famille $(G_B,M_B)$-orthogonale $\yc_{B,U}=\sum_{v\in S}\yc_{B,U_v}   $. Pour $\pi\in \Pi(R)$, on définit alors un élément $\yc_{\pi,U}\in \ec_\pi $ comme au § \ref{S:ofpi}.  On a  alors un accouplement bilinéaire
  \begin{align*}
     (a,f)\in   \Ac_{R}\times  \SI(\ggo(F_S)) \mapsto \bg a, f\bd
  \end{align*}
  donné,  pour $a\in \ec_\pi^*$, par
  \begin{align*}
    \bg a, f\bd=\int_{\of_\pi(F_S)}  f_\pi(U)   a(\yc_{\pi,U})\, dU,
  \end{align*}
où $f_\pi\in \SI(\lgo_\pi(F_S))$ désigne le terme constant le long d'un élément quelconque de $\pc^G(L_\pi)$ et $\of_\pi(F_S)=\prod_{v\in S}\of_\pi(F_v)$ est muni de la mesure produit.
\end{paragr}

\begin{paragr}
  Soit $Q\in \fc^G(L_\pi)$. L'intégrale orbitale  pondérée  nilpotente normalisée semi-locale est définie par 
  \begin{align}\label{eq:IOP semiloc}
    J_{L_\pi}^Q(\of_\pi,f)=      \int_{\of(F_S)}f(U)   v_{L_\pi}^Q(\Yc_U) \, dU.
  \end{align}
\end{paragr}

\begin{paragr} \label{S:zeta norm semiloc}   On définit l'intégrale zêta normalisée ainsi : pour tout $\varphi\in \Sc(\lgo_\pi(F_S))$, 
\begin{align*}
   \tilde Z_{\of_\pi}^{L_\pi}(\varphi,s)=\int_{\of_\pi(F_S)}  \varphi(U)   \prod_{B\in \pi}\exp(s\delta_{\yc_{B,U_B}})\, dU. 
\end{align*}
Il résulte de la sous-section \ref{ssec:zeta} que l'intégrale converge absolument dans un demi-plan ouvert contenant $0$ et y définit une fonction holomorphe de la variable $s$.  On dispose aussi de la fonction zêta non normalisée
\begin{align*}
     Z_{\of_\pi}^{L_\pi}(\varphi,s)=   \tilde Z_{\of_\pi}^{L_\pi}(\varphi,s)  \prod_{B\in \pi } Z_{\of_B}^{G_B}(\un_S,0).
\end{align*}
 \end{paragr}

 \begin{paragr} Le théorème  suivant admet la même preuve (qui est donc omise) que celle du théorème \ref{thm:IOP loc}.

    \begin{theoreme}\label{thm:IOP semiloc}
    Soit $f\in\SI(\ggo(F_S))$ et $L\in \lc^G(M)$. On a
    \begin{align*}
    \sum_{L'\in\lc(L)}\mu_{L' }^G     \tilde Z_{\of_{L'}}^{L'}(f_{L'},s)  =  s^{r_L^G}   J_L^G(\of_L,f)+ O(s^{r_L}).
    \end{align*}
  \end{theoreme}

  Dans bien des cas, ce théorème permet d'expliciter l'intégrale orbitale pondérée pour une fonction presque invariante. Illustrons-le avec l'exemple de la fonction unité $\un_S$. Pour cela, introduisons pour tout $b\geq 0$
    \begin{align}\label{eq:Li S}
      & L_b(s)= \log(\xi^{}_{F,S}(1+b+s)/ \xi^{}_{F,S}(1+b)) 
    \end{align}
    qu'on voit  soit  comme une fonction holomorphe  au voisinage de $s=0$ et  nulle  en ce point, soit comme une série (formelle) de Taylor dans $s\CC[[s]]$. Pour tout $C\subset R$ non vide, soit
     \begin{align}\label{eq:poids Sloc}
       w_C=  w_{(L_b)_{b\geq 0}}(m_C^-,m_C^+,|C|-1).
     \end{align}
       où $w_{(L_b)_{b\geq 0}}$ est défini en \eqref{eq:wk1k2}.

  \begin{theoreme}
    \label{thm:IOP unite}
    On a
    \begin{align}
      J_M^G((0),\un_S)=\sum_{\tc} \prod_{C\in\tc}w_C,
     \end{align}
     où la  somme  porte sur les hyperarbres  $\tc$  sur $R$. 
     \end{theoreme}

  \begin{remarque}\label{rq:IOP unite}
    Si $R$ est un singleton, alors l'intégrale orbitale pondérée  est simplement $\un_S(0)=1$ et le second membre est réduit à l'hyperarbre vide et le produit associé vaut $1$ par convention. Il est clair que la formule ci-dessus permet grâce à la formule de descente (ou plutôt sa variante évidente sur $F_S$) de calculer toutes les intégrales orbitales nilpotentes $J_L^G(\of',\un_S)$ avec $L\in \lc(M)$ et $\of'$ orbite nilpotente dans $\lgo$ (on renvoie le lecteur également au  lemme \ref{lem:new def IOP}).
  \end{remarque}

  \begin{preuve} Le théorème \ref{thm:IOP semiloc} pour $L=M$ se traduit par
    \begin{align}\label{eq:asym pi}
      \sum_{\pi\in \Pi(R)}\mu(\pi)   \prod_{B\in \pi} \exp(\La_B(s)) =s^{|R|-1}     J_M^G((0),\un_S) + O(s^{|R|}).
    \end{align}
    où l'on pose $\La_B(s)=\sum_{y\in Y_B} L_{b_y}(j_ys)$ suivant \eqref{eq:LaB}. En effet, il résulte de la proposition \ref{prop:zeta unv} qu'on a $\tilde Z_{\of_\pi}^{L_\pi}(\un_S,s)= \prod_{B\in \pi} \exp(\La_B(s)) $. La formule de la proposition \ref{prop:zeta unv} ne fait pas apparaître les éléments de jambe $j_y$ nulle: on peut les rajouter dans l'intégrale normalisée car leur contribution (multiplicative) est égale à $1$. En utilisant la fonction $\varphi_B$ définie en \eqref{eq:phiB}, on a
    \begin{align*}
      \exp(\La_B(s)) =\prod_{\emptyset\not=C \subset B} \exp(\varphi_C(s)).
    \end{align*}
    On peut utiliser le lemme \ref{lem:asym phi} pour évaluer $\varphi_C$ modulo $s^{|C|}$. Il en résulte qu'on peut appliquer le lemme \ref{lem:hypertree} assertion 2 ce qui donne
    \begin{align*}
       \sum_{\pi\in \Pi(R)}\mu(\pi)   \prod_{B\in \pi} \exp(\La_B(s)) =s^{|R|-1} \sum_{\tc} \prod_{C\in\tc}w_C + O(s^{|R|}),
    \end{align*}
    où l'on  somme   sur les hyperarbres  $\tc$  sur $R$.   Il suffit de comparer à \eqref{eq:asym pi} pour avoir le résultat.
    
  \end{preuve}
 \end{paragr}

\section{Intégrales tronquées de séries d'Eisenstein}\label{sec:Eis}

\subsection{Des troncatures}\label{ssec:tronc}

\begin{paragr}
Soit $n\geq 1$.  On rappelle dans cette sous-section les troncatures d'Arthur pour le groupe $G=G_n$  (en fait pour un paramètre $T$ légèrement plus général, version qu'on peut trouver dans \cite{suvta} ou dans \cite[§§ 2.4, 2.5]{IRTF}) et une variante considérée dans \cite{suvta}.
\end{paragr}

\begin{paragr} Soit $T\in \overline{\ago_B^{+}}$. Pour tout  $g\in G(\AAA)$, on définit
\begin{align}\label{eq:FQ}
  F^G(g,T)=\sum_{P\in \fc^G(B)} \eps_P^G \sum_{\delta \in P(F)\back G(F)} \hat{\tau}_P^G(H_P(\delta g)-T).
\end{align}

La somme est à support fini et $F^G(\cdot,T)$ définit une application sur $G(F) Z_G(\AAA)\back G(\AAA)/K$ à valeurs dans $\{0,1\}$. 
\end{paragr}

\begin{paragr}\label{S:EG} L'espace $\ago_B^*$ est de dimension $n$ et il est engendré par les caractères $(e_i^*)_{1\leq i \leq n}$ associés aux coefficients diagonaux. Les éléments de $\Delta_B$ sont alors  les $\al_i=e_i^*-e_{i+1}^*$ pour $1\leq i<n$. Soit $g\in G(\AAA)$. On définit un point $T_g\in \ago_B^{G}$ par la condition
\begin{align}\label{eq:Tg}
 \forall 1\leq i<n,\   \bg\al_i,T_g\bd=-\log |\det(g)|_\AAA\,\delta_{i,n-1}
\end{align}
où l'on introduit dans le membre de droite le symbole de Kronecker. Soit $\chi_G$ la fonction caractéristique des $g\in G(\AAA)$ tels que $|\det(g)|_\AAA\leq 1$. C'est encore la fonction caractéristique des $g\in G(\AAA)$ tels que $T_g\in \overline{\ago_B^{+}}$. On pose alors
\begin{align*}
  E^G(g)=\chi_G(g)\,F^G(g,T_g).
\end{align*}

\begin{lemme}
  La fonction $E^G$ est la fonction éponyme introduite en \cite[(3.2.1)]{suvta}. 
\end{lemme}

\begin{preuve} Soit $g\in G(\AAA)$ tel que $|\det(g)|_\AAA\leq 1$. Pour tout sous-groupe parabolique standard maximal  $P$ de type $(r,n-r)$, on écrit $\varpi_P=r^{-1}\sum_{i=1}^r e_i^*$ et $\varpi_G=n^{-1}\sum_{i=1}^n e_i^*$. Alors $\varpi_P-\varpi_G$ est l'unique poids dans $\hat\Delta_P$ à un coefficient strictement positif près. 
  Il résulte assez facilement de la formule \eqref{eq:FQ} que $F^G(g,T_g)=1$ si et seulement si pour tout  sous-groupe parabolique standard maximal $P$ et tout $\delta\in G(F)$ on a
  \begin{align*}
           \bg \varpi_P-\varpi_G , H_P(\delta g)-T_g\bd \leq 0.
  \end{align*}
  On vérifie qu'on a $\bg \varpi_G , H_P(\delta g) \bd=  \bg \varpi_G , H_G( g) \bd=  -\bg \varpi_P-\varpi_G ,  T_g\bd$.  Ainsi  $F^G(g,T_g)=1$  si et seulement si pour tout  sous-groupe parabolique standard maximal $P$ et tout $\delta\in G(F)$ on a   $\bg \varpi_P , H_P(\delta g)\bd \leq 0$. On conclut alors par  \cite[corollaire 3.5.1]{suvta}. 
\end{preuve}
\end{paragr}

\subsection{Séries d'Eisenstein}\label{ssec:Eis}

\begin{paragr}[Série d'Eisenstein et opérateurs d'entrelacement.] --- \label{S:Eis}
  Soit $m\geq 1$ un entier. 

  Pour $\la\in\ago_{B_m,\CC}^*$, on pose
\begin{align*}
  \ec^m(g,\la)=\sum_{\delta\in B_m(F)\back G_m(F)}\exp\bg2\rho_{B_m}+\la,H_{B_m}(\delta g)\bd,
\end{align*}
où $\rho_{B_m}=\rho_{B_m}^{G_m}$.  Cette série converge pour  $\Re(\la)\in\ago_{B_m}^{G_m,*,+}$.  La série $\ec^m(g,\la)$ admet un prolongement méromorphe à $\ago_{B_m,\CC}^*$. Au voisinage d'un point $\la_0$ dont la partie réelle $\Re(\la_0)$ est adhérente au domaine de convergence, les  seules singularités sont  simples et portées par  les hyperplans $\bg\la,\al^\vee\bd=0$ passant par $\la_0$ pour $\al\in \Delta_{B_m}$. Plus généralement, pour $Q\in \fc^{G_m}(B_m)$ et $\la\in \ago_Q^*$, on définit 
\begin{align*}
    \ec_Q^m(\la,g)=\sum_{\delta\in Q(F)\back G_m(F)}\exp\bg2\rho_Q+\la,H_Q(\delta g)\bd .
\end{align*}
\end{paragr}

\begin{paragr} \label{S:rappelsEis} 
Soit $W=W^{G_m}$. Pour $w\in W$, on introduit
\begin{align*}
  M(w,\la)=\prod_{\substack{\al\in \Sigma_{B_m}\\ w \al<0}}\frac{\xi_F(\bg\la+\rho_{B_m},\al^\vee \bd)}{\xi_F(\bg\la+\rho_{B_m},\al^\vee \bd+1)},
\end{align*}
où la positivité est relative au sous-groupe de Borel $B_m$. D'après la formule de Gindikin-Karpelevich, c'est le scalaire par lequel agit l'opérateur d'entrelacement associé à $w$  sur les vecteurs sphériques. On introduit l'action affine de $W$ sur $\ago_{B_m,\CC}^*$ 
$$w\cdot\la=w(\la+\rho_{B_m})-\rho_{B_m}.$$
\end{paragr}

\begin{paragr} Soit $Q\in \fc^{G_m}(B_m)$. Soit $\la_0\in\ago_{Q,\CC}^*$ tel que $\Re(\bg  \la_0,\al^\vee\bd)>0$ pour tout $\al\in \Delta_{B_m}\setminus  \Delta_{B_m}^Q$. On a 
\begin{align}\label{eq:lim eis}
  \lim_{\la\to\la_0}\ \theta_{B_m}^Q(\la)\,\ec^m(g,\la)=  \frac{v_1^{m}}{v_Q} \ec_Q^m(\la_0,g)
\end{align}
où la limite est prise sur les $\la\in \ago_{B_m,\CC}^*$ dans la zone de convergence de $\ec^m(g,\la)$.
\end{paragr}

\subsection{Calcul d'intégrales tronquées de séries d'Eisenstein}\label{ssec:ITEis}

\begin{paragr}\label{S:ITEis}
  On continue avec les notations de la sous-section précédente. Soit $(e_1,\ldots,e_m)$ la base de $\ago_{B_m}$ duale de la base $(e_1^*,\ldots,e_m^*)$ donnée par les coordonnées  d'une matrice diagonale. On a introduit au § \ref{S:EG} une fonction $E^{G_m}$.

  \begin{theoreme}\label{thm:thetaB}
  Soit $\la\in \ago_{B_m,\CC}^*$ tel que $\Re(\la)\in \ago_{B_m}^{G_m,*,+}$ et $\Re(\bg \la,e_m\bd )>0$.  L'intégrale
  \begin{align*}
      \Theta_{B_m}(\la)=\int_{[{G_m}]}E^{G_m}(g)\,\ec^m(g,\la)\,dg
  \end{align*}
  converge absolument. De plus, on a
  \begin{align}\label{eq:thetaB}
    \Theta_{B_m}(\la)=v_1^m\sum_{w\in W}\frac{M(w,\la)}{\bg w\cdot\la,e_m\bd\ \theta_{B_m}^{G_m}(w\cdot\la)} ,
  \end{align}
  où $v_1$ est défini en \eqref{eq:vm}.  En particulier, $\Theta_{B_m}$ se prolonge en une fonction méromorphe sur  $\ago_{B_m,\CC}^*$.
\end{theoreme}

\begin{preuve}
Par définition de $E^{G_m}$, on a
  \begin{align*}
    \int_{[{G_m}]}E^{G_m}(g)\,\ec^m(g,\la)\,dg&= \int_{[{G_m}]}\chi_{G_m}(g) F^{G_m}(g,T_g)\,\ec^m(g,\la)\,dg\\
    &= \int_{A_{G_m}^\infty}  \chi_{G_m}(a)     \exp(\bg \la_{G_m},H_{G_m}(a)\bd )\int_{[{G_m}]^1} F^{G_m}(g,T_a)\,\ec^m(g,\la^{G_m} )\,dg da.
  \end{align*}
  L'intégrale intérieure est le calcul d'une intégrale tronquée de série d'Eisenstein qu'on peut interpréter comme le produit scalaire de la série d'Eisenstein avec la fonction de troncature $F^{G_m}(\cdot,T_a)$. Ce calcul est classique. Rappelons-en les grandes lignes. On introduit pour tout $T\in  \overline{\ago_{B_m}^{+}}$ l'opérateur de troncature d'Arthur $\La^T$, cf. \cite{ar2}.  La définition \eqref{eq:FQ} se traduit par l'égalité  
 \begin{align*}
\forall g\in {G_m}(\AAA), \forall T\in  \overline{\ago_{B_m}^{+}}\ \     F^{G_m}(g,T)=(\La^{T} 1)(g), 
  \end{align*}
  où $1$ est la fonction constante égale à $1$. Notons que, pour tout  $a\in A_{G_m}^\infty$, on a $\chi_{G_m}(a)=1$ si et seulement si  $T_a\in \overline{\ago_{B_m}^{+}}$. En outre, $\La^{T}$ est un opérateur auto-adjoint pour le produit scalaire (il suffit de reprendre   \cite[lemme 1.3]{ar2} pour avoir l'énoncé pour  tout $T\in  \overline{\ago_{B_m}^{+}}$). Ainsi, on obtient, pour tout  $a\in A_{G_m}^\infty$ tel que  $\chi_{G_m}(a)=1$,

  \begin{align*}
    \int_{[{G_m}]^1} F^{G_m}(g,T_a)\,\ec^m(g,\la^{G_m} )\,dg& =\int_{[{G_m}]^1} (\La^{T_a}1)(g) \,\ec^m(g,\la^{G_m} )\,dg\\
                                               &=\int_{[{G_m}]^1} (\La^{T_a}\ec^m)(g,\la^{G_m} )\,dg\\
    &=v_1^m \sum_{w\in W}\frac{M(w,\la^{G_m})\,e^{\bg w\cdot\la^{G_m},T_a\bd}}{\theta_{B_m}^{G_m}(w\cdot\la^{G_m})}.
  \end{align*}
  Ce dernier calcul résulte immédiatement du calcul explicite de $(\La^{T_a}\ec^m)(g,\la^{G_m} ) $ tel qu'on peut le trouver dans \cite[lemme 15.2]{Ar-intro}.  Soit $(\varpi_i^\vee)_{1\leq i\leq m-1}$ l'ensemble des copoids duaux des racines simples $(\al_i)_ {1\leq i\leq m-1}$. On a
  \begin{align*}
    \bg w\cdot\la^{G_m},T_a\bd&= \sum_{i=1}^{m-1}  \bg w\cdot\la^{G_m},\varpi_i^\vee\bd \bg \al_i,T_a\bd\\
    &= -\bg w\cdot\la^{G_m},\varpi_{m-1}^\vee\bd \log|a^m|_\AAA.
  \end{align*}
  Il s'ensuit  qu'on a 
  \begin{align*}
    \bg \la_{G_m},H_{G_m}(a)\bd + \bg w\cdot\la^{G_m},T_a\bd&=   \bg \la_{G_m},H_{G_m}(a)\bd  -\bg w\cdot\la^{G_m},\varpi_{m-1}^\vee\bd \log|a^m|_\AAA\\
    &= \bg w\cdot\la, e_m\bd \log|a^m|_\AAA.
  \end{align*}
  Il est alors facile de conclure.

\end{preuve}
\end{paragr}

\begin{paragr}
  Pour tout $\la\in \ago_{B_m,\CC}^*$, on pose
  \begin{align*}
    \tilde\Theta_{B_m}(\la)= (v_1)^{-m }\bg \la,e_m\bd \theta_{B_m}(\la) \Theta_{B_m}(\la).
  \end{align*}

  \begin{lemme}\label{lem:tildetheta}
    \begin{enumerate}
    \item     La fonction $\tilde\Theta_{B_m}$ est  holomorphe au voisinage de $\la=0$.
    \item  On identifie $\ago_{B_{m-1},\CC}^*$ à l'hyperplan de  $\ago_{B_{m},\CC}^*$ défini par $\bg \la,e_m\bd=0$. Pour tout $\la\in \ago_{B_{m-1},\CC}^*$, on a 
      \begin{align}\label{eq:restriction}
          \tilde\Theta_{B_m}(\la)=\tilde\Theta_{B_{m-1}}(\la).
      \end{align}
      En particulier, $\tilde\Theta_{B_m}(0)=1$.
    \end{enumerate}
  \end{lemme}

  \begin{preuve}
1.    Soit  $w\in W$. En utilisant la formule \eqref{eq:thetaB} pour $\Theta_{B_m}(\la)$, on voit qu'il suffit de prouver que la fonction
    \begin{align*}
      \la\mapsto M(w,\la) \frac{\bg \la,e_m\bd \theta_{B_m}(\la) }{\bg w\cdot\la,e_m\bd\ \theta_{B_m}^{G_m}(w\cdot\la)}
    \end{align*}
    est holomorphe au voisinage de $\la=0$. Comme le produit
    \begin{align*}
      \left( \prod_{\al\in \Delta_{B_m}, w\al<0} \bg \la,\al^\vee\bd \right) M(w,\la) 
    \end{align*}
 est    holomorphe au voisinage de $\la=0$, il reste à vérifier l'holomorphie au voisinage de $0$  du  produit
      \begin{align}\label{eq:fract}
      \frac{\bg \la,e_m\bd \prod_{\substack{\al\in \Delta_{B_m}\\ w\al>0}} \bg \la,\al^\vee\bd }{ \bg w\cdot\la,e_m\bd\ \theta_{B_m}^{G_m}(w\cdot\la) }.
      \end{align}
      Considérons les singularités du dénominateur au voisinage de $0$. Tout d'abord le facteur  $\bg w\cdot\la,e_m\bd$ s'annule en $\la=0$ si et seulement si $ \bg w\rho_{B_m} -\rho_{B_m}  ,e_m\bd=0$ c'est-à-dire $w(m)=m$ (en identifiant $w$ à un élément du groupe symétrique $\SG_m$). Mais alors on a $\bg w\cdot\la,e_m\bd=  \bg \la,e_m\bd$ et ce facteur apparaît aussi au numérateur. Soit $\al\in\Delta_{B_m}$. Le facteur $\bg w\cdot\la,\al^\vee\bd=\bg\la+\rho_{B_m},w^{-1}\al^\vee\bd-1$ s'annule en $\la=0$ si et seulement si $w^{-1}\al\in  \Delta_{B_m}$. Dans ce cas, on a  $\bg w\cdot\la,\al^\vee\bd=\bg \la, w^{-1}\al^\vee\bd $ et ce facteur est présent au numérateur. 

      2. Soit  $w\in W$. Si $w(m)\not=m$ alors le quotient \eqref{eq:fract} s'annule sur l'hyperplan $\bg \la,e_m\bd=0$ et le terme associé à $w$ dans la formule \eqref{eq:thetaB} ne contribue pas à   $\tilde\Theta_{B_m}(\la)$ pour  $\la\in \ago_{B_{m-1},\CC}^*$. Supposons désormais qu'on a  $w(m)=m$. En numérotant les racines dans $\Delta_{B_m}$ comme au § \ref{S:EG}, on voit que, pour tout $\la\in \ago_{B_{m-1},\CC}^*$,
      \begin{align*}
        \theta_{B_m}(\la)=  \theta_{B_{m-1}}(\la)  \bg \la,\al_{m-1}^\vee\bd=  \theta_{B_{m-1}}(\la)  \bg \la,e_{m-1}\bd.
      \end{align*}
      Les restrictions à $A_{m-1}$ des racines $\al\in \Sigma_{B_m}$ telles que $w\al<0$ sont les racines $ \be\in \Sigma_{B_{m-1}}$ telles que $w\be<0$. Notons que pour les racines $\al$ dans   $\Sigma_{B_{m-1}}$, on a $\bg \rho_{B_m},\al^\vee\bd= \bg \rho_{B_{m-1}},\al^\vee\bd$. Il s'ensuit que, pour tout $\la\in \ago_{B_{m-1},\CC}^*$,  le facteur $M(w,\la)$ est le même pour $G_m$ et $G_{m-1}$. De même, on a, pour tout $\la\in \ago_{B_{m-1},\CC}^*$, 
            \begin{align*}
        \theta_{B_m}(w\cdot \la)=  \theta_{B_{m-1}}(w\cdot \la)  (\bg w\cdot \la,e_{m-1}\bd  - \bg w\cdot \la,e_{m}\bd )= \bg w\cdot \la,e_{m-1}\bd     \theta_{B_{m-1}}(w\cdot \la)  
      \end{align*}
      car $\bg w\cdot \la,e_{m}\bd =\bg \la, e_m\bd+ \bg \rho_{B_m}, w^{-1}e_m-e_m\bd=0$. On a ainsi obtenu \eqref{eq:restriction}.

      Il est clair qu'on a $\tilde\Theta_{B_1}(\la)=1$. Par récurrence, on obtient  $\tilde\Theta_{B_m}(0)=1$.
    \end{preuve}
\end{paragr}

\subsection{Calcul des $\Theta_\of$}\label{ssec:Thetaof}

\begin{paragr}
  On rappelle que $n\geq 1$ est un entier et $G=G_n$. Soit  $\of$  une orbite nilpotente dans $\ggo(F)$. Soit $d_i$ la multiplicité du bloc de taille $i$ dans la décomposition de Jordan de $\of$ et $r=\max\{j\mid d_j\not=0\}$. Soit $R$ l'ensemble des lignes du diagramme de Young $Y_\of$. Pour tout $x\in R$, soit $m_x$ la longueur de la ligne correspondante. La plus grande ligne est de longueur  $m=\sum_{i=1}^r d_i$. 

Soit $P$ le sous-groupe parabolique standard de $G_m$ de type $(d_r,d_{r-1},\ldots, d_1)$. On écrit un élément $x\in M_P$ sous la forme $(x_r,x_{r-1},\ldots,x_1)$ avec $x_i\in G_{d_i}$. Soit $\la_P\in \ago_P^*$ tel que  pour tout $x\in M_P(\AAA)$ on ait
\begin{align*}
  \exp(\bg \la_P,H_P(x)\bd)= \prod_{i=1}^r |\det(x_i)|^{i}_\AAA.
\end{align*}
Introduisons la base de $\ago_{B_m}^*$ donnée par $(\det_{[i]})_{1\leq i \leq m}$ où,  pour $1\leq i \leq m$, on pose $\det_{[i]}=e_1^*+e_2^*+\ldots+e_i^*$. On voit alors qu'on a $\la_P=\sum_{x\in R}   \det_{[m_x]}$.

   Suivant \cite[section 7]{suvta}, on introduit,  pour $s\in  \CC_{>0}$,
  \begin{align}\label{eq:Thetao}
    \Theta_\of(s)=\Theta_\of^{G_n}(s)=\int_{[G_m]} E(g) \ec_P^m(s\la_P,g) \, dg
  \end{align}
L'intégrale converge absolument  pour $s\in  \CC_{>0}$ et définit sur cet ouvert une fonction holomorphe (\cite[proposition 7.2.1]{suvta}).

\begin{theoreme}\label{thm:Thetao}
  Pour $s\in \CC_{>0}$, on a
 \begin{align*}
       \Theta_\of(s)=v_P    \left(\prod_{i, \ell_{i}\not=0} \ell_{i}\right)^{-1}   s^{-t}  \tilde\Theta_{B_m}(s\la_P),
  \end{align*}
  où $\ell_{i}$ est le nombre de lignes de longueur $i$ dans le diagramme $Y_{\of}$ et $t$ est le nombre de longueurs de lignes distinctes. Notons que $t$ est  aussi  le nombre d'entiers $j$ tels que $d_j\not=0$.

  En particulier, la fonction   $s^{t}   \Theta_\of(s)$ se prolonge en une fonction holomorphe dans un voisinage de $0$ et   non nulle en ce point.
\end{theoreme}

\begin{preuve} Comme il s'agit de fonctions méromorphes, on montre l'égalité dans un voisinage de $0$. Soit $s\in \CC_{>0}$ dans un voisinage de $0$. En utilisant \eqref{eq:lim eis} et la décomposition à l'\oe uvre dans la preuve de \cite[proposition 7.2.1]{suvta}, on montre l'égalité suivante,
  \begin{align*}
    \Theta_\of(s)= \frac{v_P}{v_1^m}\lim_{\eps\to 0} \theta_{B_m}^P(\eps) \Theta_{B_m}(s\la_P+\eps),
  \end{align*}
  où la limite est prise sur les $\eps\in \ago_{B_m,\CC}^{P,*}$ tels que $\Re(\eps)\in \ago_{B_m}^{P,*,+}$. On suppose que  $\tilde\Theta_{B_m}(\la)$ est holomorphe au voisinage de $s\la_P$ (ce qui vaut dès que le voisinage de $0$ dans lequel $s$ est pris est assez petit).  Il s'ensuit qu'on a
  \begin{align*}
      \Theta_\of(s)= v_P \frac{\tilde\Theta_{B_m}(s\la_P)}{ \bg s\la_P,e_m\bd     \prod_{\al\in \Delta_{B_m}\setminus \Delta_{B_m}^P}  \bg s\la_P,   \al^\vee\bd}.
  \end{align*}
  Le théorème s'ensuit vu que $\tilde\Theta_{B_m}(s\la_P)$ est holomorphe au voisinage de $0$ de valeur $1$ en $0$, cf. lemme \ref{lem:tildetheta}.  Les constantes annoncées viennent des calculs suivants.  On a $\bg \det_{[k]},\alpha_i^\vee\bd=\delta_{ik}$ pour $i<m$ et $\bg\det_{[k]},e_m\bd=\delta_{km}$. Donc $\bg\lambda_P,\alpha_i^\vee\bd=\ell_i$  et $\bg\lambda_P,e_m\bd=\ell_m$.

  \end{preuve}
\end{paragr}

\begin{paragr}
  Finalement, on pose
  \begin{align}\label{eq:tildeTheta}
    \tilde \Theta_\of(s)=s^t \Theta_\of(s)/ \lim_{s\to 0}s^t \Theta_\of(s)=\tilde\Theta_{B_m}(s \sum_{x\in R} \det\!_{[m_x]}).
  \end{align}
  La première égalité est une définition alors que la seconde résulte du théorème \ref{thm:Thetao} et de l'égalité $\tilde\Theta_{B_m}(0)=1$, cf. lemme \ref{lem:tildetheta}.

  \begin{remarque}\label{rq:permanence}
      On peut remplacer $\tilde\Theta_{B_m}$ par $\tilde\Theta_{B_k}$ pour $k\geq m$ comme il résulte du lemme \ref{lem:tildetheta} assertion 2. 
    \end{remarque}
    
  Comme on a  $\tilde \Theta_\of(0)=1$, le logarithme $\log(\tilde \Theta_\of(s))$ est bien défini   dans un voisinage de $0$. Pour toute partie $B\subset R$, soit $Y_B$ le diagramme de Young formé des lignes dans $B$. Soit  $\of_B$ l'orbite associée à $Y_B$.

  \begin{proposition}\label{prop:somme alt}
    Pour $s$ dans un voisinage de $0$ dans $\CC$, on  a 
    \begin{align}\label{eq:a estimer}
      \sum_{B\subset R, B\not=\emptyset}(-1)^{|R\setminus B|} \log\Big( \tilde \Theta_{\of_B}(s)\Big)=O(s^{|R|}).
    \end{align}
  \end{proposition}

  \begin{preuve} Soit  $\varphi$  une fonction holomorphe  au voisinage de $0$ dans $\ago_{B_m,\CC}^*$ telle que $\varphi(0)=0$.  On va montrer que $\varphi$ vérifie
      \begin{align}\label{eq:estim phi}
      \sum_{B\subset R}(-1)^{|R\setminus B|} \varphi(s \sum_{x\in B} \det\!_{[m_x]})=O(s^{|R|}).
      \end{align}
      En appliquant à $\varphi=\log\circ  \, \tilde\Theta_{B_m}$, on aura  la proposition vu que, compte tenu de la remarque \ref{rq:permanence}  et l'égalité  $\tilde\Theta_{B_m}(0)=1$, le membre de gauche de     \eqref{eq:a estimer}    se réécrit
       \begin{align*}
      \sum_{B\subset R} (-1)^{|R\setminus B|}  \log\Big( \tilde\Theta_{B_m}(s \sum_{x\in B} \det\!_{[m_x]})\Big).
       \end{align*}
       Pour $t=(t_x)_{x\in R}\in\CC^R$ voisin de $0$, on pose $F(t)=\varphi\Big(\sum_{x\in R}t_x\det\!_{[m_x]}\Big)$. C'est une fonction holomorphe au voisinage de $0$ dans $\CC^R$ dont on note  $\sum_{\alpha\in\NN^R}c_\alpha\,t^\alpha$, avec $ t^\alpha=\prod_{x\in R}t_x^{\alpha_x}$, le développement de Taylor. Le membre de gauche de \eqref{eq:estim phi}  s'écrit
       \begin{align*}
         \sum_{B\subset R}(-1)^{|R\setminus B|}F(s1_B)=\sum_{\alpha\in\NN^R}c_\alpha\,s^{|\alpha|}\sum_{\mathrm{supp}(\alpha)\subset B\subset R}(-1)^{|R\setminus B|}.
       \end{align*}
où $1_B\in \CC^R$ est la fonction indicatrice de $B$, $|\alpha|=\sum_{x\in R}\alpha_x$ et $\mathrm{supp}(\alpha)=\{x\in R\mid\alpha_x\not=0 \}$. On a utilisé le fait que le monôme $t^\alpha$ vaut $s^{|\alpha|}$ en $t=s1_B$ si $\mathrm{supp}(\alpha)\subset B$ et $0$ sinon. La somme intérieure est nulle sauf si $R=\mathrm{supp}(\alpha)$ auquel cas on a $|\alpha|\geq|R|$. Le résultat s'ensuit.
\end{preuve}
\end{paragr}

\section{Théorie globale}\label{sec:theorie glob}

\subsection{La contribution d'une classe nilpotente dans la formule des traces}\label{ssec:contrib nil}

\begin{paragr}
  Soit $n\geq 1$ et $G=G_n$. On fixe $\of$ une orbite nilpotente dans $\ggo$.
\end{paragr}

\begin{paragr} Soit $f\in \Sc(\ggo(\AAA))$. Pour tout sous-groupe parabolique standard $P$ de $G$, soit
  \begin{align*}
      k_{P,\of}(f,g)=\sum_{X\in \mgo_P(F), I_P^G(X)=\of} \int_{\ngo_P(\AAA)} f(g^{-1}(X+U)g)\, dU,
  \end{align*}
  où l'on note $I_P^G(X)$ l'induite de la $M_P$-orbite de $X$ (cf. § \ref{S:LS}). La mesure de Haar sur $\ngo_P(\AAA)$ est celle considérée au  § \ref{S:mes Lie}.

 Soit 
\begin{equation}
  \label{eq:kflat}
k^\flat_\of(f,g)=\sum_{P\in \fc^G(B)} \eps_P^G  \sum_{\delta \in P(F)\back G(F)} \hat{\tau}_P(H_P(\delta g)) k_{P,\of}(f,\delta g)
\end{equation}
 On introduit alors l'intégrale absolument convergente (cf. \cite[théorème 3.2.2]{cuft} et \cite[théorème 4.4.2]{suvta})
  \begin{align}
  \label{eq:Jof}
  J_\of(f)=\int_{[G]^1 } k^\flat_\of(f, g)\, dg.
  \end{align}
\end{paragr}

\begin{paragr}
  Le but de cette section est d'établir le développement de $J_\of(f)$ en termes d'intégrales orbitales pondérées nilpotentes semi-locales et de coefficients \emph{explicites}.
\end{paragr}

\subsection{Intégrales zêta globales}\label{ssec:zetaglob}

\begin{paragr} Soit $\of$ une orbite nilpotente dans $\ggo$. Soit $f\in \Sc(\ggo(\AAA))$. Pour $s\in \CC$, on définit l'intégrale zêta globale associée à $\of$  par
  \begin{align}\label{eq:zetaglob}
    Z_{\of}^G(f,s)=\int_{G_X(\AAA)\back G(\AAA)  } f(\Ad(g^{-1})X) \exp(s\delta_{\yc_g})\, dg^*,
  \end{align}
  où  $dg^*$ est la mesure quotient et $\delta_{\yc_g}$ est le réel associé par \eqref{eq:deltaY} à la famille $(G,M)$-orthogonale
  \begin{align*}
   \yc_g= \sum_{v\in V_F} \yc_{g_v}
  \end{align*}
  où   $\yc_{g_v}$ est la famille introduite en  \eqref{eq:Yg}. Notons que si $g_v\in K_v$ alors  la famille   $\yc_{g_v}$ se réduit à la famille nulle ; en particulier, la somme ci-dessus est finie.

\begin{proposition}\label{prop:cvglob}
  L'intégrale $Z^G_{\of}(f,s)$ converge absolument pour
\begin{align*}
    \Re(s)>-\min_{\substack{1\leq i<j\leq r\\ d_j\neq0}}\frac{d_i+\ldots+d_{j-1}}{j-i}.
  \end{align*}
et définit sur ce domaine une fonction holomorphe. De plus, elle coïncide avec la fonction éponyme de \cite[§ 8.3]{suvta}.
\end{proposition}

  \begin{remarque}
Le minimum ci-dessus est nul dès qu'il existe $i<r$ pour lequel on a  $d_i=0$ (par exemple pour l'orbite régulière). Dans tous les cas, l'intégrale converge sur $\CC_{>0}$. Si $f$ est un tenseur pur de fonctions locales, alors $Z^G_{\of}(f,s)$ est un produit eulérien, convergeant sur le domaine de la proposition \ref{prop:cvglob},  d'intégrales zêta locales.
\end{remarque}

\begin{preuve}
   Elle est similaire à la preuve du cas local, à savoir la proposition \ref{prop:cvloc}. On se ramène à la variante globale de l'assertion 2 de  la proposition \ref{prop:cvloc}, cette variante étant  l'égalité de  $Z^G_{\of}(f,s)$  avec la construction  de \cite[§ 8.3]{suvta}. La différence de domaine de convergence par rapport au cas local est que, dans le cas global,  $|\det X|_\AAA^s$ est localement intégrable sur $\mathfrak{gl}(m,\AAA)$ si et seulement si $\Re(s)>0$ (cf. \cite{GJ} ou \cite{scuft} § 10.2). 
\end{preuve}

\end{paragr}

\begin{paragr} Soit $S\subset V_F$ un ensemble fini. On peut généraliser la construction en remplaçant $\AAA$ par $\AAA^S$,  $G$ par un sous-groupe de Levi semi-standard $L$ et $\of$ par $\of'$ orbite nilpotente dans $\lgo$. On pose alors pour $f\in \Sc(\lgo(\AAA^S))$
     \begin{align}\label{eq:zetaglob 2}
    Z_{\of'}^L(f,s)=\int_{L_{X'}(\AAA^S)\back L(\AAA^S)  } f(\Ad(l^{-1})X') \exp(s\delta_{\yc_l})\, dl^*,
   \end{align}
   où l'on écrit $L=\prod_{i=1}^k G_{n_i}$ et $\of'=\prod_{i=1}^k\of_i$. Pour chaque bloc $G_{n_i}$, on dispose d'un représentant $X_i'$ de $\of_i$ défini comme dans la sous-section \ref{ssec:rappel scuft} ainsi que d'un sous-groupe de Levi $M_i\subset G_{n_i}$, cf. § \ref{S:M}. On note $X'=(X'_i)_{1\leq i \leq k}\in \lgo$. On écrit  $l=(l_i)_{1\leq i \leq k}\in L(\AAA^S)=\prod_{i=1}^k G_{n_i}(\AAA^S)$. On pose
   \begin{align*}
     \delta_{\yc_l}=\sum_{i=1}^k \delta_{\yc_{l_i}},
   \end{align*}
   où $\yc_{l_i}=\sum_{v\in V_F\setminus S} \yc_{l_{i,v}} $ et $\yc_{l_{i,v}} $ est la famille $(G_{n_i},M_i)$-orthogonale introduite en  \eqref{eq:Yg}.  Là encore, cette intégrale converge au moins pour $s\in \CC_{>0}$ et y définit une fonction holomorphe de la variable $s$.
\end{paragr}

\begin{paragr} La proposition suivante  résulte aisément de la proposition \ref{prop:zeta unv}.
  
  \begin{proposition}\label{prop:zeta unS}
Soit $S\subset V_F$ un ensemble fini de places.     Pour toute orbite nilpotente $\of$  de $\ggo$ et tout $s\in\CC_{>0}$, on a
     \begin{align*}
       Z^G_{\of}(\un^S,s) =\prod_{y\in Y_\of,\ j_y>0}\xi_F^S(1+b_y+j_ys).
  \end{align*}
\end{proposition}
  
\end{paragr}

\subsection{Principaux résultats}\label{ssec:resultats}

\begin{paragr}
 On continue avec la situation de la sous-section \ref{ssec:contrib nil}. Rappelons que $\of$ est une orbite nilpotente fixée. On reprend les notations de la sous-section \ref{ssec:une formule}. On dispose donc d'un sous-groupe de Levi semi-standard $M$ tel que $I_M^G(0)=\of$ ainsi que de l'ensemble $R=[r]$ qui indexe les lignes du diagramme de Young $Y_\of$.

\end{paragr}

\begin{paragr}[Ensemble $\lc(\of)$ et $\Pi(R)$.] ---   \label{S:ens Lof}Soit $\lc(\of) $ l'ensemble  des couples $(L,\of')$ formés d'un sous-groupe de Levi semi-standard $L$ et d'une $L$-orbite nilpotente $\of'$ dans $\lgo$ tels que $I_L^G(\of')=\of$.  Le groupe $W$ agit de manière évidente sur $\lc(\of)$. Pour  $(L,\of')\in \lc(\of)$, soit $\stab_W(L,\of')$ le  stabilisateur de $(L,\of')$ dans $W$.  Soit $W(L,\of')$ le quotient de $\stab_W(L,\of')$ par le sous-groupe  $W^L$.

  Pour tout $\pi\in \Pi(R)$, le couple $(L_\pi,\of_\pi)$ introduit au § \ref{S:ofpi}  appartient à $\lc(\of)$.
Soit $\SG_R=\prod_{i\geq 1}\SG_{\ell_{R,i}}$ le groupe des permutations des lignes de $R$ de même longueur. Il a  pour ordre $\ell_R!$ et il agit sur $\Pi(R)$. Il s'identifie naturellement au quotient du normalisateur de $M$ dans $W$ par le groupe de Weyl $W^M$.

Pour $\pi\in\Pi(R)$ et tout diagramme de Young $Y$, on note
\begin{align*}
  \ell_{\pi,Y}=|\{B\in\pi\mid Y_B=Y\}|.
\end{align*}

\begin{lemme}\label{lem:lcof}
  L'application $\Pi(R) \to \lc(\of)$ qui, à $\pi$, associe  $(L_\pi,\of_\pi)$ induit une bijection
  \begin{align*}
    \Pi(R) / \SG_R \simeq \lc(\of)/W.
  \end{align*}
   De plus, pour tout $\pi\in\Pi(R)$, on a
  \begin{align*}
    |\stab_{\SG_R}(\pi)|=\prod_{Y}\ell_{\pi,Y}!\ \prod_{B\in\pi}\ell_B!
    \quad\text{ et }\quad
    |W(L_\pi,\of_\pi)|=\prod_{Y}\ell_{\pi,Y}!\,,
  \end{align*}
  où les produits portent sur les diagrammes de Young $Y$.

\end{lemme}

\begin{preuve}
  Soit $(L,\of') \in \lc(\of)$. Comme l'induite de $\of'$ est $\of$, les composantes de l'orbite $\of'$ ont des diagrammes de Young dont la fusion donne celui de $\of$. On en déduit que l'application est surjective. Soit  $\pi,\pi'\in\Pi(R)$ et $w\in W$ qui conjugue $(L_\pi,\of_{\pi})$ en  $(L_{\pi'},\of_{\pi'})$. Quitte à translater à gauche  $w$ par un élément de $W^{L_{\pi'}}$, on peut supposer que $w$ appartient au normalisateur de $M$ dans $W$. Il s'ensuit que $\pi'$ est dans la $\SG_R$-orbite de $\pi$. Ainsi l'application est aussi injective.

  Un élément de $\SG_R$ qui stabilise $\pi$ permute les blocs de $\pi$ en préservant   leur diagramme. On obtient ainsi un morphisme surjectif de $\stab_{\SG_R}(\pi)$ vers le groupe des  permutations des blocs qui préservent le diagramme,  qui est d'ordre  $\prod_Y\ell_{\pi,Y}!$. Son noyau, qui  est   formé des permutations qui stabilisent chaque bloc $B$, est d'ordre   $\prod_{B\in\pi}\ell_B!$. Cela donne le premier ordre. Pour le second, on ne compte plus les permutations internes à un bloc $B$.  
\end{preuve}
\end{paragr}

\begin{paragr}[Des coefficients globaux. ] --- Soit $S\subset V_F$ un ensemble fini de places (éventuellement vide).   On définit
    \begin{align}\label{eq:Li}
      & L_0(s)= \log(\xi^{S,*}_F(1+s)/ \xi^{S,*}_F(1))\\
\nonumber      & L_b(s)= \log(\xi^{S}_F(1+b+s)/ \xi^{S}_F(1+b)) \ \forall b\geq 1.
    \end{align}
    qu'on voit tantôt comme des fonctions holomorphes au voisinage de $s=0$ et qui s'annulent en ce point, tantôt comme des séries formelles dans $s\CC[[s]]$. On passe d'un point de vue à l'autre en prenant la série de Taylor en $s=0$.  Suivant  § \ref{S:diff},   pour tout $C\in \mathscr{P}(R)$ non vide, on pose
     \begin{align}\label{eq:poids S}
     w_C=  w_{(L_b)_{b\geq 0}}(m_C^-,m_C^+,|C|-1),
     \end{align}
     où $w_{(L_b)_{b\geq 0}}$ est défini en \eqref{eq:wk1k2}.
On pose alors
     \begin{align}\label{eq:acC}
       a_C=\sum_{\tc} \prod_{B\in\tc}w_B
     \end{align}
     où la  somme  porte sur tous les hyperarbres  $\tc$  sur $C$. Notons que $a_C=1$ si $C$ est un singleton.
  On pose alors, pour tous $\pi \in \Pi(R)$ et  $\of_{\pi}=I_M^{L_\pi}(0)$,
  \begin{align}\label{eq:coef glob pi}
    a^{L_\pi}(S, \of_{\pi})=    \prod_{C\in \pi}  \frac{v_C  a _{C}}{\ell_C !}= \left( \prod_{k\in R}v_{m_k}\right) \prod_{C\in \pi}  \frac{  a _{C}}{\ell_C !},
      \end{align}
où $\ell_C !$ est défini au § \ref{S:YB}, $v_C=\prod_{k\in C}v_{m_k}$ avec $v_{m_k}$ défini en \eqref{eq:vm}.

\begin{lemme}\label{lem:inv a}
    Le coefficient  $a^{L_\pi}(S, \of_{\pi})$ ne dépend que de l'orbite de $\pi$ sous l'action de $\SG_R$.
  \end{lemme}

  \begin{preuve}
    Il s'agit de voir que $\prod_{C\in \pi}  \frac{v_C  a _{C}}{\ell_C !}$ ne dépend que de l'orbite de $\pi$ sous l'action de $\SG_R$. Il est clair sur la définition  que $\frac{v_C  a _{C}}{\ell_C !}$ ne dépend que des entiers $\ell_{C,i}$ pour $i\geq 1$ (nombre de lignes de longueur $i$). Un élément  $\sigma \in \SG_R$ envoie   la partition $\pi $ sur une partition $\sigma(\pi)$ de même cardinal et tout $C\in \pi$ s'envoie sur $\sigma(C)\in \sigma(\pi)$  tel que $\ell_{C,i}=\ell_{\sigma(C),i}$ pour tout  $i\geq 1$.  Le lemme s'ensuit.
  \end{preuve}

  Pour tout $(L,\of')\in \lc(\of)$, on pose alors
  \begin{align}\label{eq:coef glob}
    a^{L}(S, \of')=  a^{L_\pi}(S, \of_{\pi}),
  \end{align}
où  $\pi$ est une partition quelconque de $R$ telle que $(L,\of')$ et $(L_\pi,\of_\pi)$ ont même image dans $ \lc(\of)/W$. D'après les lemmes \ref{lem:lcof} et \ref{lem:inv a}, cette définition est loisible.
\end{paragr}

\begin{paragr}[Une formule limite pour les fonctions presque invariantes.] ---  Inspiré par \cite[théorème 10.1.1]{suvta}, pour tout $f\in \SI(\ggo(\AAA))$ et $s\in \CC$, on définit
  \begin{align}\label{eq:Sigmas}
\Sigma_\of(f,s)=\sum_{(L,\of')\in\lc(\of)/W}\frac{ \mu_L^G }{|W(L,\of')|}\,Z^L_{\of'}(f_L,s)\,\Theta^L_{\of'}(s).
  \end{align}
  où l'on somme sur l'ensemble fini $\lc(\of)/W$ des  $W$-orbites  dans $\lc(\of)$.  La fonction $\Theta^L_{\of'}(s)$ est celle introduite dans \cite[§ 7.3]{suvta}. Si $L=G_{n_1}\times \ldots \times G_{n_k}$ et $\of'=\of'_1\times \ldots \times \of'_k$, on a
  \begin{align*}
    \Theta^L_{\of'}(s)=\prod_{i=1}^k    \Theta^{G_{n_i}}_{\of'_i}(s),
  \end{align*}
où $\Theta^{G_{n_i}}_{\of'_i}(s)$ est la fonction introduite en \eqref{eq:Thetao}. La fonction  zêta $Z^L_{\of'}(f_L,s)$ est celle définie à la sous-section \ref{ssec:zetaglob}.

\begin{theoreme}\label{thm:une limite}
    Soit $S\subset V_F$ un ensemble fini non vide de places et $f_S\in \SI(\ggo(F_S))$. On a
    \begin{align}\label{eq:une limite}
      \lim_{s\to 0} s \Sigma_\of(f_S\otimes\un^S,s)=  \sum_{(L,\of')\in \lc(\of)}  |W^L| \,|W^G|^{-1} a^L(S,\of')   J_{L}^G(\of',f_S).
    \end{align}
  \end{theoreme}

La démonstration du théorème \ref{thm:une limite} se trouve \emph{in extenso} dans la sous-section \ref{ssec:une limite}.
  
  \begin{remarque}
    Lorsque $f$ est presque invariante et à support compact, de support  \og assez petit \fg, \cite[théorème 10.1.1]{suvta} affirme l'existence d'une limite pour le membre de gauche et que cette limite est précisément $J_\of(f)$. Le théorème   \ref{thm:une limite} montre, sans hypothèse de support compact, que la limite existe toujours et en donne une autre expression. Notons \emph{qu'une fois} les théorèmes \ref{thm:une limite} et \ref{thm:dvp fin} démontrés, on aura aussi prouvé l'égalité     $\lim_{s\to 0} s \Sigma_\of(f,s)=J_\of(f)$ pour \emph{toute} fonction  $f=f_S\otimes\un^S$ avec $f_S \in \SI(\ggo(F_S))$.
  \end{remarque}
  
\end{paragr}

\begin{paragr}[Le développement semi-local de la contribution $J_\of(f)$.] --- Soit $S\subset V_F$ un ensemble fini et non vide de places. Nous aurons besoin des  intégrales orbitales pondérées $J_L(\of',f_S)$ pour tout couple $(L,\of')\in \lc(\of)$. On a vu, au lemme \ref{lem:lcof}, qu'un tel couple est $W$-conjugué à un couple $(L_\pi,\of_\pi)$ pour $\pi\in \Pi(R)$. On pose alors
  \begin{align*}
     J_L(\of',f_S)= J_{L_\pi}(\of_\pi,f_S).
  \end{align*}
  Cette définition est loisible d'après le lemme suivant. Le lecteur, mal à l'aise avec cette définition apparemment \emph{ad hoc},  pourra consulter \cite[théorème 8.5.1, remarque 8.5.2]{scuft} pour vérifier qu'elle coïncide bien avec celle d'Arthur.

  \begin{lemme}
    \label{lem:new def IOP}
    Soit  $w\in W$ qui  normalise $M$ et qui  envoie $(L_\pi,\of_\pi)$ sur $(L_{\pi'},\of_{\pi'})$. On a, pour tout $f_S\in \Sc(\ggo(F_S))$,
    \begin{align*}
       J_{L_\pi}(\of_\pi,f_S)=J_{L_{\pi'}}(\of_{\pi'},f_S).
    \end{align*}
  \end{lemme}

  \begin{preuve}
      Soit  $w\in W$ qui  normalise $M$ et qui  envoie $(L_\pi,\of_\pi)$ sur $(L_{\pi'},\of_{\pi'})$. Les intégrales $ J_{L_\pi}(\of_\pi,f_S)$ et  $J_{L_{\pi'}}(\of_{\pi'},f_S)$ sont toutes deux données par  l'intégrale  \eqref{eq:IOP semiloc} (pour $Q=G$). Il suffit de montrer qu'on a $v_{L_\pi}^G(\yc_U)=v_{L_{\pi'}}^G(\yc_U)$ pour tout $U\in \of(F_S)$. Vérifions-le. Il suffit de traiter le cas $S=\{v\}$ et de montrer qu'on a $v_{L_\pi}^G(\yc_g)=v_{L_{\pi'}}^G(\yc_g)$ pour tout $g\in G(F_v)$. Le premier poids est le \og volume\fg{}  de la famille $(G,L_\pi)$-orthogonale déduite de la famille  $(R_P(g))_{P\in\pc(M)}$ (ce n'est pas la famille $\yc_g$ mais un translaté, ce qui ne change pas le \og volume\fg). On peut interpréter le second, à l'aide de l'isomorphisme $\ago_{L_\pi}^G \to \ago_{L_{\pi'}}^G$ induit par $w$, comme le \og volume\fg{}  de la famille $(G,L_\pi)$-orthogonale déduite de la famille  $(w^{-1}\cdot R_{wPw^{-1}}(g))_{P\in\pc(M)}$ (où $\cdot$ désigne l'action de $w$ sur $\ago_M^G$). Or, par définition, voir § \ref{S:Yg}, on a $R_{wPw^{-1}}(g)=H_{wPw^{-1}}(ww_P g)=w\cdot H_P(w_P g)$. Les \og volumes\fg{} sont donc ceux d'une même famille   $(G,L_\pi)$-orthogonale. 
    \end{preuve}
    
    On peut alors énoncer le principal résultat de cet article.   Il donne une formule explicite pour les coefficients introduits par Arthur dans \cite{ar_unipvar}.
  
  \begin{theoreme}\label{thm:dvp fin}
    Soit $S\subset V_F$ un ensemble fini et non vide de places.  Pour tout $f_S\in \Sc(\ggo(F_S))$, on a
  \begin{align*}
      J_\of(f_S\otimes \un^S)=  \sum_{(L,\of')\in \lc(\of) }   |W^L| \, |W^G|^{-1} a^{L}(S,\of') J_L(\of',f_S).
  \end{align*}
  En particulier, les coefficients  $a^{L}(S,\of') $ définis en \eqref{eq:coef glob pi} et \eqref{eq:coef glob} sont égaux aux coefficients implicitement définis par Arthur pour $G=GL(n)$ dans \cite[théorème 8.1]{ar_unipvar}, via l'identification donnée par $X\mapsto I_n+X$ entre le cône nilpotent de $\ggo$ et la variété unipotente de $G$.
  \end{theoreme}

  \begin{preuve}
    Notons $a^{L}_{Ar}(S,\of') $ les coefficients qu'Arthur définit dans \cite[théorème 8.1]{ar_unipvar} pour le groupe $G=GL(n)$ (modulo l'identification entre  cône nilpotent et  variété unipotente). On va en fait admettre  que la définition d'Arthur vaut pour tout ensemble $S$, cf. remarque \ref{rq:ext arthur} ci-dessous. Par \cite[corollaire  8.3]{ar_unipvar}, on a donc, pour tout $f_S\in \Sc(\ggo(F_S))$,
 \begin{align*}
      J_\of(f_S\otimes \un^S)=  \sum_{(L,\of')\in \lc(\of) }   |W^L| \, |W^G|^{-1} a^{L}_{Ar}(S,\of') J_L(\of',f_S).
 \end{align*}
  En effet, la distribution notée $J_U$ dans  \cite[corollaire  8.3]{ar_unipvar} est la valeur en $T=0$ d'un polynôme en $T$,  noté $J_U^T$,  qui est caractérisé par l'asymptotique (4.3) de  \cite[théorème 4.2]{ar_unipvar}. Par ailleurs, il résulte alors de  \cite[théorème 1.2.1]{cuft} que $J_\of$ est aussi la valeur en $T=0$ d'un polynôme en $T$ qui vérifie la même asymptotique. De la sorte, on peut identifier, \emph{mutatis mutandis}, la distribution $J_U$ à la distribution $J_\of$. Plus exactement, on considère les distributions $J_U$ et $J_\of$ comme formes linéaires respectivement sur $\Cc(G(F_S))$ et $\Sc(\ggo(F_S))$. Le lien entre les deux se fait via l'exponentielle pour des fonctions supportées dans un voisinage assez petit de l'élément neutre.

    Les coefficients d'Arthur sont définis par récurrence, cf. le début de la preuve de \cite[théorème 8.1]{ar_unipvar}. En particulier, pour un sous-groupe de Levi propre $L$, on écrit $L=G_{n_1}\times \ldots \times G_{n_k}$ et $\of'=\of'_1\times \ldots \times \of'_k$, alors on  a
    \begin{align*}
      a^{L}_{Ar}(S,\of') =\prod_{i=1}^k    a^{G_{n_i}}_{Ar}(S,\of'_i). 
    \end{align*}
    Si $\of_i'$ est l'orbite nulle $(0)$, alors Arthur donne une formule dans \cite[théorème 8.5]{ar_unipvar} pour le coefficient correspondant à savoir  $a^{G_{n_i}}_{Ar}(S,\of'_i)=v_{n_i}$. C'est aussi ce que donne la formule \eqref{eq:coef glob}. Plus généralement, par récurrence, on va supposer qu'on a l'égalité $a^{G_{n'}}_{Ar}(S,\of')=a^{G_{n'}}(S,\of')$ pour tout $n'<n$ et toute orbite nilpotente $\of'$ dans $G_{n'}$;  le cas $n'=1$ amorce la récurrence vu qu'alors on a $\of'=(0)$. Il s'ensuit que, pour tout couple $(L,\of')\in \lc(\of)$ avec  $L\subsetneq G$, on a $a^{L}_{Ar}(S,\of')=a^{L}(S,\of')$.

     Posons
  \begin{align*}
      D_\of(f_S)=  \sum_{(L,\of')\in \lc(\of) }   |W^L| \, |W^G|^{-1} a^{L}(S,\of') J_L(\of',f_S).
  \end{align*}

  Il s'agit de voir qu'on a $J_\of(f_S\otimes \un^S)- D_\of(f_S)=0$   pour tout $f_S\in \Sc(\ggo(F_S))$. Par l'hypothèse de récurrence, on a
  \begin{align*}
    J_\of(f_S\otimes \un^S)- D_\of(f_S) =  (a^{G}_{Ar}(S,\of) -a^{G}_{}(S,\of))   J_G(\of,f_S). 
  \end{align*}
  On va prouver qu'on a
  \begin{align}
    \label{eq:but des a}
    (a^{G}_{Ar}(S,\of) -a^{G}_{}(S,\of))   J_G(\of,\un_S)=0;
  \end{align}
vu qu'on a $J_G(\of,\un_S)=1$, cela permettra de conclure qu'on a $a^{G}_{Ar}(S,\of) =a^{G}_{}(S,\of) $ et ainsi d'achever la récurrence et la preuve du théorème.   Supposons pour le moment qu'on a  $V_{F,\infty}\subset S$. Pour  $v\in V_{F,\infty}$ et $X_v\in \ggo(F_v)$ soit $ \|X_{v}\|_v^2$  la somme des carrés des modules des coefficients de $X_v$ dans la base des matrices élémentaires, cf. § \ref{S:mes Lie}.   Pour $X=(X_v)_{v\in S}\in \ggo(F_{S})$, on pose  $\|X\|^2=\sum_{v\in  V_{F,\infty}}    \|X_{v}\|_v^2$. Soit $\chi$ une fonction lisse à support compact sur $\RR$ qui vaut $1$ sur $[-1;1]$. Soit $N\geq 1$ et 
  \begin{align*}
 f_{S,N}:   X\in \ggo(F_S) \mapsto    \chi( \|X\|^2/N) \un_S(X).
  \end{align*}
Soit $v_0\in S$.   Pour tout  $t\in F_{v_0}^\times$ , soit $f_{S,N}^t\in \Sc(\ggo(F_S))$ définie par $f_{S,N}^t(  (X_v)_{v\in S})=   f_{S,N}(   ((X_v)_{v\in S,v\not=v_0}, tX_{v_0}))$.  Les fonctions $f_{S,N}$ et  $f_{S,N}^t$ sont  des fonctions dans $\Sc(\ggo(F_S))$ qui sont à support compact et presque invariantes, vu qu'elles sont  invariantes à gauche et à droite par $K_S=\prod_{v\in S}K_v$. De plus, pour $|t|_{v_0}$ assez grand (cette notion va dépendre de $N$), le support de la fonction   $f_{S,N}^t$ est \og suffisamment petit\fg, cf. \cite[remarque 9.1.2]{suvta} de sorte que \cite[théorème 10.1.1]{suvta} implique qu'on a
  \begin{align*}
    J_\of(f_{S,N}^t\otimes \un^S)=\lim_{s\to 0} s \Sigma_\of(f_{S,N}^t\otimes \un^S,s).
  \end{align*}
  Le théorème \ref{thm:une limite} affirme que $D_\of(f_{S,N}^t)$ est précisément cette limite. On en déduit que  pour tout $N\geq 1$ et $|t|_{v_0}$  grand devant $N$,
  \begin{align*}
    (a^{G}_{Ar}(S,\of) -a^{G}_{}(S,\of))   J_G(\of,f_{S,N}^t)=0. 
  \end{align*}
  À ce stade, on utilise l'homogénéité des intégrales orbitales nilpotentes, évidente par la formule \eqref{eq:orb terme cst} et l'égalité  bien connue  $\dim(\of)=\dim(G)-\dim(M)$, 
  \begin{align*}
    J_G(\of,f_{S,N}^t)=|t|_{v_0}^{-\dim(\of)/2}  J_G(\of,f_{S,N}).
  \end{align*}
  On a donc pour tout $N\geq 1$
   \begin{align*}
    (a^{G}_{Ar}(S,\of) -a^{G}_{}(S,\of))   J_G(\of,f_{S,N})=0. 
   \end{align*}
   Or,  on a $f_{S,N}\to \un_S$ pour $N\to+\infty$. Par continuité de l'application $f_S\in \Sc(\ggo(F_S))\mapsto J_G(\of,f_S)$, on obtient  \eqref{eq:but des a} ce qui conclut la démonstration pour $V_{F,\infty}\subset S$.

   Considérons maintenant le cas général. On pose $S'=V_{F,\infty}\cup S$ et $S_\infty=V_{F,\infty}\cap S$.   Soit   $f_S\in\SI(\ggo(F_S))$ et $f=f_S\otimes \un ^S\in \SI(\ggo(\AAA))$. D'après ce qui précède, le théorème \ref{thm:dvp fin} vaut pour $S'$, et en comparant avec le théorème \ref{thm:une limite} appliqué à $S'$, on obtient 
   \begin{align*}
     J_\of(f_S\otimes \un^S)&=      J_\of( (f_S\otimes \un_{V_{F,\infty}\setminus S_\infty}) \otimes\un^{S'})\\
     &= \lim_{s\to 0} s\Sigma_\of(f).
   \end{align*}
   À ce stade, on peut utiliser le théorème \ref{thm:une limite} appliqué à $S$. On obtient alors la formule \eqref{eq:une limite} pour tout $f_S\in\SI(\ggo(F_S))$. Pour $f_S=\un_S$ on obtient \eqref{eq:but des a} ce qui conclut.
      \end{preuve}

   \begin{remarque}\label{rq:ext arthur}
     La preuve présentée utilise le travail d'Arthur \cite{ar_unipvar} ce qui permet de faire le lien avec les coefficients qu'Arthur construit. Pour éviter ces contorsions,  on peut faire appel directement aux constructions de  \cite{cuft}. Par récurrence, on montre que la distribution
    \begin{align*}
   f_S\in \Sc(\ggo(F_S))   \mapsto J_\of(f_S\otimes \un^S) - \sum_{(L,\of')\in \lc(\of), L\subsetneq G }   |W^L| \, |W^G|^{-1} a^{L}(S,\of') J_L(\of',f_S)
    \end{align*}  
    est invariante sous l'action adjointe de $G(F_S)$. Cette étape est similaire à \cite[bas de p. 1269]{ar_unipvar}: elle repose sur les propriétés similaires de covariance sous l'action adjointe de $G(F_S)$ de la  distribution $f_S\mapsto J_\of(f_S\otimes \un^S) $ et des intégrales orbitales pondérées. Comme la distribution ne dépend en fait que des valeurs de $f_S$ sur l'orbite $\of(F_S)$, elle est égale à un coefficient près à $J_G(\of,f_S)$. On montre ensuite comme dans la preuve du théorème \ref{thm:dvp fin}  que ce coefficient est précisément $a^G(S,\of)$.
  \end{remarque}
\end{paragr}

\begin{paragr}[Le cas de la fonction unité.] --- Donnons pour conclure deux formules pour  $J_\of(\un)$. Voici la première.
  
  \begin{corollaire}
    \label{cor:unite}
    On a $J_\of(\un)=a^G(\emptyset,\of)$.
  \end{corollaire}

  \begin{preuve}
    Elle est donnée au § \ref{S:cor unit}.
  \end{preuve}

La seconde est dans l'esprit de \cite[conjecture 11.4.1]{suvta}. Pour cela, pour chaque diagramme de Young $Y$, on introduit la fonction  de la variable $s\in \CC$
  \begin{align*}
    \zc_{Y}(s)=\prod_{y\in Y} \xi_F(1+b_y+ (1+b_y+j_y)s).
  \end{align*}
  Soit $\of$ une orbite nilpotente, $R$ l'ensemble des lignes de $Y_\of$. Pour tout $B\subset R $ non vide, soit $Y_B$ le diagramme de Young dont les lignes sont celles dans $B$.

  \begin{theoreme}\label{thm:conjsuvta}
    L'expression
    \begin{align}\label{eq:conjsuvta}
     s  (\ell_R!)^{-1} \sum_{\pi\in \Pi(R)}  \mu(\pi) \Big(\prod_{B\in\pi}\ell_B!\,\zc_{Y_B}(s)\Big) 
    \end{align}
    est holomorphe en $s=0 $ et sa valeur en ce point est $J_\of(\un)$.
  \end{theoreme}

  \begin{remarque} 
    Un calcul similaire à celui effectué dans la preuve de la proposition \ref{prop:reecriture} montre que l'expression considérée est égale à celle introduite dans \cite[conjecture 11.4.1]{suvta}. En particulier, le théorème ci-dessus prouve cette conjecture pour tout corps de nombres.
  \end{remarque}

  \begin{preuve}
    Elle se trouve au § \ref{S:conjsuvta}.
  \end{preuve}
\end{paragr}

\subsection{Démonstration du théorème \ref{thm:une limite} et autres}\label{ssec:une limite}

\begin{paragr} On reste dans le cadre de la sous-section \ref{ssec:resultats}. On va donner la démonstration du théorème \ref{thm:une limite}.  On trouvera aussi aux §§ \ref{S:cor unit} et \ref{S:conjsuvta} les démonstrations du corollaire \ref{cor:unite} et du théorème \ref{thm:conjsuvta}.
\end{paragr}

\begin{paragr}[Réécriture.] --- On commence par réécrire $ \Sigma_\of(f,s)$ de manière plus combinatoire.
  
\begin{proposition}\label{prop:reecriture}
   Pour tout $f\in \SI(\ggo(\AAA))$, on a 
    \begin{align*}
     \ell_R! \Sigma_\of(f,s)=\sum_{\pi\in \Pi(R)}  \mu(\pi) \Big(\prod_{B\in\pi}\ell_B!\,\Theta_{\of_B}(s)\Big)\,Z^{L_\pi}_{\of_{\pi}}(f_{L_\pi},s).
    \end{align*}
  \end{proposition}

  \begin{preuve}
    On utilise le lemme \ref{lem:lcof} et le fait qu'on a 
  \begin{align*}
    & \of_\pi= (\of_B)_{B\in \pi},  \text{   } &\Theta^{L_\pi}_{\of_\pi}(s)=\prod_{B\in \pi}\Theta_{\of_B}(s),\\
      &\mu_{L_\pi}^G= \mu(\pi) .
      \end{align*}
  Il vient alors
  \begin{align*}
    \Sigma_\of(f,s)&=\sum_{\pi\in \Pi(R)  }  \mu(\pi)   \frac{|\stab_{\SG_R}(\pi)|}{|\SG_R  |}  \frac1{|W(L_\pi,\of_\pi)|  }    \Big(\prod_{B\in\pi}\Theta_{\of_B}(s)\Big)\,Z^{L_\pi}_{\of_{\pi}}(f_{L_\pi},s)\\
    &= \frac1{ |\SG_R|}\sum_{\pi\in \Pi(R)  }  \mu(\pi) \Big(\prod_{B\in\pi}\ell_B!\,\Theta_{\of_B}(s)\Big)\,Z^{L_\pi}_{\of_{\pi}}(f_{L_\pi},s)
  \end{align*}
ce qui donne le résultat.

  \end{preuve}

\end{paragr}

\begin{paragr}Soit $\pi\in \Pi(R)$ et $f_S\in \SI(\ggo(F_S))$.  Soit  $f=f_S\otimes \un^S$. On a alors 

  \begin{align*}
    Z^{L_\pi}_{\of_{\pi}}(f_{L_\pi},s)= \tilde Z^{L_\pi}_{\of_{\pi}}(f_{S,L_\pi},s)   \prod_{B\in \pi}   \big(Z^{G_B}_{\of_{B}}(\un^S_{B},s)   \prod_{v\in S}   Z^{G_B}_{\of_{B}}(\un_v,0)\big),
  \end{align*}
  où la fonction zêta normalisée $\tilde Z^{L_\pi}_{\of_{\pi}}(f_{S,L_\pi},s) $ est définie au § \ref{S:zeta norm semiloc} et $\un_{B}^S$ est la fonction unité hors $S$ sur l'algèbre de Lie de $G_B$. Les autres fonctions zêta sont celles introduites dans la sous-section \ref{ssec:zetaglob}. Pour $B\in \pi$, on pose
  \begin{align*}
    g_B(s)&=  s^{|B|} \Big(\prod_{i\in B} v_{m_i}\Big)^{-1}  \ell_B!\,\Theta_{\of_B}(s)  Z^{G_B}_{\of_{B}}(\un^S_{B},s)   \prod_{v\in S}   Z^{G_B}_{\of_{B}}(\un_v,0).
  \end{align*}

  \begin{lemme}
    On a      $ g_B(0)=1$.
  \end{lemme}

  \begin{preuve} Soit  $d'_i$ le nombre de colonnes de taille $i$ dans $Y_B$ et $k$ la taille de la colonne la plus grande.     Soit $t'$ le nombre de longueurs de lignes distinctes dans $B$. Un calcul élémentaire fondé sur la proposition \ref{prop:zeta unS}  montre qu'on a
    \begin{align*}
      s^{|B|-t'}  Z^{G_B}_{\of_{B}}(\un^S_{B},s)   \prod_{v\in S}   Z^{G_B}_{\of_{B}}(\un_v,0) \to_{s\to 0}  \frac{\prod_{i\in B} v_{m_i}}{ \prod_{i=1}^k v_{d_i'}\prod_{i=1, \ell_{B,i}\not=0}^{m_B^+}(\ell_{B,i}-1)!}.
    \end{align*}
    Rappelons que $\ell_{B,i}$ est défini au § \ref{S:YB}.     Par ailleurs, il résulte du théorème \ref{thm:Thetao} et du lemme \ref{lem:tildetheta} assertion 2 qu'on a
    \begin{align*}
      s^{t'} \Theta_{\of_B}(s) \to_{s\to 0}\big( \prod_{i=1}^k v_{d_i'}\big) \left(\prod_{i=1, \ell_{B,i}\not=0}^{m_B^+} \ell_{B,i}\right)^{-1} .
    \end{align*}
    Le lemme s'en déduit.
  \end{preuve}

\end{paragr}

\begin{paragr}   On définit un élément  $g\in \Ac^1[[s]]$ en  posant $g_\emptyset=1$ et en identifiant $g_B(s)$ à un élément de $\ec_B^*$ donné par une fonction polynomiale constante. Soit $\kappa( g)\in \Ac^0[[s]]$ déduit de $g$ par la définition \ref{def:cumulant}.

  \begin{lemme} \label{lem:asym gC} Pour tout $C\in \mathscr{P}(R)$ non vide, on a 
    \begin{align*}
          \kappa(g)_C(s)=    a_C s^{|C|-1}+O(s^{|C|}),
    \end{align*}
    où $a_C$ est défini en \eqref{eq:acC} et dépend du choix de $S$. Ici $S$ peut être vide.  
  \end{lemme}
  
  \begin{preuve}
    On peut définir $\log(g_B(s))\in s\CC[[s]]$. Notons qu'avec les définitions \eqref{eq:Li} on a 
    \begin{align*}
      \log(g_B(s))=   \sum_{y\in Y_B}L_{b_y}(j_y s)+ \log( \tilde \Theta_{\of_B}(s)),
    \end{align*}
    où $\tilde \Theta_{\of_B}(s)$ est défini en \eqref{eq:tildeTheta}.    En imitant les constructions du § \ref{S:diff}, on pose, pour tout $C\in \mathscr{P}(R)$,
    \begin{align*}
          \varphi_C(s)=\sum_{B\subset C}(-1)^{|C\setminus B|}\log(g_B(s)) \in  s\CC[[s]].
    \end{align*}
    Il résulte alors du lemme \ref{lem:asym phi} et de la proposition  \ref{prop:somme alt}, qu'on a   $\varphi_C(s)=w_C s^{|C|-1}+ O(s^{|C|})$ où $w_C$ est défini en \eqref{eq:poids S}. On observe qu'on a $w_C=0$ si $C$ est  un singleton. On a donc
    \begin{align*}
      \exp(\varphi_C(s))= \left\lbrace\begin{array}{l} 1+O(s) \text{ si } C \text{ est un singleton;}\\
       1+ w_C  s^{|C|-1}+ O(s^{|C|})  \text{ sinon.}
         \end{array}\right.
    \end{align*}
    Comme $g_C(s)=\prod_{B\subset C } \exp( \varphi_B(s))$, il résulte du lemme \ref{lem:hypertree} qu'on a
    \begin{align*}
      \kappa(g)_C(s)= s^{|C|-1}\sum_{\tc} \prod_{B\in\tc}w_B +O(s^{|C|}),
      \end{align*}
      où la  somme  porte sur tous les hyperarbres  $\tc$  sur $C$. Il suffit alors de comparer avec la définition \eqref{eq:acC}.
  \end{preuve}
\end{paragr}

\begin{paragr}  On définit un élément de $\Ac_R[[s]]$ par
  \begin{align*}
    b(s)&=  \sum_{\pi\in \Pi(R)}  \mu(\pi) \prod_{B\in \pi}  g_B(s) \exp(s\delta_B).
  \end{align*}

On a alors
  \begin{equation}\label{eq:sigmafo}
    \ell_R! s \Sigma_\of(f,s)= v_M s^{1-r}   \bg b(s), f_S\bd .
 \end{equation}

Par le lemme \ref{lem:vers Mob}, on a, pour tout $B\in \mathscr{P}(R)$ non vide, $g_B=\sum_{\rho\in \Pi(B)} \prod_{C\in \rho} \kappa(g)_C$. On en déduit qu'on a   $b(s)= \sum_{\rho\in \Pi(R)}   c_\rho(s)$ où l'on pose pour tout $\rho\in \Pi(R)$

  \begin{align} 
    c_\rho(s)=    \Big( \prod_{C\in \rho}   \kappa(g)_C(s) \Big)  \Big(  \sum_{\pi\in \Pi(R),\pi\geq \rho }  \mu(\pi)  \prod_{B\in \pi}\exp(s\delta_B)\Big)
  \end{align}

\begin{proposition}\label{prop:estimee}
    Soit $\rho\in \Pi(R)$. On a 
    \begin{align*}
    \bg c_\rho(s),f_S\bd      =   s^{r-1} \big(\prod_{C\in \rho}a_C \big)  J_{L_\rho}^G(\of_\rho,f_S)+ O(s^{r}).
    \end{align*}
    
  \end{proposition}

  \begin{preuve}
    On pose $L=L_\rho\in \lc^G(M)$. On a explicitement
    \begin{align*}
      \bg c_\rho(s),f_S\bd      =     \Big( \prod_{C\in \rho}   \kappa(g)_C(s) \Big)     \bg \sum_{\pi\in \Pi(R),\pi\geq \rho }  \mu(\pi)  \prod_{B\in \pi}\exp(s\delta_B)     , f_S\bd
    \end{align*}

    D'une part, d'après le lemme \ref{lem:asym gC}, on  a
    \begin{align*}
      \prod_{C\in \rho}   \kappa(g)_C(s) &=    s^{r_M^L}   \prod_{C\in \rho} a_C+ O(s^{1+r_M^L}).
        \end{align*}
    D'autre part, d'après l'extension évidente de la proposition \ref{prop:accoup} au cas d'un ensemble fini qui n'est pas forcément un singleton, on a 
    \begin{align*}
        \bg \sum_{\pi\in \Pi(R),\pi\geq \rho }  \mu(\pi)  \prod_{B\in \pi}\exp(s\delta_B)     , f_S\bd=   s^{r_L^G}   J_{L}^G(\of_\rho,f_S)+ O(s^{r_L}).
    \end{align*}
    Le résultat  est alors clair vu qu'on a $r=r_M$. 
  \end{preuve}

\end{paragr}

\begin{paragr}[Fin de la démonstration du théorème \ref{thm:une limite}.] ---  On part de l'expression \eqref{eq:sigmafo} qui donne
  \begin{align*}
    s \Sigma_\of(f,s)= v_M s^{1-r} |\SG_R|^{-1}   \bg b(s), f_S\bd,
  \end{align*}
  on utilise   ensuite $b(s)= \sum_{\rho\in \Pi(R)}   c_\rho(s)$  et la proposition \ref{prop:estimee} pour estimer l'accouplement $\bg c_\rho(s),f_S\bd$. On obtient
  
    \begin{align*}
    s \Sigma_\of(f,s)= v_M |\SG_R|^{-1} \sum_{\pi\in \Pi(R)}  \big(\prod_{C\in \pi}a_C \big)   J_{L_\pi}^G(\of_\pi,f_S)+ O(s).
    \end{align*}
On utilise alors l'égalité $v_M=\prod_{C\in \pi} v_C$ pour tout $\pi\in \Pi(R)$ et   le lemme \ref{lem:lcof} pour réécrire le terme principal sous la forme suivante 
    \begin{align*}
      v_M |\SG_R|^{-1} \sum_{\pi\in \Pi(R)}  \big(\prod_{C\in \pi}a_C \big)   J_{L_\pi}^G(\of_\pi,f_S)&= \sum_{\pi\in \Pi(R)/\SG_R} |\stab_{\SG_R}(\pi)|^{-1}  \big(\prod_{C\in \pi} v_C a_C \big)   J_{L_\pi}^G(\of_\pi,f_S)\\
                                                                                                      &=\sum_{(L,\of')\in \lc(\of)/W}   |W(L,\of')|^{-1} \big(\prod_{C\in \pi} \frac{v_C a_C}{\ell_C !} \big)   J_{L}^G(\of',f_S)\\
      &= \sum_{(L,\of')\in \lc(\of)}  |W^L| |W|^{-1} a^L(S,\of')   J_{L}^G(\of',f_S).
    \end{align*}
\end{paragr}

\begin{paragr}[Démonstration du corollaire \ref{cor:unite}.] --- \label{S:cor unit}Pour $S=\emptyset$, la fonction $g_B$ prend la définition suivante:
   \begin{align*}
    g_B(s)&=  s^{|B|} \Big(\prod_{i\in B} v_{m_i}\Big)^{-1}  \ell_B!\,\Theta_{\of_B}(s)  Z^{G_B}_{\of_{B}}(\un_{B},s).
  \end{align*}
  On a encore $g_B(0)=1$. L'égalité \eqref{eq:sigmafo} prend alors la forme
   \begin{equation}\label{eq:sigmafobis}
    \ell_R! s \Sigma_\of(f,s)= v_M s^{1-r}  \kappa(g)_R.
 \end{equation}
 Par le lemme \ref{lem:asym gC} on a, 
 \begin{align*}
    s \Sigma_\of(f,s)\to v_M a_R/\ell_R!=a^G(\emptyset,\of).
 \end{align*}
 On conclut par les théorèmes \ref{thm:dvp fin} et \ref{thm:une limite} appliqués à $\un_S\otimes \un^S$ pour un ensemble $S\subset V_F$ fini quelconque non vide.
\end{paragr}

\begin{paragr}[Démonstration du théorème \ref{thm:conjsuvta}.] --- \label{S:conjsuvta}
  On pose
  \begin{align*}
    g_B(s)&=  s^{|B|} \Big(\prod_{i\in B} v_{m_i}\Big)^{-1}  \ell_B!  \zc_{Y_{B}}(s). 
  \end{align*}
  Cette fonction est holomorphe en $s=0$ et $g_B(0)=1$. L'expression \eqref{eq:conjsuvta} est donc égale à
  \begin{align*}
    \frac{  \prod_{i\in R} v_{m_i}}{   \ell_R!  s^{|R|-1}   }  \kappa(g)_R.
  \end{align*}
Comme ci-dessus, on  conclut alors par les lemmes \ref{lem:hypertree} et \ref{lem:asym phi} utilement complétés par la remarque  \ref{rq:asym} que cette fonction a pour limite  $a^G(\emptyset,\of)$. On conclut par le corollaire \ref{cor:unite}.  
\end{paragr}

\bibliography{biblio}
\bibliographystyle{alpha}

\begin{flushleft}
Pierre-Henri Chaudouard \\
Université Paris Cité\\
IMJ-PRG \\
Bâtiment Sophie Germain\\
8 place Aurélie Nemours\\
F-75013 PARIS \\
France\\
\medskip
Institut Universitaire de France\\
\medskip

email:\\
Pierre-Henri.Chaudouard@imj-prg.fr \\
\end{flushleft}

\end{document}